\documentclass[11pt]{amsart}
\usepackage[T1]{fontenc}
\usepackage{lmodern,microtype,amsmath,amssymb,amsthm,mathtools}
\usepackage[margin=1in]{geometry}
\usepackage[colorlinks=true,allcolors=blue]{hyperref}
\hypersetup{pdftitle={Exotic spheres with positive sectional curvature in infinitely many even dimensions},pdfauthor={Fernando Galaz-Garcia}}
\numberwithin{equation}{section}
\newtheorem{theorem}{Theorem}[section]
\newtheorem{proposition}[theorem]{Proposition}
\newtheorem{lemma}[theorem]{Lemma}
\newtheorem{corollary}[theorem]{Corollary}

\newtheorem{theoremAlph}{Theorem}

\newtheorem{corollaryAlph}[theoremAlph]{Corollary}

\theoremstyle{definition}\newtheorem{definition}[theorem]{Definition}
\theoremstyle{remark}\newtheorem{remark}[theorem]{Remark}

\newcommand{\R}{\mathbb R}\newcommand{\Z}{\mathbb Z}\newcommand{\Q}{\mathbb Q}\newcommand{\HH}{\mathbb H}
\newcommand{\F}{\mathbb F}
\newcommand{\K}{\mathcal K}\newcommand{\J}{\mathcal J}
\DeclareMathOperator{\SO}{SO}\DeclareMathOperator{\Diff}{Diff}\DeclareMathOperator{\im}{Im}
\DeclareMathOperator{\coker}{coker}\DeclareMathOperator{\Ext}{Ext}\DeclareMathOperator{\hofib}{hofib}
\DeclareMathOperator{\holim}{holim}\DeclareMathOperator{\AN}{AN}
\newcommand{\id}{\mathrm{id}}

\newcommand{\Lone}{L(1)_{23}}
\newcommand{\tmf}{\mathit{tmf}}

\newif\ifextended
\ifdefined\extendedversion\extendedtrue\fi

\title[Exotic spheres with positive sectional curvature]{Exotic spheres with positive sectional curvature in infinitely many even dimensions}
\author{Fernando Galaz-Garc\'ia}
\address{Department of Mathematical Sciences, Durham University, Durham, United Kingdom}
\email{fernando.galaz-garcia@durham.ac.uk}
\date{14 December 2026}
\begin{document}
\begin{abstract}
We introduce sphere skipping, a construction that produces higher-dimensional star homotopy spheres, which are
quotients of special $S^3$--$S^3$ bundles in the sense of Speran\c ca, from a given such sphere by composing with maps between
spheres. Using this technique, we show that for every integer $t\geq0$ there is an exotic sphere of dimension $40+144t$ that is a
star homotopy sphere, and hence carries a Riemannian metric of strictly positive sectional curvature. These even-dimensional
homotopy spheres are obtained from an exotic star sphere of dimension $30$ by composing with elements of the stable homotopy groups of
spheres that are detected by the $v_2$-periodic $\beta$-family at the prime $3$. The main step is to show that these elements
come from maps to $S^{23}$. Along the way, we show that every homotopy sphere of dimension $13$ or $30$, and every homotopy
$23$-sphere of order three, is a star homotopy sphere, and hence carries positive sectional curvature. For the
$13$-spheres, both facts have also been obtained by Chen, Deng and Ni, and, independently of this work, Liu, Liu and Yau have obtained
the $13$-spheres and an order-three $23$-sphere by the same compositions.
\end{abstract}

\maketitle
\enlargethispage{3pt}
\section{Introduction and results}
Exotic spheres are a natural setting for investigating how curvature interacts with smooth structures. For scalar
curvature, the question is settled in all dimensions other than $4$. In dimensions $2$ and $3$, every homotopy sphere
is diffeomorphic to the standard sphere~\cite[pp.~504--505]{KM}, \cite[Corollary~0.2(a), p.~x]{MorganTian}. In dimensions at least five, a
homotopy sphere carries a metric of positive scalar curvature if and only if its $\alpha$-invariant
vanishes~\cite[p.~46]{Hitchin}, \cite[Theorem~A, p.~512]{Stolz}, and every homotopy sphere that bounds a parallelisable manifold
carries a metric of positive Ricci curvature~\cite[Theorem~2.1, p.~638]{Wraith}. Sectional curvature is more rigid. In a seminal work,
Gromoll showed that the closer the pinching constant of a Riemannian metric on a homotopy sphere is to $1$, the more
smooth structures are ruled out~\cite[Satz, p.~370]{Gromoll}. Brendle and Schoen showed that strict $1/4$-pinching
singles out the standard smooth structure~\cite[Theorem~1, p.~287]{BrendleSchoen}, and in dimensions above $24$ every simply connected
compact positively curved manifold known until recently was diffeomorphic to a compact rank-one symmetric
space~\cite[p.~26]{WilkingSurvey}; see also the surveys~\cite[pp.~5--10 and~13]{Ziller} and~\cite[pp.~120--121]{GroveSurvey}. For over fifty years, the main candidate among exotic spheres to admit positive sectional
curvature was the Gromoll--Meyer sphere~\cite[p.~401]{GM}, which carries nonnegative sectional curvature. Recently, Ouyang, and
Guo, Fang and Lu, constructed positively curved metrics on it~\cite[Theorem~1.1, p.~2]{Ouyang}, \cite[Theorem~1.1 and Corollary~1.2, p.~2]{GFL}; an earlier construction was
proposed by Petersen and Wilhelm~\cite[p.~2]{PW}.

In dimension $7$, every homotopy sphere was known to carry a metric of nonnegative sectional curvature, by work of
Grove and Ziller on the Milnor spheres~\cite[Theorem~A, p.~331]{GroveZiller} and of Goette, Kerin and Shankar~\cite[Theorem~A,
p.~830]{GKS}. Gluing methods have changed this picture. He, Liu and Yau put strictly positive sectional curvature on
every homotopy $7$-sphere, by building positively curved metrics on the two-disk models of Dur\'an, P\"uttmann and
Rigas~\cite[Theorem~1, p.~270]{DPR} that meet the hypotheses of the gluing theorem of Reiser and Wraith~\cite[Theorems~1.1 and~1.3, p.~2]{HLY}, \cite[Theorem~A, p.~3]{RW}. Two-disk and related gluing constructions now give the exotic $8$-sphere and the homotopy $10$-spheres of
order three~\cite[Theorems~A and~B, p.~2]{GG810}, the homotopy $9$-spheres with vanishing $\alpha$-invariant~\cite[Theorem~1.2, p.~2]{CDNZ}, \cite[Theorem~1.1, pp.~1--2]{HLY9}, a family of
homotopy $11$-spheres~\cite[Theorem~1.1, p.~2]{DHZ}, every homotopy $13$-sphere~\cite[Corollary~C, p.~2]{CDN} and a family of exotic $15$-spheres~\cite[Theorem~1.1, p.~2]{CDZ}. In~\cite[Theorem~A and
Corollary~B, p.~3]{GGINF}, the author obtained positively curved exotic spheres in infinitely many odd dimensions.

Most of these examples are star spheres, whose definition we now recall (cf.~\cite[Lemma~2.4, pp.~4--5]{GG810}). Let
$\rho$ be an orthogonal representation of $S^3$ on a Euclidean space $V$, and let $\beta\colon S(V)\to S^3$ be a smooth
map that is equivariant for the conjugation action on $S^3$. Gluing two copies of the disk $D(V)$ along the
diffeomorphism $y\mapsto\rho(\beta(y))^{-1}y$ of $S(V)$ (see also Dur\'an and Rigas~\cite[p.~206]{DR}) gives a homotopy sphere $\Sigma_{\rho,\beta}$, which we call a
\emph{star sphere} (Section~\ref{sec:prelim}). The construction goes back to pullbacks of the Gromoll--Meyer construction, which give
models of exotic spheres as quotients of special $S^3$--$S^3$ bundles by Dur\'an, P\"uttmann and Rigas~\cite[Theorem~1, p.~270]{DPR}, who
obtained all homotopy $7$-spheres in this way, and by Speran\c ca~\cite[Theorem~1, p.~3182]{Sp} in higher dimensions. By
the compatible-disk construction of Deng, Hu and Zhang~\cite[Proposition~5.1, p.~11]{DHZ} and the gluing theorem of Reiser and
Wraith~\cite[Theorem~A(i), p.~3]{RW}, every star sphere of dimension at least three carries a metric of strictly positive
sectional curvature, as observed in~\cite[Remark~4.4, pp.~20--21]{GG810}. Liu, Liu and Yau have recently strengthened
this: every star sphere of dimension at least five admits a metric of strongly positive curvature~\cite[\S1.1, p.~1, and
Theorem~A, p.~2]{LLY}. This condition, which goes back to Thorpe~\cite[Proposition~1.3, p.~115]{Thorpe} and
was studied systematically by Bettiol and Mendes~\cite{BM}, requires the curvature operator to become positive definite after the addition of a $4$-form, and it implies
positive sectional curvature~\cite[Definition~2.1 and the paragraph after it, p.~291]{BM}.
Every homotopy $7$-sphere is a star sphere~\cite[Theorem~1 and its proof,
pp.~270 and~278]{DPR}, \cite[\S3, p.~208]{DR}. Thus, the problem of obtaining positively curved homotopy spheres via
star spheres becomes a question in homotopy theory. Which elements of the group $\Theta_n$ of oriented diffeomorphism
classes of homotopy $n$-spheres are star spheres?

In this paper, we find exotic star spheres in infinitely many even dimensions by a construction that we think of as
skipping a stone across water, and which we call \emph{sphere skipping}. The stone is an exotic star sphere $\Sigma$ for
one of the representations $\rho_k$, $k\geq2$, defined below, of dimension $k+7$, and a skip uses a map $\gamma'\colon S^{k+t}\to S^k$ between spheres. The skip composes the map
that defines $\Sigma$ with $\gamma'$, which carries $\Sigma$ into dimension $k+t+7$, where it lands as a star sphere
$\Sigma'$ for a larger representation (Corollary~\ref{cor:rangefree} and Lemma~\ref{lem:source}). Up to sign, the Kervaire--Milnor invariant
$P(\Sigma')$, which is the stable homotopy class of $\Sigma'$ with a normal framing compatible with its orientation, taken modulo the image of the
$J$-homomorphism to remove the choice of framing (Section~\ref{subsec:km}), is the product of $P(\Sigma)$ with the
stable class of $\gamma'$. A skip can fail in two ways. First, the
stone sinks if this product vanishes, because in even dimensions a homotopy sphere is determined by its
Kervaire--Milnor invariant, so $\Sigma'$ is then standard; in odd dimensions it only lies in the subgroup of spheres
that bound parallelisable manifolds (Remark~\ref{rem:odd}). Second, a skip has no foothold if the stable class we want
to compose with does not come from a map between spheres of the right dimensions, since the composition needs an
actual map $S^{k+t}\to S^k$, not only a stable class.

In our construction, the first skips start from the order-three star sphere of dimension $10$, for which $P=\pm\beta_1$,
a stable homotopy class of maps $S^{n+10}\to S^n$ of order three (Proposition~\ref{prop:ten}). A skip by $\alpha_1$, a
stable class of order three of maps $S^{n+3}\to S^n$, carries it to dimension $13$, and a skip by $\beta_1$ from there
carries it to dimension $23$. These skips use maps that exist on the spheres where they are needed, so they have a
foothold, and they show that every homotopy $13$-sphere and every homotopy $23$-sphere of order three is a star sphere
(Theorem~\ref{thm:main.thm.D} below). Chen, Deng and Ni have also recently realised the exotic $13$-spheres as star
quotients of a special $S^3$--$S^3$ bundle, identifying the smooth structure via Schultz's composition formula, and
proved by explicit estimates that they carry positive sectional curvature~\cite[Theorems~A and~B, p.~1]{CDN}. They note that
the general statement used in their setting is already present in~\cite[Theorem~4.1, pp.~10--11]{GG810} (see~\cite[p.~2]{CDN}), and they
give a self-contained proof~\cite[Theorem~5.2, pp.~13--23]{CDN}. Their bundles satisfy the bound
$\|K_y\|\leq2$ of~\cite[Theorem~4.1, pp.~10--11]{GG810} (see~\cite[p.~23]{CDN}), so the curvature statement also follows from~\cite[Proposition~3.1, p.~6, and
Theorem~4.1, pp.~10--11]{GG810}. Since these quotients are star
spheres, the curvature statement also follows from the result of Deng, Hu and Zhang~\cite[Proposition~5.1,
p.~11]{DHZ} combined with the observation on star spheres in~\cite{GG810}, as pointed out in~\cite[Remark~4.4,
pp.~20--21]{GG810} (see
Theorem~\ref{thm:curvature-general}). We obtained this case independently, as the first skip in
Section~\ref{sec:seed}. One more skip by $\beta_1$ gives $P=\pm\alpha_1\beta_1^3$, which is
zero~\cite[Corollary, p.~839]{Toda67} (Remark~\ref{rem:odd}). When we compose the $10$-sphere repeatedly with $\beta_1$
instead, the stone lands in dimensions $20$, $30$, $40$ and $50$, where it is exotic of order three (in dimension $30$
it hits every exotic sphere, since $\Theta_{30}\cong\Z/3$~\cite[Table~1, p.~113]{IWX}), and then it sinks, because
$\beta_1^6=0$ (Theorem~\ref{thm:seed}, Remark~\ref{rem:seed} and Lemma~\ref{lem:D-low}). The skip from
dimension $10$ to $20$ already has only a partial foothold: $\beta_1$ does not come from a map between the spheres
needed there~\cite[Lemma~13.8 and (13.11), p.~180, and the proof of Theorem~13.9, p.~181]{Toda}, and we correct for this (Proposition~\ref{prop:correction}). To make the stone skip forever, we need
skips that repeat periodically and never sink. We construct them using a normalised self-map of degree $144$ of the Smith--Toda complex $V(1)$
and a separate map, of Adams filtration at least $9$, from a suspension of $V(1)$ to the sphere of its top cell. The
resulting family has the Adams--Novikov detectors $\beta_{9t+1}$ of Behrens and Pemmaraju~\cite[Corollary~1.2, p.~3]{BP},
and Appendix~\ref{app:bp6repair} gives the construction and the properties that we need. There we construct the
self-map following Belmont and Shimomura~\cite[Section~4, p.~4362]{BS} and Behrens and Pemmaraju~\cite[Section~9, p.~32]{BP}, giving proofs of the facts about
homotopy groups that the construction uses, other than the classical results listed there, and we construct a separate map of Adams filtration at least nine; the finite computations used there are certified, and the
deposit~\cite{code} contains the certificates and their checkers. We give this construction because the published version
of~\cite{BP} contains an addendum (p.~12 there) reporting a contradiction, found by Hatayama and Shimomura, between some
Adams differentials of~\cite{BP} for $V(1)$ near the $98$ stem and Ravenel's computation of the $3$-primary stable stems.
Our construction in Appendix~\ref{app:bp6repair} is independent of these differentials and of tables of the stable stems in that range. Topological modular forms detect the product of $\beta_1^3$ with each member of the family (Lemma~\ref{lem:tmf}), and one may conclude that the
stone never sinks. The difficulty is the foothold. Each element of the family must come from a map of spheres of the
right dimensions. Since consecutive members of the family differ by the self-map of $V(1)$, this reduces to showing
that, localised at $3$, one map from a suspension of $V(1)$ to $S^{23}$ comes from a map of spaces, which is
Theorem~\ref{thm:desusp} below. Proving it is the main work of this paper. All in all, one
shows that the stone skips forever, and hence exotic star spheres exist in infinitely many even dimensions.

For $k\geq0$ let
\[
 V_k=\R^k\oplus\HH\oplus\im\HH,\qquad \rho_k(q)(u,w,v)=(u,qw,qvq^{-1}),
\]
where $S^3$ acts trivially on $\R^k$, by left multiplication on $\HH$ and by conjugation on the imaginary quaternions
$\im\HH$.

\begin{theoremAlph}\label{thm:main.thm.A}
For every $t\geq0$ there is an exotic $(40+144t)$-sphere of order three in $\Theta_{40+144t}$ that is a star homotopy
sphere for $\rho_{33+144t}$.
\end{theoremAlph}

Combined with the curvature theorem for star spheres (Theorem~\ref{thm:curvature-general}), Theorem~\ref{thm:main.thm.A}
has the following consequence.

\begin{corollaryAlph}\label{cor:main.cor.B}
In every dimension $n=40+144t$ with $t\geq0$, there is an exotic $n$-sphere with a Riemannian metric of strictly
positive sectional curvature.
\end{corollaryAlph}

The dimensions in Corollary~\ref{cor:main.cor.B} are even, so they are disjoint from those of~\cite[Corollary~B, p.~3]{GGINF}.
Together, the two results give positively curved exotic spheres in infinitely many odd and infinitely many even
dimensions. Corollary~\ref{cor:main.cor.B} is the first result giving exotic spheres with positive sectional
curvature in infinitely many even dimensions.

The first skips also give the following, which we prove in Section~\ref{sec:main}.

\begin{theoremAlph}\label{thm:main.thm.D}
Every homotopy $13$-sphere, every homotopy $30$-sphere and every homotopy $23$-sphere of order three is a star
homotopy sphere. For $n=20$, $40$ and $50$, the $3$-primary part of $\Theta_n$ has order three and is generated by a star homotopy sphere. In
particular, all these homotopy spheres, and every element of these $3$-primary parts, admit Riemannian metrics of
strictly positive sectional curvature.
\end{theoremAlph}

For homotopy $13$-spheres both statements have also been obtained by Chen, Deng and Ni~\cite[Theorems~A and~B, p.~1, and
Corollary~C, p.~2]{CDN}. Independently of the present paper, Liu, Liu and Yau obtain the homotopy $13$-spheres and an
order-three homotopy $23$-sphere by the same compositions with $\alpha_1$ and $\beta_1$, using precomposition in the Gromoll
filtration~\cite[Theorem~8.2, p.~26, and Section~8.3, p.~27]{LLY}. By~\cite[Theorem~A, p.~2]{LLY}, all the star spheres of this paper, in
particular those of Theorems~\ref{thm:main.thm.A} and~\ref{thm:main.thm.D}, admit metrics of strongly positive curvature.

We now describe the proof of Theorem~\ref{thm:main.thm.A} in more detail. The Kervaire--Milnor homomorphism $P\colon\Theta_n\to\coker\J_n$ is injective in even dimensions
(see Section~\ref{subsec:km}), so it suffices to produce star spheres with $P$ nonzero. Composing homotopy spheres
with stable classes is classical. Bredon defined a pairing $\Theta_n\otimes\pi^s_k\to\Theta_{n+k}$ for $k<n-1$,
generalising a pairing of Milnor, Munkres and Novikov~\cite[p.~583]{Lashof} (see
also~\cite[p.~742]{Schultz72}), that multiplies the Kervaire--Milnor invariant by the stable
class~\cite[Corollary~2.2, pp.~441--442]{Bredon67}, and Chen, Deng and Ni use the Milnor--Munkres--Novikov pairing
for $J$-images to pass from the order-three $10$-sphere to the exotic $13$-spheres~\cite[Lemma~4.4, p.~9, and the proof of Theorem~B, pp.~10--11]{CDN}. Bredon's pairing
and Brumfiel's methods, combined with topological modular forms, have recently been used to find infinite families of exotic spheres with free
$S^1$- and $S^3$-actions~\cite[Theorem~A, p.~2]{BauerQuigley}, and the quaternionic Mahowald invariant propagates exotic
spheres to higher dimensions with $\mathrm{Sp}(1)$-actions~\cite[Theorem~B(2), p.~4]{BotvinnikQuigley}. For star
spheres, a theorem of Wang on the
Gromoll filtration~\cite[Proposition~2.4, p.~8]{Wang}, combined with Lemma~\ref{lem:assembly}, shows that adding trivial directions to a representation of the form
$\rho_k$ composes the Kervaire--Milnor invariant of a star sphere with a stable class, provided the class is in a range
determined by the dimension. We first remove the range condition.
The Kervaire--Milnor invariants of the star spheres for the representations $\rho_k$, $k\geq2$, all come from one map of spaces into
an infinite loop space (Proposition~\ref{prop:single} and Lemma~\ref{lem:source}). Hence the composition formula holds for every element of
$\pi_{k+t}S^k$ with $t\geq0$, but the element must be defined on the sphere $S^k$, not only stably
(Corollary~\ref{cor:rangefree}). We then build the stone, a star sphere $\Sigma_{30}$, the \emph{seed}, of dimension $30$ and order three with
$P(\Sigma_{30})=\pm\beta_1^3$ (Theorem~\ref{thm:seed}), where $\beta_1\in\pi_{10}^s$ is the first element of Toda's
$\beta$-family at the prime $3$. The seed $\Sigma_{30}$ belongs to the representation $\rho_{23}$, and therefore it can be composed with
maps $S^{23+t}\to S^{23}$.

For $t=0$, Theorem~\ref{thm:seed} gives the star sphere of dimension $40$ directly. For $t\geq1$, the elements we compose
with are $\widetilde\beta_{9t+1}=f_Hv^{t-1}v_2\in\pi^s_{144t+10}$,
where $v\colon\Sigma^{144}V(1)\to V(1)$ is a normalised self-map inducing multiplication by $v_2^9$ in $BP$-homology,
$f_H\colon\Sigma^{144}V(1)\to S^6$ has Adams filtration at least $9$, and $v_2\in\pi_{16}V(1)$. By the construction in
Appendix~\ref{app:bp6repair}, the element $\widetilde\beta_{9t+1}$ has the same Adams--Novikov detector $\beta_{9t+1}$
as the composite $\nu v^t v_2$, where $\nu$ is the projection of $V(1)$ onto its top cell, but the two may differ as
stable classes. The product $\beta_1^3\widetilde\beta_{9t+1}$ is nonzero, since its image in topological modular forms
is nonzero (Lemma~\ref{lem:tmf}). The proof of Lemma~\ref{lem:tmf} uses Lemma~\ref{lem:bp6ell}, which computes directly
the image of the detector $\beta_{9t+1}$ in the spectral sequence for topological modular forms, and Bauer's
computation~\cite[Section~6, pp.~21--22]{Bauer}, which shows that the corresponding product survives. The map $v_2$ and the iterates
of $v$ are represented by maps of spaces in the dimensions we need. Thus it remains to show that, localised at $3$, the
stable map $f=\Sigma^{17}f_H\colon\Sigma^{161}V(1)\to S^{23}$ comes from a map of spaces (Theorem~\ref{thm:desusp}). The proof of this fact is rather technical and computation-heavy. It uses the
Goodwillie tower of the identity functor~\cite{AM}, \cite{AroneDwyer01}, \cite[Theorem~6.7, p.~268]{Kuhn07}, resolutions of spaces in the
sense of Mahowald~\cite[Definition~3.1, p.~75]{MahowaldImJ}, Harper and Miller~\cite{HM}, and Thompson~\cite{Tho}, and the Adams spectral sequence, with Adams
$E_2$-terms computed from the chart of Behrens and Pemmaraju~\cite[Figure~3.3, p.~14]{BP} and verified by computer
programs (Appendix~\ref{app:comp}), which also give three groups of calculations used in Section~\ref{sec:adams}. We refer the reader to Sections~\ref{sec:obstruction} to~\ref{sec:vanishing} for the
details.

A pattern is emerging from the preceding results. In dimensions $7$, $8$, $9$, $10$, $13$ and $30$, a homotopy sphere carries a metric
of positive sectional curvature if and only if it carries one of positive scalar curvature, that is, if and only if its
$\alpha$-invariant vanishes, by~\cite[Theorem~1.1, p.~2]{HLY}, \cite[Corollary~C, p.~2]{GG810}, \cite[Theorem~1.2, p.~2]{CDNZ},
\cite[Theorem~1.1, pp.~1--2]{HLY9}, \cite[Corollary~C, p.~2]{CDN} and Theorem~\ref{thm:main.thm.D}. This raises a tantalising question: does every homotopy sphere with
vanishing $\alpha$-invariant carry a metric of positive sectional curvature? In other words, is the obstruction from
scalar curvature the only obstruction to positive sectional curvature on homotopy spheres? Among dimensions at least
five, the first in which the question is open is $11$.

Our article is organised as follows. Section~\ref{sec:prelim} recalls star spheres and their curvature, framed
manifolds and the Kervaire--Milnor homomorphism, identifies the order-three $10$-sphere as a star sphere, and proves
the composition results behind sphere skipping (Corollary~\ref{cor:rangefree} and Proposition~\ref{prop:correction}).
Section~\ref{sec:seed} makes the first skips, to dimensions $13$, $20$, $23$, $30$, $40$ and $50$, which give
Theorem~\ref{thm:main.thm.D}, and constructs the seed $\Sigma_{30}$. Sections~\ref{sec:obstruction}
to~\ref{sec:vanishing} prove Theorem~\ref{thm:desusp}. Section~\ref{sec:obstruction} introduces the Smith--Toda complex
$V(1)$, states Theorem~\ref{thm:desusp} and defines the obstruction $o$ to it, Section~\ref{sec:adams} collects the
facts about Adams spectral sequences that we use, Section~\ref{sec:filtration} shows that $o$ has Adams filtration at
least $9$, and Section~\ref{sec:vanishing} shows that $o=0$. Section~\ref{sec:main} proves
Theorem~\ref{thm:main.thm.A}, Corollary~\ref{cor:main.cor.B}, and Theorem~\ref{thm:main.thm.D}. Appendix~\ref{app:res} constructs the towers of the spheres and the
comparison maps that Section~\ref{sec:filtration} uses and proves the cohomological conditions on the tower of the fibre
that the argument needs, Appendix~\ref{app:comp} describes the computer programs, Appendix~\ref{app:Y1} splits
$DV(1)\wedge V(1)$ and identifies the summand $Y_1$, and Appendix~\ref{app:bp6repair} constructs the self-map $v$ and
the map $f_H$ of Section~\ref{sec:obstruction}.

\subsection*{Acknowledgements and AI Assistance}
Part of this work was carried out while the author was a participant in the Dual Trimester Program Geometric Statistics: Theory,
Application, and Computation at the Hausdorff Research Institute for Mathematics (HIM), University of Bonn, funded by the
Deutsche Forschungsgemeinschaft (DFG, German Research Foundation) under Germany's Excellence Strategy -- EXC-2047/2 --
390685813. The author thanks HIM for its hospitality and excellent working conditions.

The author used OpenAI Codex (mainly Astra 6.2 and 6.3) and Anthropic Claude (mainly Opus 5.5 and Sonnet 5.5) to help develop and
verify arguments, write the computer programs, locate references, revise the exposition and review drafts. The author takes
full responsibility for the content of this paper.

\section{Preliminaries}\label{sec:prelim}

In this section, we fix notation and recall the facts about star homotopy spheres, their curvature, framed
manifolds, the Kervaire--Milnor invariant of homotopy spheres and the equivariant maps defined by slice maps that we use. We then prove three composition results for these maps.
Throughout, $G=S^3$ is the group of unit quaternions, and $G_{\mathrm{conj}}$ denotes $G$ with the action of $G$ on
itself by conjugation. The upright letter $\mathrm{G}$, as in $\mathrm{G}/\mathrm{O}$, denotes instead the monoid of
stable self-homotopy equivalences of spheres (Section~\ref{subsec:km}).

\subsection{Star homotopy spheres}\label{subsec:star}
Let $V$ be an oriented Euclidean space of dimension $n$ and let $\rho\colon G\to\SO(V)$ be an orthogonal
representation. A map $\beta\colon S(V)\to G_{\mathrm{conj}}$ is \emph{conjugation-equivariant} if
\[
 \beta(\rho(q)y)=q\,\beta(y)\,q^{-1}\qquad(q\in G,\ y\in S(V)).
\]
If $\beta$ is smooth, its \emph{reentrance} is the map $\hat\beta(y)=\rho(\beta(y))y$, and its \emph{attaching
diffeomorphism} is
\[
 \sigma_\beta(y)=\rho\bigl(\beta(y)^{-1}\bigr)y,
\]
the inverse of $\hat\beta$; both are orientation-preserving $G$-equivariant diffeomorphisms of
$S(V)$~\cite[Lemma~2.1(1), p.~5]{GGINF}. The \emph{star homotopy sphere} associated with $\rho$ and $\beta$ is the oriented
smooth manifold
\begin{equation}\label{eq:star-sphere}
 \Sigma_{\rho,\beta}=D(V)\cup_{\sigma_\beta}\bigl(-D(V)\bigr),
\end{equation}
where a point $y$ of the boundary of the first disk is identified with the point $\sigma_\beta(y)$ of the boundary of
the second, and $-D(V)$ denotes the disk with the opposite orientation~\cite[Chapter~VI, \S5, p.~101]{Kosinski},
\cite[Lemma~2.4(2), p.~5]{GG810}. We call $\Sigma_{\rho,\beta}$ a \emph{star sphere}.

For $n\geq7$, let $\Theta_n$ be the group of oriented diffeomorphism classes of smooth homotopy $n$-spheres under
connected sum~\cite[pp.~504--505]{KM}. Write $E(\rho)$ for the group, under pointwise multiplication, of equivariant homotopy classes
of continuous conjugation-equivariant maps $S(V)\to G_{\mathrm{conj}}$. By~\cite[Lemma~2.1(3), p.~5]{GGINF}, for $n\geq7$
\[
 R_\rho\colon E(\rho)\longrightarrow\Theta_n,\qquad [\beta]\longmapsto[\Sigma_{\rho,\beta}],
\]
is a well-defined homomorphism. Its image consists of star spheres, and it is a subgroup of $\Theta_n$.

The homomorphism property rests on the following fact about twisted spheres $\Sigma(h)=D^n\cup_h(-D^n)$, where $h$ is an
orientation-preserving diffeomorphism of $S^{n-1}$: for two such diffeomorphisms $f$ and $g$,
$\Sigma(fg)\cong\Sigma(f)\#\Sigma(g)$. Kosinski leaves this as an exercise~\cite[Chapter~VI, (5.2), p.~101]{Kosinski},
so we give the argument. Applied to $\sigma_\beta\sigma_\gamma=\sigma_{\beta\gamma}$, it gives
$R_\rho([\beta][\gamma])=R_\rho([\beta])+R_\rho([\gamma])$. Here $\beta\gamma$ is the pointwise product, and the
identity holds since, by equivariance with $q=\gamma(y)^{-1}$, $\beta\bigl(\rho(\gamma(y)^{-1})y\bigr)=\gamma(y)^{-1}\beta(y)\gamma(y)$,
so that $\sigma_\beta(\sigma_\gamma(y))=\rho\bigl(\gamma(y)^{-1}\beta(y)^{-1}\gamma(y)\bigr)\rho\bigl(\gamma(y)^{-1}\bigr)y
=\rho\bigl((\beta(y)\gamma(y))^{-1}\bigr)y=\sigma_{\beta\gamma}(y)$. First, isotopic diffeomorphisms $h_0$ and $h_1$ give
diffeomorphic twisted spheres: an isotopy from the identity to $h_0^{-1}h_1$, made stationary near its ends and placed
on a collar of $\partial D^n$, extends $h_0^{-1}h_1$ to a diffeomorphism $K$ of $D^n$, and $K$ on the first disk together
with the identity on the second disk is a diffeomorphism $\Sigma(h_1)\to\Sigma(h_0)$. By the disk theorem, $f$ and $g$ are
isotopic to diffeomorphisms $f_+$ and $g_-$ that are the identity on a neighbourhood of the closed northern and of the
closed southern hemisphere of $S^{n-1}$, respectively (apply the disk theorem to slightly larger disks)~\cite[Chapter~III, (3.6), p.~52, and the proof of (6.1), p.~57]{Kosinski}, so
$fg$ is isotopic to $f_+g_-$. The map $f_+g_-$ agrees with $f_+$ on the southern and with $g_-$ on the northern
hemisphere, and it is the identity near the equator. Hence the union $S$ of the two flat disks bounded by the equator in
the two copies of $D^n$ is a smooth $(n-1)$-sphere in $\Sigma(f_+g_-)$, and it cuts $\Sigma(f_+g_-)$ into two pieces. The
piece that contains the southern hemisphere is also a piece of $\Sigma(f_+)$, cut off by the same sphere $S$, and the
other piece of $\Sigma(f_+)$ is a smooth $n$-disk, since $f_+$ is the identity on the northern hemisphere. So the first
piece is $\Sigma(f_+)$ minus an open $n$-disk, and likewise the second piece is $\Sigma(g_-)$ minus an open $n$-disk.
The gluing along $S$ is that of a connected sum. Indeed, the reflection of each copy of $D^n$ in the hyperplane of
its equator exchanges its northern and southern halves and is the identity on the flat disk; as $f_+$ is the identity
on the northern and $g_-$ on the southern hemisphere, these reflections agree across the seam and give an
orientation-reversing diffeomorphism from the $n$-disk removed from $\Sigma(f_+)$ onto the one removed from
$\Sigma(g_-)$ that is the identity on $S$. Gluing the two pieces along $S$ therefore gives
$\Sigma(f_+g_-)\cong\Sigma(f_+)\#\Sigma(g_-)$, and hence $\Sigma(fg)\cong\Sigma(f)\#\Sigma(g)$.

\subsection{Positive sectional curvature}\label{subsec:curvature}
Following Speran\c ca~\cite[\S1.1, p.~3183]{Sp}, a \emph{special $S^3$--$S^3$ bundle} is a smooth principal
$S^3$-bundle $E\to M$ together with a free smooth $S^3$-action $\star$ on $E$ that commutes with the principal action
and covers an $S^3$-action on $M$. It is a \emph{star bundle} if $M$ is the unit sphere $S(\R e\oplus V)$ and the
action on $M$ is the restriction of an orthogonal representation $\rho$ fixing $e$~\cite[Definitions~2.1 and~2.2,
p.~3]{GG810}. Star spheres are the quotients of star bundles by their free $\star$-action~\cite[Lemma~2.4 and
Proposition~3.1, pp.~4--9]{GG810}.

The model is the construction of Gromoll and Meyer~\cite[\S1, pp.~401--402]{GM}. The group $\mathrm{Sp}(2)$ of unit quaternionic
$2\times2$ matrices carries two commuting free actions of $S^3$: multiplication of the second column on the right by
$\bar q$, whose quotient map $\mathrm{Sp}(2)\to S^7$ takes a matrix to its first column~\cite[p.~3184]{Sp}, and the action $\star$ that
conjugates the first column by $q$ and multiplies the second column on the left by $q$, whose quotient is the
Gromoll--Meyer exotic $7$-sphere~\cite[(1.1)--(1.3), pp.~3181--3182]{Sp}. Thus $\mathrm{Sp}(2)\to S^7$ is a special
$S^3$--$S^3$ bundle. Speran\c ca observed that this structure can be pulled back: if $M$ is an $S^3$-manifold and
$f\colon M\to S^7$ is equivariant for the action of $S^3$ on $S^7$ by conjugation of both coordinates, then the
pullback $f^*\mathrm{Sp}(2)\to M$ is again a special $S^3$--$S^3$ bundle~\cite[(2.2)--(2.4), p.~3184]{Sp}. For suitable
equivariant maps $S^8\to S^7$ and $S^{10}\to S^7$, the quotients by the $\star$-action are the exotic $8$-sphere and a
generator of the order-three subgroup of $\Theta_{10}$~\cite[Theorem~1, p.~3182, and (2.5)--(2.9),
p.~3185]{Sp}.

A star bundle over $S(\R e\oplus V)$ is trivial over each of the two closed hemispheres around $\pm e$, and up to
equivariant isomorphism it is obtained by gluing the two trivial bundles along the equator $S(V)$ by a clutching map
$\theta\colon S(V)\to S^3$; since the $\star$-action covers $\rho$, the clutching map is conjugation-equivariant,
$\theta(\rho(q)x)=q\,\theta(x)\,q^{-1}$~\cite[Definition~2.3, p.~4, and Proposition~3.1, p.~6]{GG810}. Over each
hemisphere the points with fibre coordinate $1$ form a slice that meets every orbit of the $\star$-action exactly
once, so the quotient of each half is a copy of the disk $D(V)$. Comparing the two slices along the equator
identifies a point $y$ of the boundary of the first disk with the point $\rho(\theta(y))^{-1}y$ of the boundary of the
second~\cite[Lemma~2.4, pp.~4--5]{GG810}. Hence the quotient of the star bundle is the star sphere
$\Sigma_{\rho,\theta}$ of~\eqref{eq:star-sphere}, and conversely every star sphere $\Sigma_{\rho,\beta}$ is the quotient
of the star bundle obtained by clutching two trivial bundles with $\beta$.

The compatible-disk construction of Deng, Hu and Zhang~\cite[Proposition~5.1, p.~11]{DHZ}, applied to
the reentrance $\sigma_\beta$ of $\beta^{-1}$, together with the gluing theorem of Reiser and Wraith~\cite[Theorem~A(i), p.~3]{RW},
gives the following positive curvature result, noted in~\cite[Remark~4.4, pp.~20--21]{GG810}.

\begin{theorem}[{\cite[Proposition~5.1, p.~11]{DHZ}, \cite[Remark~4.4, pp.~20--21]{GG810}}]\label{thm:curvature-general}
Every star homotopy sphere of dimension at least three admits a smooth Riemannian metric of strictly positive sectional
curvature.
\end{theorem}

\subsection{Framed manifolds}\label{subsec:framed}
We recall Pontryagin's description of homotopy classes of maps into spheres by framed submanifolds, on which the
invariant of homotopy spheres of Kervaire and Milnor is based. Let $M$ be a closed smooth manifold. A \emph{framing}
of a closed submanifold $V\subset M$ is a smooth map $\varphi$ that assigns to each $x\in V$ a basis $\varphi(x)$ of the normal space of $V$ in $M$ at $x$, and the pair $(V,\varphi)$ is a \emph{framed
submanifold} of $M$. Two closed framed submanifolds $(V_0,\varphi_0)$ and $(V_1,\varphi_1)$ of $M$ of the same
dimension are \emph{framed cobordant} if there are a compact submanifold $X\subset M\times[0,1]$ and a framing $\psi$ of
$X$ with the following properties. For some $\epsilon>0$, the submanifold $X$ agrees with $V_0\times[0,\epsilon)$ near
$M\times\{0\}$ and with $V_1\times(1-\epsilon,1]$ near $M\times\{1\}$, the submanifold $X$ meets $M\times\{0,1\}$ only in
$\partial X=V_0\times\{0\}\cup V_1\times\{1\}$, and
\[
 \psi(x,s)=
 \begin{cases}
  (\varphi_0(x),0) & \text{for }(x,s)\in V_0\times[0,\epsilon),\\
  (\varphi_1(x),0) & \text{for }(x,s)\in V_1\times(1-\epsilon,1].
 \end{cases}
\]
Framed cobordism is an equivalence relation~\cite[\S7, pp.~42--43]{MilnorTDV}.

Let $g\colon M\to S^n$ be a smooth map and let $y\in S^n$ be a regular value of $g$. Then $g^{-1}(y)$ is a closed
submanifold of codimension $n$, and pulling back a positively oriented basis of $T_yS^n$ through the differential of
$g$ gives a framing of $g^{-1}(y)$. The resulting framed submanifold is the \emph{Pontryagin manifold} of $g$. Its framed
cobordism class does not depend on the choice of $y$ and of the basis, two smooth maps $M\to S^n$ are homotopic if and
only if their Pontryagin manifolds are framed cobordant, and every closed framed submanifold of codimension $n$ is the
Pontryagin manifold of some smooth map~\cite[\S7, Theorems~A, B and~C, pp.~43--44]{MilnorTDV}. Conversely, a framed
submanifold $(V,\varphi)$ of codimension $n$ determines its \emph{Pontryagin map} $p(V,\varphi)\colon M\to S^n$, which
maps each normal disk of a tubular neighbourhood of $V$, identified with $D^n$ by $\varphi$, to $S^n=D^n/\partial D^n$,
and the rest of $M$ to the base point. We identify $D^n/\partial D^n$ with $S^n=\R^n\cup\{\infty\}$ by
$z\mapsto z\exp\bigl(|z|^2/(1-|z|^2)\bigr)$ on the interior, so that $p(V,\varphi)$ is smooth: in the chart at $\infty$
given by inversion it is flat along the boundary of the tubular neighbourhood, and at $0$ its derivative is the
identity in the chart given by $\varphi$. The Pontryagin manifold of $p(V,\varphi)$ is $(V,\varphi)$, up to framed
cobordism~\cite[Chapter~IX, \S5 and~(5.5), pp.~179--181]{Kosinski}. For $M=S^{n+t}$, the Pontryagin manifold therefore gives a
one-to-one correspondence between $\pi_{n+t}S^n$ and the set of framed cobordism classes of closed framed
$t$-dimensional submanifolds of $S^{n+t}$: by Milnor's Theorems~A, B and~C, homotopy classes of maps $M\to S^n$ correspond to
framed cobordism classes of framed submanifolds of codimension~$n$~\cite[\S7, p.~44]{MilnorTDV}, and free and based
homotopy classes of maps $S^{n+t}\to S^n$ agree, since $S^n$ is simply connected for $n\geq2$ and a group for $n=1$.

\subsection{The Kervaire--Milnor map}\label{subsec:km}
We first recall the stable homotopy groups of spheres and the $J$-homomorphism. For $n\geq1$ and $t\geq0$, suspension
of based maps $f\colon S^{n+t}\to S^n$ induces the suspension homomorphism $\pi_{n+t}S^n\to\pi_{n+t+1}S^{n+1}$. By the
Freudenthal suspension theorem, the suspension homomorphism is an isomorphism for $n>t+1$~\cite[Theorem~1.1.4,
p.~3]{Ravenel}, \cite[Chapter~IX, (6.2.1), p.~183]{Kosinski}. The \emph{$t$-th stable homotopy group of spheres}
$\pi^s_t$ is the common value of the groups $\pi_{n+t}S^n$ for $n>t+1$~\cite[Definition~1.1.6, p.~3]{Ravenel}, and
the \emph{stable class} of an element of $\pi_{n+t}S^n$ is its image in $\pi^s_t$ under iterated suspension.
Composition makes $\pi^s_*=\bigoplus_{t\geq0}\pi^s_t$ a graded ring. If $\alpha\in\pi^s_i$ and $\beta\in\pi^s_j$ are
represented by $f\colon S^{n+i}\to S^n$ and $g\colon S^{n+i+j}\to S^{n+i}$ with $n>i+j+1$, then
$\alpha\cdot\beta\in\pi^s_{i+j}$ is the class of $f\circ g$, and $\beta\cdot\alpha=(-1)^{ij}\alpha\cdot\beta$~\cite[p.~4]{Ravenel}.

Let $\SO=\bigcup_n\SO(n)$. The group $\pi_t\SO(n)$ does not depend on $n$ for $n>t+1$, and we write $\pi_t\SO$ for
it. Let $f\colon S^t\to\SO(n)$ be a based map. Every based homotopy class of such maps contains a smooth map: the
entries of $f$ can be approximated uniformly by smooth functions~\cite[Chapter~I, (2.5), p.~8]{Kosinski}, so closely,
as $\SO(n)$ is compact, that the straight-line homotopy from $f$ stays in the open set of matrices of positive
determinant; Gram--Schmidt orthonormalisation, a smooth retraction of this set onto $\SO(n)$, carries the approximation
and the homotopy into $\SO(n)$, and multiplying both by the inverse of their value at the base point makes them based.
We take $f$ smooth. Write $S^{n+t}$ as the boundary of $D^{t+1}\times D^n$, that is, as the union
of $S^t\times D^n$ and $D^{t+1}\times S^{n-1}$, and $S^n$ as $D^n/\partial D^n$. Let $\tilde f\colon S^{n+t}\to S^n$
send $(x,y)\in S^t\times D^n$ to the class of $f(x)y$, and the rest of $S^{n+t}$ to the base point. The
Hopf--Whitehead $J$-homomorphism $\J\colon\pi_t\SO(n)\to\pi_{n+t}S^n$ sends $[f]$ to
$[\tilde f]$~\cite[Definition~1.1.12, p.~4]{Ravenel}. The $J$-homomorphism commutes with suspension, and therefore
for $n>t+1$ it induces the \emph{stable $J$-homomorphism} $\J_t\colon\pi_t\SO\to\pi^s_t$~\cite[p.~4]{Ravenel},
\cite[Chapter~IX, (6.3), pp.~184--185]{Kosinski}. To describe $\J[f]$ by a framed manifold, we round the corners of
$\partial(D^{t+1}\times D^n)$ outside $S^t\times\tfrac12D^n$, which gives a smooth sphere, and replace $\tilde f$ by the map
$\tilde f'$ that sends $(x,y)\in S^t\times\tfrac12D^n$ to the class of $f(x)(2y)$ and the rest to the base point; the maps
that send $(x,y)$ to the class of $f(x)(\lambda y)$ if $|\lambda y|\leq1$ and to the base point otherwise, $1\leq\lambda\leq2$,
form a homotopy from $\tilde f$ to $\tilde f'$. With $D^n/\partial D^n$ identified with $\R^n\cup\{\infty\}$ as in
Section~\ref{subsec:framed}, the map $\tilde f'$ is the Pontryagin map of the standard sphere $S^t=S^t\times\{0\}$ with
the tubular neighbourhood $S^t\times\tfrac12D^n$, and it is smooth, as $f$ is. Its Pontryagin manifold for the regular
value $0$ and the basis $2e_1,\dots,2e_n$, where $e_1,\dots,e_n$ is the standard basis of $\R^n$, is $S^t$ with the
framing $\varphi_f(x)=\bigl(f(x)^{-1}e_1,\dots,f(x)^{-1}e_n\bigr)$, as the derivative of $\tilde f'$ at $(x,0)$ sends
$f(x)^{-1}e_i$ to $2e_i$. Thus $\J[f]$ is the class of the standard sphere with the standard normal frame moved by
$f(x)^{-1}$; compare~\cite[Chapter~IX, (6.3), p.~184]{Kosinski}, where the framing is given by its coordinate map. We write $\coker\J_t=\pi^s_t/\im\J_t$.

Kervaire and Milnor define a homomorphism
\[
 P\colon\Theta_n\longrightarrow\coker\J_n
\]
as follows. Every homotopy sphere is stably parallelisable, that is, the Whitney sum of its tangent bundle and a
trivial line bundle is trivial~\cite[Theorem~3.1, p.~508]{KM}. Let $\Sigma$ be an oriented homotopy $n$-sphere, embed $\Sigma$ in
$S^{n+k}$ with $k>n+1$, and choose a framing $\varphi$ of the normal bundle of $\Sigma$, which is trivial, compatible
with the orientations, that is, such that at each $x\in\Sigma$ a positively oriented basis of $T_x\Sigma$ followed by
$\varphi(x)$ is a positively oriented basis of $T_xS^{n+k}$. Let
$p(\Sigma,\varphi)\colon S^{n+k}\to S^k$ be the Pontryagin map of $(\Sigma,\varphi)$~\cite[p.~510]{KM}. As $\varphi$
varies over these framings, the classes of these maps form a
coset in $\pi_{n+k}S^k=\pi^s_n$ of the subgroup obtained in the same way from the standard sphere~\cite[Lemma~4.5,
p.~511]{KM}. Kervaire and Milnor use framings compatible with the orientations in this sense: in the proof
of~\cite[Lemma~4.4, p.~511]{KM}, framings given on the boundary components of an oriented manifold $W$ are extended
over $W$. The subgroup is $\im\J_n$: the framings of the standard sphere that are compatible with its orientation are those
whose coordinate maps with respect to its standard framing all have positive, or all have negative, determinant, and
each of these two kinds of framings gives exactly the elements of $\im\J_n$~\cite[Chapter~IX, (6.3) and (6.3.1),
p.~184]{Kosinski}. The homomorphism $P$ sends
$\Sigma$ to this coset. Its kernel is the group $bP_{n+1}$ of homotopy $n$-spheres that bound parallelisable
manifolds~\cite[Lemmas~4.2 and~4.5, pp.~510--512]{KM}. For $n$ even, $bP_{n+1}=0$~\cite[Theorem~5.1, p.~512]{KM}, so $P$ is
injective. In particular, a homotopy sphere $\Sigma$ of even dimension with $P(\Sigma)\neq0$ is exotic, and its order in
$\Theta_n$ is the order of $P(\Sigma)$.

We also use a description of $P$ by classifying spaces, which we now recall. Let $\mathrm{O}=\bigcup_k\mathrm{O}(k)$ be
the stable orthogonal group. For $k\geq1$ let $\mathrm{G}(k)$ be the monoid of self-homotopy equivalences of
$S^{k-1}$, and let $\mathrm{G}=\bigcup_k\mathrm{G}(k)$, where $\mathrm{G}(k)\subset\mathrm{G}(k+1)$ by
suspension~\cite[pp.~61 and~65]{Lueck}. The unit sphere bundle of a vector bundle is a fibration with fibre a sphere,
and this gives a map $B\mathrm{O}\to B\mathrm{G}$ of classifying spaces. Its homotopy fibre $\mathrm{G}/\mathrm{O}$
classifies vector bundles together with a fibre homotopy trivialisation of their sphere bundles, and it is the
classifying space of surgery theory~\cite[p.~66, and Theorem~3.45 and its proof, pp.~66--67]{Lueck}. In the same way,
$PL/O$ is the homotopy fibre of the map $B\mathrm{O}\to BPL$ that regards a vector bundle as a piecewise linear
bundle~\cite[p.~139]{Lueck}, and it is the classifying space of smoothing theory. There are fibrations
\[
 \mathrm{O}\longrightarrow\mathrm{G}\xrightarrow{\ q\ }\mathrm{G}/\mathrm{O}\qquad\text{and}\qquad
 \mathrm{O}\longrightarrow PL\longrightarrow PL/O,
\]
\cite[p.~138]{Lueck}, and a canonical map $p\colon PL/O\to\mathrm{G}/\mathrm{O}$, the first map of a fibration
$PL/O\to\mathrm{G}/\mathrm{O}\to\mathrm{G}/PL$~\cite[p.~139]{Lueck}. For $n\geq5$ every homotopy
$n$-sphere is piecewise linearly homeomorphic to $S^n$, and its smooth structure gives an element of $\pi_n(PL/O)$. This
defines the smoothing theory isomorphism $\kappa\colon\Theta_n\to\pi_n(PL/O)$~\cite[p.~139]{Lueck}. For
$n\geq1$ there is a canonical isomorphism $\pi_n(\mathrm{G})\cong\pi^s_n$~\cite[proof of Theorem~6.48, p.~139]{Lueck}, \cite[Corollary~3.8, p.~48]{MadsenMilgram}, under which the homomorphism
$\pi_n(\mathrm{O})\to\pi_n(\mathrm{G})$ is $\J_n$~\cite[p.~1780]{CrowleySchick}. By exactness
of the homotopy sequence of the first fibration, the subgroup $q_*\pi_n(\mathrm{G})$ of $\pi_n(\mathrm{G}/\mathrm{O})$ is
therefore isomorphic to $\coker\J_n$. The homomorphism $p_*\kappa$ maps $\Theta_n$ into this subgroup, and
$p_*\kappa=P$ under this identification for $n\geq5$~\cite[Theorem~2.9 and Proposition~2.10, p.~1780]{CrowleySchick}.

\subsection{Slice maps}\label{subsec:ball}
We now describe the conjugation-equivariant maps that we use. They are supported near the free orbits of a representation, and their star
spheres are computed by Gromoll's assembly of families of diffeomorphisms of a disk. Let $R_0=\R$ with the trivial action
of $G$, $Q_1=\HH$ with left multiplication and $R_2=\im\HH$ with conjugation. Let $W=Q_1\oplus R_2$, with
$\rho(q)(w,v)=(qw,qvq^{-1})$, so that $m=\dim W=7$, and let $d=m-4=3$. A point $(w,v)$ of $S(W)$ with $w\neq0$ has trivial
stabiliser, since $G$ acts freely on $\HH\setminus0$. The map
\[
 \Psi_W\colon G\times\operatorname{int}D^3\longrightarrow S(W),\qquad \Psi_W(g,z)=\bigl((1-|z|^2)^{1/2}g,\,gzg^{-1}\bigr),
\]
where $\operatorname{int}D^3$ is the open unit ball of $\im\HH$, is an equivariant diffeomorphism onto the open invariant
set $U=\{w\neq0\}$, with inverse $g=w/|w|$, $z=g^{-1}vg$, and $\Psi_W(qg,z)=\rho(q)\Psi_W(g,z)$. Thus $\Psi_W$ is a tube about each orbit in $U$, and $\Psi_W(\{1\}\times\operatorname{int}D^3)$ is a slice at each
of its points~\cite[Chapter~II, \S4 and Definition~4.1, p.~82]{Bredon}. We call $\Psi_W$, and also its image $U$, the
\emph{tube}.

For $k\geq0$ let $V=\R^k\oplus W=kR_0\oplus Q_1\oplus R_2$, with $G$ acting trivially on $\R^k$, and write the points of
$S(V)$ as $(u,ry)$ with $u\in\R^k$, $y\in S(W)$ and $r=(1-|u|^2)^{1/2}$. Let $b\colon D^k\times D^d\to G$ be a smooth map
that equals $1$ unless $|u|\leq\tfrac12$ and $|z|\leq\tfrac12$. We call $b$ a \emph{slice map}. Its \emph{equivariant extension} $\beta_b\colon S(V)\to G_{\mathrm{conj}}$ is
\begin{equation}\label{eq:balldatum}
 \beta_b\bigl(u,r\Psi_W(g,z)\bigr)=g\,b(u,z)\,g^{-1}\quad(|u|<1),
\end{equation}
and $\beta_b=1$ elsewhere. Near the boundary of the region where~\eqref{eq:balldatum} applies, we have $|u|>\tfrac12$
or $|z|>\tfrac12$, so $b=1$ and~\eqref{eq:balldatum} gives $1$. Hence $\beta_b$ is smooth, and it is
conjugation-equivariant since $\Psi_W(qg,z)=\rho(q)\Psi_W(g,z)$.

\begin{lemma}\label{lem:righttranslation}
In the coordinates of~\eqref{eq:balldatum}, the reentrance of $\beta_b$ is right translation on the tube,
\[
 \hat\beta_b\bigl(u,r\Psi_W(g,z)\bigr)=\bigl(u,r\Psi_W(g\,b(u,z),z)\bigr),
\]
and $\hat\beta_b$ is the identity elsewhere.
\end{lemma}

\begin{proof}
Let $y=\bigl(u,r\Psi_W(g,z)\bigr)$ with $|u|<1$, and write $a=b(u,z)$. By the definition of the reentrance
and~\eqref{eq:balldatum}, $\hat\beta_b(y)=\rho(gag^{-1})\,y$. Since $\rho$ is linear and acts trivially on $\R^k$, this
equals $\bigl(u,r\,\rho(gag^{-1})\Psi_W(g,z)\bigr)$. By the equivariance of the tube, $\Psi_W(g,z)=\rho(g)\Psi_W(1,z)$, and
therefore
\[
 \rho(gag^{-1})\Psi_W(g,z)=\rho(gag^{-1})\rho(g)\Psi_W(1,z)=\rho(ga)\Psi_W(1,z)=\Psi_W(ga,z).
\]
At all other points of $S(V)$ we have $\beta_b=1$, so $\hat\beta_b$ is the identity there.
\end{proof}

\begin{lemma}\label{lem:ballhom}
Let $k\geq0$. Collapsing the boundary identifies $D^k\times D^d/\partial$ with $S^{k+3}$, so every slice map $b$ represents
a class $[b]\in\pi_{k+3}S^3$. The rule $[b]\mapsto R_\rho(\beta_b)$ is a well-defined homomorphism
\[
 h_k=h^W_k\colon\pi_{k+3}S^3\longrightarrow\Theta_{k+7},
\]
and every value of $h_k$ is a star sphere for $kR_0\oplus Q_1\oplus R_2$.
\end{lemma}

\begin{proof}
A homotopy $b_s$ through continuous maps that equal $1$ unless $|u|\leq\tfrac12$ and $|z|\leq\tfrac12$ gives the
continuous equivariant homotopy $\beta_{b_s}$, so $R_\rho(\beta_b)$ depends only on the class of $b$ up to such
homotopies (recall that $E(\rho)$ consists of continuous classes). Every class of $\pi_{k+3}S^3$ is represented by a
slice map, since radial shrinking of both factors by a factor $3$, followed by smooth approximation within distance
$\tfrac12$ relative to the closed set where $|u|\geq\tfrac12$ or $|z|\geq\tfrac12$~\cite[Chapter~I, (2.5), p.~8]{Kosinski} and
radial projection in $\HH$ of the straight-line homotopy, deforms any representative through based maps to a slice map. Two slice maps $b$ and $b'$ that represent the same class are homotopic through such maps. Indeed, for every slice
map $c$ the maps $(u,z)\mapsto c(\lambda u,\lambda z)$, $1\leq\lambda\leq3$, extended by $1$ where $|\lambda u|>1$ or
$|\lambda z|>1$, form such a homotopy from $c$ to $c_3(u,z)=c(3u,3z)$, since $c(\lambda u,\lambda z)=1$ unless
$|u|\leq\frac1{2\lambda}$ and $|z|\leq\frac1{2\lambda}$. If $b_s$ is a based homotopy from $b$ to $b'$, then the maps
$b_s(3u,3z)$, extended by $1$ where $|u|>\tfrac13$ or $|z|>\tfrac13$, are continuous, since $b_s=1$ on the boundary, and
they form such a homotopy from $b_3$ to $b'_3$. Composing the first homotopy for $c=b$, this one and the reverse of the
first for $c=b'$ gives the claim. Hence $h_k$ is well defined. Pointwise
multiplication gives $\beta_b\beta_{b'}=\beta_{bb'}$, and $bb'$ represents $[b]+[b']$. Since $R_\rho$ is a homomorphism,
so is $h_k$. Its values are star spheres for $kR_0\oplus Q_1\oplus R_2$ by definition.
\end{proof}

Let $\Diff_\partial(D^n)$ be the group of diffeomorphisms of $D^n$ that are the identity near the boundary, with the
$C^\infty$ topology.
For $j\geq0$ and $N\geq1$ with $N+j\geq5$, so that $\pi_0\Diff_\partial(D^{N+j})\cong\Theta_{N+j+1}$~\cite[p.~2]{Wang}, let
$\lambda^{N+j}_{j,j}\colon\pi_j\Diff_\partial(D^N)\to\pi_0\Diff_\partial(D^{N+j})\cong\Theta_{N+j+1}$ be Gromoll's
homomorphism, or \emph{assembly}, which sends a family $f\colon(D^j,\partial D^j)\to(\Diff_\partial(D^N),\id)$ to the diffeomorphism
$(u,y)\mapsto(u,f(u)(y))$ of $D^j\times D^N$~\cite[Section~1.1, p.~1]{Wang}. For this formula to give a diffeomorphism,
the family is taken \emph{jointly smooth}: $(u,y)\mapsto f(u)(y)$ is smooth and equals $y$ near the boundary of
$D^j\times D^N$. Wang represents every class of $\pi_j\Diff_\partial(D^N)$ by such a family and defines $\lambda$ on
classes~\cite[Section~1.1, p.~1]{Wang}, and Crowley and Schick work likewise with differentiable
loops~\cite[(2.4), p.~1777]{CrowleySchick}. We use $\lambda$ only in Lemma~\ref{lem:assembly}; the proof of
Proposition~\ref{prop:single} below works with an explicit jointly smooth family instead.

Let $\K_d$ be the group, under pointwise multiplication, of smooth maps $D^d\to G$ that equal $1$ unless
$|z|\leq\tfrac12$, with the $C^\infty$ topology, and let $j$ be its inclusion into the space $\Omega^dS^3$ of continuous
maps $(D^d,\partial D^d)\to(G,1)$, whose compact-open topology is the topology of uniform
convergence~\cite[Proposition~A.13, p.~530]{Hatcher}. Then $j$ is a weak homotopy equivalence. To see this, we regard
the maps in both spaces as maps $\R^d\to G\subset\HH$ that equal $1$ outside $D^d$. Let $L$ be a compact space and
$v\mapsto c^v$ a continuous map $L\to\Omega^dS^3$. The map $(v,z)\mapsto c^v(z)$ is
continuous~\cite[Proposition~A.14(b), p.~530]{Hatcher}, so the maps $c^v_1(z)=c^v(3z)$, which equal $1$ for
$|z|\geq\tfrac13$, are uniformly continuous in $(v,z)$, and there is $\varepsilon\in(0,\tfrac16]$ with
$|c^v_1(z-w)-c^v_1(z)|\leq\tfrac12$ for all $v$, $z$ and $|w|\leq\varepsilon$. Fix a smooth function $\kappa\geq0$ on
$\R^d$ with integral $1$ and support in $\{|w|\leq\varepsilon\}$, and let $e^v=c^v_1*\kappa$. Then $e^v$ is smooth,
with $\partial^\alpha e^v=c^v_1*\partial^\alpha\kappa$, it equals $1$ for $|z|\geq\tfrac13+\varepsilon$, hence for
$|z|\geq\tfrac12$, and $|e^v-c^v_1|\leq\tfrac12$. Since
$\sup|\partial^\alpha e^v-\partial^\alpha e^{v'}|\leq\sup|c^v_1-c^{v'}_1|\int|\partial^\alpha\kappa|$, the map
$v\mapsto e^v$ is continuous for the $C^\infty$ topology. The homotopy $c^v((1+2s)z)$, $s\in[0,1]$, from $c^v$ to
$c^v_1$, followed by the homotopy $\nu\bigl((1-s)c^v_1+se^v\bigr)$, $s\in[0,1]$, where $\nu(x)=x/|x|$, is defined,
since $|(1-s)c^v_1+se^v|\geq\tfrac12$; it deforms $c$ through maps $L\to\Omega^dS^3$ to the map
$v\mapsto\nu(e^v)$, which is continuous into $\K_d$ by the chain rule, since $\nu$ is smooth on $|x|\geq\tfrac12$. It
fixes the constant map $1$. If $L_0\subset L$ is closed and $v\mapsto c^v$ is a continuous map $L_0\to\K_d$, then for
$v\in L_0$ the whole deformation consists of smooth maps that equal $1$ for $|z|\geq\tfrac12$, and by the chain rule it
is continuous into $\K_d$ on $L_0\times[0,1]$. Applied to a based map $S^i\to\Omega^dS^3$, with $L_0$ the base point,
this shows that $\pi_i(j)$ is onto at the base point $1$. Applied to a based homotopy $S^i\times[0,1]\to\Omega^dS^3$
between two based maps $S^i\to\K_d$, with $L_0=S^i\times\{0,1\}\cup\{\ast\}\times[0,1]$, it shows that $\pi_i(j)$ is
injective at $1$, for all $i\geq0$. Left translation by an element of $\K_d$ is a homeomorphism of both groups that
commutes with $j$, so the same holds at every base point, and $j$ is a weak homotopy equivalence. Since $\Omega^dS^3$ has
the homotopy type of a CW complex~\cite[Theorem~3, p.~276]{MilnorCW}, there is a map $\bar j\colon\Omega^dS^3\to\K_d$
with $j\circ\bar j$ homotopic to the identity~\cite[Proposition~4.22, p.~357]{Hatcher}, and we identify $\pi_*(\K_d)$
with $\pi_*(\Omega^dS^3)$ through $j$. Let
\[
 H\colon\K_d\longrightarrow\Diff_\partial(D^{m-1}),\qquad H(c)\bigl(\Psi_W(g,z)\bigr)=\Psi_W(g\,c(z),z),
\]
be right translation on the tube, extended by the identity off $U$. Here $D^{m-1}$ is a closed disk in $S(W)$ that
contains $\Psi_W(G\times D^d_{1/2})$ in its interior, where $D^d_r$ is the closed disk of radius $r$; it exists because this set is compact and misses the complement
$S(\im\HH)$ of $U$, and $S(W)$ minus a point of $S(\im\HH)$ is diffeomorphic to $\R^{m-1}$. The map $b$
defines a based map $b^\sharp\colon(D^k,\partial)\to(\K_d,1)$, $b^\sharp(u)=b(u,\cdot)$, and its class in
$\pi_k\K_d\cong\pi_{k+3}S^3$ is the class of $b$.

\begin{lemma}\label{lem:assembly}
For $k\geq1$,
\begin{equation}\label{eq:assembly}
 h_k(b)=\pm\lambda^{N+k}_{k,k}\bigl(H_*[b^\sharp]\bigr),\qquad N=m-1=6,
\end{equation}
where the sign depends only on orientation conventions.
\end{lemma}

\begin{proof}
Let $\Omega\subset S(V)$ be the region where $|u|\leq\tfrac34$. The map $\phi\colon\Omega\to D^k_{3/4}\times S(W)$,
$\phi(u,ry)=(u,y)$, is a diffeomorphism. By Lemma~\ref{lem:righttranslation}, $\phi$ carries the restriction of
$\hat\beta_b$ to $\Omega$ to the diffeomorphism
\[
 F(u,y)=\bigl(u,H(b^\sharp(u))(y)\bigr),
\]
and $\hat\beta_b$ is the identity outside $\Omega$. Since $b^\sharp(u)=1$ for $|u|>\tfrac12$, and $H(c)$ is the identity
outside $\Psi_W(G\times D^d_{1/2})$, the support of $F$ lies in the interior of $D^k_{3/4}\times D^{m-1}$. Rounding the
corners of $\phi^{-1}(D^k_{3/4}\times D^{m-1})$ within a collar gives a smoothly embedded disk in $S(V)$ that contains the
support of $\hat\beta_b$ in its interior.

A diffeomorphism of $S(V)$ supported in an embedded disk represents in $\pi_0\Diff^+(S(V))$ the image of the class of its
restriction to the disk in $\pi_0\Diff_\partial(D^{m+k-1})$ under extension by the identity. This image does not depend on the disk, since any two
orientation-preserving embeddings of a disk are ambient isotopic~\cite[Chapter~III, (3.6), p.~52]{Kosinski}.

It remains to identify the class of $F$. By the definition of $\lambda^{N+k}_{k,k}$, the restriction of $F$ to
$D^k_{3/4}\times D^{m-1}$ is the image of the family $u\mapsto H(b^\sharp(u))$, $u\in D^k_{3/4}$, which is the identity near $\partial D^k_{3/4}$. The rescaling
$v\mapsto\tfrac34v$ identifies this family with $f_b=H\circ b^\sharp_{3/4}$, where $b^\sharp_t(v)=b^\sharp(tv)$. The
family $f_b$ is jointly smooth, since $b$ and $\Psi_W$ are smooth, and it is the identity for $|v|>\tfrac23$ and outside
$\Psi_W(G\times D^d_{1/2})$, so $\hat\beta_b$ is the extension by the identity of a diffeomorphism conjugate to
$(v,y)\mapsto(v,f_b(v)(y))$. For
$t\in[\tfrac34,1]$ the maps $b^\sharp_t$ are based, since $b^\sharp(tv)=1$ when $|tv|>\tfrac12$, so they form a based
homotopy from $b^\sharp_{3/4}$ to $b^\sharp$. Hence $\hat\beta_b$ represents $\lambda^{N+k}_{k,k}(H_*[b^\sharp])$.
Finally, $h_k(b)$ is the twisted sphere of the attaching diffeomorphism $\sigma_{\beta_b}=\hat\beta_b^{-1}$, so it is
$\lambda^{N+k}_{k,k}(H_*[b^\sharp])$ up to a sign that depends only on orientation conventions.
\end{proof}

For $k\geq2$, every equivariant homotopy class for $\rho_k$ is the equivariant extension of a slice map, up to a central constant.

\begin{lemma}\label{lem:source}
Let $k\geq2$ and $\rho=\rho_k$. Every class in $E(\rho)$ has the form $c[\beta_b]$ with $c\in\{1,-1\}$ and a slice map
$b$, whose class lies in $\pi_{k+3}S^3$, and $R_\rho(c)=0$ for the constant maps $c=\pm1$.
\end{lemma}

\begin{proof}
For the last statement, the constant map $c$ has attaching diffeomorphism $\rho(c^{-1})\in\SO(V)$, which extends over
$D(V)$, so the star sphere is standard.

Let $\beta\colon S(V)\to G_{\mathrm{conj}}$ be conjugation-equivariant, and let
\[
 A=\{w=0\}=S(\R^k\oplus\im\HH),\qquad F=\{w=0,\ v=0\}=S(\R^k).
\]
The stabiliser of every point of $F$ is $G$, so $\beta$ takes values in the centre $\{1,-1\}$ on $F$. Since $k\geq2$, $F$
is connected, and $\beta|_F=c$ for a constant $c\in\{1,-1\}$. Set $\delta=c\beta$, so that $\delta|_F=1$.

At a point $(u,0,v)\in A\setminus F$ the stabiliser is the circle of unit quaternions that commute with $\hat v=v/|v|$,
so there are unique real continuous functions $f_0$, $f_1$ on $A\setminus F$ with
\[
 \delta(u,0,v)=f_0(u,v)+\hat v\,f_1(u,v),\qquad f_0^2+f_1^2=1.
\]
By equivariance and uniqueness, $f_0$ and $f_1$ are invariant under $v\mapsto qvq^{-1}$. Since $G$ acts transitively on
the unit imaginary quaternions and $|v|=(1-|u|^2)^{1/2}$ on $A$, they depend only on $u\in\operatorname{int}D^k$. This set
is convex, so $f_0+if_1$ has a continuous real lift $\tilde\theta(u)$. By continuity of $\delta$ and compactness of $F$,
the value $f_0+if_1$ lies in a small arc about $1$ near $\partial D^k$, and the collar $\{1-\varepsilon<|u|<1\}$ is
connected since $k\geq2$. Subtracting a constant multiple of $2\pi$, we may therefore assume that $\tilde\theta$ is the
argument in $(-\pi/2,\pi/2)$ on this collar, so that $\tilde\theta\to0$ at $F$. Then
\[
 \delta_s(u,0,v)=\cos\bigl(s\tilde\theta(u)\bigr)+\hat v\sin\bigl(s\tilde\theta(u)\bigr),\qquad \delta_s|_F=1,
\]
is an equivariant homotopy on $A$ from $1$ to $\delta|_A$, continuous at $F$ uniformly in $s\in[0,1]$.

We extend the reversed homotopy with the equivariant retraction $\mathrm{pr}_A(u,w,v)=(u,0,v)/(|u|^2+|v|^2)^{1/2}$, defined for
$|w|<1$. Let $\chi(t)=\max(0,\min(1,2-4t))$ and $\tau(s,y)=1-s\chi(|w|)$, and let $L_s(y)=\delta(y)\delta(\mathrm{pr}_Ay)^{-1}
\delta_{\tau(s,y)}(\mathrm{pr}_Ay)$ for $|w|<1$ and $L_s(y)=\delta(y)$ for $|w|=1$. For $|w|\geq\tfrac12$ the first formula also
equals $\delta(y)$, so $L_s$ is a continuous equivariant homotopy, with $L_0=\delta$ and $L_s|_A=\delta_{1-s}$. Hence
$\delta'=L_1$ equals $1$ on $A$.

Define $b(u,z)=\delta'(u,r\Psi_W(1,z))$ on the interior of $D^k\times D^3$. Equivariance gives
$\delta'(u,r\Psi_W(g,z))=g\,b(u,z)\,g^{-1}$. The map $\varphi(u,z)=\bigl(u,r(1-|z|^2)^{1/2},rz\bigr)$ is continuous on the
closed $D^k\times D^3$, equals $(u,r\Psi_W(1,z))$ on the interior, and sends the boundary into $A$. Hence $b=\delta'\circ\varphi$
is continuous on the closed disk and equals $1$ on the boundary, so it represents a class in $\pi_{k+3}S^3$. Radial
shrinking of both factors by a factor $3$, which makes the map equal to $1$ on the open set where $|u|>\tfrac13$ or
$|z|>\tfrac13$, followed by smooth approximation within distance $\tfrac12$ relative to the closed set where
$|u|\geq\tfrac12$ or $|z|\geq\tfrac12$~\cite[Chapter~I, (2.5), p.~8]{Kosinski} and radial projection in $\HH$ of the
straight-line homotopy, gives a based homotopy $b_s$ to a slice map, again denoted $b$. Conjugating by $g$
and extending by $1$ on $A$ turns this homotopy into an equivariant homotopy. To see this, let
\[
 \Xi\colon G\times D^k\times D^3\longrightarrow S(V),\qquad \Xi(g,u,z)=\bigl(u,r(1-|z|^2)^{1/2}g,rgzg^{-1}\bigr).
\]
It is a continuous surjection from a compact space onto a Hausdorff space, hence a quotient map, and so is
$\Xi\times\id_{[0,1]}$. The map $(g,u,z,s)\mapsto g\,b_s(u,z)\,g^{-1}$ is constant on the fibres of
$\Xi\times\id_{[0,1]}$, since $\Xi$ is injective on $G\times\operatorname{int}(D^k\times D^3)$ and $b_s=1$ on the
boundary. Hence it descends to a continuous equivariant homotopy $S(V)\times[0,1]\to G_{\mathrm{conj}}$ from $\delta'$ to
$\beta_b$, and $[\beta]=c[\beta_b]$.
\end{proof}

The star sphere from which we start is the order-three homotopy $10$-sphere. Recall that a finite abelian group is the
direct sum of its \emph{$p$-primary components}, or $p$-primary parts, the subgroups of elements whose order is a power of
$p$; we write $\Z/3\{x\}$ for the cyclic group of order three generated by $x$. Toda shows that the $3$-primary component
of $\pi_6S^3\cong\Z/12$ is $\Z/3\{\alpha_1(3)\}$, that the stable class of $\alpha_1(3)$ generates the $3$-primary component
$\Z/3\{\alpha_1\}$ of $\pi^s_3$, and that the $3$-primary components of $\pi^s_{10}$ and $\pi^s_{13}$ are $\Z/3\{\beta_1\}$
and $\Z/3\{\alpha_1\beta_1\}$, where $\beta_1$ is Toda's element of order three in $\pi^s_{10}$~\cite[Lemma~13.5, p.~178,
Proposition~13.6, p.~179, (13.11), p.~180, and the table on p.~186]{Toda}. The last two groups also follow from
Ravenel's list of the $3$-primary components of the groups $\coker\J_n$, whose only entries in stems $10$ and $13$ are
$\beta_1$ and $\alpha_1\beta_1$~\cite[Theorem~7.5.3, p.~278]{Ravenel}. This list is the output of Ravenel's input/output
procedure~\cite[7.1.17 and~7.1.18, pp.~232--233, and pp.~277--279]{Ravenel}. A target of a differential is enclosed in square brackets, with its source written to its right, and such pairs are
omitted from the output; the other entries in stem $n$ are the factors of a filtration of the $3$-primary component of
$\coker\J_n$ that survive the spectral sequence of that procedure, an input generator of order greater than $3$
contributing one factor for itself and one for each of its nontrivial multiples by powers of $3$. So a stem without
entries has $3$-primary component zero, and a stem whose only entry is $x$, with no square brackets, has a $3$-primary
component generated by the element $x$, which is nonzero. If moreover $x$ is a
product with $\beta_1$, then $3x=0$, as $3\beta_1=0$, and the component is $\Z/3\{x\}$. This gives the two groups, since the image of $\J$ is zero in these stems,
as $\pi_{10}\SO=\pi_{13}\SO=0$~\cite[p.~315]{Bott}.

\begin{proposition}\label{prop:ten}
Let $h_3\colon\pi_6S^3\to\Theta_{10}$ be the homomorphism of Lemma~\ref{lem:ballhom} for $k=3$, whose values are
star spheres for $\rho_3$, and let $P\colon\Theta_{10}\to\coker\J_{10}$ be the Kervaire--Milnor homomorphism of
Section~\ref{subsec:km}. If $\Sigma_{10}$ is a homotopy $10$-sphere of order three, then
\[
 h_3(\alpha_1(3))=\pm\Sigma_{10},\qquad P(\Sigma_{10})=\pm\beta_1\in\coker\J_{10}.
\]
\end{proposition}

\begin{proof}
Speran\c ca constructs a special $S^3$--$S^3$ bundle $E^{13}\to S^{10}$, the pullback of $\mathrm{Sp}(2)\to S^7$
along an equivariant map $S^{10}\to S^7$~\cite[(2.8)--(2.9), p.~3185]{Sp}, whose quotient represents a generator of the
order-three subgroup of $\Theta_{10}$~\cite[Theorem~1, p.~3182]{Sp}. It is a star bundle for $\rho_3$~\cite[Section~5.1
and~(5.2), pp.~21--22]{GG810}, where the representation space is $\im\HH\oplus\HH\oplus\im\HH$, with $S^3$ acting
trivially on the first summand, that is, $\rho_3$ on $V_3$, so its quotient is $\pm\Sigma_{\rho_3,\beta}$ for an equivariant map
$\beta$~\cite[Lemma~2.4 and Proposition~3.1, pp.~4--9]{GG810}. By Lemma~\ref{lem:source}, $[\beta]=c[\beta_b]$, and
$R_{\rho_3}(\beta)=R_{\rho_3}(c)+h_3(b)=h_3(b)$. So the image of $h_3\colon\pi_6S^3\to\Theta_{10}$ contains an element of
order three. The group $\Theta_{10}$ has order $6$~\cite[Table~1, p.~113]{IWX}, as Kervaire and Milnor state~\cite[p.~504]{KM}. A homomorphism of finite abelian groups maps the
$3$-primary component onto the $3$-primary component of its image, and the $3$-primary component of $\pi_6S^3$ is generated
by $\alpha_1(3)$. Hence $h_3(\alpha_1(3))=\pm\Sigma_{10}$. Since $P$ is injective in even dimensions
(Section~\ref{subsec:km}), $P(\Sigma_{10})$ has order three. The image of $\J$ in $\pi^s_{10}$ is zero because
$\pi_{10}\SO=0$~\cite[p.~315]{Bott}, so $P(\Sigma_{10})=\pm\beta_1$.
\end{proof}

\subsection{Composition}\label{subsec:composition}
We now show that the Kervaire--Milnor invariants of all the star spheres $R_\rho(\beta_b)$ come from one map of spaces into an infinite loop
space, and deduce how they behave under composition. For $n\geq1$ let $PL_n/O_n$ be the homotopy fibre of $BO_n\to BPL_n$, and let $\mu_n\colon\Diff_\partial(D^n)\to\Omega^{n+1}(PL_n/O_n)$ be the
Morlet equivalence $M_n$ of Crowley and Schick~\cite[Theorem~2.3, p.~1777]{CrowleySchick}, constructed by Burghelea and
Lashof~\cite[Theorem~4.4(a), pp.~32--33]{BurgheleaLashof}; the results of Crowley and Schick~\cite{CrowleySchick} that we
use below concern these maps. Let $\operatorname{st}\colon PL_N/O_N\to PL/O$ be stabilisation. Let
\begin{equation}\label{eq:PhiW}
 \Phi_W=\Omega^m(p\circ \operatorname{st})\circ\mu_N\circ H\colon\K_d\longrightarrow\Omega^m(\mathrm{G}/\mathrm{O}).
\end{equation}

\begin{proposition}\label{prop:single}
Let $k\geq1$, let $h_k$ be the homomorphism of Lemma~\ref{lem:ballhom}, and let $P$ be the Kervaire--Milnor
homomorphism of Section~\ref{subsec:km}. For every $b\in\pi_{k+3}S^3$, represented by a slice map also denoted $b$,
\[
 P\,h_k(b)=\pm(\Phi_W)_*[b^\sharp]\in\coker\J_{k+7}\subset\pi_{k+7}(\mathrm{G}/\mathrm{O}),
\]
where $(\Phi_W)_*\colon\pi_k(\K_d)\to\pi_k\Omega^m(\mathrm{G}/\mathrm{O})=\pi_{k+7}(\mathrm{G}/\mathrm{O})$.
\end{proposition}

\begin{proof}
We first show that, for every jointly smooth family $f\in\Omega^k_{\mathrm{sm}}\Diff_\partial(D^N)$, defined below,
\begin{equation}\label{eq:iterated-morlet}
 (\mu_{N+k})_*\bigl[\Lambda^{N+k}_{k,k}(f)\bigr]=\pm(\operatorname{st}_{N,N+k})_*(\mu_N)_*[f]\in
 \pi_{N+k+1}(PL_{N+k}/O_{N+k}),
\end{equation}
where, for $n\leq n'\leq\infty$, $\operatorname{st}_{n,n'}\colon PL_n/O_n\to PL_{n'}/O_{n'}$ is the partial stabilisation,
the composite of the canonical inclusions $PL_i/O_i\to PL_{i+1}/O_{i+1}$, with $PL_\infty/O_\infty=PL/O$; thus
$\operatorname{st}=\operatorname{st}_{N,\infty}$. Wang states the corresponding commutative square for
$\lambda_{i,i}$~\cite[Section~2.4, p.~8]{Wang}, with references to~\cite[Lemma~2.5, p.~1778]{CrowleySchick} and to a paper of
Crowley, Schick and Steimle; we now give the iteration.

Following Crowley and Schick~\cite[(2.4), p.~1777]{CrowleySchick}, we use cubes in place of disks and differentiable
loops, which we take to be jointly smooth, the reading under which their formula (2.4) gives a diffeomorphism. For
$n\geq1$ and $j\geq1$ let $\Omega^j_{\mathrm{sm}}\Diff_\partial(D^n)$ be the space of jointly smooth families
$f\colon[0,1]^j\to\Diff_\partial([0,1]^n)$, as above, topologised by the $C^\infty$ topology on the maps
$(u,y)\mapsto f(u)(y)$. The map $\Omega^j_{\mathrm{sm}}\Diff_\partial(D^n)\to\Omega^j\Diff_\partial(D^n)$ that forgets
smoothness in $u$ is continuous~\cite[(1.4), p.~4]{KhokhliukMaksymenko}; we write $[f]\in\pi_j\Diff_\partial(D^n)$ for the
class of the image of $f$. A jointly smooth $j$-family is also a jointly smooth $(j-1)$-family of jointly smooth loops, and
the corresponding map $B_j\colon\Omega^j_{\mathrm{sm}}\to\Omega^{j-1}\Omega_{\mathrm{sm}}$ is continuous for the same
reason. Let $\Lambda^{n+j}_{j,j}\colon\Omega^j_{\mathrm{sm}}\Diff_\partial(D^n)\to\Diff_\partial(D^{n+j})$ send such a
family $f$ to the diffeomorphism
$(u,y)\mapsto(u,f(u)(y))$ of $[0,1]^j\times[0,1]^n$; by the definition of $\lambda$, the class of $\Lambda^{n+j}_{j,j}(f)$
is $\lambda^{n+j}_{j,j}[f]$. For $j\geq2$, write
$u=(u',u_j)$ with $u'\in[0,1]^{j-1}$, and let $A_j(f)$ be the family
$u'\mapsto\bigl((u_j,y)\mapsto(u_j,f(u',u_j)(y))\bigr)$, obtained by applying $\Lambda^{n+1}_{1,1}$ to each loop of
$B_j(f)$. Its joint map $(u',u_j,y)\mapsto(u_j,f(u',u_j)(y))$ is smooth, and its partial derivatives are those of
$(u,y)\mapsto f(u)(y)$ together with those of a coordinate projection, so
$A_j\colon\Omega^j_{\mathrm{sm}}\Diff_\partial(D^n)\to\Omega^{j-1}_{\mathrm{sm}}\Diff_\partial(D^{n+1})$ is continuous, and
forgetting smoothness in $u'$ carries $A_j(f)$ to $\Omega^{j-1}\Lambda^{n+1}_{1,1}(B_j(f))$. Applying
$\Lambda^{n+j}_{j-1,j-1}$ to $A_j(f)$ gives $(u',u_j,y)\mapsto(u',u_j,f(u',u_j)(y))$. Hence
\begin{equation}\label{eq:Lambda-iterate}
 \Lambda^{n+j}_{j,j}=\Lambda^{n+j}_{j-1,j-1}\circ A_j
\end{equation}
as maps of spaces.

Crowley and Schick show that, for $n\geq4$, the square formed by $\Lambda^{n+1}_{1,1}$ and the Morlet equivalences
commutes up to homotopy, that is,
$\mu_{n+1}\circ\Lambda^{n+1}_{1,1}\simeq\Omega^{n+2}(\operatorname{st}_{n,n+1})\circ\Omega\mu_n$ as maps
$\Omega_{\mathrm{sm}}\Diff_\partial(D^n)\to\Omega^{n+2}(PL_{n+1}/O_{n+1})$~\cite[Lemma~2.5, p.~1778]{CrowleySchick}, where, as
there, $\Omega_{\mathrm{sm}}$ is the space of differentiable loops and $\Omega\mu_n$ is restricted to it, where they write
$\lambda^n_{1,1}$ for $\Lambda^{n+1}_{1,1}$. Their proof deduces the lemma from Burghelea's corresponding result for
$Top_n/O_n$ using that $Top_n/PL_n\simeq K(\Z/2,3)$, which holds for $n\geq5$; we use the lemma only for $n\geq N=6$.
We show by induction on $j\geq1$ that, for every $n\geq N$,
\[
 \mu_{n+j}\circ\Lambda^{n+j}_{j,j}\simeq\Omega^{n+j+1}(\operatorname{st}_{n,n+j})\circ\Omega^j\mu_n
 \colon\Omega^j_{\mathrm{sm}}\Diff_\partial(D^n)\longrightarrow\Omega^{n+j+1}(PL_{n+j}/O_{n+j}),
\]
where $\Omega^j\mu_n$ is applied after forgetting smoothness in $u$.
For $j=1$ this is the lemma of Crowley and Schick. For $j\geq2$, by~\eqref{eq:Lambda-iterate}, by the induction hypothesis
for $n+1$ and $j-1$, applied after $A_j$, and by the case $j=1$ looped $j-1$ times, applied after $B_j$,
\[
 \begin{aligned}
 \mu_{n+j}\Lambda^{n+j}_{j,j}
 &\simeq\Omega^{n+j+1}(\operatorname{st}_{n+1,n+j})\,\Omega^{j-1}\bigl(\mu_{n+1}\Lambda^{n+1}_{1,1}\bigr)B_j\\
 &\simeq\Omega^{n+j+1}(\operatorname{st}_{n+1,n+j})\,\Omega^{j-1}\bigl(\Omega^{n+2}(\operatorname{st}_{n,n+1})\,\Omega\mu_n\bigr)B_j,
 \end{aligned}
\]
which is $\Omega^{n+j+1}(\operatorname{st}_{n,n+j})\circ\Omega^j\mu_n$, since forgetting smoothness in all loop
coordinates of $B_j(f)$ gives $f$. Here $\Omega^{j-1}\Omega^{n+2}$ and $\Omega^{j-1}\Omega$
are identified with $\Omega^{n+j+1}$ and $\Omega^j$ by ordering the loop coordinates as in~\eqref{eq:Lambda-iterate}; another
ordering changes the induced maps on homotopy groups only by a sign. Taking $n=N$ and $j=k$ and evaluating the homotopy at the point $f$ gives~\eqref{eq:iterated-morlet}.

Applying $(\operatorname{st}_{N+k,\infty})_*$ to~\eqref{eq:iterated-morlet} gives
\[
 (\operatorname{st}_{N+k,\infty})_*(\mu_{N+k})_*\bigl[\Lambda^{N+k}_{k,k}(f)\bigr]=\pm(\operatorname{st}\,\mu_N)_*[f]
 \quad\text{for }f\in\Omega^k_{\mathrm{sm}}\Diff_\partial(D^N).
\]
By~\cite[Lemma~2.7, p.~1778]{CrowleySchick}, the stabilised Morlet map
$(\operatorname{st}_{N+k,\infty})_*(\mu_{N+k})_*$ on $\pi_0\Diff_\partial(D^{N+k})$ is $\kappa\circ\Sigma$, where $\Sigma$
sends a diffeomorphism to the twisted sphere it defines~\cite[(2.1), p.~1776]{CrowleySchick}.
The proof of~\cite[Lemma~2.7, p.~1779]{CrowleySchick} is brief: it compares the description of~$\kappa$ by
tangent bundles~\cite[proof of Theorem~6.48, p.~139]{Lueck} with the construction of~$\mu_{N+k}$ from derivatives
of piecewise differentiable homeomorphisms~\cite[\S1, pp.~5--13, Theorem~4.2 and its proof, pp.~28--32, and proof of Theorem~4.4,
p.~33]{BurgheleaLashof}, and leaves out the details of the simplicial constructions. We use the lemma only up to sign.
By the proof of Lemma~\ref{lem:assembly}, $h_k(b)$ is, up to sign, the twisted sphere of
$\Lambda^{N+k}_{k,k}(f_b)$ for the jointly smooth family $f_b=H\circ b^\sharp_{3/4}$, which we extend by the identity to a
cube containing $D^k$, and $[f_b]=H_*[b^\sharp]$, since $b^\sharp_t$, $t\in[\tfrac34,1]$, is a based homotopy from
$b^\sharp_{3/4}$ to $b^\sharp$. Taking $f=f_b$ above, we obtain $\kappa h_k(b)=\pm(\operatorname{st}\,\mu_NH)_*[b^\sharp]$. Applying $p_*$ and
the identification $p_*\kappa=P$ of Section~\ref{subsec:km} proves the proposition.
\end{proof}

Since $\Omega^m(\mathrm{G}/\mathrm{O})$ is an infinite loop space~\cite[p.~124]{MadsenMilgram}, $\Phi_W$ corresponds to a map of spectra
$\phi_W\colon\Sigma^\infty\K_d\to\Sigma^{-m}\mathbf g$, where $\Omega^\infty\mathbf g=\mathrm{G}/\mathrm{O}$. On homotopy groups,
$(\Phi_W)_*$ is the stable Hurewicz map $\pi_k(\K_d)\to\pi^s_k(\K_d)$ followed by $(\phi_W)_*$.

\begin{corollary}\label{cor:rangefree}
Let $k\geq1$, let $b\in\pi_{k+3}S^3$ be represented by a slice map also denoted $b$, and let $\gamma'\in\pi_{k+t}S^k$,
$t\geq0$, have stable class $\gamma\in\pi^s_t$. Let $\iota_3\in\pi_3S^3$ be the class of the identity map of $S^3$, and let
$h_k$ and $P$ be as in Proposition~\ref{prop:single}. Then
\[
 P\,h_{k+t}\bigl(b\circ(\gamma'\wedge\iota_3)\bigr)=\pm P\,h_k(b)\cdot\gamma\quad\text{in }\coker\J_{k+t+7}.
\]
\end{corollary}

\begin{proof}
Evaluation of $b^\sharp\circ\gamma'$ is the composite $S^{k+t}\wedge S^3\xrightarrow{\gamma'\wedge\iota_3}S^k\wedge S^3\xrightarrow{b}G$,
so the adjoint of $b\circ(\gamma'\wedge\iota_3)$ is $b^\sharp\circ\gamma'$, and
$(\Phi_W)_*(b^\sharp\circ\gamma')=(\Phi_W)_*(b^\sharp)\circ\gamma'$. In $\pi_*(\mathrm{G}/\mathrm{O})$ this is $y\circ\Sigma^m\gamma'$, where
$y=(\Phi_W)_*[b^\sharp]$. By Proposition~\ref{prop:single}, $y$ lies in the subgroup $q_*\pi_{k+7}(\mathrm{G})$, which Section~\ref{subsec:km}
identifies with $\coker\J_{k+7}$, so we may choose $\tilde y\in\pi_{k+7}(\mathrm{G})$ with $q_*\tilde y=y$. Then
$y\circ\Sigma^m\gamma'=q_*(\tilde y\circ\Sigma^m\gamma')$. In a range of dimensions growing with $n$, $\mathrm{G}$ is
equivalent to the space $\Omega^n_{\pm1}S^n$ of based self-maps of $S^n$ of degree $\pm1$, and
$\pi_i(\mathrm{G})\cong\operatorname{colim}_n\pi_{i+n}(S^n)$~\cite[Corollaries~3.5 and~3.8, pp.~47--48]{MadsenMilgram}, where
for $i\geq1$, $\pi_i(\Omega^n_{\pm1}S^n)$ is $\pi_i$ of the component $\Omega^n_1S^n$ of degree $1$, which contains the
base point, and is identified with $\pi_{i+n}(S^n)$ by a homotopy equivalence $T$ from $\Omega^n_1S^n$ to the
component $\Omega^n_0S^n$ of degree zero~\cite[Lemma~3.4, p.~47]{MadsenMilgram} followed by adjunction; so the class of
a based map $h\colon S^i\to\Omega^n_1S^n$ corresponds to the adjoint of a based representative $h_0$ of the free
homotopy class of $T\circ h$ ($T$ need not preserve base points); this free class determines the based
class, as $\Omega^n_0S^n$ is an $H$-space under loop sum~\cite[Proposition~4A.2 and Example~4A.3, p.~422]{Hatcher}. Since $T$ is a map of spaces,
$T\circ(h\circ\gamma'')=(T\circ h)\circ\gamma''$ for a based map $\gamma''$ of spheres, so $h_0\circ\gamma''$ is a based
representative of the free class of $T\circ(h\circ\gamma'')$, and its adjoint is the adjoint of $h_0$ composed with a
suspension of $\gamma''$. With $\gamma''=\Sigma^m\gamma'$, whose stable class
is $\gamma$, this gives $\tilde y\circ\Sigma^m\gamma'=\pm\tilde y\cdot\gamma$, the sign coming from the order of the
suspension coordinates, so that it depends only on the dimensions involved, not on the maps $\gamma'$ and $\tilde y$. Changing $\tilde y$ by $\J(x)$ with $x\in\pi_{k+7}(\mathrm{O})$ changes the result by
$\J(x\circ\Sigma^m\gamma')$, which lies in the image of $\J$, so the class of $\tilde y\circ\Sigma^m\gamma'$ in $\coker\J$ is well defined. By
Proposition~\ref{prop:single}, the left-hand side is $\pm(\Phi_W)_*[b^\sharp\circ\gamma']$, and the right-hand side is
$\pm y\cdot\gamma$.
\end{proof}

No range condition on $t$ appears in Corollary~\ref{cor:rangefree}. Its only constraint is that $\gamma$ must come from
a map of spheres $S^{k+t}\to S^k$. Compare Wang's composition theorem~\cite[Proposition~2.4, p.~8]{Wang}, which needs
$t\leq N+k-1$ to define the pairing. Bredon's pairing $\Theta_n\otimes\pi^s_t\to\Theta_{n+t}$, defined for
$t<n-1$, multiplies the Kervaire--Milnor invariant by the stable class in the same way~\cite[Corollary~2.2,
pp.~441--442]{Bredon67}, but it does not concern star spheres. When $\gamma$ is born only on a larger sphere, the
following proposition gives the correction terms.

\begin{proposition}\label{prop:correction}
Let $k,k_0\geq1$, $a_0\in\pi_{k_0+3}S^3$ and $\gamma\in\pi_{k+3}S^{k_0+3}$, and let $Y=S^{k_0}$. Let
$\Phi'=\Phi_W\circ\bar j\circ\Omega^3a_0\colon\Omega^3\Sigma^3Y\to\Omega^7(\mathrm{G}/\mathrm{O})$, with adjoint
$\phi'\colon\Sigma^\infty\Omega^3\Sigma^3Y\to\Sigma^{-7}\mathbf g$. Let
\[
 \mathrm{sn}=(\mathrm{sn}_i)_{i\geq1}\colon\Sigma^\infty\Omega^3\Sigma^3Y\xrightarrow{\ \simeq\ }\bigvee_{i\geq1}D_i(Y),\qquad
 D_i(Y)=F(\R^3,i)_+\wedge_{\Sigma_i}Y^{\wedge i},
\]
be the Snaith splitting~\cite[Theorem~1.1, p.~577]{Snaith}. Snaith states it for May's model $C_3Y$, which is weakly
equivalent to $\Omega^3\Sigma^3Y$ for connected $Y$~\cite[Theorem~2.7, p.~15]{MayGILS}; its filtration quotients
$\mathcal C_3(i)_+\wedge_{\Sigma_i}Y^{\wedge i}$~\cite[Proposition~2.6(ii), p.~14]{MayGILS} are the $D_i(Y)$, since the
little cubes space $\mathcal C_3(i)$ is $\Sigma_i$-equivariantly homotopy equivalent to
$F(\R^3,i)$~\cite[Theorem~4.8, p.~34]{MayGILS}. Here $F(\R^3,i)$ is the configuration space of $i$ ordered points.
Then
\[
 P\,h_k(a_0\circ\gamma)=\pm P\,h_{k_0}(a_0)\cdot[\gamma]\pm\sum_{i\geq2}\phi''_i\bigl(\mathrm{sn}_i(\Sigma^\infty\gamma^\sharp)\bigr)\in\pi_{k+7}(\mathrm{G}/\mathrm{O}),
\]
where $[\gamma]\in\pi^s_{k-k_0}$ is the stable class of $\gamma$ for $k\geq k_0$, and $[\gamma]=0$ for $k<k_0$, when
$\gamma=0$ since $S^{k_0+3}$ is $(k_0+2)$-connected, $\gamma^\sharp\colon S^k\to\Omega^3\Sigma^3Y$ is its
adjoint, and $\phi''_i\colon D_i(Y)\to\Sigma^{-7}\mathbf g$, $i\geq2$, are maps of spectra that do not depend on $\gamma$.
\end{proposition}

\begin{proof}
Let $u\colon\Sigma^\infty Y\to\Sigma^\infty\Omega^3\Sigma^3Y$ be the stabilised unit and
$e=\Sigma^{-3}\Sigma^\infty(\mathrm{ev})\colon\Sigma^\infty\Omega^3\Sigma^3Y\to\Sigma^\infty Y$, where
$\mathrm{ev}\colon\Sigma^3\Omega^3\Sigma^3Y\to\Sigma^3Y$ is the evaluation, the adjoint of the identity of
$\Omega^3\Sigma^3Y$. Then $e\circ u=\id$, as $\mathrm{ev}$ composed with the triple suspension of the unit is the identity, and for every based map $g\colon S^j\to\Omega^3\Sigma^3Y$ the class $e\circ\Sigma^\infty g$ is the stable
class of the adjoint $S^{j+3}\to\Sigma^3Y$ of $g$. Snaith's equivalence restricts on $Y\subset\Omega^3\Sigma^3Y$ to the
inclusion of the first summand~\cite[Theorem~3.2 and its proof, p.~580]{Snaith}; here we use that May's map
$C_3Y\to\Omega^3\Sigma^3Y$ is a morphism of monads, so that it carries the inclusion of $Y$ in $C_3Y$ to the unit
$Y\to\Omega^3\Sigma^3Y$~\cite[Theorem~5.2, p.~44]{MayGILS}. Hence $\mathrm{sn}\circ u=\mathrm{in}_1$, the inclusion of
$D_1(Y)=\Sigma^\infty Y$.

We do not use that $\mathrm{sn}_1=e$. Instead, $(\mathrm{sn}_1-e)\circ u=0$, so $\mathrm{sn}_1-e=\sum_{i\geq2}c_i\circ \mathrm{sn}_i$ with
$c_i=(\mathrm{sn}_1-e)\circ \mathrm{sn}^{-1}\circ\mathrm{in}_i\colon D_i(Y)\to\Sigma^\infty Y$, where $\mathrm{in}_i$ is the inclusion of the $i$-th summand.
The sum is finite in each degree, since $D_i(Y)$ is $(ik_0-1)$-connected, so that $\bigvee_iD_i(Y)\to\prod_iD_i(Y)$ is an
equivalence~\cite[Chapter~5, Proposition~7, p.~70]{Margolis}. For the connectivity, the part of the proof of
Lemma~\ref{lem:cells} that shows that $D_i(S^3)$ is bounded below with $H_r(D_i(S^3);\Z)=0$ for $r<3i$ applies with
$S^3$, $\R^{3i}$, $D^{3i}$ and $S^{3i-1}$ replaced by $S^{k_0}$, $\R^{k_0i}$, $D^{k_0i}$ and $S^{k_0i-1}$, and with
$\Omega^3S^6$ replaced by the path-connected space $\Omega^3\Sigma^3Y$; it does not use the present proposition. So
$D_i(Y)$ is bounded below with $H_r(D_i(Y);\Z)=0$ for $r<ik_0$, and the Hurewicz theorem for the class
$\{0\}$~\cite[Chapter~6, Proposition~8(a) and Theorem~9, pp.~90--91]{Margolis} gives $\pi_r(D_i(Y))=0$ for $r<ik_0$.
Let $T$ be the self-map of $\bigvee_iD_i(Y)$ which is the identity on each summand plus $-c_i\colon D_i(Y)\to D_1(Y)$ for
$i\geq2$. It is unipotent, hence an equivalence. The composite $t=T\circ \mathrm{sn}$ has components $t_1=e$ and $t_i=\mathrm{sn}_i$ for
$i\geq2$, and $t\circ u=\mathrm{in}_1$.

By adjunction, $(a_0\circ\gamma)^\sharp=\Omega^3a_0\circ\gamma^\sharp$, so Proposition~\ref{prop:single} gives
$P\,h_k(a_0\circ\gamma)=\pm\phi'_*(x)$ with $x=\Sigma^\infty\gamma^\sharp$. Writing $x=t^{-1}t\,x$, and using $t_1=e$, $t_i=\mathrm{sn}_i$ for $i\geq2$, and $t^{-1}\circ\mathrm{in}_1=u$, which
follows from $t\circ u=\mathrm{in}_1$, we obtain
\[
 \phi'(x)=\phi'u\bigl(e(x)\bigr)+\sum_{i\geq2}\phi'\,t^{-1}\mathrm{in}_i\bigl(\mathrm{sn}_i(x)\bigr).
\]
The map $\phi'\circ u\colon\Sigma^\infty Y\to\Sigma^{-7}\mathbf g$ is the stable adjoint of
$\Phi'\circ\mathrm{unit}=\Phi_W\circ\bar j\circ a_0^\sharp$, which represents $\pm P\,h_{k_0}(a_0)$ by Proposition~\ref{prop:single},
and $e(x)=[\gamma]$. Composition in $\pi_*(\mathbf g)$ with the stable class of a map of spheres agrees with the product in
$\coker\J\subset\pi_*(\mathrm{G}/\mathrm{O})$, by the argument in the proof of Corollary~\ref{cor:rangefree}, so the first
term is $\pm P\,h_{k_0}(a_0)\cdot[\gamma]$. That argument is applied here to the map of spheres
$\Sigma^4\gamma\colon S^{k+7}\to S^{k_0+7}$, which is what the lift to $\pi_{k_0+7}(\mathrm{G})$ needs; so $\gamma$ need
only be defined on $S^{k_0+3}$, and no further desuspension of $\gamma$ is used. Hence the formula of the proposition holds with
$\phi''_i=\phi'\circ t^{-1}\circ\mathrm{in}_i$ for $i\geq2$, and these maps do not depend on $\gamma$, since $\phi'$, $t$
and $\mathrm{in}_i$ do not.
\end{proof}

When $\gamma$ is a triple suspension, $\gamma^\sharp$ factors through the unit, the correction terms vanish, and
Proposition~\ref{prop:correction} reduces to Corollary~\ref{cor:rangefree}.

\section{The first skips}\label{sec:seed}

In this section, we compose the order-three star sphere of dimension $10$ (Proposition~\ref{prop:ten}) with the
elements $\alpha_1$ and $\beta_1$ of the stable stems. The skips by maps that are defined on the sphere $S^k$ of
Corollary~\ref{cor:rangefree} give the dimensions $13$ and $23$ (Section~\ref{subsec:odd}) and need nothing beyond that
corollary. The first skip by $\beta_1$, from dimension $10$ to
dimension $20$, needs the correction terms of Proposition~\ref{prop:correction}; the later skips use
Corollary~\ref{cor:rangefree} again. They give the dimensions $20$, $30$, $40$ and $50$ and the seed $\Sigma_{30}$ used in the
proof of Theorem~\ref{thm:main.thm.A} (Section~\ref{subsec:even}).

Let $\alpha_1(3)\in\pi_6S^3$ and $\beta_1(n)\in\pi_{n+10}S^n$,
$n\geq5$, be Toda's elements~\cite[Lemma~13.5 and the definition after it, p.~178, and Lemma~13.8 and the definition after it, p.~180]{Toda}, with stable classes $\alpha_1\in\pi_3^s$ and $\beta_1\in\pi^s_{10}$; for $n\geq4$ let $\alpha_1(n)\in\pi_{n+3}S^n$ be the
$(n-3)$-fold suspension of $\alpha_1(3)$. For each $n\geq5$, $\beta_1(n+1)$ is the suspension of $\beta_1(n)$. Precomposition
with a suspension is additive, that is, if $\gamma\colon S^{j+1}\to S^{m+1}$ is a suspension, then $(a+a')\circ\gamma=a\circ\gamma+a'\circ\gamma$
for every space $X$ and all $a,a'\in\pi_{m+1}X$~\cite[(1.7), p.~7]{Toda}; for a map that is not a suspension this can fail. We call $\pi^s_t$ the
\emph{$t$-th stem}, and we write $\iota_3$ for the identity map of $S^3$, so that the map $\gamma'\wedge\iota_3$ of
Corollary~\ref{cor:rangefree} is the triple suspension of $\gamma'$ up to sign.

\subsection{Dimensions $13$ and $23$}\label{subsec:odd}
Let
\[
 b_{13}=\alpha_1(3)\circ\alpha_1(6)\in\pi_9S^3,\qquad b_{23}=b_{13}\circ\beta_1(9)\in\pi_{19}S^3,
\]
and let $\Sigma_{13}=h_6(b_{13})$ and $\Sigma_{23}=h_{16}(b_{23})$, where $h_k$ is the homomorphism of
Lemma~\ref{lem:ballhom}. They are star spheres for $\rho_6$ and $\rho_{16}$, since $kR_0\oplus Q_1\oplus R_2$ is the
representation $\rho_k$ of the introduction.

\begin{theorem}\label{thm:odd}
Let $h_6$ and $h_{16}$ be the homomorphisms of Lemma~\ref{lem:ballhom}, let $P$ be the Kervaire--Milnor homomorphism of
Section~\ref{subsec:km}, and let $\Sigma_{13}=h_6(b_{13})$ and $\Sigma_{23}=h_{16}(b_{23})$ be the star spheres defined above.
\begin{enumerate}
\item The homomorphism $h_6\colon\pi_9S^3\cong\Z/3\to\Theta_{13}\cong\Z/3$ is an isomorphism, with
$P(\Sigma_{13})=\pm\alpha_1\beta_1$. Every homotopy $13$-sphere is a star sphere.
\item The star sphere $\Sigma_{23}$ has order three, $P(\Sigma_{23})=\pm\alpha_1\beta_1^2$, and it generates the
$3$-primary part of $\Theta_{23}$. Every homotopy $23$-sphere of order three is a star sphere.
\end{enumerate}
\end{theorem}

\begin{proof}
(1) We apply Corollary~\ref{cor:rangefree} with $k=3$, $b=\alpha_1(3)$ and $\gamma'=\alpha_1(3)\in\pi_6S^3$, whose stable
class is $\alpha_1$. Since $\alpha_1(3)\wedge\iota_3=\pm\alpha_1(6)$ and $P\,h_3(\alpha_1(3))=\pm\beta_1$ by
Proposition~\ref{prop:ten}, we get $P(\Sigma_{13})=\pm\beta_1\alpha_1=\pm\alpha_1\beta_1$. The class $\alpha_1\beta_1$ generates the $3$-primary component of
$\pi^s_{13}$ (Toda's computation recalled before Proposition~\ref{prop:ten}), so it is nonzero. Since
$\pi_{13}\SO=0$~\cite[p.~315]{Bott}, the image of $\J$ in stem $13$ is zero, and therefore $P(\Sigma_{13})\neq0$ in
$\coker\J_{13}$ and $\Sigma_{13}\neq0$.
Toda shows that $\pi_9S^3\cong\Z/3$, generated by $\alpha_1(3)\circ\alpha_1(6)$~\cite[Proposition~13.6, p.~179, and
the table on p.~186]{Toda}. Moreover, $\Theta_{13}\cong\Z/3$~\cite[Table~1, p.~113]{IWX}, as Kervaire and Milnor state~\cite[p.~504]{KM}. Hence $h_6$, a nonzero homomorphism between groups of order three, is an
isomorphism, and every element of $\Theta_{13}$ is a value of $h_6$, so a star sphere.

(2) We apply Corollary~\ref{cor:rangefree} with $k=6$, $b=b_{13}$ and $\gamma'=\beta_1(6)\in\pi_{16}S^6$. Since
$\beta_1(6)\wedge\iota_3=\pm\beta_1(9)$, we get $P(\Sigma_{23})=\pm\alpha_1\beta_1\cdot\beta_1=\pm\alpha_1\beta_1^2$.
Ravenel's list of the $3$-primary components of the groups $\coker\J_n$ has $\alpha_1\beta_1^2$ as the only entry in stem
$23$~\cite[Theorem~7.5.3, p.~278]{Ravenel}, so, by the reading of this list recalled before
Proposition~\ref{prop:ten}~\cite[7.1.17 and~7.1.18, pp.~232--233, and pp.~277--279]{Ravenel}, as $\alpha_1\beta_1^2$ is a product with $\beta_1$, the $3$-primary
component of $\coker\J_{23}$ is $\Z/3\{\alpha_1\beta_1^2\}$
and $\Sigma_{23}\neq0$.
Since $\beta_1(9)$ is a suspension and $3b_{13}=0$, we have $3b_{23}=0$, so $\Sigma_{23}$ has order three. The kernel of
$P\colon\Theta_{23}\to\coker\J_{23}$ is $bP_{24}$, whose order is $t_6/8$, where $t_6=2^{11}(2^{11}-1)B_6j_{23}a_6/6$
with $B_6=691/2730$, $a_6=1$ and $j_{23}=65520$ the order of the image of $\J$ in stem
$23$~\cite[Chapter~X, Proposition~6.2, p.~216, and Chapter~IX, (8.3), p.~190, and Theorem~8.7, p.~191]{Kosinski},
\cite[Theorem~1.1.13 and the table after it, p.~5]{Ravenel}. Thus $|bP_{24}|=2^{10}\cdot23\cdot89\cdot691$, which is prime to $3$, and $P$ is
injective on the $3$-primary part of $\Theta_{23}$. The image of this part under $P$ contains $P(\Sigma_{23})\neq0$ and
lies in a group of order three, so $\Sigma_{23}$ generates the $3$-primary part of $\Theta_{23}$, and the two homotopy $23$-spheres of
order three are $\pm\Sigma_{23}$, values of $h_{16}$.
\end{proof}

\begin{remark}\label{rem:odd}
A further skip by $\beta_1$, that is, Corollary~\ref{cor:rangefree} with $k=16$, $b=b_{23}$ and $\gamma'=\beta_1(16)$, gives a
star $33$-sphere $\Sigma_{33}$ with $P(\Sigma_{33})=\pm\alpha_1\beta_1^3$, and $\alpha_1\beta_1^3=0$~\cite[Corollary and the sentence after it, p.~839]{Toda67},
\cite[Theorem~7.5.3, p.~278]{Ravenel}, so the resulting $33$-sphere lies in the kernel $bP_{34}$ of $P$.
\end{remark}

\subsection{Dimensions $20$, $30$, $40$ and $50$}\label{subsec:even}

In this subsection we construct the star sphere of dimension $30$ from which the spheres of
Theorem~\ref{thm:main.thm.A} are built. It comes from a star sphere of dimension $20$, whose construction needs the correction terms of
Proposition~\ref{prop:correction}. Throughout this subsection, all spaces and spectra are localised at $3$, except in the statement of
Theorem~\ref{thm:seed}, which we deduce from the $3$-local statement at the end of its proof, in
Corollary~\ref{cor:seed} and its proof, and in Lemmas~\ref{lem:cells} and~\ref{lem:hurewicz} and their proofs. These two
lemmas concern the spaces $\Omega^2S^5$ and $\Omega^3S^6$, the configuration spaces and the spectra $D_i(S^3)$ before
localisation, and they say explicitly where we localise or use coefficients in $\Z_{(3)}$. Localising a simply connected space or a
spectrum at $3$ replaces each of its homotopy groups $G$ by $G_{(3)}=G\otimes\Z_{(3)}$, where $\Z_{(3)}\subset\Q$ is the ring
of fractions whose denominator is prime to $3$; for a finite group $G$, $G_{(3)}$ is the $3$-primary component of $G$. Let
\[
 b_{20}=\alpha_1(3)\circ\beta_1(6)\in\pi_{16}S^3,\quad b_{30}=b_{20}\circ\beta_1(16)\in\pi_{26}S^3,\quad
 b_{40}=b_{30}\circ\beta_1(26),\quad b_{50}=b_{40}\circ\beta_1(36),
\]
so that $b_n\in\pi_{n-4}S^3$, and let $\Sigma_n=h_{n-7}(b_n)$, a star sphere for $(n-7)R_0\oplus Q_1\oplus R_2$.

\begin{theorem}\label{thm:seed}
Let $P$ be the Kervaire--Milnor homomorphism of Section~\ref{subsec:km}. For $n=20,30,40,50$, the star sphere
$\Sigma_n=h_{n-7}(b_n)$ defined above has order three, and
\[
 P(\Sigma_n)=\pm\beta_1^{n/10}\neq0\quad\text{in }\coker\J_n .
\]
\end{theorem}

We prove Theorem~\ref{thm:seed} after Proposition~\ref{prop:twenty}, which is the case $n=20$; the other cases follow
from it by Corollary~\ref{cor:rangefree}. We first collect the homotopy theory we need.

\begin{lemma}\label{lem:cells}
Let $D_i(S^3)=F(\R^3,i)_+\wedge_{\Sigma_i}(S^3)^{\wedge i}$ be the summands of the Snaith splitting of
$\Sigma^\infty\Omega^3S^6$ (Proposition~\ref{prop:correction} with $Y=S^3$). Localised at $3$, $D_1(S^3)\simeq\Sigma^\infty S^3$,
$D_2(S^3)\simeq\Sigma^\infty S^8$, and for $i\geq3$ the spectrum $D_i(S^3)$ is $3i$-connected.
\end{lemma}

\begin{proof}
For $i=1$, $F(\R^3,1)=\R^3$ is contractible, so $D_1(S^3)\simeq\Sigma^\infty S^3$. For every $i$, let $\Gamma=\Sigma_i$ act on
$F_i=F(\R^3,i)$ and on $\R^{3i}=(\R^3)^i$ by permuting the factors, and diagonally on $E_i=F_i\times D^{3i}$ and on its
subspace $\partial E_i=F_i\times S^{3i-1}$. As $(S^3)^{\wedge i}=S^{3i}=D^{3i}/S^{3i-1}$ compatibly with the actions,
$D_i(S^3)$ is the suspension spectrum of a CW approximation $K_i\to T_i$, with a single $0$-cell and preserving base
points~\cite[Proposition~4.13 and Example~4.14, p.~353]{Hatcher}, of the space
$T_i=(E_i/\Gamma)/(\partial E_i/\Gamma)$, which is path-connected since $F_i$ is (shown below). So the integral homology of $D_i(S^3)$ is $\tilde H_*(K_i)$~\cite[Part~III,
p.~198]{AdamsBlue}, which is $\tilde H_*(T_i)$~\cite[Proposition~4.21, p.~356]{Hatcher}. The pair $(E_i/\Gamma,\partial
E_i/\Gamma)$ is good: $\partial E_i/\Gamma$ is closed, and its neighbourhood $(F_i\times\{v:\tfrac12\leq|v|\leq1\})/\Gamma$
deformation retracts onto it by the radial deformation, which commutes with $\Gamma$ and so passes to the quotients. Hence
$\tilde H_*(T_i)\cong H_*(E_i/\Gamma,\partial E_i/\Gamma)$~\cite[Proposition~2.22, p.~124]{Hatcher}, and we compute this
group in low degrees.

The space $F_i$ is path-connected: given $x,y\in F_i$, choose $w\in\R^3$ parallel to none of the vectors $x_a-x_b$ and
$y_a-y_b$ ($a\neq b$) and put $z=(w,2w,\dots,iw)$; then $(1-t)(x_a-x_b)+t(z_a-z_b)\neq0$ for $0\leq t\leq1$ and $a\neq b$,
so the segment from $x$ to $z$ lies in $F_i$, and so does the segment from $z$ to $y$. The group $\Gamma$ acts freely on
$F_i$, since the points $x_a$ are distinct, hence freely on $E_i$; and a free action of a finite group on a Hausdorff
space satisfies condition $(*)$ of~\cite[p.~72]{Hatcher}: given $e$, choose disjoint open sets $U_\gamma\ni e$ and
$V_\gamma\ni\gamma e$ for $\gamma\neq1$, and put $U=\bigcap_{\gamma\neq1}(U_\gamma\cap\gamma^{-1}V_\gamma)$. So $E_i\to E_i/\Gamma$ and
$\partial E_i\to\partial E_i/\Gamma$ are covering spaces~\cite[Proposition~1.40(a), p.~72]{Hatcher}. Every singular simplex
of $E_i/\Gamma$ lifts to $E_i$, since a simplex is simply connected and locally path-connected, and its lifts form one
$\Gamma$-orbit~\cite[Propositions~1.33 and~1.34, pp.~61--62]{Hatcher}, so the projection identifies the singular chains of $E_i/\Gamma$ with the coinvariants of those of
$E_i$, and $\Gamma$ permutes the singular simplices of $E_i$ freely~\cite[pp.~337--338]{McCleary}; the same holds for
$\partial E_i$. Hence $C=C_*(E_i,\partial E_i)$ is a complex of free $\Z\Gamma$-modules, with basis a set of representatives of the $\Gamma$-orbits of
the singular simplices not in $\partial E_i$, and, as coinvariants are right exact, $C_*(E_i/\Gamma,\partial E_i/\Gamma)\cong C_\Gamma=\Z\otimes_{\Z\Gamma}C$.

By the K\"unneth theorem for a pair times a space~\cite[Chapter~VI, \S1, p.~320]{BredonTG}, applied with the factors
exchanged, the cross product gives
$H_n(E_i,\partial E_i)\cong H_{3i}(D^{3i},S^{3i-1})\otimes H_{n-3i}(F_i)$, naturally, since $H_*(D^{3i},S^{3i-1})$ is $\Z$ in
degree $3i$ and zero otherwise. So $H_n(C)=0$ for $n<3i$, and $H_{3i}(C)\cong\Z$, on which $\gamma\in\Gamma$ acts by the
degree of $\gamma$ on $S^{3i-1}$, as $\gamma$ acts trivially on $H_0(F_i)$. A transposition of two factors $\R^3$ is the
composite of three transpositions of coordinates, each a reflection of $S^{3i-1}$, so it has degree
$-1$~\cite[p.~134, (d) and (e)]{Hatcher}, and $\gamma$ acts by $\operatorname{sgn}(\gamma)$.

Now write $Z_k$ for the cycles of $C$. As $H_k(C)=0$ for $k<3i$, induction on $k$ shows that for $k\leq3i$ the module
$Z_k$ is projective and $C_k=Z_k\oplus C_k'$, where $\partial$ maps $C_k'$ isomorphically onto $Z_{k-1}$: begin with
$Z_0=C_0$, and for $1\leq k\leq3i$ split the map $\partial\colon C_k\to Z_{k-1}$, which is onto as $H_{k-1}(C)=0$, using
that $Z_{k-1}$ is projective. These direct sums
and isomorphisms survive taking coinvariants, so $H_k(C_\Gamma)=0$ for $k<3i$, and $H_{3i}(C_\Gamma)$ is the cokernel of
$(C_{3i+1})_\Gamma\to(Z_{3i})_\Gamma$, which is $H_{3i}(C)_\Gamma$ because coinvariants are right exact. For $i\geq2$ the
coinvariants of the sign representation on $\Z$ are $\Z/2$. Hence $H_r(D_i(S^3);\Z)$ is zero for $r<3i$ and is $\Z/2$
for $r=3i$, when $i\geq2$. The spectrum $D_i(S^3)$ is bounded below. Indeed, it is a wedge summand of
$\Sigma^\infty\Omega^3S^6$, the suspension spectrum of a CW complex $X$ with a single $0$-cell and a weak equivalence
$X\to\Omega^3S^6$ that preserves base points; $X$ exists since $\Omega^3S^6$ is path-connected~\cite[Proposition~4.13 and
Example~4.14, p.~353]{Hatcher}. By~\cite[Part~III,
Proposition~2.8, p.~145]{AdamsBlue}, applied to the sphere spectrum, $\pi_r(\Sigma^\infty X)=\operatorname{colim}_n\pi_{n+r}(\Sigma^nX)$, and
$\Sigma^nX$ is $(n-1)$-connected, since its cells other than the base point have dimension at least
$n$~\cite[Corollary~4.12, p.~351]{Hatcher}. As $\Z_{(3)}$ is torsion free, $H_r(D_i(S^3);\Z)\otimes\Z_{(3)}\cong
H_r(D_i(S^3);\Z_{(3)})$~\cite[Chapter~6, Proposition~4(a), p.~88]{Margolis}, and for $i\geq2$ this is
zero for $r\leq3i$, by the computation above. So the Hurewicz theorem modulo the class of abelian groups $G$ with
$G\otimes\Z_{(3)}=0$~\cite[Chapter~6, Proposition~8(e) and Theorem~9, pp.~90--91]{Margolis} gives
$\pi_r(D_i(S^3))\otimes\Z_{(3)}=0$ for $r\leq3i$, that is, $D_i(S^3)$ is $3i$-connected after localisation at
$3$~\cite[Chapter~8, Theorem~1, p.~110]{Margolis}. For $i=2$, let
$\gamma$ generate $\Gamma=\Sigma_2$ and let $\pi\colon E_2\to E_2/\Gamma$ be the projection. The transfer $\tau$ of this
two-sheeted covering carries chains of $\partial E_2/\Gamma$ to chains of $\partial E_2$, and $\pi_\sharp\tau=2$ and
$\tau\pi_\sharp=1+\gamma$ on singular chains~\cite[p.~321, and proof of Proposition~3G.1, p.~322]{Hatcher}. With
coefficients in $\Z_{(3)}$, where $2$ is a unit, $\pi_*$ is therefore onto, vanishes on the image of $1-\gamma$, and if
$\pi_*x=0$ then $x=\tfrac12\tau_*\pi_*x+\tfrac12(x-\gamma x)=\tfrac12(x-\gamma x)$; so $\pi_*$ induces an isomorphism from
the coinvariants $H_*(E_2,\partial E_2;\Z_{(3)})_\Gamma$ onto $H_*(E_2/\Gamma,\partial E_2/\Gamma;\Z_{(3)})$. The map
$F_2\to S^2$, $(x_1,x_2)\mapsto(x_1-x_2)/|x_1-x_2|$, is a homotopy equivalence, with homotopy inverse $u\mapsto(u,-u)$
(a straight-line homotopy in $F_2$), and it carries $\gamma$ to the antipodal map, of degree
$-1$~\cite[p.~134, (f)]{Hatcher}. So $H_n(E_2,\partial E_2)\cong H_6(D^6,S^5)\otimes H_{n-6}(F_2)$ is $\Z$ for $n=6,8$ and zero
otherwise, with $\gamma$ acting by $-1$ for $n=6$ and by $(-1)(-1)=1$ for $n=8$. As $\Z_{(3)}$ is torsion free,
$H_n(E_2,\partial E_2;\Z_{(3)})\cong H_n(E_2,\partial E_2)\otimes\Z_{(3)}$, naturally~\cite[Corollary~3A.4, p.~264, and
Proposition~3A.5(3), p.~265]{Hatcher}, so $H_*(D_2(S^3);\Z_{(3)})$ is $\Z_{(3)}$ in degree $8$ and zero otherwise. Hence, by the same Hurewicz theorem, $\pi_8(D_2(S^3)_{(3)})=\pi_8(D_2(S^3))\otimes\Z_{(3)}\cong
H_8(D_2(S^3);\Z_{(3)})\cong\Z_{(3)}$, and a generator is a map $\Sigma^\infty S^8\to D_2(S^3)_{(3)}$ that induces an
isomorphism in $3$-local homology: by naturality of the Hurewicz map~\cite[Chapter~6, \S2, p.~89]{Margolis} it carries
the Hurewicz image of the bottom class, a generator of $H_8(\Sigma^\infty S^8;\Z_{(3)})$, to its own Hurewicz image, a
generator of $H_8(D_2(S^3);\Z_{(3)})$, and $\tilde H_*(S^8;\Z_{(3)})$ is $\Z_{(3)}$ in degree $8$ and zero otherwise~\cite[p.~153]{Hatcher}
and the homology of a suspension spectrum is that of the space~\cite[Part~III, p.~198]{AdamsBlue}. By the Whitehead
theorem for bounded below spectra~\cite[Chapter~8, Proposition~11, p.~115, and Theorem~1, p.~110]{Margolis},
$D_2(S^3)\simeq\Sigma^\infty S^8$ after localisation at $3$.
\end{proof}

\begin{lemma}\label{lem:hurewicz}
Let $\gamma=\beta_1(6)\in\pi_{16}S^6$ and let $\gamma^\sharp\in\pi_{13}(\Omega^3S^6)$ be its adjoint. The Hurewicz image of
$\gamma^\sharp$ in $H_{13}(\Omega^3S^6;\Z_{(3)})$ is zero.
\end{lemma}

\begin{proof}
Since $\beta_1(6)$ is the suspension of $\beta_1(5)$, we have $\gamma^\sharp=\Omega^2E'\circ\beta_1(5)^\sharp$, where
$\beta_1(5)^\sharp\in\pi_{13}(\Omega^2S^5)$ is the adjoint of $\beta_1(5)$ and $E'\colon S^5\to\Omega S^6$ is the
suspension. The mod $3$ homology of $\Omega^2S^5$ is the tensor product $E[x_3,x_{11},\dots]\otimes P[y_{10},\dots]$ of an exterior and a
polynomial algebra on generators whose subscripts are their degrees, with Bockstein $\beta x_{11}=y_{10}$~\cite[III,
Theorems~3.1 and~3.2, pp.~225--226, and the decomposition (B)(i), pp.~233--234]{Cohen}. It is zero in degree $12$,
spanned by $x_3y_{10}$ in degree $13$ and by $x_3x_{11}$ in degree $14$, and $\beta(x_3x_{11})=\pm x_3y_{10}$, since $\beta$ is a
derivation and $\beta x_3=0$.

We now deduce that $H_{13}(\Omega^2S^5;\Z_{(3)})\cong\Z/3$ and that reduction mod $3$ maps this group injectively to
$H_{13}(\Omega^2S^5;\F_3)$. Write $H_i$ for $H_i(\Omega^2S^5;\Z_{(3)})=H_i(\Omega^2S^5;\Z)\otimes\Z_{(3)}$, a finitely generated
$\Z_{(3)}$-module: the integral homology of $\Omega S^5$, and then that of $\Omega^2S^5$, is finitely generated in each degree,
by~\cite[Chapter~III, \S1, Proposition~1, p.~465]{Serre} applied to the path fibrations over the simply connected spaces
$S^5$ and $\Omega S^5$. By the universal coefficient theorem, $H_{12}\otimes\F_3=0$, so $H_{12}=0$, and then
$H_{13}\otimes\F_3\cong H_{13}(\Omega^2S^5;\F_3)\cong\F_3$, so $H_{13}$ is cyclic and nonzero. The Bockstein is the composite of the connecting map
$\partial\colon H_{14}(\Omega^2S^5;\F_3)\to H_{13}$ of the coefficient sequence $0\to\Z_{(3)}\xrightarrow{3}\Z_{(3)}\to\F_3\to0$
with reduction mod $3$, and the kernel of reduction mod $3$ on $H_{13}$ is $3H_{13}$. By exactness, the image of $\partial$ is the kernel of multiplication
by $3$ on $H_{13}$. Since $\beta(x_3x_{11})\neq0$, this kernel contains an element outside $3H_{13}$. If
$H_{13}\cong\Z_{(3)}$ this kernel is zero, and if $H_{13}\cong\Z/3^e$ with $e\geq2$ it lies in $3H_{13}$. Hence
$H_{13}\cong\Z/3$, and $3H_{13}=0$, so reduction mod $3$ is injective on $H_{13}$.

We now show that the Hurewicz image of $\beta_1(5)^\sharp$ is zero. The Hurewicz image $c$ of a class of $\pi_*(\Omega^2S^5)$ is primitive, that is, its coproduct, which is induced by the
diagonal, is $c\otimes1+1\otimes c$, since the fundamental class of a sphere is primitive. The coproduct is multiplicative, since $\Omega^2S^5$ is an $H$-space and its mod $3$ homology is finite in each
degree~\cite[pp.~283 and~289--290, and Proposition~3C.10]{Hatcher}, and $x_3$ and
$y_{10}$ are primitive, since $H_*(\Omega^2S^5)$ is zero in degrees $1$, $2$ and $4$ to $9$. Thus the coproduct of
$x_3y_{10}$ contains the term $x_3\otimes y_{10}\neq0$, and $x_3y_{10}$ is not primitive. Hence the Hurewicz image of $\beta_1(5)^\sharp$ is zero, and by naturality of the Hurewicz map~\cite[p.~370]{Hatcher} so is that of
$\gamma^\sharp=\Omega^2E'\circ\beta_1(5)^\sharp$.
\end{proof}

\begin{lemma}\label{lem:nonzero}
The products $\beta_1^2,\beta_1^3,\beta_1^4,\beta_1^5$ are nonzero in $\pi^s_*$ and in $\coker\J$, and the $3$-primary part
of $\coker\J_{n}$ is $\Z/3\{\beta_1^{n/10}\}$ for $n=20,30,40,50$.
\end{lemma}

\begin{proof}
Ravenel's list of the $3$-primary components of the groups $\coker\J_n$, $n<108$, contains $\beta_1^2,\beta_1^3,\beta_1^4$
and $\beta_1^5$ unbracketed in stems $20$, $30$, $40$ and $50$, as the only entries in these stems~\cite[Theorem~7.5.3, pp.~278--279]{Ravenel}.
By the reading of this list recalled before Proposition~\ref{prop:ten}~\cite[7.1.17 and~7.1.18, pp.~232--233, and
pp.~277--279]{Ravenel}, these single entries, which are products with $\beta_1$, are nonzero elements of order exactly
$3$ that generate the $3$-primary components of $\coker\J_n$ for $n=20,30,40,50$. The stems $20$, $30$, $40$ and $50$ are not of the
form $4s-1$, and the $3$-primary image of $\J$ lies in such stems~\cite[Theorem~1.1.13, p.~5]{Ravenel}, since $\pi_k\SO$ is $0$ or $\Z/2$ for the other $k\geq1$ by Bott periodicity~\cite[Corollary~(1.5), p.~314, and p.~315]{Bott}.
\end{proof}

\begin{lemma}\label{lem:GO}
Let $\mathrm{G}/\mathrm{O}$ be the classifying space of surgery theory of Section~\ref{subsec:km}. Then
$\pi_j(\mathrm{G}/\mathrm{O})_{(3)}=0$ for $j=17,18,19$.
\end{lemma}

\begin{proof}
Ravenel's list has no entries in stems $17$, $18$ and $19$~\cite[Theorem~7.5.3, p.~278]{Ravenel}, so, by the reading of
this list recalled before Proposition~\ref{prop:ten}~\cite[7.1.17 and~7.1.18, pp.~232--233, and pp.~277--279]{Ravenel},
the $3$-primary components of $\coker\J_n$ vanish for $n=17,18,19$, and the $3$-primary
image of $\J$ lies in stems of the form $4i-1$~\cite[Theorem~1.1.13, p.~5]{Ravenel}, since $\pi_k\SO$ is $0$ or $\Z/2$
for the other $k\geq1$ by Bott periodicity~\cite[Corollary~(1.5), p.~314, and p.~315]{Bott}. Hence the $3$-primary parts
of $\pi^s_{17}$ and $\pi^s_{18}$ are zero, and that of $\pi^s_{19}$ lies in the image of $\J$. Bott
periodicity~\cite[Corollary~(1.5), p.~314, and p.~315]{Bott} also gives $\pi_{16}\mathrm{O}=\pi_{17}\mathrm{O}=\Z/2$,
$\pi_{18}\mathrm{O}=0$ and $\pi_{19}\mathrm{O}=\Z$. In
the exact homotopy sequence of the fibration $\mathrm{O}\to\mathrm{G}\to\mathrm{G}/\mathrm{O}$ of Section~\ref{subsec:km}, in
which $\pi_j\mathrm{G}\cong\pi^s_j$,
\[
 \pi_j\mathrm{O}\longrightarrow\pi_j\mathrm{G}\longrightarrow\pi_j(\mathrm{G}/\mathrm{O})\longrightarrow
 \pi_{j-1}\mathrm{O}\longrightarrow\pi_{j-1}\mathrm{G},
\]
the terms $\pi_j\mathrm{G}$ and $\pi_{j-1}\mathrm{O}$ next to $\pi_j(\mathrm{G}/\mathrm{O})$ vanish after localisation at $3$ for
$j=17,18$. For $j=19$, the group $\pi_{19}\mathrm{O}$ maps onto
$\pi_{19}\mathrm{G}_{(3)}=(\pi^s_{19})_{(3)}$, and $\pi_{18}\mathrm{O}=0$. Hence $\pi_j(\mathrm{G}/\mathrm{O})_{(3)}=0$ for $j=17,18,19$.
\end{proof}

\begin{proposition}\label{prop:twenty}
The star sphere $\Sigma_{20}=h_{13}(b_{20})$ satisfies $P(\Sigma_{20})=\pm\beta_1^2\neq0$, and it has order three.
\end{proposition}

\begin{proof}
We apply Proposition~\ref{prop:correction} with $a_0=\alpha_1(3)$, $k_0=3$, $Y=S^3$, $\gamma=\beta_1(6)$ and $k=13$. By
Proposition~\ref{prop:ten}, $P\,h_3(\alpha_1(3))=\pm\beta_1$. Hence
\[
 P\,h_{13}(b_{20})=\pm\beta_1\cdot\beta_1\pm\sum_{i\geq2}\phi''_i\bigl(\mathrm{sn}_i(\Sigma^\infty\gamma^\sharp)\bigr).
\]
We show that each correction term vanishes, whatever the maps $\phi''_i$ are. Let $x=\Sigma^\infty\gamma^\sharp$. The stable Hurewicz map $h(y)=(1\wedge f)y$, for $f\colon S\to H\Z$ a
generator~\cite[Chapter~6, \S2, p.~89]{Margolis}, is natural in $y$, and for a map of spaces $g\colon S^n\to Y$ it gives
$h(\Sigma^\infty g)=(\Sigma^\infty g)_*h(\iota_n)$, which is $\pm g_*[S^n]$ under $H_*(\Sigma^\infty Y)\cong\tilde
H_*(Y)$~\cite[Part~III, p.~198]{AdamsBlue}. So, by Lemma~\ref{lem:hurewicz}, the Hurewicz image of $\Sigma^\infty\gamma^\sharp$ in
$H_{13}(\Sigma^\infty\Omega^3S^6;\Z_{(3)})$ is zero before localisation, and by naturality, applied to the localisation
map, the Hurewicz image of $x$ is zero; by naturality again so is that of $\mathrm{sn}_i(x)$ for every $i$.
\begin{itemize}
\item For $i=2$, $\mathrm{sn}_2(x)\in\pi_{13}(\Sigma^\infty S^8)=(\pi^s_5)_{(3)}$ by Lemma~\ref{lem:cells}, and this group is zero since
$\pi^s_5=0$~\cite[the table on p.~186]{Toda}.
\item For $i\geq4$, $D_i(S^3)$ is $12$-connected after localisation at $3$ by Lemma~\ref{lem:cells}, so the Hurewicz map
$\pi_{13}(D_i(S^3))\otimes\Z_{(3)}\to H_{13}(D_i(S^3);\Z_{(3)})$ is an isomorphism~\cite[Chapter~6, Theorem~9,
p.~91]{Margolis}, and the image of $\mathrm{sn}_i(x)$ in the $3$-localisation is zero, which is all we use.
\item For $i=3$, let $D_3$ be the localisation of $D_3(S^3)$ at $3$. It is $9$-connected by Lemma~\ref{lem:cells}. Recall that
$\pi_r(S^c_{(3)})=\pi_r(S^c)\otimes\Z_{(3)}$ is zero for $r<c$ and $\Z_{(3)}$ for $r=c$~\cite[Chapter~8, Theorem~1, p.~110, and
Chapter~6, Theorem~9, p.~91]{Margolis}, and that $\pi_*$ of a coproduct is the direct sum of the $\pi_*$ of its
summands~\cite[Chapter~2, Axioms~1 and~4, pp.~20 and~23]{Margolis}. If the homotopy groups of $Y$ are $\Z_{(3)}$-modules,
restriction to $S^c$ is a bijection $[S^c_{(3)},Y]\to\pi_c(Y)$, by~\cite[Chapter~8, Theorem~1 and Lemma~2, p.~110]{Margolis}
applied to the cofibre of $S^c\to S^c_{(3)}$, and we use it to let elements of $\pi_c(Y)$ define maps $S^c_{(3)}\to Y$. This
applies to $D_3$ and to every $K_c$ below, by the five lemma for multiplication by a prime $q\neq3$. We construct maps $f_c\colon K_c\to D_3$, $c=10,11,12$,
with $\pi_r(K_c)=0$ for $r<10$, such that $\pi_r(f_c)$ is an isomorphism for $r<c$ and onto for $r=c$. Let $K_{10}$ be a
coproduct of copies of $S^{10}_{(3)}$, one for each element of $\pi_{10}(D_3)$, and let $f_{10}$ be given by these
elements. Given $f_c$ with $c<12$, let $W$ be a coproduct of copies of $S^c_{(3)}$, one for each element of the kernel
of $\pi_c(f_c)$, let $w\colon W\to K_c$ be given by these elements, and let $W\xrightarrow{w}K_c\to C_w\to\Sigma W$ be exact. Since
$f_cw=0$, $f_c$ extends to $C_w$~\cite[Appendix~2, Proposition~5, p.~458]{Margolis}. Let $K_{c+1}$ be the coproduct of $C_w$
and of copies of $S^{c+1}_{(3)}$, one for each element of $\pi_{c+1}(D_3)$, and let $f_{c+1}$ be this extension on $C_w$
and these elements on the spheres. By the exact sequence $\pi_r(W)\to\pi_r(K_c)\to\pi_r(C_w)\to\pi_{r-1}(W)$ of the same
proposition, $\pi_r(K_c)\to\pi_r(C_w)$ is an isomorphism for $r<c$, and $\pi_c(C_w)$ is the quotient of $\pi_c(K_c)$ by
the kernel of $\pi_c(f_c)$; hence $f_{c+1}$ has the stated properties. The cofibre of $K_c\to K_{c+1}$ is the coproduct of
$\Sigma W$ and the new spheres~\cite[Chapter~2, Proposition~1(b), p.~22]{Margolis}, a coproduct of copies of
$S^{c+1}_{(3)}$, since localisation at $3$ is smashing with the Moore spectrum $S(\Z_{(3)})$ and so commutes with
$\Sigma$~\cite[Chapter~8, Corollary~3, p.~111]{Margolis}. Let $K=K_{12}$. As $K\to D_3$ is an isomorphism on $\pi_r$ for $r\leq11$ and onto on $\pi_{12}$, the
cofibre $D_3/K$ is $12$-connected, and its Hurewicz map $\pi_{13}(D_3/K)\to H_{13}(D_3/K;\Z_{(3)})$ is an
isomorphism~\cite[Chapter~6, Theorem~9, p.~91]{Margolis}. Hence the image of $\mathrm{sn}_3(x)$ in $\pi_{13}(D_3/K)$ is
determined by the Hurewicz image of $\mathrm{sn}_3(x)$, which is zero. By the exact sequence of the cofibration
$K\to D_3\to D_3/K$, the image of $\mathrm{sn}_3(x)$ in $\pi_{13}D_3$ therefore lifts to $\pi_{13}K$. Let
$Y=(\Sigma^{-7}\mathbf g)_{(3)}$, and let $\phi\colon D_3\to Y$ be the localisation of $\phi''_3$ at $3$, that is,
$\phi''_3\wedge S(\Z_{(3)})$~\cite[Chapter~8, Corollary~3, p.~111]{Margolis}. Now
$[K,Y]=0$ by induction over $K_{10}\to K_{11}\to K_{12}$, since $K_{10}$ and the cofibres of these
maps are coproducts of spheres $S^c_{(3)}$, by the exact sequences of $[-,Y]$ on cofibre
sequences~\cite[Chapter~2, Axiom~2, pp.~20--21, and Appendix~2, Proposition~5, p.~458]{Margolis}, since maps out of a coproduct
form the product of the groups $[S^c_{(3)},Y]=[S^c,\Sigma^{-7}\mathbf g]\otimes\Z_{(3)}=\pi_{c+7}(\mathrm{G}/\mathrm{O})_{(3)}$~\cite[Chapter~8,
Proposition~6(a), p.~112]{Margolis}, which are zero for $c=10,11,12$ by Lemma~\ref{lem:GO}. Hence $\phi$ vanishes on the
image of $\mathrm{sn}_3(x)$ in $\pi_{13}D_3$, that is, the image of $\phi''_3(\mathrm{sn}_3(x))$ in the $3$-localisation is
zero, which is all we use.
\end{itemize}
Thus $P(\Sigma_{20})=\pm\beta_1^2$, which is nonzero by Lemma~\ref{lem:nonzero}. Since
$\beta_1(6)$ is a suspension, precomposition with $\beta_1(6)$ is additive, so $3b_{20}=(3\,\alpha_1(3))\circ\beta_1(6)=0$,
as $3\,\alpha_1(3)=0$. Since $h_{13}$ is a homomorphism, it follows that $3\Sigma_{20}=h_{13}(3b_{20})=0$. Moreover,
$\Sigma_{20}\neq0$ because $P(\Sigma_{20})\neq0$, so $\Sigma_{20}$ has order three.
\end{proof}

\begin{proof}[Proof of Theorem~\ref{thm:seed}]
The case $n=20$ is Proposition~\ref{prop:twenty}. For $n=30$, we apply Corollary~\ref{cor:rangefree} with $k=13$,
$b=b_{20}$ and $\gamma'=\beta_1(13)\in\pi_{23}S^{13}$, whose stable class is $\beta_1$. Since
$\beta_1(13)\wedge\iota_3=\pm\beta_1(16)$, this gives $P(\Sigma_{30})=\pm\beta_1^3$. The cases $n=40$ and $n=50$ follow in
the same way, with $k=23$, $b=b_{30}$ and $\gamma'=\beta_1(23)$, and with $k=33$, $b=b_{40}$ and $\gamma'=\beta_1(33)$.
The classes $\beta_1^3$, $\beta_1^4$ and $\beta_1^5$ are nonzero by Lemma~\ref{lem:nonzero}. The elements $\beta_1(16)$, $\beta_1(26)$ and $\beta_1(36)$ composed in the definitions of $b_{30}$, $b_{40}$ and $b_{50}$ are
suspensions, so precomposition with them is additive, and $3b_n=0$ follows from $3b_{20}=0$ by induction on $n$.

It remains to remove the localisation at $3$. Toda's elements $\alpha_1(3)$ and $\beta_1(k)$ are integral classes in the
$3$-primary components of the homotopy groups of spheres, and $3\,\alpha_1(3)=0$ integrally, so for each $n=20,30,40,50$
the class $b_n$ is defined without localisation, and the additivity argument above, applied to these integral
representatives, gives $3b_n=0$ before localisation. Hence the sphere $\Sigma_n=h_{n-7}(b_n)$, formed with the integral
homomorphism $h_{n-7}$, satisfies $3\Sigma_n=0$. Only the identification of $P(\Sigma_n)$ uses the localised
calculation: $P(\Sigma_n)\mp\beta_1^{n/10}$ has order dividing three, since $3\Sigma_n=0$ and $3\beta_1=0$. Since localisation
at $3$ is injective on elements of order dividing three, the equality $P(\Sigma_n)=\pm\beta_1^{n/10}$ holds in
$\coker\J_n$ itself. Finally, since $n$ is even, $P$ is injective on $\Theta_n$ (Section~\ref{subsec:km}), and $\Sigma_n$
has order three.
\end{proof}

\begin{corollary}\label{cor:seed}
For $n=20,30,40,50$, the $3$-primary component of $\Theta_n$ has order three and is generated by the star sphere
$\Sigma_n$ of Theorem~\ref{thm:seed}.
\end{corollary}

\begin{proof}
For $n$ even, $bP_{n+1}=0$~\cite[Theorem~5.1, p.~512]{KM}, so $P$ is injective on $\Theta_n$, and it maps the $3$-primary
component of $\Theta_n$ into the $3$-primary component of $\coker\J_n$, which is $\Z/3\{\beta_1^{n/10}\}$ by
Lemma~\ref{lem:nonzero}. By Theorem~\ref{thm:seed}, $\Sigma_n$ lies in the $3$-primary component of $\Theta_n$ and
$P(\Sigma_n)=\pm\beta_1^{n/10}$ generates $\Z/3\{\beta_1^{n/10}\}$. Hence $P$ maps the $3$-primary component of $\Theta_n$
isomorphically onto $\Z/3\{\beta_1^{n/10}\}$, and this component has order three and is generated by $\Sigma_n$.
\end{proof}

\begin{remark}\label{rem:seed}
One more step, composing $b_{50}$ with $\beta_1(46)$, would
give $P=\pm\beta_1^6$, which is zero (Lemma~\ref{lem:D-low}). For
Theorem~\ref{thm:main.thm.A} we use only the star sphere $\Sigma_{30}=h_{23}(b_{30})$ for $\rho_{23}$, which we compose
with maps $S^{23+t}\to S^{23}$ by Corollary~\ref{cor:rangefree}.
\end{remark}

\section{The obstruction to desuspending the periodic family}\label{sec:obstruction}

In this section, we define the stable map whose desuspension gives the maps of spheres $x_t$ that are composed with the seed in the
proof of Theorem~\ref{thm:main.thm.A},
and we identify the one obstruction to desuspending it to $S^{23}$, that is, to showing that it is the stable class of a map
of spaces with target $S^{23}$. In Sections~\ref{sec:obstruction}--\ref{sec:vanishing} and in Corollary~\ref{cor:family}, all spaces and spectra are localised at $3$ (as in Section~\ref{subsec:even}),
except in Section~\ref{subsec:goodwillie} up to the end of the proof of Lemma~\ref{lem:range}, where we say explicitly
when we localise;
$H^*(-)$ denotes cohomology with coefficients in $\F_3$, and $\{X,Y\}$ denotes the group of stable maps from $X$ to $Y$,
that is, of homotopy classes of maps of spectra $\Sigma^\infty X\to\Sigma^\infty Y$; for finite complexes $X$ and $Y$ it is
the colimit of the groups $[\Sigma^nX,\Sigma^nY]$ under suspension. When we apply a result stated for simply connected
finite complexes, such as the theorem of Harper and Miller~\cite[Theorem, p.~69]{HM}, to a sphere, we apply it to the
ordinary sphere, before localisation, and then pass to the localisation; Section~\ref{sec:filtration} and
Appendix~\ref{app:res} explain this at each use.
By the \emph{$3$-completion} of a spectrum we mean its localisation with respect to the mod~$3$ Moore
spectrum~\cite[Proposition~2.5, p.~262]{Bousfield79}. If $X$ is bounded below and its homotopy groups are finitely
generated $\Z_{(3)}$-modules, then the map from $X$ to its $3$-completion induces the natural map
$\pi_*X\to\hat\Z_3\otimes\pi_*X$ on homotopy groups. Indeed, this map is the localisation of $X$ with respect to mod~$3$
homology~\cite[Theorem~3.1, p.~265]{Bousfield79}, which for such $X$ induces the $3$-adic completion on each homotopy
group~\cite[Chapter~9, p.~129, and Corollary~12, p.~140]{Margolis}, and the $3$-adic completion of a finitely generated
$\Z_{(3)}$-module $G$ is the natural map $G\to G\otimes\hat\Z_3$~\cite[Appendix~3, Lemma~11, p.~477]{Margolis}. Bousfield
states the same formula for spectra whose homotopy groups are finitely generated abelian
groups~\cite[Proposition~2.5, pp.~262--263]{Bousfield79}.

\subsection{The Smith--Toda complex}\label{subsec:V1}
Let $V(0)$ be the mod $3$ Moore spectrum, the cofibre (mapping cone) of the map of degree $3$ of the sphere spectrum
$S$, and let $v_1\colon\Sigma^4V(0)\to V(0)$ be the Adams map, a self-map of $V(0)$~\cite[pp.~18--19]{Ravenel}.
The Smith--Toda complex $V(1)$ is the cofibre of $v_1$~\cite[Section~1, p.~1]{BP}. It has cells in dimensions $0,1,5,6$, and
$H^*V(1)\cong E(Q_0,Q_1)$, the exterior algebra on $Q_0$ and $Q_1$, as a module over the mod~$3$ Steenrod algebra $A$ of
stable cohomology operations, with the module structure of the quotient of $A/\!/\mathcal P=A/A\bar{\mathcal P}$ by its
elements of degree above~$6$, where $\mathcal P$ is the subalgebra of reduced powers and $\bar{\mathcal P}$ its part of
positive degree; this quotient is Toda's module spanned by $1,Q_0,Q_1,Q_0Q_1$~\cite[p.~53]{TodaTopology}. Indeed, as $v_1$
induces zero on $H^*$ for degree reasons, $H^*V(1)$ has a basis $e_0,e_1,e_5,e_6$, with $e_k$ in degree $k$, and $\beta$
joins the classes of degrees $0,1$ and $5,6$, as these cells form $V(0)$ and $\Sigma^5V(0)$. Next, $P^1e_1\neq0$. Let
$\iota\colon S^4\to\Sigma^4V(0)$ be the inclusion of the bottom cell, $\pi\colon V(0)\to S^1$ the projection onto the top
cell, $D$ the cofibre of $v_1\iota$, and $C$ the cofibre of $c=\pi v_1\iota\colon S^4\to S^1$. The fill-in
axiom~\cite[Chapter~1, \S2, axiom~(e), p.~8]{Margolis} gives maps of cofibre sequences $D\to V(1)$, induced by $\iota$ and the
identity of $V(0)$, and $D\to C$, induced by the identity of $S^4$ and by $\pi$. Both induce isomorphisms on $H^1$ and $H^5$,
by the five lemma applied to the long exact cohomology sequences, as $\iota^*$ is an isomorphism in degree $4$, $\pi^*$ is
one in degree $1$, and $H^*V(0)$ is zero outside degrees $0$ and $1$. The map $c$ is detected by
$\partial(v_1)=\alpha_1$~\cite[Theorem~2.3.4, p.~54]{Ravenel} (as $v_1$ restricted to the bottom cell
realises $v_1\in BP_4V(0)$~\cite[pp.~18--19]{Ravenel}), so it is nonzero in $\pi_3(S)_{(3)}\cong\Z/3$~\cite[Theorems~1.1.13
and~1.1.14, p.~5]{Ravenel} and a unit multiple of the map of~\cite[Example~4L.6, p.~495]{Hatcher}, whose mapping cone
has $P^1\neq0$ on $H^1$. By naturality $P^1\neq0$ on $H^1D$, and so on $H^1V(1)$; that is, $P^1e_1$ is a nonzero multiple
of $e_5$. Hence $H^*V(1)$ is cyclic, generated by $e_0$, and the map $A\to H^*V(1)$, $a\mapsto ae_0$, is onto. It
annihilates $A\bar{\mathcal P}$, as $\bar{\mathcal P}e_0$ lies in degrees divisible by $4$ and positive, where $H^*V(1)$ is
zero, and it annihilates the elements of degree above $6$. So it induces a surjection onto $H^*V(1)$ from the quotient of
$A/\!/\mathcal P$ described above, which, like $H^*V(1)$, has dimension $4$~\cite[p.~53]{TodaTopology}; this surjection
is an isomorphism. So the cofibre of $v_1$ is Toda's $V(1)$~\cite[Corollary~4.2,
p.~58]{TodaTopology}; here $Q_0=\beta$ is the Bockstein and $Q_1=P^1\beta-\beta P^1$, the first two Milnor
primitives. For $a\geq9$ there is a simply
connected finite complex whose suspension spectrum is $\Sigma^aV(1)$, unique up to homotopy equivalence among simply
connected complexes. It is built cell by cell, since
each attaching map lies in the stable range by the Freudenthal suspension theorem~\cite[Chapter~1, Theorem~4,
p.~6]{Margolis}. Two such complexes are
$(a-1)$-connected and, up to homotopy, of dimension $a+6<2a-2$. Indeed, the integral homology of $V(1)$ is $\Z/3$ in
degrees $0$ and $5$ and zero otherwise, by the long exact homology sequences of the cofibre sequences defining $V(0)$ and $V(1)$, as
$v_1$ induces zero on integral homology for degree reasons. So the reduced integral homology of each complex, which is
that of its suspension spectrum~\cite[Part~III, p.~198]{AdamsBlue}, is $\Z/3$ in degrees $a$ and $a+5$ and zero
otherwise, and, as the complex is simply connected, it is homotopy equivalent to a CW complex with one $0$-cell and one
cell in each of the dimensions $a$, $a+1$, $a+5$ and $a+6$~\cite[Proposition~4C.1, p.~429]{Hatcher}. By the same
theorem of Freudenthal, applied to these finite complexes, a stable equivalence between them is the suspension spectrum
of a map of spaces; this map induces an isomorphism in integral homology, and it is a homotopy equivalence by
Whitehead's theorem~\cite[Corollary~4.33, p.~367]{Hatcher}. We also denote this complex by
$\Sigma^aV(1)$. Statements below about maps of spaces out of or into $\Sigma^aV(1)$ refer to these complexes.

Proposition~\ref{prop:bp6repair} of Appendix~\ref{app:bp6repair} gives two maps
\[
 v\colon\Sigma^{144}V(1)\longrightarrow V(1),\qquad
 f_H\colon\Sigma^{144}V(1)\longrightarrow S^6.
\]
The self-map $v$ induces multiplication by $v_2^9$ in $BP$-homology, where $|v_2|=16$~\cite[Theorem~1.3.13, p.~17]{Ravenel}.
The map $f_H$ has classical Adams filtration at least $9$. Let
$\nu\colon V(1)\to S^6$ be the projection onto the top cell. Then
\[
 f_H-\nu v\in F_{BP}^4\{\Sigma^{144}V(1),S^6\},
\]
where $F_{BP}$ denotes the Adams--Novikov filtration. The construction of $v$ and $f_H$ uses the
symmetric summand and the projection specified in Lemma~\ref{lem:Y1}, and the two filtration bounds for $f_H$
come from a separate class of $\pi_{144}V(1)$, normalised by its BP-Hurewicz image. We do not identify
$f_H$ with $\nu v$.

Let $v_2\colon S^{16}\to V(1)$ be the normalised class with BP-Hurewicz image $v_2$;
Appendix~\ref{app:bp6repair} gives its realisation and its normalisation.
For $t\geq1$ define
\begin{equation}\label{eq:beta}
 \widetilde\beta_{9t+1}=f_Hv^{t-1}v_2\in\pi^s_{144t+10},
 \qquad \widetilde\beta_1=\beta_1,
\end{equation}
with suspensions understood. We distinguish these stable elements from the
Adams--Novikov classes $\beta_{9t+1}$ that detect them. Indeed, the comparison element $\nu v^t v_2$ has
BP filtration at least $2$, with filtration-two representative $\delta_0\delta_1(v_2^{9t+1})=\beta_{9t+1}$,
since the two projections $V(1)\to\Sigma^5V(0)$ and $V(0)\to S^1$ are zero on BP-homology, and so the
geometric boundary theorem applies twice~\cite[Theorem~2.3.4, p.~54, and Definition~1.3.14, p.~17]{Ravenel}.
Here $BP_*V(1)=BP_*/(3,v_1)$, and the normalised self-map $v$ acts by $v_2^9$.
The composite $\widetilde\beta_{9t+1}=f_Hv^{t-1}v_2$ differs from the comparison element by
\[
 (f_H-\nu v)v^{t-1}v_2\in F_{BP}^4\pi^s_{144t+10},
\]
and therefore has the same filtration-two representative. Lemma~\ref{lem:bp6ell} shows that this representative is
not a boundary, and Lemma~\ref{lem:tmf} uses its image in $\tmf$; neither requires the two stable elements to be equal.

Let $f=\Sigma^{17}f_H$, a stable map
\[
 f\colon\Sigma^{161}V(1)\longrightarrow S^{23}.
\]
The top-cell projection $\Sigma^{17}V(1)\to S^{23}$ itself is represented by a map of spaces,
namely the collapse of the $22$-skeleton. The question is whether $f$ comes from a map of spaces. The target $S^{23}$ is dictated by
the seed, since $\Sigma_{30}$ is a star sphere for $\rho_{23}$ and Corollary~\ref{cor:rangefree}
composes it with maps into $S^{23}$.

\subsection{The Goodwillie tower}\label{subsec:goodwillie}
Let $\{P_dX\}_{d\geq1}$ be the Goodwillie tower of the identity functor evaluated at a space
$X$~\cite[Example~5.4, p.~257]{Kuhn07}. It is a tower of fibrations $\cdots\to P_3X\to P_2X\to P_1X$ under $X$ that
interpolates between the stable homotopy of $X$, at $P_1X=QX=\Omega^\infty\Sigma^\infty X$, whose homotopy groups are the
stable homotopy groups of $X$, and the homotopy of $X$ itself. Let $D_d^{\mathrm{st}}(X)$ be the
spectrum whose infinite loop space is the fibre of $P_dX\to P_{d-1}X$~\cite[Theorem~2.3, p.~248, and \S6.4,
p.~267]{Kuhn07}; we compare Kuhn's infinite loop spaces with the telescopes of~\eqref{eq:G} in the proof of
Lemma~\ref{lem:range}. For simply connected $X$ the tower converges strongly to $X$~\cite[\S6.4, p.~267]{Kuhn07}, by Goodwillie's
convergence theorem for analytic functors~\cite[Theorem~1.13, p.~665]{GoodwillieIII}, since the identity functor is
$1$-analytic~\cite[Example~4.3, p.~321]{GoodwillieII} and $X\to*$ is $2$-connected. For $n\geq2$ the layers have the
model
\[
 D^{\mathrm{st}}_n(X)=\operatorname{Map}_*\bigl(S^1\wedge\mathbf P_n^\diamond,\Sigma^\infty X^{\wedge n}\bigr)_{h\Sigma_n}
\]
\cite[1.16, p.~233]{AroneDwyer01}, \cite[Theorem~2.1, p.~755]{AM}, where $\mathbf P_n^\diamond$ is the unreduced suspension of
the complex $\mathbf P_n$ of non-trivial partitions of $\{1,\dots,n\}$, which is spherical, that is, homotopy equivalent to a wedge of spheres, of dimension $n-3$~\cite[p.~230 and
p.~231]{AroneDwyer01}.
Thus $S^1\wedge\mathbf P_n^\diamond$ is a finite complex with an action of $\Sigma_n$, homotopy equivalent to a wedge of
$(n-1)$-spheres, so for $X=S^m$ the layer $D^{\mathrm{st}}_n(S^m)$ is $(mn-n)$-connected. It is also of finite type.
Indeed, it is the homotopy orbit spectrum $E_+\wedge_{\Sigma_n}Y$ of a finite spectrum $Y$ with an action of the finite
group $\Sigma_n$~\cite[1.16, p.~233]{AroneDwyer01}. Arone and Dwyer take spaces to be simplicial
sets~\cite[1.19, pp.~233--234]{AroneDwyer01}, and they define the homotopy orbit spectrum by stabilising the reduced Borel
construction, which for a space $Z$ with a $\Sigma_n$-fixed base point is the quotient of $(E\times Z)/\Sigma_n$ by
$(E\times\{*\})/\Sigma_n$, that is, $E_+\wedge_{\Sigma_n}Z$~\cite[p.~231 and p.~234]{AroneDwyer01}. We use the following
model. Let $E$ be the simplicial set whose $q$-simplices are the $(q+1)$-tuples $(g_0,\dots,g_q)$ of elements of
$\Sigma_n$, whose faces delete an entry and whose degeneracies repeat one, with $\Sigma_n$ acting freely by left
multiplication on every entry. It is contractible: the simplicial map $E\times\Delta[1]\to E$ that sends a $q$-simplex
$(g_0,\dots,g_q)$ and a $q$-simplex of $\Delta[1]$, an order-preserving map $\alpha\colon\{0,\dots,q\}\to\{0,1\}$, to the tuple whose $i$-th entry
is $g_i$ if $\alpha(i)=1$ and the unit otherwise is a simplicial homotopy from a constant map to the identity, and it
realises to a homotopy~\cite[Theorem~14.3, Remark~14.4 and Corollary~14.5, pp.~57--58]{MaySimplicial}. We take the
$j$-th space of $E_+\wedge_{\Sigma_n}Y$ to be the reduced Borel construction $E_+\wedge_{\Sigma_n}Y_j$ on the $j$-th space
$Y_j$ of $Y$, with the structure maps induced by those of $Y$, since $S^1\wedge(E_+\wedge_{\Sigma_n}Y_j)=E_+\wedge_{\Sigma_n}
(S^1\wedge Y_j)$, where $\Sigma_n$ acts trivially on $S^1$. After geometric realisation a simplicial set is a CW complex
with one cell for each nondegenerate simplex~\cite[Theorem~14.1, p.~56]{MaySimplicial}, and a simplicial subset is a
subcomplex. Let $E^{(k)}\subset E$ be the simplicial subset of all degeneracies of simplices of dimension at most $k$.
It is invariant under $\Sigma_n$, and its nondegenerate simplices are the tuples of length at most $k+1$ in which
consecutive entries differ; there are finitely many, freely permuted by $\Sigma_n$. So
$W_k=E^{(k)}_+\wedge_{\Sigma_n}Y_j$ is a simplicial subset of $W=E_+\wedge_{\Sigma_n}Y_j$, and $W$ is the union of the
$W_k$. Realisation carries quotients of simplicial sets to the corresponding quotient spaces, as it is itself defined as
a quotient of the disjoint union of the spaces $K_q\times\Delta_q$, with the sets $K_q$ of simplices
discrete~\cite[p.~55]{MaySimplicial}, and it carries $E^{(k)}\times Y_j$ to the product of the realisations, as that of
$E^{(k)}$ is a finite complex~\cite[Theorem~14.3 and Remark~14.4, pp.~57--58]{MaySimplicial}. Hence, after realisation,
$W_k/W_{k-1}$ is the quotient of $E^{(k)}\times Y_j$ that collapses $E^{(k-1)}\times Y_j$ and $E^{(k)}\times\{*\}$ and
divides by $\Sigma_n$. As the cells of $E^{(k)}$ outside $E^{(k-1)}$ are the nondegenerate $k$-simplices, freely permuted
by $\Sigma_n$, this quotient is a wedge of finitely many copies of $(\Delta_k/\partial\Delta_k)\wedge Y_j=S^k\wedge Y_j$,
one for each orbit of these simplices. Here $E^{(-1)}$ is empty, so that $W_{-1}$ is the base point, and for $k=0$ the
quotient $\Delta_0/\partial\Delta_0$ is the based quotient $(\Delta_0)_+=S^0$. So the cofibre of $E^{(k-1)}_+\wedge_{\Sigma_n}Y\to
E^{(k)}_+\wedge_{\Sigma_n}Y$ is a wedge of finitely many copies of $\Sigma^kY$. If
$H_i(Y;\Z)=0$ for $i<c$, the long exact homology sequences show, by induction on $k$, that $H_i(E^{(k)}_+\wedge_{\Sigma_n}Y;\Z)$
is finitely generated for every $i$, and that the map from the $(k-1)$-st to the $k$-th of these groups is an
isomorphism for $k>i+1-c$. As $E_+\wedge_{\Sigma_n}Y$ is the
union of these spectra, its homotopy groups are the colimits of theirs. Indeed, $\pi_r$ of a spectrum is
$\operatorname{colim}_j\pi_{r+j}$ of its spaces~\cite[Part~III, p.~135]{AdamsBlue}, and the colimits over $j$ and over $k$
commute; so it suffices that a compact subset of the realisation of $W$ lies in one of the subspaces $W_k$, which we
apply to the images of spheres and of their cylinders. This holds because a compact subset of a CW complex lies in a
finite subcomplex~\cite[Proposition~A.1, p.~520]{Hatcher}, and each of its finitely many cells lies in some $W_k$. The telescope of the spectra $E^{(k)}_+\wedge_{\Sigma_n}Y$ is their minimal weak
colimit~\cite[Chapter~3, Proposition~4(a), p.~37]{Margolis}, and, by the exactness of $[-,E_+\wedge_{\Sigma_n}Y]$ on its
defining exact triangle~\cite[Chapter~3, pp.~36--37]{Margolis}, it has a map to $E_+\wedge_{\Sigma_n}Y$ that restricts to
the inclusions. This map induces an isomorphism on homotopy groups, so it is an equivalence~\cite[Chapter~2, Axiom~4,
p.~23]{Margolis}, and the integral homology of $E_+\wedge_{\Sigma_n}Y$ is the colimit of
theirs~\cite[Chapter~3, Proposition~4(a),(d), p.~37]{Margolis}. So this homology is finitely generated in each degree,
and the layer, being bounded below, is of finite type~\cite[Chapter~6, Corollary~11(a), p.~92]{Margolis}. For an odd sphere $S^m$, Arone and Mahowald show that
$D^{\mathrm{st}}_d(S^m)$, for $d\geq2$, is contractible unless $d$ is a prime power, and that $D^{\mathrm{st}}_{p^k}(S^m)$ has only
$p$-primary torsion for $k\geq1$~\cite[Theorem~0.1, p.~747]{AM}. They state this for the infinite loop space of the layer, which has the same
homotopy groups, since the layer is connective. For $n=p^k$, Arone and Dwyer show that after $p$-completion
$S^k\wedge D^{\mathrm{st}}_n(S^m)$ is equivalent to the summand of $\Sigma^\infty\bigl((S^m)^{\wedge n}\bigr)_{\tilde h(\Z/p)^k}$ split
off by the Steinberg idempotent~\cite[Corollary~9.6, p.~252]{AroneDwyer01}, where $(\Z/p)^k$ acts on the $n$ factors by
translation. Since $(S^m)^{\wedge n}$ is the one-point compactification of $m$ copies of the real regular representation of
$(\Z/p)^k$, which is the sum of $m$ trivial summands and $m$ copies of the reduced regular representation, this reads
\[
 D^{\mathrm{st}}_{p^k}(S^m)\simeq\Sigma^{m-k}L(k,m)\qquad\text{after $p$-completion,}
\]
in the notation of Kuhn, who states it without the completion~\cite[\S6.4 and Theorem~6.7, p.~268]{Kuhn07}. Here $L(k,m)$
is the stable summand of the Thom spectrum $(BE_k)^{m\bar\rho_k}$, localised at $p$, split off by the Steinberg idempotent,
an idempotent of the group ring $\Z_{(p)}[GL_k(\F_p)]$ acting on this localised Thom spectrum, where
$E_k=(\Z/p)^k$ and $\bar\rho_k$ is its reduced real regular representation. Let
\[
 \Lone=L(1,23)\quad\text{at }p=3.
\]
It is a summand of the Thom spectrum of $23\bar\rho_1$ over $B\Z/3$, and its mod $3$ cohomology is the part of
$H^*\bigl((B\Z/3)^{23\bar\rho_1}\bigr)$ fixed by $GL_1(\F_3)=\{\pm1\}$, for the following reason. The Steinberg
module of $GL_k(\F_p)$ is $\tilde H_{k-1}(\mathbf T_k^\diamond;\Z)$, where the Tits building $\mathbf T_k$ is the
realisation of the poset of non-trivial proper subspaces of $\F_p^k$ and $\mathbf T_k^\diamond$ is its unreduced
suspension~\cite[pp.~230--231]{AroneDwyer01}. For $k=1$ this poset is empty, so $\mathbf T_1^\diamond$ consists of two
points, the cone point and the base point, both fixed by $GL_1(\F_3)$, and the Steinberg module is
$\tilde H_0(\mathbf T_1^\diamond;\Z)\cong\Z$ with the trivial action. Let $g$ generate $GL_1(\F_3)$. As $2$ is a unit in
$\Z_{(3)}$, the map $a+bg\mapsto(a+b,a-b)$ is a ring isomorphism from $\Z_{(3)}[GL_1(\F_3)]$ onto
$\Z_{(3)}\times\Z_{(3)}$, so the idempotents of this group ring are $0$, $1$ and $\tfrac12(1\pm g)$, and only
$\tfrac12(1+g)$ generates an ideal isomorphic to $\Z_{(3)}$ with the trivial action. So the idempotent that represents
the Steinberg module is the averaging idempotent $e_1=\tfrac12(1+g)$, where
$g=-1$, and hence, as $\Lone$ is the summand split off by $e_1$~\cite[\S6.4, p.~267]{Kuhn07}, and cohomology carries this
splitting to a splitting of $H^*\bigl((B\Z/3)^{23\bar\rho_1}\bigr)$, $H^*\Lone=e_1^*H^*\bigl((B\Z/3)^{23\bar\rho_1}\bigr)$ is the part fixed
by $g$. Here $B\Z/3$ is the infinite lens space $S^\infty/(\Z/3)$, and $H^*(B\Z/3)=E(u)\otimes\F_3[y]$ with $|u|=1$ and
$y=\beta u$~\cite[Examples~3E.1 and~3E.2, pp.~303--304]{Hatcher}. The representation $\bar\rho_1$ is the complex line on
which a generator of $\Z/3$ acts by $e^{2\pi i/3}$, the summand $V_1$ of~\cite[p.~511]{Hatcher} for $p=3$, so $23\bar\rho_1$
is the sum of $23$ copies of the line bundle $E_1$ of~\cite[pp.~511--512]{Hatcher}, formed with $S^\infty$ in place of
$S^p$. Let $\theta$ be the Thom class of $23\bar\rho_1$, of degree $46$, and $s$ the zero section of its Thom space; then $s^*$
sends a Thom class to the Euler class~\cite[p.~444]{Hatcher}. As in~\cite[p.~512]{Hatcher}, the Thom class of a sum is the
product of the pullbacks of the Thom classes of the summands, and its image under $s^*$ is the product of their Euler
classes. The Euler class of $E_1$ is a generator $\pm y$ of $H^2(B\Z/3)$: it restricts to the generator $\pm\omega_2$ of
$H^2$ of the $3$-dimensional lens space~\cite[pp.~512--513]{Hatcher}, and this restriction is an isomorphism on $H^2$, since
$B\Z/3$ is obtained from that lens space by attaching cells of dimension at least $4$~\cite[Example~2.43,
p.~145]{Hatcher}. Hence $s^*\theta=\pm y^{23}\neq0$. The element $g$ acts on $B\Z/3=BE_1$ through the automorphism $x\mapsto-x$ of
$E_1=\pi_1(B\Z/3)$, so it acts by $-1$ on $H_1(B\Z/3;\Z)$, the abelianisation of $\pi_1(B\Z/3)$~\cite[Theorem~2A.1,
p.~166]{Hatcher}, and hence on $H^1(B\Z/3)\cong\operatorname{Hom}(H_1(B\Z/3;\Z),\F_3)$~\cite[Theorem~3.2, p.~195, and
p.~196]{Hatcher}. So $g$ sends $u$ to $-u$, and, as $\beta$ commutes with induced maps, $y=\beta u$ to $-y$; hence $y^{23}$ to
$(-1)^{23}y^{23}=-y^{23}$, and so $\theta$ to $-\theta$, as $s^*$ commutes with $g$ and is injective on $H^{46}$. So $g$
multiplies $\theta u^\varepsilon y^j$ by $(-1)^{1+\varepsilon+j}$, and the fixed part has the basis $\theta u^\varepsilon y^j$
with $\varepsilon+j$ odd, that is, $\theta y^j$ ($j$ odd, degree $46+2j$) and $\theta uy^j$ ($j$ even, degree $47+2j$),
which is the basis used in Section~\ref{subsec:cell48}. This basis has one element in each of the degrees $47+4r$ and $48+4r$,
$r\geq0$, and none in other degrees. The Steenrod algebra acts on it by
\[
 P^i(\theta u^\varepsilon y^j)=\binom{23+j}{i}\,\theta u^\varepsilon y^{j+2i},\qquad\beta(\theta uy^j)=\theta y^{j+1}.
\]
Indeed, by the Thom isomorphism~\cite[Corollary~4D.9, p.~441]{Hatcher} the classes $\theta u^\varepsilon y^j=p^*(u^\varepsilon
y^j)\smile\theta$ form a basis of $\tilde H^*\bigl((B\Z/3)^{23\bar\rho_1}\bigr)$, and $s^*(\theta u^\varepsilon y^j)=u^\varepsilon
y^j\,s^*\theta=\pm u^\varepsilon y^{23+j}$~\cite[p.~444]{Hatcher}. As multiplication by $y^{23}$ is injective on
$H^*(B\Z/3)$, the map $s^*$ is injective, and it commutes with $\beta$ and the $P^i$. In $H^*(B\Z/3)$ we have
$\beta(uy^k)=y^{k+1}$~\cite[Example~3E.2, p.~304]{Hatcher}, and the total power satisfies $\mathcal P(u^\varepsilon
y^k)=u^\varepsilon y^k(1+y^2)^k$, by the Cartan formula, $\mathcal P(u)=u$ and $\mathcal P(y)=y+y^3$~\cite[pp.~489--490]{Hatcher}.
Applied to $\pm u^\varepsilon y^{23+j}$, these give the displayed formulas in $\tilde H^*\bigl((B\Z/3)^{23\bar\rho_1}\bigr)$, and
hence in the fixed part $H^*\Lone$, as $g^*$ commutes with the Steenrod operations.

We use the equivalence $D^{\mathrm{st}}_3(S^{23})\simeq\Sigma^{22}\Lone$ after localisation at $3$, not only after
$3$-completion. The homotopy groups of $D^{\mathrm{st}}_3(S^{23})$ are finitely generated, since it is bounded below and of
finite type~\cite[Chapter~6, Proposition~8(b) and Theorem~9, pp.~90--91]{Margolis}, and those of $\Lone$ are finitely
generated $\Z_{(3)}$-modules, since they are the image of $e_1$ on $\pi_*\bigl((B\Z/3)^{23\bar\rho_1}\bigr)\otimes\Z_{(3)}$, and
this Thom spectrum is bounded below and of finite type. Indeed, it is the suspension spectrum of the Thom space $T$ of
$23\bar\rho_1$, which is a $45$-connected CW complex~\cite[Lemma~18.1, p.~205]{MilnorStasheff}. So the $n$-fold suspension of
$T$ is $(45+n)$-connected~\cite[p.~384]{Hatcher}, and the homotopy groups of the suspension spectrum, which are the stable
homotopy groups of $T$~\cite[Part~III, p.~136]{AdamsBlue}, vanish in degrees at most $45$. Its integral homology is the
reduced integral homology of $T$~\cite[Part~III, p.~198]{AdamsBlue}, which is $H_{n-46}(B\Z/3)$ in degree $n$, as the complex bundle $23\bar\rho_1$ is
oriented~\cite[Lemma~14.1, p.~155, and Lemma~18.2, p.~206]{MilnorStasheff}; this is $\Z$ for $n=46$, finite for $n>46$
and zero for $n<46$~\cite[p.~148]{Hatcher}. So the spectrum is of finite type~\cite[Chapter~6, Corollary~11(a),
p.~92]{Margolis}. Both spectra are rationally trivial: $D^{\mathrm{st}}_3(S^{23})$ by the
theorem of Arone and Mahowald, and $\Lone$ because, by this computation, the rational homology of $(B\Z/3)^{23\bar\rho_1}$ is $\Q$ in degree $46$,
dual to the integral Thom class in $H^{46}\cong\Z$. The element $g$ acts on this $\Z$ by $\pm1$, and by $-1$, since it sends the
reduction $\theta$ modulo $3$ to $-\theta$, as computed above; so $e_1$ annihilates the rational homology. Hence, after localisation at $3$, the homotopy groups of both spectra are finite $3$-groups. A finite
$3$-group $A$ satisfies $\operatorname{Hom}(\Z[\tfrac13],A)=0=\operatorname{Ext}(\Z[\tfrac13],A)$, since multiplication by $3$
induces the same endomorphism of these groups through either variable, and it is invertible through the first and nilpotent
through the second. So for both spectra the canonical
map from the localisation at $3$ to the $3$-completion is an equivalence~\cite[Proposition~2.5 and its proof,
pp.~262--263]{Bousfield79}, and the equivalence of $3$-completions gives an equivalence after localisation at $3$.

\begin{lemma}\label{lem:range}
Let $F$ be the homotopy fibre of the natural map $S^{23}\to QS^{23}$, $F_{(3)}$ its localisation at $3$, which, by the paragraph before Definition~\ref{def:o}, we take to be the homotopy fibre of the localised map $S^{23}_{(3)}\to(QS^{23})_{(3)}$, and
$\Gamma\colon F^c\to F_{(3)}$ a based CW approximation, whose source has a single vertex as base point, mapped to the base
point~\cite[Example~4.14, p.~353]{Hatcher}, which induces a bijection
$\Gamma_*\colon[K,F^c]\to[K,F_{(3)}]$ for every CW complex $K$, on free and on based homotopy
classes~\cite[Proposition~4.22, p.~357]{Hatcher}. There is a map
$\varphi\colon F^c\to\Omega^\infty\Sigma^{22}\Lone$ such that $\varphi_*\Gamma_*^{-1}\colon[K,F_{(3)}]\to[K,\Omega^\infty\Sigma^{22}\Lone]$
is a bijection for every finite complex $K$ of dimension at most $202$. After this lemma, as everywhere else in
Sections~\ref{sec:obstruction}--\ref{sec:vanishing}, we write $F$ for $F_{(3)}$.
\end{lemma}

\begin{proof}
For a map $u\colon X\to X'$ of simply connected spaces, we say that $u$ is \emph{$n$-connected at $3$} if
$\pi_i(u)\otimes\Z_{(3)}$ is bijective for $i<n$ and surjective for $i=n$, and an \emph{equivalence at $3$} if this holds
for every $n$. Localisation at $3$ induces $\pi_i(-)\otimes\Z_{(3)}$ on the homotopy groups of simply connected
spaces~\cite[Theorem~6.1.2, pp.~111--112]{MayPonto}, so $u$ is $n$-connected at $3$ if and only if its localisation is
$n$-connected. As $\Z_{(3)}$ is flat, the long exact homotopy sequence of a fibration of simply connected spaces stays
exact after tensoring with $\Z_{(3)}$. Hence a composite of maps that are $n$-connected at $3$ is $n$-connected at $3$,
and the projection of a fibration whose fibre $\Phi$ satisfies $\pi_i(\Phi)\otimes\Z_{(3)}=0$ for $i<n$ is $n$-connected
at $3$.

The spaces $P_dS^{23}$ are simply connected. Indeed, $P_1S^{23}=QS^{23}$ is $22$-connected, as its homotopy groups are the
stable homotopy groups of $S^{23}$, and the fibre of $P_dS^{23}\to P_{d-1}S^{23}$ is weakly equivalent to the infinite
loop space of the layer $D^{\mathrm{st}}_d(S^{23})$~\cite[Theorem~2.3, p.~248, and \S6.4, p.~267]{Kuhn07}, whose homotopy
groups in nonnegative degrees are those of the layer, which is $22d$-connected by the model above.

We next show that, for $d\geq4$, the homotopy groups of the layer $D^{\mathrm{st}}_d(S^{23})$ vanish in degrees at most
$204$ after tensoring with $\Z_{(3)}$. Localised at $3$, the layers $D_d^{\mathrm{st}}(S^{23})$ are contractible unless $d$ is a power of $3$, since the others are
contractible or have only $p$-primary torsion for a prime $p\neq3$~\cite[Theorem~0.1, p.~747]{AM}, and a spectrum whose homotopy groups vanish after tensoring
with $\Z_{(3)}$ is contractible after localisation at $3$~\cite[Chapter~8, Theorem~1, p.~110]{Margolis},
\cite[Part~III, Corollary~3.5, p.~150]{AdamsBlue}. For $k\geq2$, the
$3$-completion of the layer $D^{\mathrm{st}}_{3^k}(S^{23})$ is equivalent to that of $\Sigma^{23-k}L(k,23)$, where $L(k,23)$ is a
summand of the Thom spectrum of the vector bundle $23\bar\rho_k$, of dimension $23(3^k-1)$, over $B(\Z/3)^k$, localised
at $3$. Before localisation, this Thom spectrum is $(23(3^k-1)-1)$-connected and of finite type. Indeed, $B(\Z/3)^k$ is the product of $k$ copies of
$B\Z/3$~\cite[p.~148]{Hatcher}, a CW complex with finitely many cells in each dimension~\cite[Example~2.43, p.~145, and
Theorem~A.6, p.~524]{Hatcher}, so the Thom space is a $(23(3^k-1)-1)$-connected CW complex with finitely many cells in each
dimension~\cite[Lemma~18.1, p.~205]{MilnorStasheff}, and its integral homology is finitely generated in each
degree~\cite[Theorem~2.35, p.~139]{Hatcher}; the steps used for $k=1$ before Lemma~\ref{lem:range}~\cite[p.~384]{Hatcher},
\cite[Part~III, pp.~136 and~198]{AdamsBlue}, \cite[Chapter~6, Corollary~11(a), p.~92]{Margolis} then apply. The homotopy groups of $\Sigma^{23-k}L(k,23)$ are finitely generated
$\Z_{(3)}$-modules: they are the image of the Steinberg idempotent on those of the Thom spectrum localised at $3$, which
are the groups of the Thom spectrum tensored with $\Z_{(3)}$~\cite[Chapter~8, Theorem~1, p.~110]{Margolis}, and these are
finitely generated, as the Thom spectrum is bounded below and of finite type. So, by the statement at the beginning of
this section, the $3$-completion of $\Sigma^{23-k}L(k,23)$ has the homotopy groups $\hat\Z_3\otimes\pi_*(\Sigma^{23-k}L(k,23))$ and
is $(23\cdot3^k-k-1)$-connected, and so is the $3$-completion of the layer. Before localisation, the layer is bounded
below and of finite type, so its homotopy groups are finitely generated abelian groups
$M$~\cite[Chapter~6, Proposition~8(b) and Theorem~9, pp.~90--91]{Margolis}, and $\hat\Z_3\otimes M$ is
the corresponding homotopy group of its $3$-completion~\cite[Proposition~2.5, pp.~262--263]{Bousfield79}. If
$\hat\Z_3\otimes M=0$, then $M$ has no free summand and no $3$-torsion, so $\Z_{(3)}\otimes M=0$, and $\Z_{(3)}\otimes M$ is
the corresponding homotopy group of the layer localised at $3$~\cite[Chapter~8, Theorem~1, p.~110]{Margolis}. Hence the layer is
$(23\cdot3^k-k-1)$-connected after localisation at $3$, hence $204$-connected, as $23\cdot3^k-k-1\geq204$ for $k\geq2$.

We now show that the map $S^{23}\to P_3S^{23}$ of the tower is $205$-connected at $3$. As the identity functor is
$1$-analytic and $S^{23}\to*$ is $2$-connected, the connectivity of $S^{23}\to P_NS^{23}$ tends to infinity with
$N$~\cite[Theorem~1.13, p.~665]{GoodwillieIII}; choose $N\geq3$ such that it is $205$-connected. For $4\leq d\leq N$ the
fibre of $P_dS^{23}\to P_{d-1}S^{23}$ has homotopy groups that vanish in degrees at most $204$ after tensoring with
$\Z_{(3)}$, by the preceding paragraphs, so this map is $205$-connected at $3$. The map $S^{23}\to P_3S^{23}$ is, up to
homotopy, the composite of $S^{23}\to P_NS^{23}$ with these maps, and so it is $205$-connected at $3$. Similarly, $P_2S^{23}\to
P_1S^{23}$ is an equivalence at $3$, as its fibre has only $2$-torsion homotopy.

Let $G'$ and $G$ be the homotopy fibres of the maps $P_3S^{23}\to P_1S^{23}=QS^{23}$ and $P_3S^{23}\to P_2S^{23}$. The
map $S^{23}\to P_3S^{23}$, whose composite with $P_3S^{23}\to QS^{23}$ is homotopic to the natural map, induces, together with such a homotopy, chosen based, which is possible as $QS^{23}$ is simply connected~\cite[Proposition~4A.2, p.~422]{Hatcher}, a based map $F\to G'$, and $P_2S^{23}\to P_1S^{23}$ induces a map $G\to G'$. The
five lemma, applied to the exact homotopy sequences tensored with $\Z_{(3)}$, shows that $F\to G'$ is $205$-connected at $3$
and that $G\to G'$ is an equivalence at $3$. The space $G$ is weakly equivalent to the infinite loop space of
$D^{\mathrm{st}}_3(S^{23})$~\cite[Theorem~2.3, p.~248]{Kuhn07}, and $D^{\mathrm{st}}_3(S^{23})\simeq\Sigma^{22}\Lone$ after
localisation at $3$. We compare Kuhn's infinite loop space with the telescope model of~\eqref{eq:G}. Kuhn's spectra are
sequences of spaces $E_n$ with maps $\Sigma E_n\to E_{n+1}$~\cite[\S3.2, p.~251]{Kuhn07}, and $D^{\mathrm{st}}_d(S^{23})$ is
the infinite delooping of the fibre of $P_dS^{23}\to P_{d-1}S^{23}$~\cite[\S6.4, p.~267]{Kuhn07}, that is, it is represented by a spectrum $E$
whose adjoint structure maps $E_n\to\Omega E_{n+1}$ are weak equivalences (a fibrant simplicial spectrum is an $\Omega$-spectrum that is levelwise a Kan complex~\cite[2.4, p.~86]{BousfieldFriedlander}; the topological case corresponds through the singular complex and realisation, op.\ cit., pp.~87--88), with $E_0$ weakly equivalent to that fibre.
For such $E$ the inclusion of $E_0$ as the term $n=0$ of the telescope $\Omega^\infty E$ is a weak equivalence, since
every map $\Omega^nE_n\to\Omega^{n+1}E_{n+1}$ of the telescope is then one and the homotopy groups of the telescope are
the colimits of those of its terms (as shown after~\eqref{eq:G}); for the same reason, a map of spectra that is bijective
on homotopy groups induces a weak equivalence of telescopes. Likewise $P_1S^{23}$ is the homotopy colimit of
$S^{23}\to T_1S^{23}\to T_1T_1S^{23}\to\cdots$ with $T_1X\simeq\Omega\Sigma X$~\cite[Definition~5.2 and Example~5.3,
pp.~256--257]{Kuhn07}, that is, weakly equivalent under $S^{23}$ to the telescope $QS^{23}$ with $S^{23}$ as its term $n=0$~\cite[Example~5.4, p.~257]{Kuhn07}.
A stable map between CW spectra is represented by a function defined on a cofinal subspectrum of
its source~\cite[Part~III, p.~154]{AdamsBlue}, and passing to a cofinal subspectrum does not change the homotopy groups
of the infinite loop space, which are those of the spectrum (as shown after~\eqref{eq:G}). So the localisations at $3$ of
these maps and spaces join $F_{(3)}$ and $\Omega^\infty\Sigma^{22}\Lone$, which is already local, by a finite chain of maps of spaces, each either pointing towards
$\Omega^\infty\Sigma^{22}\Lone$, and then $205$-connected or a weak equivalence, or pointing towards $F_{(3)}$, and then a weak
equivalence. Starting from $\Gamma$, we obtain maps from $F^c$ to the spaces of this chain, by composing with the maps of
the first kind and by lifting through those of the second kind, which is possible by based maps, as these maps are based (the spaces of the chain are based and its maps are induced by based maps of based spaces, the stages of the Goodwillie tower, the infinite loop space functor and localisation all being applied to based spaces) and $F^c$ is a CW complex with a vertex as base point~\cite[Proposition~4.22, p.~357]{Hatcher}; at the end we obtain a based
map $\varphi$. For a finite complex $K$ of dimension at
most $202$, every map of the chain induces a bijection on $[K,-]$: the spaces involved are connected, and the compression
lemma~\cite[Lemma~4.6, p.~346]{Hatcher}, applied to the mapping cylinder, or to the reduced mapping cylinder for based
classes, as in the proof of~\cite[Proposition~4.22,
p.~357]{Hatcher}, shows that an $n$-connected map induces a surjection on $[K,-]$ for $\dim K\leq n$ and an injection for
$\dim K\leq n-1$. By construction, $\varphi_*\Gamma_*^{-1}$ is the composite of these bijections and of the inverses of
those induced by the maps of the second kind, so it is a bijection.
\end{proof}

We use that $V(1)$ is self-dual, that is, its Spanier--Whitehead dual $DV(1)$, the spectrum with
$\{W\wedge V(1),Z\}\cong\{W,DV(1)\wedge Z\}$ for finite $W$ and all $Z$~\cite[Part~III, Proposition~5.4, p.~195]{AdamsBlue}, is equivalent to $\Sigma^{-6}V(1)$. Behrens and
Pemmaraju state this~\cite[Section~4, p.~16]{BP}; we give the argument. On finite spectra, $D$ is a functor with
$D(\Sigma^nX)\simeq\Sigma^{-n}DX$ and $DDX\simeq X$, it carries a cofibre sequence $X\to Y\to Z$ to a
cofibre sequence $DZ\to DY\to DX$, and $f\mapsto Df$ is a bijection $\{X,Y\}\to\{DY,DX\}$~\cite[Chapter~1, Theorem~19,
p.~18, and its proof, p.~19]{Margolis}. Dualising the cofibre sequence $S\xrightarrow{3}S\to V(0)$ gives $DV(0)\simeq\Sigma^{-1}V(0)$. Under
this equivalence $Dv_1$ becomes a map $\Sigma^{-1}V(0)\to\Sigma^{-5}V(0)$, whose $5$-fold suspension
$g\colon\Sigma^4V(0)\to V(0)$ is nonzero, because $v_1$ is nonzero. Indeed, if $v_1$ were zero, then $V(1)$ would be
$V(0)\vee\Sigma^5V(0)$, and $Q_1$ would act trivially on $H^*V(1)$. The group $\{\Sigma^4V(0),V(0)\}$ has at most three elements. Indeed, the
cofibre sequence $S\xrightarrow{3}S\to V(0)$ and the $3$-primary groups $\pi^s_3\cong\Z/3$ and
$\pi^s_4=\pi^s_5=0$~\cite[the table on p.~3]{Ravenel} give $\pi_5V(0)=0$ and $\pi_4V(0)\cong\Z/3$, and then the cofibre
sequence $S^4\to\Sigma^4V(0)\to S^5$ shows that restriction to the bottom cell embeds $\{\Sigma^4V(0),V(0)\}$ in
$\pi_4V(0)$. Since $\{\Sigma^4V(0),V(0)\}$ contains $v_1\neq0$, it is $\{0,v_1,-v_1\}$, and so $g=\pm v_1$. Dualising the cofibre
sequence $\Sigma^4V(0)\xrightarrow{v_1}V(0)\to V(1)$ now shows that $DV(1)$ is the fibre of
$\Sigma^{-5}g\colon\Sigma^{-1}V(0)\to\Sigma^{-5}V(0)$, which is $\Sigma^{-6}$ of the cofibre of $g=\pm v_1$, and this
cofibre is equivalent to $V(1)$. Hence $DV(1)\simeq\Sigma^{-6}V(1)$.

Let $K=\Sigma^{160}V(1)$, a finite complex of dimension $166$, and let $M=V(1)\wedge\Lone$. Since $K$ is a suspension, the bijection $\varphi_*\Gamma_*^{-1}$ of
Lemma~\ref{lem:range} on $[K,F]$ is an isomorphism of groups, as $\Gamma_*$ and $\varphi_*$ are homomorphisms. By that lemma, the adjunction between $\Sigma^\infty$ and
$\Omega^\infty$, which on homotopy classes of maps out of a finite complex $K$ is
$[\Sigma^\infty K,E]=\operatorname{colim}_n[\Sigma^nK,E_n]$~\cite[Part~III, Proposition~2.8, p.~145]{AdamsBlue}
$=\operatorname{colim}_n[K,\Omega^nE_n]=[K,\Omega^\infty E]$, with $\Omega^\infty E$ as below, Spanier--Whitehead duality and the equivalence $DV(1)\simeq\Sigma^{-6}V(1)$, there are isomorphisms
\begin{equation}\label{eq:G}
 [K,F]\cong\{\Sigma^{160}V(1),\Sigma^{22}\Lone\}\cong\pi_{144}(M).
\end{equation}
Here, as for $QX=\Omega^\infty\Sigma^\infty X$, we take $\Omega^\infty E$ to be the mapping telescope~\cite[p.~312]{Hatcher}
of the maps $\Omega^nE_n\to\Omega^{n+1}E_{n+1}$ adjoint to the structure maps of $E$, with the segment through the base
point collapsed. The last step above holds because a compact subset of this telescope lies in the union of finitely
many of its mapping cylinders, by the following criterion, applied to the unions of the first $N$ cylinders: if a space
$W$ with base point is the union of subspaces $W_0\subset W_1\subset\cdots$ containing the base point, and every set of
points other than the base point that meets each $W_k$ in a finite set is closed, then every compact subset $C$ of $W$
lies in some $W_k$. Otherwise $C$ contains points $c_N\notin W_N$, $N\geq0$, none of them the base point; as each point
of $W$ lies in some $W_k$, and $c_N\notin W_k$ for $N\geq k$, the set of the points $c_N$ is infinite and meets each
$W_k$ in a finite set, so all its subsets are closed, which is impossible in a compact space. Its hypothesis holds: the telescope is a quotient of the disjoint union of the spaces
$\Omega^nE_n\times[n,n+1]$~\cite[p.~312]{Hatcher}, and in each of these the inverse image of a point other than the
collapsed base point is a point or a set $f^{-1}(x)\times\{n+1\}$, where $f\colon\Omega^nE_n\to\Omega^{n+1}E_{n+1}$ is
the given map and $x\in\Omega^{n+1}E_{n+1}$, so it is closed, since the spaces $\Omega^nE_n$ are Hausdorff. The union of the first $N$ cylinders deformation retracts onto $\Omega^NE_N$~\cite[p.~312]{Hatcher},
keeping the base point fixed, as the deformation preserves the collapsed segment. Applying this to the images of $K$ and of
$K\wedge[0,1]_+$ shows that $\operatorname{colim}_n[K,\Omega^nE_n]\to[K,\Omega^\infty E]$ is bijective; for $K$ a sphere, it
shows that the homotopy groups of the telescope are the colimits of those of the spaces $\Omega^nE_n$.
The fibre sequence $F\to S^{23}\to QS^{23}$ gives an exact sequence
\[
 [\Sigma K,S^{23}]\longrightarrow[\Sigma K,QS^{23}]\xrightarrow{\ \partial\ }[K,F],
\]
whose middle term is $\{\Sigma^{161}V(1),S^{23}\}$ and contains $f$. Under this identification the first map sends a map
of spaces $g\colon\Sigma K\to S^{23}$ to $\Sigma^\infty g$. Indeed, $S^{23}\to QS^{23}$ is the inclusion of the term $n=0$ of the
telescope of the spaces $\Omega^n\Sigma^nS^{23}$, so $g$ gives the element of $\operatorname{colim}_n[\Sigma^n\Sigma K,\Sigma^nS^{23}]$
represented by $g$ in the term $n=0$, and the corresponding map of spectra has components
$\Sigma^ng$~\cite[Part~III, proof of Proposition~2.8, p.~146]{AdamsBlue}, so it is $\Sigma^\infty g$.

By the convention of this section, the fibre sequence above is that of the localised map $S^{23}_{(3)}\to(QS^{23})_{(3)}$,
whereas Lemma~\ref{lem:range} concerns the localisation $F_{(3)}$ of the fibre of the integral map. The two agree. The
localisations of $S^{23}$ and $QS^{23}$ form a square with the integral map, which induces a map from the integral fibre
to the fibre of the localised map. The latter fibre has local homotopy groups, by its exact homotopy sequence, and all
these spaces are simply connected, so this map factors through $F_{(3)}$~\cite[Theorems~6.1.1 and~6.1.2,
pp.~111--112]{MayPonto}, and the induced map from $F_{(3)}$ is an isomorphism on homotopy groups, by flatness of $\Z_{(3)}$ and the five lemma. So this fibre is a localisation of $F$ at $3$, and we take it as $F_{(3)}$. In the same way, the map induced by the localisation of the sphere spectrum identifies
$(QS^{23})_{(3)}$ with the infinite loop space of $\Sigma^{23}S_{(3)}$, as both have the homotopy groups
$\pi^s_{*-23}\otimes\Z_{(3)}$. The same applies to $S^{83}$ and to the spaces $\Omega^n\Sigma^nS^{23}$ of the telescope.
So the boundary map $\partial$ below is the one used in Section~\ref{sec:filtration}.

\begin{definition}\label{def:o}
Let $f\colon\Sigma^{161}V(1)\to S^{23}$ be the stable map above, $K=\Sigma^{160}V(1)$, $F$ the homotopy fibre of
$S^{23}\to QS^{23}$, and $\partial\colon[\Sigma K,QS^{23}]\to[K,F]$ the connecting map. The \emph{obstruction} to desuspending
$f$ is $o=\partial f\in[K,F]$, which we regard, by~\eqref{eq:G}, as an element of $\pi_{144}(M)$, where $M=V(1)\wedge\Lone$.
\end{definition}

By exactness, $f$ comes from a map of spaces $\Sigma^{161}V(1)\to S^{23}$ if and only if $o=0$.

\begin{theorem}\label{thm:desusp}
Let $f=\Sigma^{17}f_H\colon\Sigma^{161}V(1)\to S^{23}$ be the stable map defined above.
Localised at $3$, it comes from a map of spaces, that is, the
obstruction $o$ of Definition~\ref{def:o} vanishes.
\end{theorem}

We write $H_*(Y;\Z)$ and $H^*(Y;\Z)$ for integral homology and cohomology. We record the bottom of $\Lone$ for use in
Sections~\ref{sec:filtration} and~\ref{sec:vanishing}.

\begin{lemma}\label{lem:Lbottom}
Localised at $3$, the spectrum $\Lone$ is $46$-connected and $\pi_{47}(\Lone)\cong\Z/3$. A generator $a$ of
$\pi_{47}(\Lone)$ extends to a map $j\colon\Sigma^{47}V(0)\to\Lone$ that induces an isomorphism on mod $3$ cohomology in
degrees $47$ and $48$, and $a$ may be chosen so that $j^*(\theta y)=q_0^*(\iota_{48})$, where $q_0\colon\Sigma^{47}V(0)\to
S^{48}$ is the projection and $\iota_{48}$ generates $H^{48}(S^{48})$.
\end{lemma}

\begin{proof}
We first note a criterion. Let $Y$ be a spectrum with $H_{n-1}(Y;\Z)=0$, $H_n(Y;\Z)\cong\Z/3^e$ for some $e\geq1$, and
$H_{n+1}(Y;\Z)$ finite. The universal coefficient sequences~\cite[Chapter~6, Proposition~4(b), p.~88]{Margolis} give
$H^n(Y;\Z)=0$, $H^{n+1}(Y;\Z)\cong\operatorname{Ext}(\Z/3^e,\Z)\cong\Z/3^e$ and $H^n(Y)\cong\F_3$. The coefficient
sequence $0\to\Z\xrightarrow{3}\Z\xrightarrow{\rho}\F_3\to0$ gives an exact triangle of Eilenberg--MacLane spectra with
Bockstein $\tilde\beta\colon H\F_3\to\Sigma H\Z$, and the Bockstein $\beta$ of $0\to\F_3\to\Z/9\to\F_3\to0$ is
$\rho\tilde\beta$, since the Bockstein is functorial in the extension~\cite[Chapter~6, Proposition~2 and its proof,
pp.~86--87]{Margolis} (compare~\cite[p.~303]{Hatcher}). In the exact sequence
\[
 H^n(Y;\Z)\to H^n(Y)\xrightarrow{\tilde\beta}H^{n+1}(Y;\Z)\xrightarrow{3}H^{n+1}(Y;\Z)\xrightarrow{\rho}H^{n+1}(Y)
\]
the map $\tilde\beta$ is therefore injective. Its image consists of the elements of order dividing $3$, that is, it is
$3^{e-1}H^{n+1}(Y;\Z)$, while the kernel of $\rho$ is $3H^{n+1}(Y;\Z)$. Hence $\beta\neq0$ on $H^n(Y)$ if and only if
$e=1$.

As shown before Lemma~\ref{lem:range}, the homotopy groups of $\Lone$ are finite $3$-groups, and they are a summand of those of
the bounded below Thom spectrum $(B\Z/3)^{23\bar\rho_1}$, localised at $3$. So $\Lone$ is bounded below and of
finite type, and its integral homology groups are finitely generated~\cite[Chapter~6, Corollary~11(a), p.~92]{Margolis}
and torsion, by the Hurewicz theorem modulo the class of torsion groups~\cite[Chapter~6, Theorem~9, p.~91]{Margolis};
hence they are finite. As $H^n(\Lone)=0$ for $n\leq46$, the universal coefficient sequence with coefficients $\F_3$
gives $\operatorname{Hom}(H_n(\Lone;\Z),\F_3)=0$, so $H_n(\Lone;\Z)$ has order prime to $3$ for $n\leq46$. The Hurewicz
theorem modulo the class of groups $G$ with $G\otimes\Z_{(3)}=0$~\cite[Chapter~6, Proposition~8(e) and Theorem~9,
pp.~90--91]{Margolis} then gives $\pi_n(\Lone)\otimes\Z_{(3)}=0$, so $\pi_n(\Lone)=0$, for $n\leq46$. By the Hurewicz
theorem~\cite[Chapter~6, Theorem~9, p.~91]{Margolis}, $H_n(\Lone;\Z)\cong\pi_n(\Lone)$ for $n\leq47$; so
$H_n(\Lone;\Z)=0$ for $n\leq46$, $H_{47}(\Lone;\Z)$ is a finite $3$-group, and
$\operatorname{Hom}(H_{47}(\Lone;\Z),\F_3)\cong H^{47}(\Lone)$ is spanned by $\theta u$, so $\pi_{47}(\Lone)\cong\Z/3^e$
with $e\geq1$. Since $\beta(\theta u)=\theta y\neq0$ by the formulas displayed before Lemma~\ref{lem:range}, the criterion with $Y=\Lone$ and $n=47$ gives $e=1$.

As $3a=0$, the map $a\colon S^{47}\to\Lone$ extends over the cofibre $\Sigma^{47}V(0)$ of $3\colon S^{47}\to S^{47}$ to a
map $j$. The integral homology of $\Sigma^{47}V(0)$ is $\Z/3$ in degree $47$, generated by the Hurewicz image of the
inclusion $S^{47}\to\Sigma^{47}V(0)$, and zero otherwise, by the exact sequence of the cofibration; $j$ maps this
generator to the Hurewicz image of $a$, which generates $H_{47}(\Lone;\Z)$. So $j$ induces an isomorphism on
$H_{47}(-;\Z)$, and hence, by naturality of the universal coefficient sequence, on $H^{47}$. The criterion, applied to
$\Lone$ and to $\Sigma^{47}V(0)$ with $n=47$ and $e=1$, shows that $\beta\colon H^{47}\to H^{48}$ is an isomorphism of
one-dimensional vector spaces for both spectra; as $j^*$ commutes with $\beta$, it is an isomorphism on $H^{48}$ too.
Finally, $H^{48}(\Sigma^{47}V(0))$ is spanned by $q_0^*(\iota_{48})$, by the exact sequence of the cofibration, since
$3$ induces zero on mod $3$ cohomology; and replacing $a$ by $-a$ replaces $j$ by $-j$, so we
may take $j^*(\theta y)=q_0^*(\iota_{48})$.
\end{proof}

Sections~\ref{sec:adams} to~\ref{sec:vanishing} prove Theorem~\ref{thm:desusp}.

\section{The Adams spectral sequence of $V(1)\wedge L(1)_{23}$}\label{sec:adams}

In this section, we set up the Adams spectral sequence of $M=V(1)\wedge\Lone$, list the facts about its $E_2$-term
that we use, and recall the facts about the Adams spectral sequences of the sphere and of $V(1)$ on which the proof
rests. With three exceptions, we derive all the facts about Adams $E_2$-terms that we use from the chart of $E_2(V(1))$ of Behrens and Pemmaraju, from Ravenel's description of $\Ext^1$ and $\Ext^2$ of the sphere, and from the May spectral sequence, by comparison with the class in degree $48$ (Section~\ref{subsec:cell48}) and, for one unstable fact (Proposition~\ref{prop:D}), by explicit unstable extensions. The three exceptions rest in part on the computations of Appendix~\ref{app:comp}. The first consists of the groups of the sphere in stems $34$, $60$ and $61$ and the products $a_0^kb_1$ in stem $34$ used in Lemma~\ref{lem:sphere} (those in stem $34$ also appear in Ravenel's chart~\cite[Figure~1.2.15, p.~11]{Ravenel}); the conclusions that the lemma draws from them also follow from differentials stated by Toda and by Behrens and Pemmaraju. The second is the basis of $(144,9)_{V(1)}$ in Lemma~\ref{lem:V1}, and the third consists of the products of the sphere class $b_1$ with the generators of $(110,8)$ and
$(109,11)$, which show that the restriction of $b_1$ to $E_2(V(1))$ is nonzero
(Section~\ref{subsec:adams-notation}) and span $(144,10)$ and $(143,13)$ in (F3) and (F4).

We recall the facts about the Adams spectral sequence that we use~\cite[Theorem~2.1.1, Definitions~2.1.3 and~2.1.8,
pp.~41--44]{Ravenel}. For a connective spectrum $X$ of finite type, the mod~$3$ Adams spectral sequence consists of groups
$E_r^{s,t}(X)$, $r\geq2$, and differentials $d_r\colon E_r^{s,t}(X)\to E_r^{s+r,t+r-1}(X)$ with $E_{r+1}=\ker d_r/\operatorname{im}d_r$.
Its $E_2$-term is the algebraic object $E_2^{s,t}(X)=\Ext_A^{s,t}(H^*X,\F_3)$, which depends only on the cohomology of $X$ as a
module over the Steenrod algebra $A$. The group $\pi_nX\otimes\Z_3$, where $\Z_3$ is the ring of $3$-adic integers, has a
decreasing filtration $F^0\supset F^1\supset\cdots$, the \emph{Adams filtration}, with $F^s/F^{s+1}\cong E_\infty^{s,n+s}(X)$.
Here $F^s$ is the image of $\pi_n(X_s\wedge S\Z_3)=\pi_n(X_s)\otimes\Z_3$ for an Adams resolution $(X_s)$ of $X$, which
smashing with the Moore spectrum $S\Z_3$ turns into one of $X\wedge S\Z_3$, whose homotopy is $\pi_*X\otimes\Z_3$~\cite[Lemmas~2.1.12
and~2.1.15(b), p.~46, and the proof of Theorem~2.1.1(b), p.~47]{Ravenel}. As $\Z_3$ is flat, $F^s$ is $F^s\pi_nX\otimes\Z_3$,
where $F^s\pi_nX$ is the image of $\pi_n(X_s)$ in $\pi_nX$ (\emph{op.\ cit.}, p.~44), and an element of $\pi_nX$ has
Adams filtration at least $s$ if it lies in $F^s\pi_nX$. This is the filtration pulled back from $\pi_nX\otimes\Z_3$.
Indeed, the cofibre $K_i$ of $X_{i+1}\to X_i$ is a wedge of suspensions of $H\F_3$ (\emph{op.\ cit.}, Definition~2.1.3,
p.~42), so three times an element of $\pi_n(X_i)$ lifts to $\pi_n(X_{i+1})$, by the exact sequence~(2.1.5) on p.~43
there; hence the quotient $Q=\pi_nX/F^s\pi_nX$ is annihilated by $3^s$, and the map $Q\to Q\otimes\Z_3$, whose target is
$(\pi_nX\otimes\Z_3)/F^s$ by flatness, is bijective, as $\Z_3/3^s\Z_3\cong\Z/3^s$.
We use this for the sphere spectrum before localisation at $3$, which is connective and of finite type and has the same
mod~$3$ cohomology and the same groups $\pi_n(S)\otimes\Z_3$ as its localisation, and for the finite spectrum $V(1)$; for
$M$ we verify the hypotheses of the convergence statements that we use in Section~\ref{subsec:proofC}. We call $n=t-s$ the \emph{stem} and $s$ the \emph{filtration}. A class \emph{survives to $E_r$} if $d_2,\dots,d_{r-1}$ vanish on
it, so that it defines an element of $E_r$; it is a \emph{permanent cycle} if it survives to every page; it is \emph{hit} by
$d_r$ if it is in the image of $d_r$, so that it is zero from $E_{r+1}$ on; and it \emph{detects} an element $x\in\pi_nX$ of
Adams filtration $s$ if it represents the image of $x$ in $F^s/F^{s+1}$. Composition of maps preserves Adams filtration
and induces on $E_\infty$ the composition pairing of Lemma~\ref{lem:D-signs}(a)~\cite[Theorem~2.1(iv), p.~185]{Moss},
which on $E_2$ is the Yoneda product up to sign. Hence, if permanent cycles $a$ and $b$ detect $x$ and $y$, then the
composite of $x$ and $y$ has filtration at least the sum of theirs, with image $\pm ab$ there: if $ab\neq0$ in $E_\infty$, it
detects the composite up to sign, and if the composite is zero, then $ab=0$ in $E_\infty$. Through Lemma~\ref{lem:D-signs}(b)
this applies to the action of $\pi_*S$ on $\pi_*X$, by composition with $\alpha\wedge1_X$.

\subsection{Notation}\label{subsec:adams-notation}
Let $A$ be the mod $3$ Steenrod algebra and $A_*$ its dual, which by Milnor's theorem is the Hopf algebra $A_*=E(\tau_0,\tau_1,\dots)\otimes
\F_3[\xi_1,\xi_2,\dots]$ with $|\tau_i|=2\cdot3^i-1$ and $|\xi_i|=2(3^i-1)$~\cite[Theorem~3.1.1, p.~59]{Ravenel}.
The ideal $(\tau_0,\tau_1)$ of $A_*$ is a Hopf ideal, since $\Delta\tau_0=\tau_0\otimes1+1\otimes\tau_0$ and
$\Delta\tau_1=\tau_1\otimes1+\xi_1\otimes\tau_0+1\otimes\tau_1$~\cite[Theorem~3.1.1(b), p.~59]{Ravenel}; let
$B_*=A_*/(\tau_0,\tau_1)$ be the quotient Hopf algebra, $f\colon A_*\to B_*$ the projection and $B\subset A$ the dual
sub-Hopf algebra. Then $A_*\Box_{B_*}\F_3=E(\tau_0,\tau_1)=H_*V(1)$, where $\Box_{B_*}$ is the cotensor product of
comodules~\cite[Definition~A1.1.4, p.~303]{Ravenel}. Indeed, $A_*\Box_{B_*}\F_3$ is the equaliser of the algebra maps
$\rho=(1\otimes f)\Delta$ and $a\mapsto a\otimes1$ from $A_*$ to $A_*\otimes B_*$, hence a subalgebra, and it contains
$\tau_0$ and $\tau_1$, as the formulas above give $\rho(\tau_i)=\tau_i\otimes1$. As $A_*\cong(A_*\Box_{B_*}\F_3)\otimes
B_*$ as graded vector spaces~\cite[Corollary~A1.1.20, p.~308]{Ravenel}, the Poincar\'e series of $A_*\Box_{B_*}\F_3$ is
the quotient of those of $A_*$ and $B_*$, namely $(1+t)(1+t^5)$, which is that of $E(\tau_0,\tau_1)$; so the two are
equal. Dually, $A\otimes_B\F_3$, whose dual is this equaliser, is one-dimensional in each of the degrees $0,1,5,6$ and
zero otherwise. Like $B_*$, the algebra $B$ is zero in degrees $1$, $5$ and $6$, so its elements of positive degree
annihilate the bottom class of the cyclic $A$-module $H^*V(1)$ of Section~\ref{subsec:V1}, which has a basis in degrees
$0,1,5,6$. Hence $a\otimes1\mapsto a\cdot1$ is an $A$-linear surjection $A\otimes_B\F_3\to H^*V(1)$, an isomorphism by
counting dimensions, and its dual identifies $H_*V(1)$ with $A_*\Box_{B_*}\F_3$ as comodules. For an
$A_*$-comodule $C$, with coaction $\psi(x)=\sum x'\otimes x''$, the map $\theta(a\otimes x)=\sum ax'\otimes x''$ is an
isomorphism of comodules $(A_*\Box_{B_*}\F_3)\otimes C\cong A_*\Box_{B_*}C$. Indeed, let $c$ be the conjugation of $A_*$, so
that $\sum y'c(y'')=\varepsilon(y)=\sum c(y')y''$ for $y\in A_*$~\cite[Definition~A1.1.1(f), p.~302]{Ravenel}. For an
algebra map $\phi$ from $A_*$ to an algebra $R$, the map $R\otimes C\to R\otimes C$, $r\otimes x\mapsto\sum r\phi(x')\otimes
x''$, is bijective, with inverse $r\otimes x\mapsto\sum r\phi(c(x'))\otimes x''$, by coassociativity and these identities.
For $\phi$ the identity this is $\theta$, on $A_*\otimes C$. For $\phi=\rho=(1\otimes f)\Delta\colon A_*\to A_*\otimes B_*$,
where $f\colon A_*\to B_*$ is the projection, it is a map $\Theta$ with $(\rho\otimes1)\theta=\Theta(\rho\otimes1)$, as $\rho$ is
an algebra map, and $(1\otimes(f\otimes1)\psi)\theta=\Theta(1\otimes\eta\otimes1)$, where $\eta$ is the unit of $B_*$, by
coassociativity. So $\theta$ carries the kernel of $\rho\otimes1-1\otimes\eta\otimes1$, which is $(A_*\Box_{B_*}\F_3)\otimes C$,
onto the kernel of $\rho\otimes1-1\otimes(f\otimes1)\psi$, which is $A_*\Box_{B_*}C$~\cite[Definition~A1.1.4,
p.~303]{Ravenel}. As $\Delta$ is an algebra map, $\theta$ carries the coaction of the comodule tensor
product~\cite[Definition~A1.1.2, p.~302]{Ravenel} to $\Delta\otimes1$; signs follow the usual convention. The change of rings
isomorphism~\cite[Corollary~A1.3.13, p.~320]{Ravenel} therefore gives
\begin{equation}\label{eq:change-of-rings}
 E_2^{s,t}\bigl(V(1)\wedge Z\bigr)=\Ext_{A_*}^{s,t}\bigl(\F_3,H_*V(1)\otimes H_*Z\bigr)\cong\Ext_{B_*}^{s,t}(\F_3,H_*Z),
\end{equation}
naturally in the spectrum $Z$; for $Z$ of finite type we also write this group as $\Ext_B^{s,t}(H^*Z,\F_3)$. The pairing $S\wedge M\to M$ makes the Adams spectral sequence of $M$ a module over the
Adams spectral sequence of the sphere $S$, and on $E_2$ the sphere acts through the restriction
$\Ext_A(\F_3,\F_3)\to\Ext_B(\F_3,\F_3)$. The isomorphism~\eqref{eq:change-of-rings} is compatible with these actions, as we now show for $Z$ bounded below and of
finite type, the case of all our uses. By
Lemma~\ref{lem:D-signs}(a)--(c), the action of $\xi\in\Ext_{A_*}(\F_3,\F_3)$ on $E_2(V(1)\wedge Z)$, which is composition
with $\xi\wedge1$ under $S\wedge V(1)\wedge Z=V(1)\wedge Z$, is, up to a sign depending only on the bidegrees, the external cup product~\cite[Definition~A1.2.13, p.~313]{Ravenel}, which is induced on cobar complexes, up to a sign depending
only on the bidegrees, by the Koszul cup product of Lemma~\ref{lem:D-signs}(c); when the left factor is a cobar word of
the sphere, this pairing is concatenation of cobar words up to a sign that depends only on degrees, as
is~\cite[(A1.2.15), p.~314]{Ravenel} in that case. We write $f\colon A_*\to B_*$ for the projection and
$N=H_*Z$, regarded as a $B_*$-comodule through $f$, so that $H_*V(1)\otimes H_*Z\cong A_*\Box_{B_*}N$. Applying $f$
to each factor of a cobar word and the counit $A_*\Box_{B_*}N\to N$ to the coefficient defines a chain map
$\Phi\colon C_{A_*}(\F_3,A_*\Box_{B_*}N)\to C_{B_*}(\F_3,N)$, natural in the $B_*$-comodule $N$.

We first show that $\Phi$ induces an
isomorphism in cohomology. Since $A_*$ is an extended right $B_*$-comodule~\cite[Corollary~A1.1.20,
p.~308]{Ravenel}, the functor $A_*\Box_{B_*}-$ is exact, and therefore both sides are cohomological functors of $N$. Both vanish in positive
degrees when $N=B_*\otimes V$ is extended, since then $A_*\Box_{B_*}N=A_*\otimes V$~\cite[Lemma~A1.2.8(b),
p.~311]{Ravenel}, and every $B_*$-comodule embeds into an extended one by its coaction. In degree $0$, $\Phi$ is the
adjunction isomorphism between the primitives of $A_*\Box_{B_*}N$ and those of $N$. Hence $\Phi$ induces an
isomorphism in every degree, by induction on the degree. The construction and this proof apply to any quotient Hopf algebra of $A_*$ in place of $B_*$, as $A_*$ is an
extended right comodule over each of them~\cite[Corollary~A1.1.20, p.~308]{Ravenel}. We take this isomorphism
as~\eqref{eq:change-of-rings};
Ravenel obtains an isomorphism between the same groups from a spectral sequence that collapses~\cite[Theorem~A1.3.12 and
Corollary~A1.3.13, pp.~318--320]{Ravenel}. Since $f$ is a map of Hopf algebras, $\Phi$ carries the concatenation of
a cobar word $\xi$ of the sphere with a cochain $x$ to the concatenation of $f(\xi)$ with $\Phi(x)$, with the same sign.
Hence the isomorphism~\eqref{eq:change-of-rings} carries $\xi\cdot x$ to $f_*(\xi)\cdot\Phi_*(x)$, where $f_*$ is the restriction. As a consistency check, the first
program of Appendix~\ref{app:comp} computes the products of classes of $E_2(M)$ by $b_0$, $b_1$ and $z$ both over $A$ and,
through the restriction, over $B$, and the two computations agree on which products vanish in all $69$ cases computed both ways.

For integers $n$ and $s$ we write $(n,s)$ for the group $E_2^{s,n+s}(M)$, of
stem $n$ and filtration $s$, and also for its generator when it is one-dimensional. For the corresponding groups of the
sphere $S$ and of $V(1)$ we write $(n,s)_S$ and $(n,s)_{V(1)}$.

In $E_2$ of the sphere, let $h_0\in(3,1)_S$, $h_1\in(11,1)_S$, $b_0\in(10,2)_S$ and $b_1\in(34,2)_S$ be the generators
of these groups, which are one-dimensional by the description of $\Ext^1$ and $\Ext^2$ at odd primes~\cite[Theorem~3.4.2,
p.~86]{Ravenel} (we use the odd-primary statement, although its heading reads $p=2$~\cite[p.~86]{Ravenel}) and a count of internal degrees. The classes $h_0$ and $b_0$ are permanent cycles and detect $\alpha_1$ and $\beta_1$ up to sign. Indeed, for $p=3$ the
group $\Ext_A^{s,t}(\F_3,\F_3)$ vanishes for $0<t-s<4s-2$~\cite[Corollary~1, p.~972]{LiuleviciusZeroes}, \cite[Theorem~3.4.5(b), p.~87]{Ravenel}, so $E_2$ of the
sphere is zero in stem $2$ for $s\geq2$ and in stem $9$ for $s\geq4$; hence no differential leaves $h_0$ or $b_0$. No
differential reaches them, since its source would have filtration at most $0$, and in filtration $0$ the group $E_2$ of
the sphere is concentrated in stem $0$. So $h_0$ and $b_0$ are nonzero in $E_\infty$. The $3$-primary components of
$\pi^s_3$ and $\pi^s_{10}$ have order three and are generated by $\alpha_1$ and $\beta_1$ (Section~\ref{subsec:ball}),
so by convergence~\cite[Theorem~2.1.1(b), pp.~41--42]{Ravenel}, applied to the sphere before localisation, the groups
$E_\infty$ in stems $3$ and $10$, which are subquotients of a filtration of these groups of order three, are spanned
by $h_0$ and $b_0$, which therefore detect $\pm\alpha_1$ and $\pm\beta_1$. The group $(61,6)_S$ is
one-dimensional (Appendix~\ref{app:comp}); let $z$ be a generator. The class $z$ supports a differential $d_6(z)=\pm b_0^6$
(Lemma~\ref{lem:sphere}), which Behrens and Pemmaraju state for the class they call $h_0b_0v_2^3$, a name matching the class $h_0b_0v_2^3$
of $(61,6)_{V(1)}$~\cite[proof of Lemma~8.4, p.~27]{BP}. In $E_2(V(1))=\Ext_B(\F_3,\F_3)$ let $v_2\in(16,1)_{V(1)}$ be the class of $[\tau_2]$; the groups $(11,1)_{V(1)}$,
$(31,5)_{V(1)}$ and $(32,2)_{V(1)}$ are one-dimensional, spanned by $h_1$, $h_1b_0^2$ and $v_2^2$ in the notation
of Behrens and Pemmaraju~\cite[Section~3, pp.~11--16]{BP}. Here $h_1$ and $b_0$ are the images
of the sphere classes of the same names under the restriction $\Ext_A(\F_3,\F_3)\to\Ext_B(\F_3,\F_3)$, so products with
them are products with classes of the sphere. We choose the signs of the sphere classes $h_1$ and $b_0$ so that these
images are the classes of Behrens and Pemmaraju~\cite{BP}, which are normalised so that their representatives in the lambda algebra have
leading coefficient $+1$~\cite[p.~4 and the table on p.~15]{BP}. We choose the signs of $h_0$ and $b_1$, which Section~\ref{sec:vanishing}
uses as classes of the sphere, in the same way. The class $h_0$ is represented by the primitive $\xi_1$ in the cobar complexes of both
$A_*$ and $B_*$, so its restriction is nonzero. The restriction of $b_1$ is nonzero, since its products with the
generators of $(110,8)$ and $(109,11)$, computed over $A$, are nonzero (Appendix~\ref{app:comp}). As $(3,1)_{V(1)}$ and
$(34,2)_{V(1)}$ are one-dimensional, the restrictions are unit multiples of the classes $h_0$ and $b_1$
of Behrens and Pemmaraju~\cite[Figure~3.3, p.~14]{BP}.

\subsection{The class in degree $48$}\label{subsec:cell48}
We now show that, in filtrations $s$ with $16s>n-24$ in stem $n$ (Proposition~\ref{prop:compare}), $E_2(M)$ is a
shifted copy of $E_2(V(1))$, the copy carried by the class $\theta y$ of $H^*\Lone$ in degree $48$
(compare Lemma~\ref{lem:Lbottom}). Let $N=H^*\Lone$. It has a basis $\theta y^j$ ($j$ odd, degree $46+2j$) and $\theta uy^j$ ($j$ even,
degree $47+2j$), where $H^*(B\Z/3)=E(u)\otimes\F_3[y]$ with $|u|=1$, $|y|=2$ and $\beta u=y$ for the Bockstein $\beta=Q_0$, and $\theta$ is
the Thom class of the complex bundle $23\bar\rho_1$. The total reduced power $\mathcal P=\sum_{i\geq0}P^i$ is given by
$\mathcal P(\theta)=\theta(1+y^2)^{23}$ and $\mathcal P(y)=y+y^3$, that is, for $\varepsilon\in\{0,1\}$ (the formulas displayed
before Lemma~\ref{lem:range}, as $\sum_a\binom{23}{a}\binom{j}{i-a}=\binom{23+j}{i}$),
\begin{equation}\label{eq:Pi}
 P^i(\theta u^\varepsilon y^j)=\sum_{a=0}^{i}\binom{23}{a}\binom{j}{i-a}\,\theta u^\varepsilon y^{j+2i}.
\end{equation}

\begin{lemma}\label{lem:Bmodule}
Let $B\subset A$ be the sub-Hopf algebra of Section~\ref{subsec:adams-notation}, which contains the reduced powers $P^i$
and the Milnor primitives $Q_k$ for $k\geq2$ but not $Q_0$ or $Q_1$, and let $N=H^*\Lone$ with the basis above. As a module
over $B$, $N$ has the following structure.
\begin{enumerate}
\item The Milnor primitives $Q_k$, $k\geq2$, act by $Q_k(\theta uy^j)=\theta y^{j+3^k}$ and $Q_k(\theta y^j)=0$.
\item $P^1(\theta u^\varepsilon y^j)=(j+2)\,\theta u^\varepsilon y^{j+2}$.
\item The span $N'$ of all basis elements other than $\theta y$ is a $B$-submodule, and $N/N'\cong\Sigma^{48}\F_3$.
\item The module $N'$ has a filtration by $B$-submodules whose subquotients are the modules $\Sigma^bD$, $b\in\{47+12m,52+12m:
m\geq0\}$, where $D$ has basis $e_0,e_4,e_8$ in degrees $0,4,8$, with $P^1e_0=e_4$, $P^1e_4=e_8$, hence $P^2e_0=-e_8$
(since $P^1P^1=2P^2$), and every other element of positive degree in the Milnor basis acting by zero.
\end{enumerate}
\end{lemma}

\begin{proof}
We first prove (1). The $Q_k$ are primitive, hence derivations~\cite[Lemma~9 and the remark after it, p.~166]{MilnorSteenrod},
and $Q_k(u)=y^{3^k}$ and $Q_k(y)=0$, by the coaction on the cohomology of the lens spaces $S^{2n+1}/(\Z/3)$, $n$
large~\cite[Lemma~6, p.~159]{MilnorSteenrod}, as $Q_k$ is dual to $\tau_k$ and acts by duality~\cite[pp.~156 and~163]{MilnorSteenrod}.
Hence $Q_k(uy^m)=y^{m+3^k}$ and $Q_k(y^m)=0$. The map $s^*$ induced by the zero section is injective on the cohomology of
the Thom spectrum, commutes with $Q_k$, and sends $\theta u^\varepsilon y^j$ to $\pm u^\varepsilon y^{23+j}$ (Section~\ref{subsec:goodwillie},
before Lemma~\ref{lem:range}); this gives (1).
Statement (2) is~\eqref{eq:Pi} with $i=1$, since $\binom{23}{1}\equiv2$.

For (3), the only operation of degree $1$ is $\beta=Q_0$, which
is not in $B$, and no basis element other than $\theta u$ has degree $47$. Hence nothing in $N'$ maps to $\theta y$, and
$N'$ is a submodule.

For (4), we first group the basis of $N'$ into chains. By (2), $P^1$ maps $\theta u^\varepsilon y^j$ isomorphically to $\theta u^\varepsilon y^{j+2}$
unless $j\equiv1\pmod 3$. Hence the basis elements of $N'$ fall into chains $\{j,j+2,j+4\}$ joined by $P^1$, namely
$j\equiv0\pmod6$ for $\varepsilon=1$ (bottom degree $47+12m$) and $j\equiv3\pmod6$ for $\varepsilon=0$ (bottom degree
$52+12m$); the element $\theta y$ ($j=1$) is the only one left over. Let $N'_{\geq b}$ be the span of the chains with bottom
degree at least $b$. An operation from a chain with bottom degree at least $b$ into a chain with smaller bottom degree would
raise the degree by less than $8$. By degree, such an operation would be $P^1$, which preserves chains, or an odd-degree operation, and
every element of odd degree in $B$ has degree at least $17$, the degree of $Q_2$. Hence the $N'_{\geq b}$ are submodules. Within one
chain the only operations between its elements are $P^1$ and $P^2$, and after rescaling the basis the chain is $\Sigma^bD$.
\end{proof}

\begin{lemma}\label{lem:Dvanish}
Let $D$ be the $B$-module of Lemma~\ref{lem:Bmodule}(4). Then $\Ext_B^{s,t}(D,\F_3)=0$ whenever $16s>t-s+6$.
\end{lemma}

\begin{proof}
The dual of $D$ is the subcomodule of $B_*$ spanned by $1,\xi_1,\xi_1^2$. We give $A_*$ the May filtration
of~\cite[Theorem~3.2.5, p.~70]{Ravenel}, and we give $B_*$ and this subcomodule the induced filtrations. The associated graded Hopf
algebra $E^0B_*$ is primitively generated, the tensor product of the truncated polynomial algebras $T(\xi_{i,j})$ of
height $3$, $i\geq1$, $j\geq0$, with the exterior algebra on the $\tau_k$, $k\geq2$. So $E^0B_*=T(\xi_{1,0})\otimes R_*$,
where $R_*$ is the tensor product of the other factors, and the associated graded comodule of the dual of $D$ is $T(\xi_{1,0})$, which is
$E^0B_*\,\Box_{R_*}\F_3$. The spectral sequence of a filtered comodule~\cite[Theorem~A1.3.9, p.~317]{Ravenel} and the change
of rings isomorphism~\cite[Corollary~A1.3.13, p.~320]{Ravenel} give a spectral sequence converging to
$\Ext_B(D,\F_3)$ with
\[
 E_1=\Ext_{R_*}(\F_3,\F_3)=E(h_{i,j})\otimes P(b_{i,j})\otimes P(a_k),\qquad (i,j)\neq(1,0),\ k\geq2,
\]
where $h_{i,j}$ has $s=1$ and stem $2(3^i-1)3^j-1$, $b_{i,j}$ has $s=2$ and stem $2(3^i-1)3^{j+1}-2$, and $a_k$ (which corresponds to $\tau_k$) has
$s=1$ and stem $2\cdot3^k-2$. Every polynomial generator $g$ satisfies $16s(g)\leq\operatorname{stem}(g)$, with equality only
for $a_2$. The two exterior generators of smallest stem are $h_{1,1}$ and $h_{2,0}$, of stems $11$ and $15$, and every
product of $m$ distinct exterior generators has stem at least $16m-6$. Hence every monomial in $E_1$ satisfies
$16s\leq(t-s)+6$, and so does $\Ext_B(D,\F_3)$.
\end{proof}

\begin{lemma}\label{lem:vline}
We have $\Ext_B^{s,t}(\F_3,\F_3)=0$ if $t<6s-2$; equivalently, $(n,s)_{V(1)}=0$ if $n<5s-2$.
\end{lemma}

\begin{proof}
This holds already for the $E_1$-term of the May spectral sequence of $\Ext_B(\F_3,\F_3)$, since there the exterior
generator $h_{1,0}$ has $t=6s-2$ and every other generator has $t\geq6s$, so every monomial satisfies $t\geq6s-2$.
\end{proof}

\begin{proposition}\label{prop:compare}
The projection $N\to\Sigma^{48}\F_3$ induces a homomorphism
\[
 \pi^*\colon E_2^{s,t}(\Sigma^{48}V(1))=\Ext_B^{s,t}(\Sigma^{48}\F_3,\F_3)\longrightarrow\Ext_B^{s,t}(N,\F_3)=E_2^{s,t}(M)
\]
of modules over $E_2(V(1))=\Ext_B(\F_3,\F_3)$. In stem $n=t-s$ it is surjective if $16s>n-41$ and an isomorphism if
$16s>n-24$.
\end{proposition}

\begin{proof}
By Lemmas~\ref{lem:Bmodule}(4) and~\ref{lem:Dvanish} and induction over the filtration of $N'$, which in each internal
degree involves finitely many subquotients, $\Ext_B^{s,t}(N',\F_3)=0$ if $16s>(t-s)-47+6=n-41$, since every subquotient
$\Sigma^bD$ has $b\geq47$. The short exact sequence $0\to N'\to N\to\Sigma^{48}\F_3\to0$ gives the exact
sequence~\cite[Chapter~V, Proposition~4.1, p.~85]{CE}, whose proof applies verbatim to graded modules,
\[
 \Ext_B^{s-1,t}(N',\F_3)\to\Ext_B^{s,t}(\Sigma^{48}\F_3,\F_3)\xrightarrow{\ \pi^*\ }\Ext_B^{s,t}(N,\F_3)\to\Ext_B^{s,t}(N',\F_3).
\]
The right-hand group vanishes if $16s>n-41$, and then $\pi^*$ is surjective. The left-hand group has stem $n+1$ and filtration $s-1$, so it vanishes if
$16(s-1)>n+1-41$, that is, if $16s>n-24$, and then $\pi^*$ is also injective. The map $\pi^*$ is induced by a map of modules and is therefore linear over
$\Ext_B(\F_3,\F_3)$.
\end{proof}

\subsection{The groups we use}\label{subsec:data}
We read the $E_2$-term of $V(1)$ in the stems we need from the chart of Behrens and Pemmaraju~\cite[Figure~3.3, p.~14, and
pp.~15--16]{BP}. In that chart a rectangle on a drawn generator $x$ indicates that $b_0^ax\neq0$ for all $a$ in the calculated range, a
convention that Behrens and Pemmaraju~\cite{BP} state for their Figure~3.1 on p.~15 and use in Figure~3.3; a small circle indicates that $v_2^cx\neq0$
for all $c$ in the range, and multiplications by $v_2$ not covered by a circle are drawn as dash-dot lines (p.~16).
Solid lines represent multiplications by $h_0$ and $h_1$, and dotted lines the Massey products $\langle-,h_0,h_0\rangle$,
a secondary operation on Ext that we do not use; these conventions are also stated for Figure~3.1 (p.~15) and used in
Figure~3.3. The chart shows filtrations up to about $5$ in stems below
$56$ and up to about $7$ in stems $56$ to $150$, and we read it only there. Some marks are drawn slightly off the lattice. In stems at most $86$, which contain every mark
we use, there are two: the
generator we place in $(70,3)$ is drawn a quarter below it, so the nearest lattice point is unique, and the rectangle of
the class we place in $(45,3)$ and call $q_{45}$ below is drawn half a stem to the right, halfway between $(45,3)$ and
$(46,3)$. The chart does not label it, but the lines of products that end on it fix it: the solid line from $b_1$ in
$(34,2)$ and the dotted lines from $(38,2)$ and to $(52,4)$ all end at $(45,3)$, and the products they draw change the
bidegree by $(11,1)$ for $h_1$ and by $(7,1)$ for $\langle-,h_0,h_0\rangle$. No reading of a mark uses the computations of
Appendix~\ref{app:comp}. We read the chart as saying that the classes $b_0^av_2^cx$
allowed by the marks span each bidegree. The marks assert that $b_0^ax\neq0$ and $v_2^cx\neq0$, but they do not show that
a mixed product $b_0^av_2^cx$ with $a,c>0$ is nonzero. When a lower bound is needed for a mixed product, we prove it
separately or identify the computation used.
The dimension of every group read below agrees with the computations of Appendix~\ref{app:comp}, which we use
only as a check of the reading, except for the three facts listed at the beginning of this section.

We use the labels of Behrens and Pemmaraju for the generators~\cite[Figure~3.3, p.~14]{BP}, and all bidegrees in the rest of this paragraph and in
Lemma~\ref{lem:V1} are bidegrees of $V(1)$. In stems at most $56$ the drawn generators are $1$ in $(0,0)$, $h_0$ in
$(3,1)$, $g_0$ in $(18,2)$, $h_0g_0=h_1b_0$ in $(21,3)$, $k_0$ in $(26,2)$, $h_0k_0=h_1g_0$ in $(29,3)$, $b_1$ in
$(34,2)$ and $h_0b_1=h_1k_0$ in $(37,3)$, each with a rectangle and a circle; $h_1$ in $(11,1)$, with a circle; a class
in $(45,3)$, which the chart does not label and which we call $q_{45}$, and a class in $(52,4)$, with a rectangle; and $h_2$ in $(35,1)$ and $h_0h_2$ in $(38,2)$, with neither. In
stems $56$ to $86$ the drawn generators lie in the bidegrees
$(57,3)$ ($\eta_1$), $(60,4)$ ($h_0\eta_1$), $(65,4)$, $(68,5)$, $(70,3)$, $(73,4)$, $(75,5)$, $(78,3)$, $(78,6)$, $(81,4)$,
$(83,5)$ and $(86,6)$, with a rectangle and a circle; $(58,2)$ ($g_1$), $(63,2)$ ($v_3h_1$), $(68,4)$ ($h_1\eta_1$) and
$(81,3)$ ($\gamma_2$), with a circle; and $(69,3)$, $(82,2)$ ($k_1$) and $(84,4)$, with neither.
The three relations in these names are stated, with signs, in the cohomology of the polynomial part
$P_*=\F_3[\xi_1,\xi_2,\dots]$~\cite[(3.1), p.~15]{BP}. We use only the first, in the form that $h_1b_0\neq0$, so that $h_1b_0$
spans the one-dimensional group $(21,3)$, and we prove this directly. By the formula for $\Delta\tau_k$~\cite[Theorem~3.1.1(b),
p.~59]{Ravenel}, the ideal of $B_*$ generated by the $\tau_k$, $k\geq2$, is a Hopf ideal with quotient $P_*$, and the composite
of the restriction to $E_2(V(1))$ with the induced algebra map $\Ext_{B_*}(\F_3,\F_3)\to\Ext_{P_*}(\F_3,\F_3)$ is induced by the
projection $A_*\to P_*$ of the proof of Lemma~\ref{lem:sphere}. It sends $h_1$, the class of $[\xi_1^3]$~\cite[Theorem~3.4.2(b),
p.~86]{Ravenel}, to $h_{11}$, and $b_0$ to a unit multiple of $b_{10}$ (proof of Lemma~\ref{lem:sphere}(a)), and
$h_{11}b_{10}\neq0$~\cite[Theorem~4.4.8, p.~131]{Ravenel}, as its internal degree $24$ is less than $52$. Hence $h_1b_0\neq0$.

\begin{lemma}\label{lem:b0periodic}
Multiplication by $b_0$ is an isomorphism $E_2^{s-2,t-12}(V(1))\to E_2^{s,t}(V(1))$ whenever $16s>(t-s)+36$.
\end{lemma}

\begin{proof}
Let $D'\subset D$ be the span of $e_4$ and $e_8$. The map $\Sigma^4D\to D'$ sending the basis to $e_4,e_8,0$ is a surjection
of $B$-modules with kernel $\Sigma^{12}\F_3$. The exact sequences $0\to D'\to D\to\F_3\to0$ and $0\to\Sigma^{12}\F_3\to
\Sigma^4D\to D'\to0$ give connecting homomorphisms
\[
 \Ext_B^{s-2,t}(\Sigma^{12}\F_3,\F_3)\longrightarrow\Ext_B^{s-1,t}(D',\F_3)\longrightarrow\Ext_B^{s,t}(\F_3,\F_3).
\]
The terms adjacent to these two connecting homomorphisms in the two long exact sequences are
\[
 \Ext^{s,t}_B(D,\F_3),\quad \Ext^{s-1,t}_B(D,\F_3),\quad \Ext^{s-2,t}_B(\Sigma^4D,\F_3),\quad \Ext^{s-1,t}_B(\Sigma^4D,\F_3).
\]
By Lemma~\ref{lem:Dvanish} they vanish if $16s>(t-s)+6$, $(t-s)+23$, $(t-s)+36$ and $(t-s)+19$ respectively, so both maps are isomorphisms when $16s>(t-s)+36$. Dually, they are the connecting homomorphisms, in the cobar complex
of $B_*$, which is an exact functor of the coefficients~\cite[(A1.2.11) and Corollary~A1.2.12, p.~313]{Ravenel}, of the
short exact sequences of comodules $0\to\F_3\to D^\#\to D'^\#\to0$ and $0\to D'^\#\to\Sigma^{4}D^\#\to
\Sigma^{12}\F_3\to0$, where $N^\#$ denotes the degreewise dual of a module $N$ of finite type, with $(N^\#)_n$ the
dual of $N^n$ (not the dual with degrees negated used in Section~\ref{subsec:D-xH}), so that $D^\#$ is spanned by classes in degrees $0$, $4$, $8$ and $(\Sigma^4D)^\#=\Sigma^4D^\#$. Let $e\in\Ext_B^{2,12}(\F_3,\F_3)$ be the image under their composite of the class $1$ of
$\Ext_B^{0,12}(\Sigma^{12}\F_3,\F_3)$. The class $e$ is nonzero, since its image under the projection to the quotient Hopf
algebra $C_*=\F_3[\xi_1]/(\xi_1^3)$ of $B_*$ is nonzero; this projection commutes with connecting
homomorphisms~\cite[p.~127]{Hatcher}. Indeed, as a $C_*$-comodule $D^\#$, spanned by $1,\xi_1,\xi_1^2$ (proof of
Lemma~\ref{lem:Dvanish}), is $C_*$ itself, which is extended, so $\Ext^s_{C_*}(\F_3,D^\#)=0$ for
$s>0$~\cite[Lemma~A1.2.8(b), p.~311]{Ravenel} and the first connecting homomorphism is injective in degree two over
$C_*$; and the primitives of $\Sigma^{4}D^\#$ lie in degree $4$, that of its bottom class, whereas $\Sigma^{4}D^\#\to
\Sigma^{12}\F_3$ is nonzero only on its top class, in degree $12$, so the second connecting homomorphism is injective on
$1$. As
$\Ext_B^{2,12}(\F_3,\F_3)=(10,2)_{V(1)}$ is spanned by $b_0$ (in the chart above, only $b_0\cdot1$ reaches $(10,2)$), $e$
is a unit multiple of $b_0$. Every class of $\Ext_B(\Sigma^{12}\F_3,\F_3)$ is the Koszul cup product $1\smile y$ with a
class $y$ of $E_2(V(1))$, and the rule $(\delta x)\smile y=\delta(x\smile y)$ (proof of Lemma~\ref{lem:D-signs}) shows
that the composite sends $1\smile y$ to $e\smile y$, which is, up to sign, the product of $y$ with $e$
(Section~\ref{subsec:adams-notation}). So the composite is a unit multiple of multiplication by $b_0$, up to sign.
\end{proof}

\begin{lemma}\label{lem:V1}
In $E_2(V(1))$ the groups in the bidegrees of $V(1)$
\begin{gather*}
 (11,2),\ (16,2),\ (16,3),\ (25,3),\ (31,3),\ (31,4),\ (32,3),\ (32,4),\\
 (32,5),\ (33,3),\ (35,4),\ (46,4),\ (46,5),\ (56,5),\ (65,5),\ (65,6),\ (66,6)
\end{gather*}
are zero, as are $(34,s)_{V(1)}$ and $(35,s)_{V(1)}$ for $s\geq4$. The following groups are one-dimensional, spanned by
the classes shown:
\[
\begin{array}{llll}
 (21,3)\colon h_1b_0, & (31,5)\colon h_1b_0^2, & (36,5)\colon b_0^2v_2, & (42,4)\colon b_0v_2^2,\\
 (45,4)\colon h_0k_0v_2, & (45,5)\colon h_0b_0v_2^2, & (46,6)\colon b_0^2k_0, & (55,5)\colon b_0q_{45}.
\end{array}
\]
The groups $(76,6)$, $(76,7)$ and $(86,7)$ are at most one-dimensional, spanned by $b_0v_2^2b_1$, $b_0v_2^3g_0$ and
$b_0v_2h_0\eta_1$, respectively.
Finally, $(144,9)_{V(1)}$ is two-dimensional, spanned by $v_2^9$ and $b_0v_2^4x_{70}$, where $x_{70}$ is the generator in
$(70,3)_{V(1)}$.
\end{lemma}

\begin{proof}
A class $b_0^av_2^cx$ lies in bidegree $(n_x+10a+16c,\,s_x+2a+c)$ if $x$ lies in $(n_x,s_x)$. For each listed bidegree we
check from the list of generators above which triples $(x,a,c)$ land there, using the marks to decide which values of $a$
and $c$ are allowed. Since $b_0$ and $v_2$ change the bidegree by $(10,2)$ and $(16,1)$, a generator $x$ reaches $(n,s)$ only if
$n-n_x=10a+16c$ and $s-s_x=2a+c$ with $a,c\geq0$, and these two equations have at most one solution. For example, $(76,6)$ is reached only by $b_1$ with $(a,c)=(1,2)$, $(76,7)$ only by $g_0$ with $(a,c)=(1,3)$, and
$(86,7)$ only by $h_0\eta_1$ with $(a,c)=(1,1)$; no generator reaches $(65,5)$, $(65,6)$ or $(66,6)$. For $(76,6)$, $(76,7)$
and $(86,7)$ this gives the stated spanning classes, which are mixed products; we do not show that they are nonzero.

The classes named in the table are nonzero, and so span their one-dimensional groups. The class $h_1b_0$ is nonzero, as shown after the
list of generators, and so is a unit multiple of the drawn generator in $(21,3)$, and $h_1b_0^2$, $h_0k_0v_2$, $b_0^2k_0$ and $b_0q_{45}$ are multiples of drawn generators by powers of $b_0$
alone or of $v_2$ alone, which are nonzero by the marks; $h_1b_0^2\neq0$ is also proved in Lemma~\ref{lem:bp6low}. For
the three mixed products we use the maps $Q$ and $T$ of Section~\ref{subsec:D-pairing}. They are induced by maps of
spectra, so they commute up to sign with the action of the sphere (Lemma~\ref{lem:D-signs}(a),(b)), and $Q(v_2)$ and
$T(v_2^2)$ are unit multiples of $h_1$ and $k_0$ (Lemma~\ref{lem:D-QT}). Hence $Q(b_0^2v_2)$, $T(b_0v_2^2)$ and
$T(h_0b_0v_2^2)$ are unit multiples of $h_1b_0^2$, $b_0k_0$ and $h_0b_0k_0$, which are nonzero by the rectangles on
$h_1b_0$, $k_0$ and $h_0k_0$.

The groups $(46,6)$, and $(34,s)$ and $(35,s)$ for $s\geq6$, lie above the filtrations drawn in stems below $56$, and
we reduce them to drawn ones. Since
$16\cdot6>46+36$, Lemma~\ref{lem:b0periodic} shows that multiplication by $b_0$ is an isomorphism $(36,4)\to(46,6)$. The
group $(36,4)$ is reached only by $x=k_0$ with $(a,c)=(1,0)$, so it is spanned by $b_0k_0$, and $(46,6)$ is spanned by
$b_0^2k_0$. No generator reaches $(34,s)$ or $(35,s)$ for $s=4,5$. For $s=6,7$, since $16s>35+36$,
Lemma~\ref{lem:b0periodic} gives isomorphisms from $(24,s-2)$ and $(25,s-2)$, which no generator reaches. For $s\geq8$
the groups $(34,s)$ and $(35,s)$ vanish by Lemma~\ref{lem:vline}, since $35<5s-2$.

The group $(144,9)$ lies above the filtrations drawn in the
chart, so we do not read it there. Both programs of Appendix~\ref{app:comp} find that this group is two-dimensional. The
first program also computes the products $v_2^9$ and $b_0v_2^4x_{70}$ in $\Ext_B(\F_3,\F_3)$, by successive multiplication
by $v_2$ and $b_0$ in both orders, and finds that they are linearly independent, so they form a basis. In particular both classes are nonzero; for $v_2^9$, a class that Behrens and Pemmaraju also
use~\cite[Section~9, p.~32]{BP}, this is also proved in Lemma~\ref{lem:D-k2}. The chart does not show this filtration
in stem $144$, so the claim that the two classes span $(144,9)$ rests on the computed dimension and products.
\end{proof}

We write $\iota_{48}=\pi^*(1)\in(48,0)$, and for a class $\bar x$ of $E_2(V(1))$ we write $\bar x\iota_{48}=\pi^*(\bar x)$
(Proposition~\ref{prop:compare}). In the following names the subscript is the stem. Let
\[
 w_{59}=h_1\iota_{48},\quad y_{80}=v_2^2\iota_{48},\quad w_{83}=h_0v_2^2\iota_{48},\quad u_{110}=b_0^2k_0v_2\iota_{48},\quad
 x_{109}=b_0^5w_{59},\quad y_{110}=b_0^3y_{80}.
\]

\begin{proposition}\label{prop:data}
The following hold in $E_2(M)$, $M=V(1)\wedge\Lone$, for the classes defined above.
\begin{enumerate}
\item[(F1)] $(79,4)=(80,3)=0$, and $b_0^2w_{59}\neq0$.
\item[(F2)] $(109,9)=(109,10)=(109,12)=0$ and $(110,9)=0$; $(109,11)$ is spanned by $x_{109}\neq0$, and $y_{110}\neq0$.
\item[(F3)] For $s\geq9$, $(144,s)$ is at most one-dimensional for $s=9,11$, one-dimensional for $s=10,16,17$ and zero
otherwise. The group $(144,10)$ is
spanned by $b_1y_{110}$, $(144,16)$ by $b_0^6\cdot b_0k_0\iota_{48}$, and $(144,17)$ by $b_0^6\cdot b_0^2v_2\iota_{48}$.
\item[(F4)] $(143,11)=(143,12)=0$, and $(143,13)$, $(143,14)$, $(143,15)$ are one-dimensional, spanned by
$T_{13}=b_1x_{109}$, $T_{14}=h_0b_0^3u_{110}$ and $T_{15}=b_0^6w_{83}$.
\item[(F5)] $(82,s)=0$ for $s\geq4$, and $(83,s)=0$ for $s\geq6$.
\item[(F6)] $z\,w_{83}=0$, where $z\in(61,6)_S$ is the class of Section~\ref{subsec:adams-notation}.
\end{enumerate}
\end{proposition}

\begin{proof}
All the bidegrees in (F1)--(F5) satisfy $16s>n-41$, and those asserted to be nonzero or at most one-dimensional satisfy
$16s>n-24$, so by
Proposition~\ref{prop:compare} each group $(n,s)$ is a quotient of $(n-48,s)_{V(1)}$, isomorphic to it for the latter bidegrees,
and $\pi^*$ is linear over $E_2(V(1))$; in particular $b_0$ and $b_1$ act on $\bar x\iota_{48}$ through $\bar x$. It
remains to compute the groups $(n-48,s)_{V(1)}$. Lemma~\ref{lem:V1} gives some of them directly, namely the groups $(31,4)_{V(1)}$,
$(32,3)_{V(1)}$ and $(31,5)_{V(1)}=\langle h_1b_0^2\rangle$ for (F1), and $(34,s)_{V(1)}$, $(35,s)_{V(1)}$ for (F5). For
the others, Lemma~\ref{lem:b0periodic} gives isomorphisms, by powers of $b_0$, down to a bidegree covered by
Lemma~\ref{lem:V1}; in the following table all bidegrees are those of $V(1)$:
\[
\begin{array}{ll}
 (61,s)\cong(31,s-6)\ (s=9,10), & (61,11)\cong(21,3),\quad (61,12)\cong(11,2),\\
 (62,8)\cong(42,4),\quad (62,9)\cong(32,3), & (96,9)\cong(86,7),\quad (96,10)\cong(76,6),\\
 (96,11)\cong(76,7),\quad (96,12)\cong(66,6), & (96,13)\cong(56,5),\quad (96,s)\cong(46,s-10)\ (s=14,15,16),\\
 (96,17)\cong(36,5),\quad (96,18)\cong(16,2), & (96,19)\cong(16,3),\quad (95,11)\cong(65,5),\\
 (95,12)\cong(65,6),\quad (95,13)\cong(55,5), & (95,14)\cong(45,4),\quad (95,15)\cong(45,5),
\end{array}
\]
and $(96,s)_{V(1)}=0$ for $s\geq20$ by Lemma~\ref{lem:vline}. Tracing the generators through these isomorphisms gives the stated spanning classes, which are
$b_0^4\cdot h_1b_0=b_0^5h_1$ in $(61,11)$, $b_0^2\cdot b_0v_2^2=b_0^3v_2^2$ in $(62,8)$,
$b_0^5\cdot b_0^2k_0=b_0^6\cdot b_0k_0$ in $(96,16)$,
$b_0^6\cdot b_0^2v_2=b_0^8v_2$ in $(96,17)$, $b_0^4\cdot b_0q_{45}=b_0^5q_{45}$ in $(95,13)$,
$b_0^5\cdot h_0k_0v_2=h_0b_0^3\cdot b_0^2k_0v_2$ in $(95,14)$, and $b_0^5\cdot h_0b_0v_2^2=b_0^6\cdot h_0v_2^2$ in $(95,15)$, all bidegrees being those of $V(1)$. The chart's $h_1$-line from $b_1$ identifies $q_{45}$ with $\pm h_1b_1$, but we do not use this;
for (F4) we use instead that $(95,13)$ is one-dimensional and that $T_{13}=b_1x_{109}$ is nonzero, which both programs
compute (Appendix~\ref{app:comp}). For $(96,9)$, $(96,10)$ and $(96,11)$, the table above and Lemma~\ref{lem:V1}, applied to $(86,7)$, $(76,6)$ and
$(76,7)$, give only that these groups are at most one-dimensional. The
group $(144,10)$ is spanned by $b_1y_{110}$, since this product is nonzero, which both programs compute
(Appendix~\ref{app:comp}); this is the third of the computational facts listed at the beginning of this section. The
proof of Theorem~\ref{thm:desusp} in Section~\ref{sec:vanishing} uses only that $(144,9)$ and $(144,11)$ are at most
one-dimensional. The classes $b_0^2w_{59}$, $x_{109}$ and $y_{110}$ in (F1) and (F2) are nonzero by the table and
Lemma~\ref{lem:V1}, as they correspond to $h_1b_0^2$, $b_0^4\cdot h_1b_0$ and $b_0^2\cdot b_0v_2^2$; both programs
confirm this (Appendix~\ref{app:comp}).

For (F6), the image of $z$ under the restriction lies in $(61,6)_{V(1)}$, and in the chart only $h_0$ reaches this
bidegree, with $(a,c)=(1,3)$; so $(61,6)_{V(1)}$ is spanned by the mixed product $h_0b_0v_2^3$, which the marks do not
show to be nonzero, and the image of $z$ is a multiple of $h_0b_0v_2^3$, possibly zero. As $\pi^*$ is linear over
$E_2(V(1))$ and $w_{83}=\pi^*(h_0v_2^2)$, the product $z\,w_{83}$ is therefore a multiple of
$\pi^*(h_0b_0v_2^3\cdot h_0v_2^2)$. The algebra $\Ext_B(\F_3,\F_3)$ is graded commutative~\cite[Corollary~A1.2.14,
p.~314]{Ravenel}, so $h_0b_0v_2^3\cdot h_0v_2^2=\pm h_0^2b_0v_2^5$, which is zero because $h_0^2=0$. Indeed, $\xi_1$ is primitive, so $[\xi_1]$ is a cocycle, nonzero since there are no cochains of length $0$ in internal degree $4$; as $(3,1)_S$ is one-dimensional, $h_0$ is a unit multiple of its class. Moreover $d[\xi_1^2]=\pm2[\xi_1|\xi_1]$, so $[\xi_1|\xi_1]$ is a boundary, and the product with a class of the sphere is concatenation of cobar words up to sign (Section~\ref{subsec:adams-notation}). Hence $z\,w_{83}=0$. Both programs also compute $z\,w_{83}=0$ (Appendix~\ref{app:comp}).
\end{proof}

We write $c_9$, $c_{10}$ and $c_{11}$ for spanning classes of $(144,9)$, $(144,10)$ and $(144,11)$, which (F3) shows to be
at most one-dimensional; by (F3) we may take $c_{10}=b_1y_{110}$, which is nonzero.

The proof of Theorem~\ref{thm:AF} uses one further fact, about the unstable Adams $E_2$-term of $S^{23}$. Recall that an
$A$-module $E$ is \emph{unstable} if $\beta^\varepsilon P^ix=0$ whenever $2i+\varepsilon>|x|$, for $x\in E$, $i\geq0$ and
$\varepsilon\in\{0,1\}$; the cohomology of a space is unstable, and the unstable modules form an abelian category
$\mathcal U$. Let $m$ be odd, so that $H^*S^m=U(N_m)$, the exterior algebra on one class of degree $m$, where
$N_m=\Sigma^m\F_3$ is $\F_3$ in degree $m$. For a finite complex $W$ we call $\Ext_{\mathcal U}^s(\Sigma^m\F_3,\Sigma^t\tilde
H^*W)$, computed in $\mathcal U$ instead of in all $A$-modules, the \emph{unstable Adams $E_2$-term} of $S^m$ for maps out
of $\Sigma^{t-s}W$. Thompson~\cite[Definition~2.15, p.~541, proof of Proposition~2.24, p.~543, and (2.35), p.~547]{Tho} uses it as the $E_2$-term of a spectral sequence when $W$ is a
sphere. We use no spectral sequence for general $W$: we use these groups only as the $E_2$-terms of
Section~\ref{sec:towers} of the Massey--Peterson towers of Appendix~\ref{app:res}, and only in the following range.
Let $P_*\to N_m$ be a free unstable resolution as there, so that the fibres of the tower are the spaces
$K(\omega^sP_s)$, where $\omega$ is the algebraic loop functor, and let $W$ be a finite complex which is a suspension. As
$\omega^i F$ is the maximal unstable quotient of $\Sigma^{-i}F$~\cite[p.~69]{HM}, maps of unstable modules $\omega^iF\to E$
correspond to $A$-linear maps $\Sigma^{-i}F\to E$, that is, to maps $F\to\Sigma^iE$ of unstable modules. With the
representability $[X,K(F)]\cong\operatorname{Hom}_{\mathcal U}(F,H^*X)$~\cite[p.~72]{HM}, which also describes based maps,
as $K(\omega^sP_s)$ is simply connected~\cite[Proposition~4A.2, p.~422]{Hatcher}, this gives, for $i\geq0$,
\[
 [\Sigma^iW,K(\omega^sP_s)]\cong\operatorname{Hom}_{\mathcal U}(\omega^sP_s,\Sigma^i\tilde H^*W)
 \cong\operatorname{Hom}_{\mathcal U}(P_s,\Sigma^{s+i}\tilde H^*W).
\]
For $t-s\geq1$ the group $E_1^{s,t}$ of maps out of $\Sigma^{t-s}W$, the target $E_1^{s+1,t}$ of its $d_1$, of maps out of $\Sigma^{t-s-1}W$, and, when $s>0$, the source $E_1^{s-1,t}$ of the incoming $d_1$ are all of this form (for $s=0$ there is no incoming $d_1$), with $s+i=t$. As the
composite of the fibre inclusion with the next classifying map is $K(\omega^s\partial_s)$~\cite[(3.3), p.~79]{HM}, $d_1$ is
induced by the differential $\partial$ of $P_*$, up to a sign that changes neither kernels nor images
(Section~\ref{sec:towers} and Appendix~\ref{app:res}), so $E_2^{s,t}=\Ext^s_{\mathcal U}(\Sigma^m\F_3,\Sigma^t\tilde H^*W)$ in this range. For $t=s$
the outgoing $d_1$ is defined only through a desuspension $W=\Sigma W'$, with target $[W',K(\omega^{s+1}P_{s+1})]$
(Section~\ref{sec:towers}), which the same isomorphisms identify with $\operatorname{Hom}_{\mathcal U}(P_{s+1},\Sigma^s\tilde
H^*W)$, as $\tilde H^*W=\Sigma\tilde H^*W'$. We use this edge, and the exact couple of Section~\ref{sec:towers}, only
in Lemma~\ref{lem:stab}, where $W'=\Sigma^{76}V(1)$ and these groups vanish. The fact (D) below concerns $W=K=\Sigma^{160}V(1)$,
the complex of Section~\ref{sec:obstruction} used in Theorem~\ref{thm:AF}, with $s=9$ and $t=10$, so that $t-s=1$ and $\Sigma^t\tilde H^*W=\Sigma^{170}H^*V(1)$.
Forgetting instability gives the
\emph{suspension homomorphism} to the stable $E_2$-term $\Ext_A^s(\Sigma^m\F_3,\Sigma^t\tilde H^*W)$.

\begin{proposition}\label{prop:D}
For maps $\Sigma^{161}V(1)\to S^{23}$ in filtration $9$, the suspension homomorphism
\[
 \Ext_{\mathcal U}^{9}\bigl(\Sigma^{23}\F_3,\Sigma^{170}H^*V(1)\bigr)\longrightarrow\Ext_A^{9}\bigl(\Sigma^{23}\F_3,\Sigma^{170}H^*V(1)\bigr)
\]
from the unstable Adams $E_2$-term of $S^{23}$ to the stable one is surjective.
\end{proposition}

We refer to this statement as (D). Its proof uses the following observation about unstable modules.

\begin{lemma}\label{lem:window}
Let $E$ be a module over $A$ concentrated in degrees $[d,d+l]$ with $2d\geq l+2$. Then $E$ is unstable.
\end{lemma}

\begin{proof}
At the prime $3$ the operation $\beta^\varepsilon P^i$ raises degree by $4i+\varepsilon$. Suppose that
$\beta^\varepsilon P^ix\neq0$ for some $x\in E$, $i\geq1$ and $\varepsilon\in\{0,1\}$. Both $x$ and $\beta^\varepsilon P^ix$ lie
in degrees $[d,d+l]$, so $4i\leq l$. By the hypothesis $2d\geq l+2$, it follows that $2i+\varepsilon\leq l/2+1\leq d\leq|x|$.
For $i=0$ the condition $2i+\varepsilon>|x|$ would force $|x|=0$, which does not occur, since $2d\geq l+2$ gives
$d\geq1$. Hence every nonzero $\beta^\varepsilon P^ix$ satisfies $2i+\varepsilon\leq|x|$, and $E$ is unstable.
\end{proof}

\begin{proof}[Proof of Proposition~\ref{prop:D}]
The unstable $E_2$-term is $\Ext_{\mathcal U}^{s}\bigl(\Sigma^{23}\F_3,\Sigma^{t}H^*V(1)\bigr)$, the Ext group over unstable
modules (see the paragraph before Proposition~\ref{prop:D}), and the suspension homomorphism is the forgetful map to $\Ext_A$; here $t-s=161$ and
$s=9$. As a module over $A$, $H^*V(1)=A\otimes_B\F_3$ is induced from $B$ (Section~\ref{subsec:adams-notation}), and since $V(1)$ is self-dual it is also
coinduced, $H^*V(1)\cong\Sigma^6\operatorname{Hom}_B(A,\F_3)$, the dual of $A\otimes_B\F_3$, with evaluation corresponding to
the projection $p\colon H^*V(1)\to\Sigma^6\F_3$ onto the top class. Since $A$ is free as a left
$B$-module~\cite[Theorem~4.4, p.~228]{MilnorMoore}, and hence, using the conjugation, as a right $B$-module, the Eckmann--Shapiro lemma~\cite[Chapter~VI, Proposition~4.1.4, p.~118]{CE}, whose proof applies verbatim to
graded modules, shows that composition with $p$ is an isomorphism
\[
 \Ext_A^{9}\bigl(\Sigma^{23}\F_3,\Sigma^{170}H^*V(1)\bigr)\cong\Ext_B^{9}\bigl(\Sigma^{23}\F_3,\Sigma^{176}\F_3\bigr)
 =E_2^{9,153}(V(1)),
\]
whose inverse sends the class of a $B$-module extension $\mathcal E$ to the pull-back of $\operatorname{Hom}_B(A,\mathcal E)$
along the inclusion $[\nu]\colon\Sigma^{23}\F_3\to\Sigma^{17}H^*V(1)$ of the top class. This inclusion is $\nu^*$ for the
projection $\nu\colon\Sigma^{17}V(1)\to S^{23}$ onto the top cell, which is a map of spaces (Section~\ref{sec:obstruction}),
so $[\nu]$ is a map of unstable modules.
By Lemma~\ref{lem:V1}, $E_2^{9,153}(V(1))=(144,9)_{V(1)}$ is spanned by $v_2^9$ and $b_0v_2^4x_{70}$. It suffices to lift
these two classes.

Each of these classes is a Yoneda product $e_1\cdots e_m$ of classes $e_j\in\Ext_B^{s_j}(\F_3,\Sigma^{t_j}\F_3)$, which we order as
$v_2,\dots,v_2$ (nine factors, $t_j=17$), respectively $v_2,v_2,v_2,v_2,b_0,x_{70}$ ($t_j=17,17,17,17,12,73$). A class
in $\Ext_B^{s_j}(\F_3,\Sigma^{t_j}\F_3)$ is represented by an exact sequence of $B$-modules concentrated in degrees
$[0,t_j]$, obtained from a minimal resolution truncated above degree $t_j$. Indeed, a cocycle of internal degree $t_j$ on
the $s_j$-th term of the resolution factors through the $s_j$-th syzygy; pushing the initial segment of the resolution out
along the resulting map to $\Sigma^{t_j}\F_3$ gives an extension representing the class, and dividing each of its terms
by its part in degrees above $t_j$, a subcomplex that is exact since exactness holds degreewise, gives an exact sequence
with the same end terms, to which the pushout maps by a map of extensions, so the two extensions are equivalent. Applying $\operatorname{Hom}_B(A,-)$ and the
suspension $\Sigma^{a_j}$, where $a_j=23+t_1+\dots+t_{j-1}$, gives an exact sequence of $A$-modules concentrated in degrees
$[a_j-6,a_j+t_j]$. Since $a_1-6=17$ and $t_1=17$, and $a_j$ grows with $j$ while $t_j\leq17$ until the last factor $x_{70}$ of the second product, for
which $a_6-6=97$ and $t_6=73$, Lemma~\ref{lem:window} shows that every module in these sequences is unstable. Splicing
these sequences and pulling back along $[\nu]$ gives an extension of unstable modules, that is, a class of $\Ext_{\mathcal U}^9$
whose image in $\Ext_A^9$ corresponds to $e_1\cdots e_m$ under the isomorphism above.
\end{proof}

\subsection{The sphere and $V(1)$}\label{subsec:sphere-V1}

\begin{lemma}\label{lem:sphere}
In the Adams spectral sequence of the sphere spectrum $S$, the classes $h_0$ and $b_0$ are permanent cycles, $b_1$ survives
to $E_5$ with $d_5(b_1)=\pm h_0b_0^3$, and the class $z\in(61,6)_S$ of Section~\ref{subsec:adams-notation} survives to $E_6$ with
$d_6(z)=\pm b_0^6$.
\end{lemma}

\begin{proof}
The classes $h_0$ and $b_0$ are permanent cycles detecting $\alpha_1$ and $\beta_1$
(Section~\ref{subsec:adams-notation}); for $b_0$ see also~\cite[Theorem~3.4.4(c), p.~87]{Ravenel}.

For $b_1$ we use the relation $\alpha_1\beta_1^3=0$ in $\pi^s_{33}$, which Toda proves~\cite[Corollary, p.~839]{Toda67}.
Toda observes that in the Adams spectral sequence this relation means that $b_1$ cancels
$h_0b_0^3$~\cite[the sentence after the Corollary, p.~839]{Toda67}, and Behrens and Pemmaraju state the resulting
differential~\cite[proof of Lemma~8.4, p.~27]{BP}. We now derive the differential from the relation. Let $a_0\in(0,1)_S$
be the class that detects $3\in\pi_0S$, and let $h_2$ be the generator of $(35,1)_S$~\cite[Theorem~3.4.2,
p.~86]{Ravenel}. We use four facts about $E_2$ of the sphere.
\begin{enumerate}
\item[(a)] The class $h_0b_0^3\in(33,7)_S$ is nonzero. Indeed, let $P_*=\F_3[\xi_1,\xi_2,\dots]$ be the quotient Hopf
algebra of $A_*$ by the ideal generated by the $\tau_i$. The projection $A_*\to P_*$ induces a ring homomorphism
$\Ext_{A_*}(\F_3,\F_3)\to\Ext_{P_*}(\F_3,\F_3)$, which sends $h_0$, the class of $[\xi_1]$, to the class $h_{10}$
of~\cite[Theorem~4.4.8, p.~131]{Ravenel}. The cocycle $\sum_{0<i<3}3^{-1}\binom{3}{i}[\xi_1^i|\xi_1^{3-i}]$ represents, up to
sign, the class $b_{10}$, the image under $t_1\mapsto\xi_1$ of the class $b_{1,0}$ of~\cite[Definition~4.3.14, p.~121]{Ravenel}. It is also a cocycle in the cobar
complex of $A_*$, since $\xi_1$ is primitive, and its class there is nonzero, because its image $\pm b_{10}$ is nonzero.
As $(10,2)_S$ is one-dimensional, this class is a unit multiple of $b_0$, so $b_0$ is sent to a unit multiple of
$b_{10}$. Hence $h_0b_0^3$ is sent to a unit multiple of $h_{10}b_{10}^3$, which is nonzero by~\cite[Theorem~4.4.8,
p.~131]{Ravenel}, since its internal degree $40$ is less than $(p^2+p+1)(2p-2)=52$ for $p=3$.
\item[(b)] The groups $(34,0)_S$ and $(34,1)_S$ are zero, and $(34,2)_S$ is spanned by $b_1$, by the description of
$\Ext^1$ and $\Ext^2$ recalled in Section~\ref{subsec:adams-notation} and a count of internal degrees.
\item[(c)] For $3\leq s\leq5$, the group $(34,s)_S$ is one-dimensional and spanned by the Yoneda product $a_0^{s-2}b_1$,
which is nonzero. This is computed by the first program of Appendix~\ref{app:comp} and agrees with Ravenel's chart of the
Adams spectral sequence of the sphere~\cite[Figure~1.2.15, p.~11]{Ravenel}.
\item[(d)] $d_2(h_2)=\pm a_0b_1$~\cite[Theorem~1.2.14, p.~9]{Ravenel}.
\end{enumerate}
Since $a_0$ is a permanent cycle, (d) and the Leibniz rule give $d_2(a_0^kh_2)=\pm a_0^{k+1}b_1$ for $k\geq0$. By (c),
every element of $(34,s)_S$ with $3\leq s\leq5$ is therefore hit by $d_2$, and is zero from $E_3$ on. The class
$h_0b_0^3$ is a product of permanent cycles and therefore supports no outgoing differential. If it were nonzero in $E_\infty$, it would detect
$\pm\alpha_1\beta_1^3$ (Section~\ref{sec:adams}), which is zero; by (a), it is therefore hit by a differential $d_r$ with source in $(34,7-r)_S$ and
$2\leq r\leq7$. For $r=6,7$ the source is zero by (b). For $r=3,4$ the source is $(34,4)_S$ or $(34,3)_S$, which is zero
in $E_3$. For $r=2$ the source $(34,5)_S$ is spanned by $a_0^3b_1=\pm d_2(a_0^2h_2)$, on which $d_2$ vanishes. Hence
$h_0b_0^3$ is nonzero in $E_5$ and is hit by $d_5$, with source in the group of $E_5$ in bidegree $(34,2)$. Since every
differential into bidegree $(34,2)$ starts in a filtration $s\leq0$ of stem $35$, where $E_2$ is zero, this group is a
subgroup of $(34,2)_S$, which is spanned by $b_1$ by (b). The group of $E_5$ in bidegree $(34,2)$ is nonzero, so it is spanned by $b_1$. Thus $b_1$ survives to $E_5$, and
$d_5(b_1)=\pm h_0b_0^3$, since the coefficient is a unit of $\F_3$.

For $z$ we use three facts computed by both programs of Appendix~\ref{app:comp}, namely that the groups $(61,s)_S$ with
$s\leq10$ vanish except $(61,6)_S$, which is one-dimensional, that $(60,12)_S$ is two-dimensional, and that $b_0^6\neq0$ in
$(60,12)_S$, since $b_0^6w_{83}=T_{15}\neq0$ (Proposition~\ref{prop:data}). The ordinary relation $\beta_1^6=0$ is proved in Lemma~\ref{lem:D-low}
of Appendix~\ref{app:bp6repair}, from $\pi_{53}S=\pi_{57}S=0$ and Toda's composition identity.
The class $b_0^6$ is a product of permanent cycles and supports no outgoing differential. Since
$b_0$ detects $\beta_1$, the class $b_0^6$ would detect $\pm\beta_1^6=0$ if it survived to $E_\infty$ (Section~\ref{sec:adams}), so it is hit by a differential $d_r$ with source in $(61,12-r)_S$ and $2\leq r\leq12$. The only
such group that is nonzero is $(61,6)_S$, so $r=6$. Hence nothing hits $b_0^6$ before $E_6$, so $b_0^6\neq0$ in $E_6$.
Moreover, $z$ survives to $E_6$, since otherwise nothing could hit $b_0^6$. In $E_6$ the image of $d_6$ in $(60,12)_S$ is
spanned by $d_6(z)$ and contains $b_0^6\neq0$, so $d_6(z)=\pm b_0^6$. The differential also follows from the one
that Behrens and Pemmaraju state for the class they call $h_0b_0v_2^3$~\cite[proof of Lemma~8.4, p.~27]{BP}. That class supports a
differential, so it is nonzero, and since $(61,6)_S$ is one-dimensional, it is $\pm z$.
\end{proof}

\begin{lemma}\label{lem:BP}
In the Adams spectral sequence of $V(1)$, the class $v_2^2$ survives to $E_3$, and
$d_3(v_2^2)=\lambda h_1b_0^2$ for a fixed $\lambda\in\F_3^\times$.
\end{lemma}

\begin{proof}
The class $v_2^2$ survives to $E_3$, since its $d_2$ lies in $(31,4)_{V(1)}=0$ (Lemma~\ref{lem:V1}), and the
formula for $d_3$ is Lemma~\ref{lem:bp6low}. Its proof uses the actual cofibre pairing of Appendix~\ref{app:bp6repair}
and the unique possible incoming source of the nonzero class $h_1b_0^2$.
We keep the same scalar $\lambda$ when transporting this differential along maps and products.
\end{proof}

\section{The Adams filtration of the obstruction}\label{sec:filtration}

In this section, we prove that the obstruction $o$ of Definition~\ref{def:o} has Adams filtration at least $9$ in the
Adams spectral sequence of $M$ (Theorem~\ref{thm:AF}). Proposition~\ref{prop:D}, which we call (D), states that the
$E_2$-class of $f$ comes from the unstable Adams $E_2$-term of $S^{23}$. Without (D) the argument gives only filtration at least $8$, and (D) provides the extra unit. We use resolutions of spaces in the sense of Mahowald~\cite[Definition~3.1, p.~75]{MahowaldImJ}, Harper and Miller~\cite{HM}, and Thompson~\cite{Tho}, and the
Massey--Peterson towers of the spheres $S^{23}$ and $S^{83}$, which realise free resolutions of their cohomology by
unstable modules. We construct these towers, together with the comparison maps we need, in Appendix~\ref{app:res}.

\subsection{Towers and resolutions}\label{sec:towers}
We use resolutions of spaces in the sense of \cite[Definitions~2.14--2.17, pp.~540--542]{Tho}. A \emph{tower under} a
space $X$ is a sequence of maps
$\cdots\to X_s\xrightarrow{p_s}X_{s-1}\to\cdots\to X_0$ with maps $j_s\colon X\to X_s$ such that $p_sj_s\simeq j_{s-1}$; following~\cite[p.~541]{Tho}, we denote such a tower by $X'$, and we set $X_{-1}=*$.
A tower under a simply connected $3$-local space $X$ of finite type is a \emph{resolution} if, in addition, each $p_s$ is a principal fibration whose fibre $\Phi_s$ is a generalised
Eilenberg--MacLane space, $X_0=\Phi_0$, and $X\to\holim X_s$ is a $3$-completion. (A generalised Eilenberg--MacLane space is a product of Eilenberg--MacLane spaces
$K(\Z/3,m)$ with finitely many factors for each $m$, as in~\cite[Definition~2.14(i), p.~540]{Tho}, so that maps into it are families of mod~$3$ cohomology classes.) For a finite complex $W$, a resolution gives
$E_1$-terms $[\Sigma^\bullet W,\Phi_s]$ and $d_1$ induced by the composite of the fibre inclusion
$\Phi_s\to X_s$ with the classifying map $X_s\to B\Phi_{s+1}$ of the next fibration; under the condition stated below
they are the terms of a spectral sequence. We do not use its convergence: the arguments below use only the
exact sequences of the fibrations and the filtration defined below.
More generally, suppose that each $p_s$ is a fibration with fibre $\Phi_s$. If $W$ is a suspension, the sets
$[\Sigma^tW,-]$, $t\geq0$, in the long exact sequences of these fibrations are groups, and the maps in these sequences
are homomorphisms, as they are induced by maps of spaces, the boundary maps by the maps $\Omega X_{s-1}\to\Phi_s$; if
$W$ is a double suspension, these groups are abelian~\cite[pp.~395--396]{Hatcher}. We let $E_1=[\Sigma^\bullet W,\Phi_s]$,
with $d_1$ the composite of the map induced by $\Phi_s\to X_s$ with the boundary map
$[\Sigma^tW,X_s]\to[\Sigma^{t-1}W,\Phi_{s+1}]$ of the next fibration, where for $t=0$ we write $\Sigma^{-1}W$ for a fixed
$W'$ with $W=\Sigma W'$, and $E_2=\ker d_1/\operatorname{im}d_1$. For a resolution, $d_1$ is the
differential above, since the boundary map of a principal fibration is induced by its classifying map. The exact sequences end
with $[W,X_s]\to[W,X_{s-1}]$. If $W$ is a double suspension, $W=\Sigma W'$, and $[W',\Phi_s]=0$ for all $s$, then this map is onto, as
$[W',\Phi_s]$ is the next term of the exact sequence of the fibration; then the long exact sequences form an exact couple,
which gives a spectral sequence with these $E_1$- and $E_2$-terms. Below we use the $E_1$- and $E_2$-terms for maps
out of the suspension $K=\Sigma^{160}V(1)$ (Proposition~\ref{prop:lead}), and the
spectral sequence only for $W=\Sigma^{77}V(1)$ and towers whose fibres are $82$-connected (Lemma~\ref{lem:stab}), so that
$[\Sigma^{76}V(1),\Phi_s]=0$, as $\Sigma^{76}V(1)$ has dimension $82$. The complexes $\Sigma^aV(1)$, $a\geq76$, are double
suspensions: for $a\geq11$ the complex $\Sigma^2(\Sigma^{a-2}V(1))$ is simply connected with suspension spectrum
$\Sigma^aV(1)$, so it is homotopy equivalent to $\Sigma^aV(1)$ by the uniqueness in Section~\ref{subsec:V1}. For a finite complex $K$ let
\[
 F^n[K,X]=\ker\bigl([K,X]\to[K,X_{n-1}]\bigr),
\]
the elements of \emph{filtration} at least $n$; if $K$ is a suspension, these are subgroups. We number conditions as in~\cite[Definitions~2.14 and~2.16, pp.~540--541]{Tho}. Thompson's conditions (i)--(iii) are the
conditions defining a resolution above, and conditions (iv) and (v) below are the additional conditions defining an Adams
resolution. A tower satisfies (iv) and (v) \emph{in degrees below $D$} if, in cohomological degrees below $D$ and for all $s\geq0$,
\begin{enumerate}
\item[(iv)] $\ker\bigl(p_{s+1}^*\colon H^*X_s\to H^*X_{s+1}\bigr)=\ker\bigl(j_s^*\colon H^*X_s\to H^*X\bigr)$, and
\item[(v)] $j_s^*\colon H^*X_s\to H^*X$ is surjective.
\end{enumerate}
A resolution satisfying (iv) and (v) in all degrees is an \emph{Adams resolution}~\cite[Definition~2.16, p.~541]{Tho}.
A \emph{map of towers} $c\colon X'\to Z'$ covering a map $g\colon X\to Z$ is a family of maps $c_s\colon X_s\to Z_s$ such
that $p_s\circ c_s\simeq c_{s-1}\circ p_s$ and $c_s\circ j_s\simeq j_s\circ g$ for all $s$, where each $p_s$ and $j_s$
belongs to the tower of its source. A map of towers whose squares with the $p_s$ commute strictly induces a map of
the spectral sequences above.

\emph{Spaces of CW type.} A space has \emph{CW type} if it is homotopy equivalent to a CW complex. For a space $X$
of CW type and $m\geq2$, unbased homotopy classes of maps $X\to K(\Z/3,m)$ correspond to classes in $H^m(X)$, and a weak
homotopy equivalence between spaces of CW type is a homotopy equivalence, as for CW complexes~\cite[Proposition~4.22,
p.~357, Theorem~4.57, p.~393, and Proposition~4A.2, p.~422]{Hatcher}, applied to a CW complex homotopy equivalent to
$X$, with a vertex as base point. We take generalised Eilenberg--MacLane spaces,
and the spaces $K(F)$ of Appendix~\ref{app:res}, to be weak products, the unions of the finite products, of the
realisations of the minimal simplicial abelian groups $K(\Z/3,m)$~\cite[Theorem~23.9, p.~101]{MaySimplicial}. These
are countable CW complexes and topological abelian groups~\cite[Theorem~14.1, p.~56, and Corollary~14.6,
p.~58]{MaySimplicial}, so the weak products, with the colimit topology of their finite subproducts, are CW complexes~\cite[Theorem~A.6, p.~524]{Hatcher} and topological
abelian groups. As a compact subset of a CW complex lies in a finite subcomplex~\cite[Proposition~A.1,
p.~520]{Hatcher} and only finitely many factors have a given $m$, the inclusion of a weak product into the product is
bijective on homotopy groups, so maps from a space of CW type into a weak product are families of cohomology classes.
A map $g$ into a topological abelian group, such as a weak product, is made based by replacing it with $g-g(*)$, and a
homotopy $g_t$ by $g_t-g_t(*)$. So based and unbased homotopy classes of maps into such a group, if it is path-connected, agree, and a homotopy
equivalence between path-connected such groups has a based homotopy inverse, with based homotopies to the identities
(subtracting the value at the base point changes an inverse by a homotopy along a path to $0$). All maps into these
groups, and all homotopies between such maps, are made based in this way. The homotopy fibre
$\hofib(f)$, the space of pairs $(x,\gamma)$ with $\gamma$ a path from $f(x)$ to the base point, of a map $f\colon X\to
Y$ of spaces of CW type, at any base point of $Y$, has CW type. Indeed, let $a\colon K\to X$ and $c\colon Y\to L$ be homotopy equivalences, where $K$ and $L$
are CW complexes and $L$ has base point $c(*)$, with homotopy inverses $b$ and $d$ and homotopies $H_t$ from $ab$ to
$1$ and $H'_t$ from $dc$ to $1$. The maps $(x,\gamma)\mapsto(bx,(fH_t(x))_t\cdot\gamma)$ and $(k,\gamma)\mapsto(ak,\gamma)$
show that $\hofib(f)$ is dominated by $\hofib(fa)$, as their composite is homotopic to the identity through the maps
$(x,\gamma)\mapsto(H_u(x),(fH_t(x))_{u\leq t\leq1}\cdot\gamma)$, $0\leq u\leq1$; likewise $(k,\delta)\mapsto(k,c\delta)$ and
$(k,\delta)\mapsto\bigl(k,(H'_{1-t}fa(k))_t\cdot d\delta\cdot(H'_t(*))_t\bigr)$ show that $\hofib(fa)$ is dominated by
$\hofib(cfa)$, which has CW type~\cite[pp.~407--408]{Hatcher}. A space dominated by a space of CW type has CW
type~\cite[Proposition~A.11, p.~528]{Hatcher}. In particular, the loop space of a space $X$ of CW type at any point $x_0$
has CW type, as it is the homotopy fibre of the map from a point to $X$ with value $x_0$; by iteration, so do the
iterated loop spaces of homotopy fibres of maps of spaces of CW type.

\emph{Towers of infinite loop spaces.} For a spectrum $E$ we take $\Omega^\infty E$ to be the mapping telescope of
the spaces $\Omega^nE_n$, as after~\eqref{eq:G}. It is functorial in functions of spectra and in homotopies between
them, and its homotopy groups are the colimits of those of the spaces $\Omega^nE_n$, that is, those of $E$; the proof
given after~\eqref{eq:G}, that a compact subset of the telescope lies in finitely many of its cylinders, applies to the
telescope of any sequence of maps of Hausdorff spaces. Let $q\colon E'\to E$ be a map of CW spectra, represented by
a cellular function defined on a cofinal subspectrum of $E'$, which we take for $E'$, as this does not change the
homotopy groups (every finite subcomplex of a space of $E'$ enters the cofinal subspectrum after finitely many
suspensions~\cite[Part~III, p.~140]{AdamsBlue}), let $N$ be its mapping cone, whose $n$th space is $E_n$ with the cone $E'_n\wedge I$ attached
along $q$, where $I=[0,1]$ has base point $1$, and let $\kappa\colon E\to N$ be the
inclusion~\cite[Part~III, p.~154]{AdamsBlue}. The homotopy $h_t(x)=[x,t]$ from $\kappa q$ to the constant map gives a
map over $\Omega^\infty E$,
\[
 \theta\colon\Omega^\infty E'\to P=\hofib(\Omega^\infty\kappa),\qquad x\mapsto\bigl(\Omega^\infty q(x),\,
 (\Omega^\infty h_t(x))_{0\leq t\leq1}\bigr).
\]
Let $c\colon N\to\operatorname{Susp}E'$, where $\operatorname{Susp}E'$ has $n$th space $E'_n\wedge I/\{0,1\}$, collapse
$E$; it is the boundary map of the cofibre sequence of $q$ (\emph{op.\ cit.}, p.~155). For $E=*$ the map $\theta$ is a
map $e\colon\Omega^\infty E'\to\Omega\Omega^\infty\operatorname{Susp}E'$, natural in $E'$.
\begin{enumerate}
\item[(a)] If $E'$ and $E$ are $1$-connected, the map $\theta$ is a weak homotopy equivalence; in particular, so is
$e$ if $E'$ is $1$-connected.
\item[(b)] Under the hypothesis of (a), let $i$ be the inclusion of the fibre $\Omega\Omega^\infty N$ of $P$, and let $A$ be a CW complex. Then
the map $\theta_*^{-1}i_*$ from $[A,\Omega\Omega^\infty N]$ to $[A,\Omega^\infty E']$ is $e_*^{-1}$ composed with the
map induced by $\Omega\Omega^\infty c$.
\end{enumerate}
For (b), the map $\rho\colon P\to\Omega\Omega^\infty\operatorname{Susp}E'$, $(x,\gamma)\mapsto\Omega^\infty
c\circ\gamma$, is defined since $c\kappa$ is constant, and $\rho\theta=e$ and $\rho i=\Omega\Omega^\infty c$. By (a),
$\theta_*$ and $e_*$ are bijective on $[A,-]$~\cite[Proposition~4.22, p.~357]{Hatcher}, so $\theta_*^{-1}=e_*^{-1}\rho_*$,
which gives (b).

We prove (a). The spaces in the exact sequences of homotopy groups below are connected, as $E'$ and $E$ are
$1$-connected and so, by the exact sequence of the cofibre sequence of $q$~\cite[Part~III, Proposition~3.10,
p.~155]{AdamsBlue}, is $N$; so the five lemma applies to them. First, we may assume that $q$ is the inclusion of a subcomplex and $h$ is constant. Indeed, let $M$ be the
mapping cylinder of $q$, with $n$th space $E_n\cup_q(E'_n\wedge[0,1]_+)$ and $E'_n$ included at $1$, so that $E$ is a
deformation retract of $M$ and $M/E'=N$, and let $\kappa'\colon M\to N$ be the quotient map, which extends $\kappa$.
The map from $P$ to $P'=\hofib(\Omega^\infty\kappa')$ induced by $E\subset M$ is a weak equivalence, by the five lemma
applied to the exact sequences of these two fibrations~\cite[Theorem~4.41, p.~376]{Hatcher}, which lie over the
homotopy equivalence $\Omega^\infty E\to\Omega^\infty M$, and the homotopy
$(x,u)\mapsto\bigl(\Omega^\infty[x,u],(\Omega^\infty[x,u+t(1-u)])_t\bigr)$ joins its composite with $\theta$ to the map
$\theta'(x)=(x,\mathrm{const})$. Second, let $F_n=\hofib(\kappa'_n)$. The spaces $\Omega^nF_n=\hofib(\Omega^n\kappa'_n)$
form a telescope, which maps to $P'$ by a weak equivalence, by the five lemma applied to the colimits of the exact
sequences of the fibrations $\Omega^nF_n\to\Omega^nM_n$ and the exact sequence of $P'\to\Omega^\infty M$; and $\theta'$
is the composite of this map with the telescope of the maps $\Omega^n\theta_n$, where $\theta_n(x)=(x,\mathrm{const})$.
So it suffices that the maps $\operatorname{colim}_n\pi_{n+k}E'_n\to\operatorname{colim}_n\pi_{n+k}F_n$ induced by the
$\theta_n$ are bijective. Third, for a CW pair $(X,Y)$ let $F_X$ be the homotopy fibre of the quotient map $X\to X/Y$
and $\theta_X\colon Y\to F_X$, $y\mapsto(y,\mathrm{const})$. If $(X,Y)$ is $r$-connected and $Y$ is $s$-connected,
then $\theta_X$ is bijective on $\pi_i$ for $i<r+s$. Indeed, the space of pairs $(x,\gamma)$, with $\gamma$ a path in
$X/Y$ starting at the image of $x$, maps to $X/Y$ by the end point of $\gamma$, a fibration with fibre $F_X$; the
map $x\mapsto(x,\mathrm{const})$ from $X$ to this space is a homotopy equivalence carrying $Y$ into $F_X$, and its
composite with the fibration is the quotient map. So the induced map of relative homotopy groups is bijective on
$\pi_i$ for $i\leq r+s$~\cite[Proposition~4.28, p.~364, and Theorem~4.41, p.~376]{Hatcher}, and the five lemma for the
exact sequences of the two pairs gives the claim. Finally, an element of $\pi_{n+k}F_n$, or an element of
$\pi_{n+k}E'_n$ together with a null-homotopy of its image in $F_n$, has compact image, so it comes from $F_X$, or
from $Y=X\cap E'_n$, for a finite subcomplex $X$ of $M_n$~\cite[Proposition~A.1, p.~520]{Hatcher}. The structure maps
give maps of pairs $(\Sigma^mX,\Sigma^mY)\to(M_{n+m},E'_{n+m})$ compatible with the maps $\theta$, and the cells of
$\Sigma^mX$, other than the base point, have dimension at least $m$, so $(\Sigma^mX,\Sigma^mY)$ and $\Sigma^mY$ are
$(m-1)$-connected~\cite[Corollary~4.12, p.~351]{Hatcher}, and $\theta_{\Sigma^mX}$ is bijective on $\pi_{n+k+m}$ for
$m>n+k+2$. Hence the map of colimits is surjective and injective. This proves (a).

\emph{CW models.} For a CW spectrum $E$ let $\mathcal R E$ be the mapping telescope, with the segment through the base
point collapsed, of the realisations $|S\Omega^nE_n|$ of the singular complexes, with the realised maps. It is a CW
complex~\cite[Theorem~14.1, p.~56]{MaySimplicial}, \cite[p.~312]{Hatcher}, functorial in functions of spectra, and the
natural maps $|SX|\to X$, which are bijective on homotopy groups~\cite[Theorem~16.6(ii), p.~65]{MaySimplicial}, give a
natural map $\nu_E\colon\mathcal R E\to\Omega^\infty E$, bijective on homotopy groups as both sides have the colimits of
those of the terms. A homotopy $F\colon X\times[0,1]\to Y$ induces $|SX|\times[0,1]=|SX\times\Delta[1]|\to|SY|$, by
$(\sigma,\tau)\mapsto F\circ(\sigma,|\tau|)$ on simplices~\cite[Theorem~14.3 and Remark~14.4, pp.~57--58]{MaySimplicial},
compatibly with the maps $|S-|\to-$. So $\mathcal R$ is functorial in homotopies, and we define $\theta$, $c$ and $e$ for
$\mathcal R$ in place of $\Omega^\infty$ by the same formulas. Then (b) holds for $\mathcal R$ with the same proof, and so
does (a), since $\nu$ carries the maps for $\mathcal R$ to those for $\Omega^\infty$ by maps that are bijective on
homotopy groups, on the homotopy fibres by the five lemma.

\emph{Stable classes.} For a finite complex $A$ let $\alpha_A\colon H^*(\Sigma^\infty A)\to\tilde H^*(A)$ be the natural
isomorphism~\cite[Chapter~16, p.~250]{Margolis}; under it, composition with $\theta\in A$ is the Steenrod operation
$\theta$ (\emph{op.\ cit.}, Proposition~1 and the diagram in its proof, p.~251). Let $E$ be a CW spectrum and $v\in H^b(E)$, $b\geq1$, a stable class. For a map $g\colon A\to\mathcal RE$ let $\hat g\in\{A,E\}$ correspond to $\nu g$ under the adjunction
of~\eqref{eq:G}. The classes $\alpha_A(v\hat g)$ for the inclusions of the finite subcomplexes $A$ of $\mathcal RE$ are
compatible, and the cohomology of a CW complex is the inverse limit of that of its finite subcomplexes (\emph{op.\ cit.},
p.~251), so there is a unique class $\bar v\in H^b(\mathcal RE)$ with $g^*\bar v=\alpha_A(v\hat g)$ for these $g$, and then,
by cellular approximation and naturality, for every map $g$ from a finite complex. The class $\bar v$ is natural in $E$;
$\overline{\theta v}=\theta\bar v$ for $\theta\in A$, by uniqueness, as $\alpha_A(\theta v\hat g)=\theta\alpha_A(v\hat g)$; for $E=\Sigma^bH\F_3$
the class $\iota_b=\bar1$ generates $H^b(\mathcal R\Sigma^bH\F_3)\cong\Z/3$, as one sees for $g$ a generator of $\pi_b$; and
if $v$ is a function on a cofinal subspectrum $E'$, then $\bar v$ restricts to $(\mathcal Rv)^*\iota_b$ on $\mathcal RE'$.

\emph{Adams filtration.} Let $W$ be a finite spectrum and $Y$ a spectrum. An element of $\{W,Y\}$ has \emph{Adams
filtration at least $n$} if it is a composite of $n$ maps of spectra each of which induces zero in mod~$3$ cohomology,
equivalently in mod~$3$ homology~\cite[Chapter~6, Proposition~4(b), p.~88]{Margolis}. By the K\"unneth
formula~\cite[Chapter~6, Proposition~7, p.~89]{Margolis}, $g\wedge1_D$ induces zero in homology if $g$ does. So
Spanier--Whitehead duality $T\colon\{W,Z\wedge DX\}\to\{W\wedge X,Z\}$ for finite $X$~\cite[Part~III,
Proposition~5.4, p.~195]{AdamsBlue} preserves the filtration in both directions, as it is natural in $W$ and in $Z$:
$T(f_1\cdots f_n)=T(1)(f_1\wedge1_X)\cdots(f_n\wedge1_X)$ and $T^{-1}(g_1\cdots g_ng')=(g_1\wedge1_{DX})\cdots
(g_n\wedge1_{DX})T^{-1}(g')$. In particular, the Adams filtration of a stable map of finite spectra $\Sigma^mX\to Z$ is
that of its adjoint in $\pi_m(DX\wedge Z)$; it is preserved by suspension and by composition with equivalences. Now
let $Y=Y_0\leftarrow Y_1\leftarrow\cdots$ be a mod~$3$ Adams resolution~\cite[Definition~2.1.3, p.~42]{Ravenel} whose
spectra $K_s$ are wedges of spectra $\Sigma^dH\F_3$, with $d$ bounded below and finitely many summands for each $d$.
Then an element of $\{W,Y\}$ has Adams filtration at least $n$ if and only if it lifts to $Y_n$. Indeed, as $H^*K_s\to
H^*Y_s$ is onto, the maps $Y_{s+1}\to Y_s$ induce zero in cohomology. Conversely, if $g\colon W'\to Y_s$ induces zero in
cohomology, then so does its composite with $Y_s\to K_s$, which is therefore zero, as maps into $K_s$ are families of
cohomology classes (proof of Lemma~\ref{lem:stabcomp}), so that $g$ lifts to $Y_{s+1}$~\cite[Part~III,
Proposition~3.10, p.~155]{AdamsBlue}; a lift of $g$ composed with a map that induces zero in cohomology again induces
zero, so a composite of $n$ such maps lifts to $Y_n$, by induction. For $W$ a sphere $S^k$ and $Y$ connective of finite
type, this filtration of $\pi_kY$ is therefore the filtration by the images of the groups
$\pi_kY_n$~\cite[p.~44]{Ravenel}, and it does not depend on such a resolution. Section~\ref{sec:adams} recalls instead a
filtration of the completed group $\pi_kY\otimes\Z_3$, by the images for the completed resolution $(Y_n\wedge S\Z_3)$
(\emph{op.\ cit.}, Theorem~2.1.1(b), p.~42, and pp.~46--47), into which the completion map carries this one. We identify the two only when the homotopy groups of $Y$ are finite $3$-groups, as for $M=V(1)\wedge\Lone$
(Section~\ref{subsec:proofC}): then $\pi_kY=\pi_kY\otimes\Z_3$, and for every Adams resolution $E_\infty$ is the graded group
of the filtration of $\pi_kY$ by the images of the $\pi_kY_n$, whose intersection is zero (\emph{op.\ cit.},
Lemmas~2.1.12 and~2.1.16, pp.~46--47).

\emph{The tower of an Adams tower.} Let $c\geq2$, let $Y_0$ be a CW spectrum and $Y_0\leftarrow Y_1\leftarrow\cdots$ an
Adams tower of $Y_0$ realising a free resolution $Q_*\to H^*Y_0$ by modules of finite type with $Q_s$ generated in
degrees at least $c+s$ (we use $c=83$ and $c=69$), as constructed by Margolis~\cite[Chapter~16, \S4,
pp.~273--274]{Margolis} (see the proof of Lemma~\ref{lem:stabcomp} for the hypotheses): the maps $f_s\colon Y_{s+1}\to
Y_s$, which we represent by cellular functions, have mapping cones $K_s$ equivalent to wedges of suspensions of
$H\F_3$ with $H^*K_s\cong\Sigma^{-s}Q_s$, so with finitely many summands $\Sigma^dH\F_3$ for each $d$, all with $d\geq c$,
the maps $H^*K_s\to H^*Y_s$ are onto, so that the tower is an Adams resolution as above, and the differential
$Q_{s+1}\to Q_s$ is induced by the composite of the boundary map $K_s\to\operatorname{Susp}Y_{s+1}$ with
$\operatorname{Susp}$ of the inclusion $Y_{s+1}\to K_{s+1}$. Let $C_s$ be the mapping cone of the composite
$Y_s\to Y_0$ of the $f$'s, let $q_s\colon C_{s+1}\to C_s$ be the map that is the identity on $Y_0$ and the cone on
$f_s$ on $CY_{s+1}$, and let $N_s$, $\kappa_s$ and $h^s$ be the mapping cone of $q_s$, the inclusion $C_s\to N_s$ and
the homotopy $h$ above. The inclusions $Y_0\to C_s$ commute with the $q_s$, and $C_1=K_0$. Collapsing the cone on
$Y_0$ in $N_s$ gives a map onto $\operatorname{Susp}K_s$, the mapping cone of $\operatorname{Susp}f_s$; it is bijective
on homotopy groups, as it is the composite of an equivalence~\cite[Part~III, p.~155]{AdamsBlue} with the inclusion of
$N_s$ in the mapping cone of the inclusion of the contractible cone, which is bijective on homotopy groups by the exact
sequences of cofibre sequences~\cite[Part~III, Proposition~3.10, p.~155]{AdamsBlue}. By the same exact sequences for
$C_{s+1}\to C_s\to N_s$, starting from $C_1=K_0$, every $C_s$ is $(c-1)$-connected and every $N_s$ is $c$-connected; so
(a) applies to the $q_s$ and to the $C_s$, $N_s$ and their suspensions. For $s\geq1$ let $B_s$ be the generalised
Eilenberg--MacLane space with one factor $K(\Z/3,d+1)$ for each summand $\Sigma^dH\F_3$ of $K_s$. For each summand, the
composite $\pi\colon N_s\to\operatorname{Susp}K_s\to\Sigma^{d+1}H\F_3$ of the collapse and the
projection~\cite[Chapter~5, Theorem~6 and Proposition~7, p.~70]{Margolis} gives a class $\bar\pi\in H^{d+1}(\mathcal R N_s)$
(\emph{Stable classes} above). Let $k_s\colon\mathcal R N_s\to B_s$ be the based map with the components $\bar\pi$; it is
bijective on homotopy groups, since $g^*\bar\pi=\alpha(\pi\hat g)$ for $g$ a map from a sphere, so a homotopy
equivalence. Let $H_0$ be the generalised Eilenberg--MacLane space with
one factor $K(\Z/3,d)$ for each summand $\Sigma^dH\F_3$ of $K_0$, and $\varepsilon_0\colon\mathcal R C_1=\mathcal R K_0\to H_0$ the analogous based map which is a homotopy equivalence. Given $\varepsilon_{s-1}\colon\mathcal R C_s\to H_{s-1}$, a based map which is a homotopy equivalence, with $H_{s-1}$ of CW type, choose $\ell_{s-1}\colon H_{s-1}\to B_s$ and a homotopy $G_{s-1}$ from $\ell_{s-1}\varepsilon_{s-1}$ to
$k_s\mathcal R\kappa_s$, which is possible as maps into $B_s$ are families of cohomology classes, and make both based by
subtracting their values at the base point in the topological group $B_s$. Let $H_s=\hofib(\ell_{s-1})$, a space of CW
type, with projection $p_s$, and let
\[
 \varepsilon_s(x)=\bigl(\varepsilon_{s-1}\mathcal R q_s(x),\ G_{s-1}(\mathcal R q_s(x))\ \text{followed by}\
 (k_s\mathcal R h^s_t(x))_t\bigr).
\]
Then $\varepsilon_s=\Psi_s\theta$, where $\theta$ is the map of (a) for $q_s$, and where the map
$\Psi_s\colon\hofib(\mathcal R\kappa_s)\to H_s$ sends $(y,\gamma)$ to $\varepsilon_{s-1}y$ with the path $G_{s-1}(y)$
followed by $k_s\gamma$; it is a map of fibrations over $\varepsilon_{s-1}$ which on the fibres over the base points
sends $\gamma$ to the constant path $G_{s-1}(*)$ followed by $k_s\gamma$, that is, is $\Omega k_s$ up to
reparametrisation, so a weak equivalence by the five lemma, as these spaces are simply connected ($c\geq2$); hence
$\varepsilon_s$, a based map, is a weak, and so a homotopy, equivalence. Let $j_s=\varepsilon_s\circ\mathcal R(Y_0\to
C_{s+1})\colon\mathcal R Y_0\to H_s$. We call $H=\{H_s\}$ the \emph{tower of the Adams tower}, a tower under $\mathcal R Y_0$; for
a CW complex $K$, $\nu$ identifies $[K,\mathcal R Y_0]$ with $[K,\Omega^\infty Y_0]$~\cite[Proposition~4.22,
p.~357]{Hatcher}. It has the following properties.
\begin{enumerate}
\item[(i)] $p_s\varepsilon_s=\varepsilon_{s-1}\mathcal R q_s$ and $p_sj_s=j_{s-1}$. Each $p_s$ is the principal
fibration induced by $\ell_{s-1}$ from the path fibration over $B_s$, with fibre $\Omega B_s$, and $H_0$ and the $B_s$
are generalised Eilenberg--MacLane spaces, with factors $K(\Z/3,m)$, $m\geq c$ for $H_0$ and $m\geq c+1$ for the $B_s$.
\item[(ii)] For a finite complex $K$, an element $x\in[K,\mathcal R Y_0]=[K,\Omega^\infty Y_0]$ satisfies
$j_{n-1}x\simeq*$ if and only if its adjoint has Adams filtration at least $n$. Indeed, as $\varepsilon_{n-1}$ is a
homotopy equivalence, $j_{n-1}x\simeq*$ if and only if $x$ maps to zero in $[K,\mathcal R C_n]=[K,\Omega^\infty C_n]$, that
is, by adjunction as in the derivation of~\eqref{eq:G}, if and only if its adjoint maps to zero in $C_n$, or, by
exactness~\cite[Part~III, Proposition~3.10, p.~155]{AdamsBlue}, lifts to $Y_n$, which by the paragraph on Adams
filtration says that the adjoint has Adams filtration at least $n$.
\item[(iii)] Let $\iota_s\colon\Omega B_s\to H_s$ be the fibre inclusion. For a CW complex $A$ and
$u\in[A,\Omega\mathcal R N_s]$, we have $\ell_s\iota_s(\Omega k_s)u\simeq k_{s+1}\mathcal R\kappa_{s+1}\,
e_*^{-1}(\Omega\mathcal R c_s)u$, where $c_s\colon N_s\to\operatorname{Susp}C_{s+1}$ is the boundary map. Indeed,
$\iota_s\Omega k_s\simeq\Psi_si$, so $\iota_s(\Omega k_s)u=\varepsilon_s\theta_*^{-1}i_*u=\varepsilon_s e_*^{-1}(\Omega
\mathcal R c_s)u$ by (b), and $\ell_s\varepsilon_s\simeq k_{s+1}\mathcal R\kappa_{s+1}$. After the collapse of
the cones on $Y_0$, the composite of $c_s$ with $\operatorname{Susp}\kappa_{s+1}$ is $\operatorname{Susp}$ of the
composite $K_s\to\operatorname{Susp}Y_{s+1}\to\operatorname{Susp}K_{s+1}$ above, up to the sign of an interchange of
suspension coordinates, as one sees on the cones.
\end{enumerate}

\begin{lemma}\label{lem:mono}
Let $c\colon X'\to Z'$ be a map of towers covering a map $g\colon X\to Z$, and let $K$ be a finite complex. Then
$g_*(F^n[K,X])\subset F^n[K,Z]$ for every $n\geq1$, where the filtrations are those of $X'$ and $Z'$.
\end{lemma}

\begin{proof}
Write $j'_s\colon Z\to Z_s$ for the maps of the tower $Z'$. Since $c$ covers $g$, we have
$j'_{n-1}\circ g\simeq c_{n-1}\circ j_{n-1}$. Let $x\in F^n[K,X]$, so that $j_{n-1}\circ x\simeq*$. Then
$j'_{n-1}\circ g\circ x\simeq c_{n-1}\circ j_{n-1}\circ x\simeq*$, so $g_*x=g\circ x$ lies in $F^n[K,Z]$.
\end{proof}

\subsection{The lifting lemma}
The following lemma is the lifting theorem of Mahowald~\cite[Proposition~2.19, p.~542]{Tho} in a range of degrees, with
the proof of~\cite[Theorem~2.27, pp.~544--545]{Tho}.

\begin{lemma}\label{lem:lift}
Let $D$ and $n\geq1$ be integers. Let $Z'$ be a tower under a space $Z$, and suppose that $Z'$ satisfies (iv) and (v) in degrees below
$D+2n$. Let $T'$ be a tower under a space $T$ whose maps $p_s$ are principal fibrations, induced from the path
fibrations over spaces $B_s$, such that $T_0$, the $B_s$ and the $\Omega B_s$ are weakly equivalent to generalised
Eilenberg--MacLane spaces (for instance, a resolution of $T$), and let $c\colon Z\to T$ be a map, or more generally a
map $c\colon\Gamma\to T$ from a CW complex with a weak homotopy equivalence $\gamma\colon\Gamma\to Z$, through which $c$
acts on $[K,Z]=[K,\Gamma]$ for CW complexes $K$~\cite[Proposition~4.22, p.~357]{Hatcher}. Then $c_*(F^n[K,Z])\subset
F^n[K,T]$ for every finite complex $K$ of dimension at most $D$, where the filtrations are those of $Z'$ and $T'$.
\end{lemma}

\begin{proof}
We write $p_s$ and $j_s$ for the structure maps of both towers; the source of each map shows which tower is meant.
We may assume that $Z$ and the $Z_s$ are CW complexes and that the maps $p_s$ and $j_s$ are cellular. Indeed, choose
weak homotopy equivalences $\gamma\colon\Gamma\to Z$, in the second case the given one, and $\gamma_s\colon\Gamma_s\to Z_s$ from CW
complexes~\cite[Proposition~4.13, p.~353]{Hatcher}. As composition with $\gamma$ or $\gamma_s$ is bijective on homotopy
classes of maps out of a CW complex~\cite[Proposition~4.22, p.~357]{Hatcher}, there are maps $p'_s\colon\Gamma_s\to
\Gamma_{s-1}$ and $j'_s\colon\Gamma\to\Gamma_s$ with $\gamma_{s-1}p'_s\simeq p_s\gamma_s$ and $\gamma_sj'_s\simeq j_s\gamma$,
which we take to be cellular~\cite[Theorem~4.8, p.~349]{Hatcher}, and $p'_sj'_s\simeq j'_{s-1}$, since both become
homotopic to $j_{s-1}\gamma$ after composition with $\gamma_{s-1}$. The maps $\gamma^*$ and $\gamma_s^*$ are isomorphisms
in cohomology~\cite[Proposition~4.21, p.~356]{Hatcher}, compatible with $p_s^*$, $p_s'^*$, $j_s^*$ and $j_s'^*$, so the
tower $(\Gamma_s)$ under $\Gamma$ satisfies (iv) and (v) in the same degrees as $Z'$. Moreover, $\gamma_*$ maps $[K,\Gamma]$
bijectively onto $[K,Z]$, and $F^n[K,\Gamma]$ onto $F^n[K,Z]$, since $j_{n-1}\gamma x\simeq\gamma_{n-1}j'_{n-1}x$ and
composition with $\gamma_{n-1}$ is injective on $[K,-]$. So the lemma for $\Gamma$, this tower and $c\gamma$, or $c$ in the second case, gives the lemma
for $Z$. We write $A^{(e)}$ for the $e$-skeleton of a complex $A$. Let $e_s=D+1+2(n-1-s)$ for $0\leq s\leq n-1$. We construct maps
$c_s\colon Z_s^{(e_s)}\to T_s$ such that $p_sc_s\simeq c_{s-1}p_s$ on $Z_s^{(e_s)}$ and $c_sj_s\simeq j_sc$ on
$Z^{(e_s-1)}$. We use repeatedly that restriction $H^k(A)\to H^k(A^{(e)})$ is an isomorphism for $k<e$.

We first construct $c_0$. As $T_0$ is weakly equivalent to a generalised Eilenberg--MacLane space, and
composition with a weak equivalence is bijective on homotopy classes of maps out of CW
complexes~\cite[Proposition~4.22, p.~357]{Hatcher}, maps from CW complexes into $T_0$, $B_s$ or $\Omega B_s$ are
families of cohomology classes. So the restriction of $j_0c$ to $Z^{(e_0)}$ is given by
cohomology classes of $Z$ of degree at most $e_0<D+2n$, restricted to $Z^{(e_0)}$. By (v) these classes are $j_0^*$ of
classes of $Z_0$, and the restrictions of the latter to $Z_0^{(e_0)}$ define $c_0$.

Suppose now that $c_s$ has been constructed, with $s<n-1$. The obstruction to lifting $c_sp_{s+1}$ along the principal fibration
$T_{s+1}\to T_s$ over $Z_{s+1}^{(e_{s+1})}$ is $p_{s+1}^*$ of the pull-back along $c_s$ of the classifying map of
$T_{s+1}\to T_s$, and its components of degree greater than $e_{s+1}$ vanish on the $e_{s+1}$-skeleton, so we need only those of degree at
most $e_{s+1}$. These components are classes in
$H^{\leq e_{s+1}}(Z_s^{(e_s)})$, and since $e_{s+1}<e_s$ they are restrictions of classes $w\in H^{\leq e_{s+1}}(Z_s)$.
On $Z^{(e_s-1)}$, where $c_sj_s\simeq j_sc$, the class $j_s^*w$ restricts to the obstruction for $j_sc$, which vanishes
because $j_{s+1}c$ lifts $j_sc$. Since $e_{s+1}<e_s-1$, this gives $j_s^*w=0$, hence $p_{s+1}^*w=0$ by (iv), and a lift
$\tilde c_{s+1}\colon Z_{s+1}^{(e_{s+1})}\to T_{s+1}$ of $c_sp_{s+1}$ exists. On $Z^{(e_{s+1})}$ the maps
$\tilde c_{s+1}j_{s+1}$ and $j_{s+1}c$ lift maps that are homotopic, because $e_{s+1}\leq e_s-1$, and therefore they differ by the
action of a map to the fibre $\Omega B_{s+1}$, that is, by a family $\delta$ of cohomology classes of $Z^{(e_{s+1})}$.
Restricted to $Z^{(e_{s+1}-1)}$, the family $\delta$ consists of restrictions of classes of $Z$ of degree less than
$e_{s+1}$, which by (v) are $j_{s+1}^*$ of classes of $Z_{s+1}$. Correcting $\tilde c_{s+1}$ by the action of these classes
gives $c_{s+1}$.

Now let $x\colon K\to Z$ be cellular with $j_{n-1}x\simeq*$. Since $e_{n-1}=D+1$, the null-homotopy may be taken in
$Z_{n-1}^{(e_{n-1})}$, and $c_{n-1}j_{n-1}\simeq j_{n-1}c$ on $Z^{(D)}$, which contains $x(K)$. Hence, as in the proof
of Lemma~\ref{lem:mono}, $j_{n-1}cx\simeq c_{n-1}j_{n-1}x\simeq*$, that is, $c_*x\in F^n[K,T]$.
\end{proof}

\subsection{The tower of a fibre}
Let $E\colon X\to Y$ be a map covered by a map of towers $\phi\colon X'\to Y'$, where the maps $p_s$ of both towers are
principal fibrations with generalised Eilenberg--MacLane fibres, and where $p_sj_s=j_{s-1}$ in both towers, as for
the Massey--Peterson towers of Appendix~\ref{app:res}, whose maps $j_s$ lift each other. Since the $p_s$ are fibrations, $\phi$ can be replaced, stage by stage and
using the homotopy lifting property, by a homotopic map of towers whose squares with the $p_s$ commute strictly; we assume
this, and fix homotopies $H_s\colon\phi_sj_s\simeq j_sE$ for the squares with the $j_s$, compatible in the sense that
$p_sH_s$ is homotopic to $H_{s-1}$ relative to the ends; the ends agree, as $p_s\phi_sj_s=\phi_{s-1}j_{s-1}$ and
$p_sj_sE=j_{s-1}E$. The maps of towers to which we apply this subsection are
constructed by Lemma~\ref{lem:comparison}, which provides such homotopies. Let $Z=\hofib(E)$, and let
$\partial\colon\Omega Y\to Z$ be the connecting map. As in~\cite[Proposition~2.20, p.~542]{Tho}, where the construction is attributed to Mahowald, let
$Y_{-1}=*$ and
\[
 Z_s=\hofib\bigl(X_s\xrightarrow{\ \phi_s\ }Y_s\xrightarrow{\ p_s\ }Y_{s-1}\bigr).
\]
Since $\phi$ commutes with the $p_s$, the map $X_s\to Y_{s-1}$ also equals $\phi_{s-1}p_s$, so the $p_s$ induce maps
$Z_s\to Z_{s-1}$, and the $j_s$, together with the homotopies $H_{s-1}$, induce maps $Z\to Z_s$; by the compatibility of the $H_s$,
these commute up to homotopy with the maps $Z_s\to Z_{s-1}$, which are fibrations, so lifting these homotopies
inductively we may take them to commute strictly. The fibre inclusions $\Omega Y_{s-1}\to Z_s$ form a map of
towers, with index raised by one, which covers $\partial$.

\begin{lemma}\label{lem:fibreE1}
Let $K$ be a finite complex, $y\in[\Sigma K,Y]$, and $n\geq0$. The image of $\partial y$ in $[K,Z_{n+1}]$ is the image of
$j_ny\in[\Sigma K,Y_n]=[K,\Omega Y_n]$ under the inclusion $\Omega Y_n\to Z_{n+1}$, and it is zero if $j_ny$ lies in the image
of $(\phi_np_{n+1})_*\colon[\Sigma K,X_{n+1}]\to[\Sigma K,Y_n]$.
\end{lemma}

\begin{proof}
The first statement holds since the inclusions $\Omega Y_{s-1}\to Z_s$ form a map of towers covering $\partial$. The second
follows from the exactness of $[K,\Omega X_{n+1}]\to[K,\Omega Y_n]\to[K,Z_{n+1}]$, where the first map is induced by
$\Omega(\phi_np_{n+1})$, for the sequence $\Omega X_{n+1}\to\Omega Y_n\to Z_{n+1}\to X_{n+1}$ of the homotopy fibre
$Z_{n+1}$ of $\phi_np_{n+1}$~\cite[p.~409]{Hatcher}, which is exact on $[K,-]$ by adjunction and the long exact homotopy sequence of a fibration.
\end{proof}

The following proposition is a form of~\cite[Propositions~2 and~3, pp.~299--301]{MahowaldThompson87}.

\begin{proposition}\label{prop:lead}
Let $K$ be a finite complex which is a suspension, and let $y\in[\Sigma K,Y]$ be an element of filtration at least $n$ in $Y'$. Suppose that
$\phi_*\colon E_2^n(X')\to E_2^n(Y')$ is surjective in the bidegree of $y$. Then $\partial y\in[K,Z]$ has filtration at
least $n+2$ in $Z'$.
\end{proposition}

\begin{proof}
Let $y_s\in[\Sigma K,Y_s]$ be the image of $y$, and let $i^X_s$ and $i^Y_s$ be the fibre inclusions and $\bar\phi_s$ the map of
fibres of $\phi_s$. As $y_{n-1}=0$, exactness gives $w\in[\Sigma K,\Phi^Y_n]=E_1^n(Y')$ with $i^Y_{n*}w=y_n$. It is a
$d_1$-cycle, since $d_1w$ is the image of $y_n$ under the boundary map of the fibration $Y_{n+1}\to Y_n$, and $y_n$ lifts to
$Y_{n+1}$. By hypothesis $w=\bar\phi_{n*}x+d_1^Y(u)$ for a $d_1$-cycle $x\in E_1^n(X')$ and some $u\in E_1^{n-1}(Y')$. As
$d_1^Y(u)$ lies in the image of the boundary map of the fibration $Y_n\to Y_{n-1}$, $i^Y_{n*}d_1^Y(u)=0$ by exactness, so
$y_n=i^Y_{n*}\bar\phi_{n*}x=\phi_{n*}i^X_{n*}x$. As $d_1^Xx=0$, the boundary of $i^X_{n*}x$ in $[K,\Phi^X_{n+1}]$ is zero, so
$i^X_{n*}x=p_{n+1*}a$ for some $a\in[\Sigma K,X_{n+1}]$, by exactness, and $y_n=(\phi_np_{n+1})_*a$. By
Lemma~\ref{lem:fibreE1}, $\partial y$ maps to zero in $[K,Z_{n+1}]$, so it has filtration at least $n+2$.
\end{proof}

\subsection{The bound}

\begin{lemma}\label{lem:stab}
Let $(S^{83})'$ be the Massey--Peterson tower of $S^{83}$ of Proposition~\ref{prop:A1}. Let $L=\Sigma^{221}V(1)$, let
$x\in[L,S^{83}]$, and let $n\leq9$. If the image of $x$ in $[L,QS^{83}]=\{L,S^{83}\}$ has Adams filtration at least $n$,
then $x$ has filtration at least $n$ in $(S^{83})'$.
\end{lemma}

\begin{proof}
Let $S'$ be the tower of Lemma~\ref{lem:stabcomp}, the tower of a stable Adams tower of $\Sigma^{83}S$
(Section~\ref{sec:towers}), a tower under $\mathcal R\Sigma^{83}S$, and let $\iota\colon S^{83}\to\mathcal R\Sigma^{83}S$ be
the map of that lemma, which lifts the inclusion $S^{83}\to QS^{83}$ through $\nu$. By
that lemma, $\iota$ is covered by a map of towers $(S^{83})'\to S'$, whose
squares with the $p_s$ we take to commute strictly, and which induces on $E_2$, for maps out of a suspension of a
finite complex $W$, the forgetful map $\Ext^s_{\mathcal U}(N_{83},\Sigma^t\tilde H^*W)\to\Ext^s_A(N_{83},\Sigma^t\tilde H^*W)$.
The fibres of both towers are $82$-connected, as their factors are spaces $K(\Z/3,m)$ with $m\geq83$ (proof of
Proposition~\ref{prop:A1} and property (i) of Section~\ref{sec:towers} with $c=83$), and so are the stages, by induction.
We consider the induced map of the spectral sequences of Section~\ref{sec:towers} for $W=\Sigma^{77}V(1)$, that is, for
maps out of $\Sigma^kL=\Sigma^{221+k}V(1)$, $k\geq-144$; all groups for maps out of $\Sigma^{76}V(1)$, which has dimension
$82$, vanish. The groups $E_2^{s,t}$ for maps out of $\Sigma^kL$
have coefficients $\Sigma^t\tilde H^*(L)$ with $t-s=k$, which vanish above degree $t+227$, so by
Lemma~\ref{lem:stablerange} the map of $E_2$-terms is an isomorphism when $227+k<249$, that is, for $k\leq21$. A
differential $d_r$ goes from maps out of $\Sigma^kL$ to maps out of $\Sigma^{k-1}L$, so by induction on $r$ the map of
$E_r$-terms is an isomorphism for $k\leq23-r$.

In this paragraph $X_s$, $\Phi_s$, $p_s$, and $j_s$ denote the stages, fibres, and structure maps of $(S^{83})'$, and
$i\colon\Phi_q\to X_q$ is the fibre inclusion; the same letters for the stable tower carry a prime. Suppose that $x$
has filtration $q<n$ in $(S^{83})'$, so that $j_{q-1}x\simeq*$ and $j_qx\not\simeq*$. Here $q\geq1$, since
$X_0=K(\Z/3,83)$ and $[L,X_0]=H^{83}(L)=0$. Let $\partial\colon[\Sigma L,X_{q-1}]\to
[L,\Phi_q]$ be the boundary of the fibration $\Phi_q\to X_q\to X_{q-1}$. Then
$j_qx=i_*u$ for some $u\in[L,\Phi_q]$, and $u\notin\operatorname{im}\partial$, since $i_*u\neq0$. Let $x'$ and $u'$ be the images of $x$ and $u$ in the stable tower.
By property (ii) of the tower of an Adams tower (Section~\ref{sec:towers}), $x'$ has filtration at least $n$, as its
adjoint has Adams filtration at least $n$. As $n>q$, we have $i'_*u'=j'_qx'=0$, so $u'$ lies in the
image of the stable boundary map. The boundaries in filtration $q$ of either spectral sequence are those of $E_{q+1}$,
because $X_{-1}$ is a point, and they form $\operatorname{im}\partial$. Hence $u'$ is zero in $E_{q+1}$ of the stable
spectral sequence, while $u$ is a nonzero cycle in $E_{q+1}$ of the unstable one, since $i_*u=j_qx$ lifts to every
stage and $u\notin\operatorname{im}\partial$. Since $q+1\leq9$ and $k=0\leq23-9$,
the map of $E_{q+1}$-terms is an isomorphism for maps out of $L$, a contradiction.
\end{proof}

The next lemma is the filtration input from the construction of $f_H$; Adams filtration is as in
Section~\ref{sec:towers}.

\begin{lemma}\label{lem:AFf}
The stable map $f=\Sigma^{17}f_H\colon\Sigma^{161}V(1)\to S^{23}$ has Adams filtration at least $9$.
\end{lemma}

\begin{proof}
Proposition~\ref{prop:bp6repair} constructs $f_H$ by the fixed Spanier--Whitehead duality
from a class of $\pi_{144}V(1)$ of Adams filtration $9$, which, as $V(1)$ is a connective finite spectrum, is a composite of
$9$ maps each inducing zero in mod~$3$ cohomology (Section~\ref{sec:towers}). Duality, multiplication by its normalising
unit, and suspension preserve this property (Section~\ref{sec:towers}), which proves the lemma.
\end{proof}

\begin{theorem}\label{thm:AF}
The obstruction $o\in\pi_{144}(M)$ of Definition~\ref{def:o}, where $M=V(1)\wedge\Lone$, has Adams filtration at least $9$.
\end{theorem}

\begin{proof}
Let $\ell=30$. Let $X'$ and $(S^{83})'$ be the Massey--Peterson towers of $S^{23}$ and $S^{83}$ of
Proposition~\ref{prop:A1}, and let $Y'=\Omega^{2\ell}(S^{83})'$. By Proposition~\ref{prop:A1}, the iterated double
suspension $E^{2\ell}\colon S^{23}\to\Omega^{2\ell}S^{23+2\ell}=\Omega^{60}S^{83}$ is covered by a map of towers
$\phi\colon X'\to Y'$ whose squares with the $p_s$ commute strictly. Let $Z'$ be the tower of $Z=\hofib(E^{2\ell})$
constructed above. (The spheres here are localised at $3$; Appendix~\ref{app:res} constructs these towers for the
localised spheres and applies the theorem of Harper and Miller on exhaustiveness to the ordinary spheres before passing
to the localisations, in the proof of Proposition~\ref{prop:A2}.)

We compare $Z$ with $F$. Let $W(m)$ be the fibre of the double suspension $S^{2m-1}\to\Omega^2S^{2m+1}$. Localised at $3$
the space $W(m)$ is $(6m-4)$-connected, since $\pi_jW(m)\cong\pi_{j+1}(\Omega^2S^{2m+1},S^{2m-1})$ and Toda shows that the
$3$-primary component of $\pi_i(\Omega^2S^{2m+1},S^{2m-1})$ is zero for $i<2mp-2=6m-2$~\cite[the proof of Theorem~13.4,
p.~176, using Corollary~13.2, p.~173; see also~(13.5), p.~176]{Toda}.
Let $F_i$ be the fibre of the iterated double suspension $S^{83}\to\Omega^{2i}S^{83+2i}$. The map
$S^{83}\to\Omega^{2i+2}S^{85+2i}$ is the composite of the iterated double suspension $S^{83}\to\Omega^{2i}S^{83+2i}$ with $\Omega^{2i}$ of the double suspension of
$S^{83+2i}=S^{2(42+i)-1}$, so there is a fibre sequence $F_i\to F_{i+1}\to\Omega^{2i}W(42+i)$, whose base is
$(248+4i)$-connected; as $F_0$ is a point, every $F_i$ is $248$-connected by induction. So the iterated double
suspension induces bijections $\pi_j(S^{83})\to\pi_j(\Omega^{2i}S^{83+2i})$ for $j\leq248$ and surjections for $j=249$.
Let $e\colon\Omega^{60}S^{83}=\Omega^{60}\Sigma^{60}S^{23}\to QS^{23}$ be the inclusion of the term $n=60$ of the telescope
of the spaces $\Omega^n\Sigma^nS^{23}$ (Section~\ref{subsec:goodwillie}). The homotopy groups of this telescope are the
colimits of those of its terms, as shown after~\eqref{eq:G}, and the terms with $n=60+2i$ are cofinal, so on $\pi_j$ the
map $e$ is the map from $\pi_{j+60}(S^{83})$ to $\operatorname{colim}_i\pi_{j+60}(\Omega^{2i}S^{83+2i})$. It is bijective
for $j\leq188$ and surjective for $j=189$, so the fibre of $e$ is $188$-connected. Let
$E^\infty\colon S^{23}\to QS^{23}$ be the natural map, the inclusion of the term $n=0$. The map $e$
satisfies $e\circ E^{2\ell}\simeq E^\infty$, through the first $60$ cylinders of the telescope, and therefore induces a
map of fibre sequences from $Z\to S^{23}\to\Omega^{60}S^{83}$ to $F\to S^{23}\to QS^{23}$. We call its first component
$g\colon Z\to F$ the comparison map. The homotopy fibre of $g$ is the loop space of the fibre of $e$, so $g$ is
$188$-connected, and it induces a bijection on $[K,-]$ for $K=\Sigma^{160}V(1)$, which has dimension $166$. Likewise $e_*\colon
[\Sigma K,\Omega^{60}S^{83}]\to[\Sigma K,QS^{23}]$ is a bijection, since $\dim\Sigma K=167$. (All these spaces are connected,
and we use the consequence of the compression lemma recalled in the proof of Lemma~\ref{lem:range}.) Let $\tilde f$ be the element
with $e_*\tilde f=f$, and let $\partial_Z\colon[\Sigma K,\Omega^{60}S^{83}]\to[K,Z]$ be the boundary map. By naturality of
the boundary maps, $g_*(\partial_Z\tilde f)=\partial f=o$.

We next show that $\tilde f$ has filtration at least $9$ in $Y'$. The filtration of $\tilde f$ in $Y'$ is the filtration in $(S^{83})'$ of its adjoint, an element of
$[L,S^{83}]$ with $L=\Sigma^{2\ell+1}K=\Sigma^{221}V(1)$. The image of this adjoint in $[L,QS^{83}]$ is the adjoint of $f$, whose stable
Adams filtration is at least $9$ by Lemma~\ref{lem:AFf}, so Lemma~\ref{lem:stab} gives the claim.

In the bidegree of $\tilde f$, the map from $E_2^9(Y')$ to the stable $E_2$-term, induced by the map of towers in the
proof of Lemma~\ref{lem:stab}, is the forgetful map from $\Ext_{\mathcal U}$ to $\Ext_A$, and it is an isomorphism by
Lemma~\ref{lem:stablerange}, as in that proof with $k=0$. By Proposition~\ref{prop:A1}, the map
$\phi_*\colon E_2^9(X')\to E_2^9(Y')$ is induced by the chain map $\sigma$. Hence the composite of $\phi_*$ with the map to the stable $E_2$-term is induced by the chain map of $A$-modules
$Q_*\to DQ_*\xrightarrow{u}R_*\to P_*(83)\to\Sigma^{60}\omega^{60}P_*(83)\to\Sigma^{60}P_*(23)$, formed with the unit of the
adjunction, the sign normalisation $u$ and the chain map $R_*\to P_*(83)$ of Lemma~\ref{lem:stabcomp}, the unit again and
$\Sigma^{60}\sigma$, with $Q_*$ and $D$ as in Lemma~\ref{lem:stabcomp}. This chain map lifts the identity of $N_{83}$, so by the comparison theorem and the isomorphism
$\Sigma^{60}\colon\Ext_A(N_{23},-)\cong\Ext_A(N_{83},\Sigma^{60}-)$ the composite is the forgetful map $\Ext^9_{\mathcal U}\to\Ext^9_A$ for $S^{23}$, which is the suspension homomorphism of
Proposition~\ref{prop:D} and is surjective by (D). Hence $\phi_*$ is surjective in this bidegree. By Proposition~\ref{prop:lead}, $\partial_Z\tilde f$
has filtration at least $11$ in $Z'$.

We now pass to the tower of Proposition~\ref{prop:A2}. Let $V_s=\hofib(X_s\to Y_s)$, $U_s=\Omega^2V_s$, and
$U=\Omega^2Z$. Since $\phi$ commutes strictly with the $p_s$, the maps $p_{s+1}\colon X_{s+1}\to X_s$ induce maps
$Z_{s+1}\to V_s$, compatible with the maps from $Z$. As $\partial_Z\tilde f$ has filtration at least $11$ in $Z'$, it is
null in $Z_{10}$, so its double adjoint $b\colon K_{--}\to U$, where $K_{--}=\Sigma^{158}V(1)$, is null in $U_9$. Let
$U^\sharp$ be the tower under $U$ with $U^\sharp_\sigma=U_{\sigma+1}$. Then $b$ has filtration at least $9$ in $U^\sharp$,
and by Proposition~\ref{prop:A2} the tower $U^\sharp$ satisfies (iv) and (v) in degrees at most $184$, hence below
$\dim K_{--}+2\cdot9=182$.

Let $T=\Omega^\infty\Sigma^{22}\Lone$. After localisation at $3$, $\Lone$ is bounded below, of finite type and
$46$-connected (Lemma~\ref{lem:Lbottom} and its proof), so $H^*(\Sigma^{22}\Lone)$ is of finite type and vanishes
below degree $69$, by the Hurewicz theorem~\cite[Chapter~6, Theorem~9, p.~91]{Margolis} and the universal coefficient
sequence~\cite[Chapter~6, Proposition~4(b), p.~88]{Margolis}. Let $Q_*$ be a minimal free resolution of this module.
Then $Q_s$ is of finite type and generated in degrees at least $69+s$. Indeed, $Q_0$ is generated in the degrees of
generators of $H^*(\Sigma^{22}\Lone)$; and, by minimality, the differential maps $Q_{s+1}$ into $\bar AQ_s$, where
$\bar A$ is the augmentation ideal, and its kernel, the image of $Q_{s+2}$, into $\bar AQ_{s+1}$, so it is injective on
the span of a set of generators of $Q_{s+1}$, and $\bar AQ_s$ vanishes in degrees at most $69+s$. Margolis's
construction, which applies here as in the proof of Lemma~\ref{lem:stabcomp}, gives an Adams tower of
$\Sigma^{22}\Lone$ realising $Q_*$; let $T'$ be its tower (Section~\ref{sec:towers}) with $c=69$, a tower under $T_{\mathcal R}=\mathcal R\Sigma^{22}\Lone$,
with the weak equivalence $\nu\colon T_{\mathcal R}\to T$. By property
(i) there, $T'_0$ and the bases $B_s$ of its classifying maps are generalised Eilenberg--MacLane spaces with
factors $K(\Z/3,m)$, $m\geq69$ for $T'_0$ and $m\geq70$ for the $B_s$. By property (ii), the filtration of $T'$
on $[K,T_{\mathcal R}]=[K,T]$ is the Adams filtration of the adjoint, and so of the corresponding element of $\pi_{144}(M)$
under~\eqref{eq:G}, since Spanier--Whitehead duality preserves Adams filtration (Section~\ref{sec:towers}). Applying
$\Omega^2$ gives a tower $\Omega^2T'$ under $\Omega^2T_{\mathcal R}$ of the same kind: $\Omega^2$ carries the homotopy fibre of a map to that of its double
loop, and $\Omega^2T'_0$, $\Omega^2B_s$ and $\Omega^3B_s$ are weakly equivalent to products of spaces $K(\Z/3,m)$ with
$m\geq67$~\cite[p.~395]{Hatcher}. Let $\Gamma\colon F^c\to F$ and $\varphi\colon F^c\to T$ be as in Lemma~\ref{lem:range}. Choose a CW approximation
$\zeta\colon Z^c\to Z$~\cite[Example~4.14, p.~353]{Hatcher}, a map $g'\colon Z^c\to F^c$ with $\Gamma g'\simeq g\zeta$, and a map
$\varphi'\colon F^c\to T_{\mathcal R}$ with $\nu\varphi'\simeq\varphi$, which exist as $\Gamma$ and $\nu$ are weak equivalences
and $Z^c$ and $F^c$ are CW complexes~\cite[Proposition~4.22, p.~357]{Hatcher}, all based, with vertices as base points
(a map from a CW complex into a path-connected space is homotopic to a based one, by homotopy extension, \emph{op.\
cit.}, proof of Proposition~4A.2, p.~422), and a based CW approximation $\zeta'\colon U^c\to\Omega^2Z^c$~\cite[Example~4.14, p.~353]{Hatcher}.
Then $\Omega^2\zeta\circ\zeta'\colon U^c\to U$ is a weak equivalence, and Lemma~\ref{lem:lift}, with $D=164$ and $n=9$,
applied to the map $\Omega^2(\varphi'g')\circ\zeta'\colon U^c\to\Omega^2T_{\mathcal R}$ and the towers $U^\sharp$ and
$\Omega^2T'$, shows that the image of $b$ in $[K_{--},\Omega^2T_{\mathcal R}]$ is null in $\Omega^2T_8$. By adjunction,
the image of $\partial_Z\tilde f$ in $[K,T_{\mathcal R}]$ is null in $T_8$, that is, it has filtration at least $9$ in $T'$.
Under $\nu$ this image is $\varphi_*\Gamma_*^{-1}(g_*\partial_Z\tilde f)=\varphi_*\Gamma_*^{-1}(o)$, which corresponds to $o$
under~\eqref{eq:G}. Hence $o$ has Adams filtration at least $9$.
\end{proof}

\section{The obstruction vanishes}\label{sec:vanishing}

In this section, we prove Theorem~\ref{thm:desusp}. By Theorem~\ref{thm:AF} it suffices to show that no nonzero
class of filtration at least $9$ in stem $144$ survives to $E_\infty$ in the Adams spectral sequence of $M$. By (F3)
the candidates are $c_9$, $c_{10}$, $c_{11}$ and the generators of $(144,16)$ and $(144,17)$. We first transport the
differential of Lemma~\ref{lem:BP} from $V(1)$ to $M$ along the bottom cells of $\Lone$, then show that two classes in stem $143$ must be hit, and finally count the possible sources.

\subsection{A differential from the bottom cells}\label{subsec:d3}
Recall the classes $w_{59}=h_1\iota_{48}$, $y_{80}=v_2^2\iota_{48}$, $x_{109}=b_0^5w_{59}$ and $y_{110}=b_0^3y_{80}$ of
Section~\ref{subsec:data}.

\begin{lemma}\label{lem:d3}
In the Adams spectral sequence of $M=V(1)\wedge\Lone$, the class $y_{80}=v_2^2\iota_{48}$ survives to $E_3$, and
$d_3(y_{80})=\lambda b_0^2w_{59}$, where $w_{59}=h_1\iota_{48}$ and $\lambda$ is the scalar of Lemma~\ref{lem:BP}.
Consequently, $d_3(y_{110})=\lambda x_{109}$.
\end{lemma}

\begin{proof}
Let $L^{(48)}=\Sigma^{47}V(0)$, and let $j\colon L^{(48)}\to\Lone$ be the map of Lemma~\ref{lem:Lbottom}, which induces
an isomorphism on mod $3$ cohomology in degrees $47$ and $48$, where $H^*\Lone$ has the classes $\theta u$ and $\theta y$ in the
notation of Section~\ref{subsec:cell48}, with $j^*(\theta y)=q_0^*(\iota_{48})$. Let $Q=V(1)\wedge L^{(48)}$, and let $i=V(1)\wedge j\colon Q\to M$. Since
$B$ has no nonzero element of degree $1$, the $B$-module $H^*L^{(48)}$ is the direct sum of two copies of $\F_3$, in degrees $47$ and $48$.
By~\eqref{eq:change-of-rings},
\[
 E_2(Q)=E_2(V(1))[47]\oplus E_2(V(1))[48],
\]
where $[k]$ marks the summand of the cell in dimension $k$. Let $q\colon Q\to\Sigma^{48}V(1)$ be $V(1)$ smashed with the
projection $q_0$ of $L^{(48)}$ onto its top cell. On $E_2$, $q$ induces the projection onto the summand $E_2(V(1))[48]$, since $q^*$ is the inclusion of the summand
of $H^*L^{(48)}$ in degree $48$ and~\eqref{eq:change-of-rings} is natural in $Z$.

The class $v_2^2[48]$ lies in bidegree $(80,2)$ of $E_2(Q)$, and its $d_2$ would lie in bidegree $(79,4)$, which is
$(31,4)_{V(1)}[48]\oplus(32,4)_{V(1)}[47]=0$ (Lemma~\ref{lem:V1}). Hence $v_2^2[48]$ survives to $E_3$. By
Lemma~\ref{lem:BP} and naturality, $q_*d_3(v_2^2[48])=d_3(v_2^2)=\lambda h_1b_0^2$. The $[47]$-summand of the
bidegree $(79,5)$ is $(32,5)_{V(1)}=0$, and $h_1b_0^2[48]$ is not a $d_2$-boundary, since the bidegree $(80,3)$ of $Q$ is
$(32,3)_{V(1)}[48]\oplus(33,3)_{V(1)}[47]=0$
(Lemma~\ref{lem:V1}). In the target of $q_*$ the incoming $d_2$ source is also zero, being $(32,3)_{V(1)}$. So $q_*$
is injective on $E_3(Q)$ in bidegree $(79,5)$. Hence
\[
 d_3\bigl(v_2^2[48]\bigr)=\lambda h_1b_0^2[48].
\]

The projection $N\to\Sigma^{48}\F_3$ of Proposition~\ref{prop:compare} factors through $j^*\colon N\to H^*L^{(48)}$, followed by
the projection onto the summand in degree $48$. Hence $i_*(\bar x[48])=\bar x\iota_{48}$ for every $\bar x\in E_2(V(1))$. In
particular, $i_*(v_2^2[48])=y_{80}$ and $i_*(h_1b_0^2[48])=b_0^2w_{59}$, which is nonzero by (F1) and is not a
$d_2$-boundary, since $(80,3)=0$. The class $y_{80}$ survives to $E_3$, since its $d_2$ lies in $(79,4)=0$, and by
naturality
\[
 d_3(y_{80})=i_*d_3\bigl(v_2^2[48]\bigr)=\lambda b_0^2w_{59}\neq0 .
\]

Finally, $b_0$ is a permanent cycle (Lemma~\ref{lem:sphere}), so $d_3(b_0^3x)=b_0^3d_3(x)$ for every $x\in E_3(M)$. The
class $y_{110}$ survives to $E_3$, since its $d_2$ lies in $(109,10)=0$, and $x_{109}$ is not a $d_2$-boundary, since $(110,9)=0$, by
(F2). With $x=y_{80}$ we obtain $d_3(y_{110})=\lambda b_0^5w_{59}=\lambda x_{109}$.
\end{proof}

\subsection{Two classes that must be hit}\label{subsec:forced}
Recall from Proposition~\ref{prop:data} the classes $T_{13}=b_1x_{109}$, $T_{14}=h_0b_0^3u_{110}$ and $T_{15}=b_0^6w_{83}$,
which span $(143,13)$, $(143,14)$ and $(143,15)$.

\begin{lemma}\label{lem:forced}
In the Adams spectral sequence of $M$, each of the classes $T_{14}=h_0b_0^3u_{110}$ and $T_{15}=b_0^6w_{83}$ of
Proposition~\ref{prop:data}(F4) is hit by a differential $d_r$ with $r\leq5$.
\end{lemma}

\begin{proof}
For $T_{15}$, the class $w_{83}\in(83,3)$ is a permanent cycle, since its differentials lie in $(82,s)$ with $s\geq5$,
which vanish by (F5). By Lemma~\ref{lem:sphere}, $z$ survives to $E_6$ with $d_6(z)=\pm b_0^6$, and $w_{83}$, being a permanent cycle, also
survives to $E_6$. Hence, by the Leibniz rule, $d_6(zw_{83})=\pm b_0^6w_{83}$ in $E_6$. But $zw_{83}=0$ already in $E_2$ by (F6), so $b_0^6w_{83}=0$ in $E_6$. As a product of
permanent cycles, $T_{15}=b_0^6w_{83}$ supports no differential; since it is nonzero in $E_2$ by (F4) and zero in $E_6$,
it is hit by some $d_r$ with $r\leq5$.

For $T_{14}$, the differentials of $u_{110}\in(110,7)$ lie in $(109,7+r)$. For $r=2,3$ these groups vanish by (F2). For
$r=4$ the group $(109,11)$ is spanned by $x_{109}$, which is zero in $E_4$ because $d_3(y_{110})=\lambda x_{109}$
(Lemma~\ref{lem:d3}). So $u_{110}$ survives to $E_5$, and $d_5(u_{110})\in(109,12)=0$ by (F2). By
Lemma~\ref{lem:sphere}, $b_1$ survives to $E_5$ with $d_5(b_1)=\pm h_0b_0^3$, so in $E_5$
\[
 d_5(b_1u_{110})=\pm h_0b_0^3u_{110}\pm b_1d_5(u_{110})=\pm T_{14}.
\]
Here $h_0b_0^3u_{110}$ is the product in $E_5$ of the class of $h_0b_0^3$ in $E_5$ of the sphere with the class of $u_{110}$,
so $T_{14}$ is a $d_r$-cycle for $r\leq4$, and in $E_5$ it is a $d_5$-boundary (it may already be zero there). Hence $T_{14}$ is hit by some $d_r$ with $r\leq5$.
\end{proof}

\subsection{Proof of Theorem~\ref{thm:desusp}}\label{subsec:proofC}
By (F3) and (F4), a differential $d_r$ with $r\leq5$ that hits $T_{13}$, $T_{14}$ or $T_{15}$ has one of the following
sources, where $T\leftarrow c\,(d_r)$ means that $d_r(c)$ may be a nonzero multiple of $T$:
\begin{align*}
 T_{13}&\leftarrow c_{11}\,(d_2),\ c_{10}\,(d_3),\ c_9\,(d_4),\ \text{a class of }(144,8)\,(d_5);\\
 T_{14}&\leftarrow c_{11}\,(d_3),\ c_{10}\,(d_4),\ c_9\,(d_5);\\
 T_{15}&\leftarrow c_{11}\,(d_4),\ c_{10}\,(d_5).
\end{align*}
All bidegrees involved other than $(144,8)$ are at most one-dimensional, and spanned by these classes, so a class among
$c_9$, $c_{10}$, $c_{11}$, $T_{13}$, $T_{14}$, $T_{15}$ that supports or receives a nonzero differential is gone from the
next page.
The class $c_{10}=b_1y_{110}$ survives to $E_3$, since its $d_2$ lies in $(143,12)$, which is zero by (F4). By
Lemma~\ref{lem:sphere}, $b_1$ survives to $E_5$, so $d_2(b_1)=d_3(b_1)=0$, and by Lemma~\ref{lem:d3} and the Leibniz rule,
in $E_3$,
\[
 d_3(c_{10})=d_3(b_1y_{110})=\pm b_1\,d_3(y_{110})=\pm\lambda b_1x_{109}=\pm\lambda T_{13}
\]
(Proposition~\ref{prop:data}). Hence $T_{13}$ is zero in $E_4$, being hit by $c_{11}$ through $d_2$ or by $c_{10}$ through
$d_3$. By
Lemma~\ref{lem:forced}, $T_{14}$ and $T_{15}$ are hit by differentials $d_r$ with $r\leq5$, so by the table above their
sources lie among $c_9$, $c_{10}$ and $c_{11}$. A class of these at most one-dimensional bidegrees supports at most one nonzero
differential, so the three nonzero classes $T_{13}$, $T_{14}$ and $T_{15}$ are hit from three different sources, and
$c_9$, $c_{10}$ and $c_{11}$ all support nonzero differentials; in particular they are nonzero. Hence $E_\infty$ vanishes in
the bidegrees $(144,9)$, $(144,10)$ and $(144,11)$.

It remains to consider $(144,16)$ and $(144,17)$. Let $w'_{84}=b_0k_0\iota_{48}\in(84,4)$ and
$w''_{84}=b_0^2v_2\iota_{48}\in(84,5)$. Their differentials lie in $(83,s)$ with $s\geq6$, which vanish by (F5), so they are
permanent cycles. By Lemma~\ref{lem:sphere}, $d_6(zw)=\pm b_0^6w$ in $E_6$ for $w=w'_{84},w''_{84}$. If $zw\neq0$ in $E_6$,
this differential exhibits $b_0^6w$ as a $d_6$-boundary. If $zw=0$ in $E_6$, then $b_0^6w=\pm d_6(zw)=0$ in $E_6$, so the permanent
cycle $b_0^6w$ was hit by an earlier differential. In both cases the classes $b_0^6w'_{84}$ and $b_0^6w''_{84}$, which span
$(144,16)$ and $(144,17)$ by (F3), are boundaries.

By (F3) and the two preceding paragraphs, $E_\infty^{s,144+s}(M)=0$ for all $s\geq9$. As $V(0)\wedge\Lone$ and $M$ are
built from $\Lone$ by the cofibre sequences of $3$ and $v_1$ (Section~\ref{subsec:V1}), the long exact
sequences~\cite[Chapter~2, pp.~21 and~23]{Margolis} show that the homotopy groups of $M$, like those of $\Lone$
(Section~\ref{subsec:goodwillie} and Lemma~\ref{lem:Lbottom}), are finite $3$-groups, zero in degrees at most $46$. In particular $M$ is connective. As $M$ is connective and its homotopy groups are finite $3$-groups, for every mod~$3$
Adams resolution $(X_s)$ of $M$ the homotopy inverse limit of the resolution spectra $X_s$ is
contractible~\cite[Lemma~2.1.16, p.~47]{Ravenel}. We take one whose layers are locally finite wedges of suspensions of
$H\F_3$, as in Section~\ref{sec:towers}. Hence, if
$F^s$ denotes the image of $\pi_{144}(X_s)$ in $\pi_{144}(M)$, the subgroup of elements of Adams filtration at least $s$,
then $F^s/F^{s+1}\cong E_\infty^{s,144+s}(M)$ and the intersection of the groups $F^s$ is
zero~\cite[Lemma~2.1.12, p.~46]{Ravenel}. The groups $F^s$ coincide for $s\geq18$, because $E_2^{s,144+s}(M)=0$ for
$s\geq18$ by (F3). Hence $F^{18}=0$. Since $F^s/F^{s+1}\cong E_\infty^{s,144+s}(M)=0$ for $9\leq s\leq17$, it follows that $F^9=0$. By
Theorem~\ref{thm:AF}, the obstruction $o=\partial f$ of Definition~\ref{def:o} lies in $F^9$. Hence $o=0$, and by the exactness statement after Definition~\ref{def:o}, $f$ comes from a map of
spaces $\Sigma^{161}V(1)\to S^{23}$. \qed

\begin{remark}\label{rem:144-8}
Our vanishing argument covers filtrations at least nine. Without (D) the proof of Theorem~\ref{thm:AF} gives only eight, leaving
$(144,8)$ to consider.
\end{remark}

\section{Proofs of the main results}\label{sec:main}

In this section, we deduce Theorem~\ref{thm:main.thm.A} and Corollary~\ref{cor:main.cor.B} from
Theorems~\ref{thm:desusp} and~\ref{thm:seed}, and we assemble Theorem~\ref{thm:main.thm.D} from the results of
Section~\ref{sec:seed}. We first show that all the stable maps $f\circ v^s$, $s\geq0$, come from maps of spaces, then compose the
resulting maps of spheres with the seed $\Sigma_{30}$, and finally show that the composites are nonzero by mapping them to
the homotopy of the ring spectrum $\tmf$ of topological modular forms.

\begin{corollary}\label{cor:family}
Let $f=\Sigma^{17}f_H$ be the stable map of Theorem~\ref{thm:desusp}. Localised at $3$, for every $s\geq0$ the stable map
$f\circ v^s\colon\Sigma^{161+144s}V(1)\to S^{23}$, where $v^s$ is the $s$-fold composite of suspensions of $v$, comes from a
map of spaces.
\end{corollary}

\begin{proof}
The space $\Sigma^{161}V(1)$ is $160$-connected, and $\Sigma^{305}V(1)$ has dimension $311<2\cdot161-2$. By the
Freudenthal suspension theorem~\cite[Chapter~1, Theorem~4, p.~6]{Margolis}, the stable map $v$ is therefore represented by a map of spaces
$v'\colon\Sigma^{305}V(1)\to\Sigma^{161}V(1)$. For $s=0$ the corollary is Theorem~\ref{thm:desusp}. For $s\geq1$, the composite
\[
 v'\circ\Sigma^{144}v'\circ\cdots\circ\Sigma^{144(s-1)}v'\colon\Sigma^{161+144s}V(1)\longrightarrow\Sigma^{161}V(1)
\]
is a map of spaces representing $v^s$, since stabilisation is a functor that commutes with suspension up to a natural
equivalence~\cite[Chapter~1, \S2, p.~7, and Proposition~6(a)]{Margolis}. Composing it with the map of spaces $\Sigma^{161}V(1)\to S^{23}$ of
Theorem~\ref{thm:desusp} gives a map of spaces representing $f\circ v^s$.
\end{proof}

\begin{lemma}\label{lem:tmf}
Let $\widetilde\beta_{9t+1}\in\pi^s_{144t+10}$ be the element~\eqref{eq:beta}. For every $t\geq0$, the product
$\beta_1^3\widetilde\beta_{9t+1}\in\pi^s_{144t+40}$ is nonzero.
\end{lemma}

\begin{proof}
Let $h\colon\pi_*^s\to\pi_*\tmf_{(3)}$ be the ring homomorphism
induced by the unit. Suppose first that $t\geq1$. By Lemma~\ref{lem:bp6ell}, the elliptic
detector of the comparison class $c_t=\nu v^tv_2$ is a nonzero
multiple of $\Delta^{6t}\beta$. The proof of that lemma uses the maps constructed in
Appendix~\ref{app:bp6repair} and a direct calculation of coefficients, and does not appeal to
the existence of a previously chosen beta family.

Bauer's calculation shows that $\pi_{144t+10}\tmf_{(3)}=\Z/3$, generated by $\Delta^{6t}\beta$,
and that its only nonzero associated-graded term lies in filtration $2$~\cite[Section~6,
pp.~21--22 and Figures~1--2]{Bauer}. Indeed, in positive filtration the associated graded
group of $\pi_*\tmf_{(3)}$ has a basis over $\F_3[\Delta^3]$ in stems $3,10,13,20,27,30,37,40$, of which only
$10$ is congruent to $10$ modulo $72$, and the modular forms, which have filtration zero, lie in
degrees divisible by $4$. The difference
$\widetilde\beta_{9t+1}-c_t$ has BP filtration at least $4$, so its image in $\pi_{144t+10}\tmf_{(3)}$ has elliptic
filtration at least $4$, by the comparison of spectral sequences in the proof of Lemma~\ref{lem:bp6ell}, and is
therefore zero. Thus
$h(\widetilde\beta_{9t+1})=u_t\Delta^{6t}\beta$, with $u_t\ne0$.
For $t=0$ we use $\widetilde\beta_1=\beta_1$ directly.

It remains to show that $h(\beta_1^3\widetilde\beta_{9t+1})\neq0$ for $t\geq0$. The elements $\beta_1$ and
$\widetilde\beta_{9t+1}$ have Adams--Novikov filtration at least $2$, with representatives $\beta_1$ and $\beta_{9t+1}$ in
filtration $2$ (Proposition~\ref{prop:bp6repair}(c) for $t\geq1$, and Lemma~\ref{lem:bp6ell} with $t=0$ for $\widetilde\beta_1=\beta_1$, up to a unit). The $MU_{(3)}$- and
$BP$-based Adams--Novikov spectral sequences of the sphere are multiplicative, and the product of homotopy groups induces
that of their $E_\infty$-terms~\cite[p.~179, Theorem~4.7.4(b), p.~183, its proof, p.~184, and Corollary~4.7.5,
p.~184]{Kochman}. The map $g\colon MU_{(3)}\to BP$ of the proof of Lemma~\ref{lem:bp6ell} is a map of ring spectra, so
it induces a map of Hopf algebroids, which preserves the pairing of cobar complexes~\cite[(A1.2.15), p.~314]{Ravenel}, and
it carries $MU_{(3)}$-detectors to $BP$-detectors; in filtration $2$ no $BP$-differential arrives, so $g$ carries
representatives of the $MU_{(3)}$-detectors of $\beta_1$ and $\widetilde\beta_{9t+1}$ to $\beta_1$ and $\beta_{9t+1}$
themselves. Hence $\beta_1^3\widetilde\beta_{9t+1}$ has Adams--Novikov filtration at least $8$, and the image under $g$
of a representative of its filtration-eight image in the $MU_{(3)}$-based spectral sequence is $\beta_1^3\beta_{9t+1}$. By the comparison of
spectral sequences in the proof of Lemma~\ref{lem:bp6ell}, $h(\beta_1^3\widetilde\beta_{9t+1})$ has elliptic filtration
at least $8$, and its class in filtration $8$ is represented by a unit multiple of $\Phi(\beta_1^3\beta_{9t+1})$, where
$\Phi$ is the map of $E_2$-terms of that proof. As $\Phi$ is also induced by a map of Hopf algebroids,
$\Phi(\beta_1^3\beta_{9t+1})=\Phi(\beta_1)^3\Phi(\beta_{9t+1})$,
and by Lemma~\ref{lem:bp6ell} and its proof, $\Phi(\beta_1)$ and $\Phi(\beta_{9t+1})$ are nonzero multiples of $\beta$ and
$\Delta^{6t}\beta$. So this class is a nonzero multiple of $\Delta^{6t}\beta^4$. It is nonzero in $E_\infty$, since in
positive filtration the associated graded group of $\pi_*\tmf_{(3)}$ is free over $\F_3[\Delta^3]$, as recalled above,
and $\beta^4$ survives in stem $40$, in filtration $8$~\cite[pp.~21--22 and Figures~1--2]{Bauer}. Hence
$h(\beta_1^3\widetilde\beta_{9t+1})$ does not have elliptic filtration at least $9$; in particular it is nonzero, and so is
$\beta_1^3\widetilde\beta_{9t+1}$.
\end{proof}

\begin{proof}[Proof of Theorem~\ref{thm:main.thm.A}]
For $t=0$, the star sphere $\Sigma_{40}=h_{33}(b_{40})$ for $\rho_{33}$ has order three and is exotic, since
$P(\Sigma_{40})\neq0$ (Theorem~\ref{thm:seed}). Now let $t\geq1$ and let $s=t-1$. The element $v_2\in\pi_{16}V(1)$ is represented, by the Freudenthal suspension theorem~\cite[Chapter~1, Theorem~4, p.~6]{Margolis}, by
a map of spaces $S^{177+144s}\to\Sigma^{161+144s}V(1)$. Composing it with the map of spaces of
Corollary~\ref{cor:family} gives, localised at $3$, a map of spaces
\[
 x_t\colon S^{177+144s}\longrightarrow S^{23},
\]
whose stable class is $f_H\circ v^s\circ v_2=\widetilde\beta_{9t+1}\in\pi^s_{144t+10}$, by~\eqref{eq:beta}. The group
$\pi_{144t+33}(S^{23})$ is finite by Serre's theorem~\cite{Serre}, \cite[Theorem~1.1.8, p.~3]{Ravenel}, so its localisation at $3$ is its $3$-primary component. We take $x_t$ in that
component. It is then a map of spheres defined without localisation, and $\widetilde\beta_{9t+1}$ lies in the $3$-primary component
of $\pi^s_{144t+10}$.

Let $b_{30}\in\pi_{26}S^3$ be the class of Section~\ref{sec:seed}, so that $\Sigma_{30}=h_{23}(b_{30})$ and
$P(\Sigma_{30})=\pm\beta_1^3$ by Theorem~\ref{thm:seed}. Since $x_t\in\pi_{33+144t}S^{23}$ is a map from a sphere to $S^{23}$
with stable class $\widetilde\beta_{9t+1}$, Corollary~\ref{cor:rangefree} applies with $k=23$, $b=b_{30}$ and $\gamma'=x_t$, its
stem (called $t$ in that corollary) being $144t+10$, and gives the star sphere
\[
 \Sigma_{40+144t}=h_{33+144t}\bigl(b_{30}\circ(x_t\wedge\iota_3)\bigr),
\]
of dimension $7+23+144t+10=40+144t$, for the representation $\rho_{33+144t}=(33+144t)R_0\oplus Q_1\oplus R_2$ of Theorem~\ref{thm:main.thm.A}, with
\[
 P(\Sigma_{40+144t})=\pm\beta_1^3\cdot\widetilde\beta_{9t+1}\in\coker\J_{40+144t}.
\]
By Lemma~\ref{lem:tmf}, $\beta_1^3\widetilde\beta_{9t+1}\neq0$, and it has order three, since $3\beta_1=0$, so it lies in the
$3$-primary component of $\pi^s_{40+144t}$. The $3$-primary image of $\J$ lies in stems of the form
$4j-1$~\cite[Theorem~1.1.13, p.~5]{Ravenel}, since $\pi_k\SO$ is $0$ or $\Z/2$ for the other $k\geq1$ by Bott periodicity~\cite[Corollary~(1.5), p.~314, and p.~315]{Bott}. As $40+144t$ is even, $\beta_1^3\widetilde\beta_{9t+1}$ does not lie in
$\im\J_{40+144t}$. Hence $P(\Sigma_{40+144t})\neq0$, and $\Sigma_{40+144t}$ is exotic. Since $3b_{30}=0$ and
$x_t\wedge\iota_3$ is a suspension, precomposition with $x_t\wedge\iota_3$ is additive, so
$3\bigl(b_{30}\circ(x_t\wedge\iota_3)\bigr)=(3b_{30})\circ(x_t\wedge\iota_3)=0$, and $3\Sigma_{40+144t}=0$ since
$h_{33+144t}$ is a homomorphism. As $\Sigma_{40+144t}\neq0$, it has order three.
\end{proof}

\begin{proof}[Proof of Corollary~\ref{cor:main.cor.B}]
By Theorem~\ref{thm:main.thm.A}, for every $t\geq0$ there is an exotic star sphere of dimension $40+144t$. By
Theorem~\ref{thm:curvature-general} it carries a metric of strictly positive sectional curvature.
\end{proof}

\begin{proof}[Proof of Theorem~\ref{thm:main.thm.D}]
By Theorem~\ref{thm:odd}, every homotopy $13$-sphere and every homotopy $23$-sphere of order three is a star sphere.
Let $n\in\{20,30,40,50\}$. By Corollary~\ref{cor:seed}, the $3$-primary part of $\Theta_n$ has order three and is
generated by the star sphere $\Sigma_n=h_{n-7}(b_n)$ of Theorem~\ref{thm:seed}. The values of $h_{n-7}$ are values of the
homomorphism $R_\rho$ of Section~\ref{subsec:star} for $\rho=(n-7)R_0\oplus Q_1\oplus R_2$, and these values form a
subgroup of $\Theta_n$ that consists of star spheres. Hence every element of the $3$-primary part of $\Theta_n$, being a
multiple of $\Sigma_n$, is a star sphere. Since $\Theta_{30}\cong\Z/3$~\cite[Table~1, p.~113]{IWX}, $\Theta_{30}$ is its
own $3$-primary part, so every homotopy $30$-sphere is a star sphere. By Theorem~\ref{thm:curvature-general}, every star
sphere of dimension $30$ admits a Riemannian metric of strictly positive sectional curvature.
\end{proof}

\appendix
\section{The towers of the spheres and of the fibre of an iterated double suspension}\label{app:res}

In this appendix we construct the towers of $S^{23}$ and $S^{83}$, the map of towers over the iterated double suspension, and
the map to the stable Adams tower that Section~\ref{sec:filtration} uses, and we prove the cohomological conditions on
the tower of the fibre that the proof of Theorem~\ref{thm:AF} needs. Throughout, $p=3$, $\omega$ denotes the algebraic
loop functor on unstable modules, left adjoint to $\Sigma$ (proof of Lemma~\ref{lem:stablerange}), so that $\omega^aM$
is the maximal unstable quotient of $\Sigma^{-a}M$~\cite[p.~69]{HM}, with left derived functors $\omega_i^a$ of its iterates
$\omega^a$, and we write $\Omega$ only for topological loops. We write $F(d)$ for the free unstable module on one
generator of degree $d$ and $N_d$ for $\F_3$ in degree $d$; then $\omega F(d)=F(d-1)$ and $\omega N_d=N_{d-1}$ for
$d\geq2$, and $H^*(S^d;\F_3)=U(N_d)$ for $d$ odd, where $U$ is the free unstable algebra functor. As in
Section~\ref{sec:filtration}, the spheres are localised at $3$; the one result we use that is stated for finite
complexes, the theorem of Harper and Miller on p.~69 of~\cite{HM}, we apply to the ordinary spheres and then pass to the
localisations (proof of Proposition~\ref{prop:A2}). Spaces of CW type and generalised Eilenberg--MacLane spaces are as in
Section~\ref{sec:towers}.

\emph{On the literature.} Unstable Adams towers of odd spheres with $E_1$-term the lambda complex $\Lambda(m)$, and maps
of such towers over the double suspension inducing $\Lambda(m)\subset\Lambda(m+2)$, are used
in~\cite[p.~538 and proof of Proposition~2.24, p.~543]{Tho}, with a reference to~\cite{BCKQRS}, which concerns the
lower central series spectral sequence. At the prime $2$, Mahowald and Thompson point out that the proof
of~\cite[Proposition~4.10 and its proof, pp.~82--83]{MahowaldImJ} constructs the tower of the fibre of the double suspension but uses properties of
the $E_2$-term of the lambda complex, and they repair the argument at the level of
$E_2$-terms~\cite[p.~302]{MahowaldThompson87}. We could not find a proof at odd primes of the statement about towers,
and we do not use it. Instead, we construct the towers from chosen resolutions and construct the comparison maps directly.

\emph{On the sources.} We use the results of Harper and Miller~\cite{HM} as published, and record where they are given
in outline or by reference. The proof of~\cite[Theorem~2.3, p.~73]{HM} is given in outline (\emph{op.\ cit.}, pp.~76--78); in it the
filtration on p.~77 with $F^{-1}=\F_p\oplus Q$ and $F^{-n}=(F^{-1})^n$ is a filtration of $U(Q)$, pulled back along the
natural map $\overline U_R(G)\to U(Q)$, not of $U(G)$ as printed. The geometric exact couple~\cite[(2.11), p.~76]{HM} is related
to the Eilenberg--Moore spectral sequence by reference to Smith (\emph{op.\ cit.}, p.~76), who does not identify his
spectral sequence with that of Eilenberg and Moore~\cite[p.~52, Remark~(1)]{SmithLNM}, and the odd-primary
differential~(2.17) is quoted from Smith, cited there as Proposition~4.4, p.~85, the reduction whose formula
is~\cite[Proposition~4.6, p.~87]{SmithLNM}. Addendum~2.10 of~\cite{HM} assumes the conditions of Theorem~2.3 for $f$,
that $B$ and $B_0$ are $2$-connected, and that $\Omega_1Q(\Omega f)=0$; we apply it only when the conditions of
Theorem~2.3 also hold for $\Omega f$. In our applications, to the iterated loops $\Omega^jf$, these hold
by~\cite[Example~2.7(b), p.~74]{HM}, since $\Omega^jf$ is a loop map into a product of Eilenberg--MacLane spaces $K(F)$
with $F$ free, and $\Omega_1$ vanishes on submodules of free modules; and the spaces $\Omega^jB$ and $\Omega^jB_0$
are $2$-connected, since in our only application, in the proof of Lemma~\ref{lem:stabcomp}, they are at least
$83$-connected. The existence of Massey--Peterson
towers~\cite[Theorem~3.8, p.~80]{HM} is attributed there to Massey and Peterson~\cite{MasseyPeterson}, whose memoir works
at the prime~$2$, and Harper and Miller also credit Barcus~\cite{Barcus}; at odd primes we rely
on~\cite[Theorem~2.1.4, p.~17]{HarperMem}, and we prove the property (DK) that we need below. The exhaustiveness of the
filtrations is asserted in the theorem on p.~69 of~\cite{HM} without separate proof, and Lemma~2.2 and some standard facts
about unstable modules (\emph{op.\ cit.}, \S1 and p.~72) are stated there without proof.

\subsection{Massey--Peterson towers}
Let $X$ be a simply connected space of finite type with $H^*X=U(M)$, and let $P_*\to M$ be a resolution of $M$ by free
unstable modules of finite type with $P_s$ zero in degrees at most $s+1$. By~\cite[(3.1)--(3.3), p.~79, and
Theorem~3.8, p.~80]{HM} and~\cite[Theorem~2.1.4, p.~17]{HarperMem}, which works at odd primes, there is a tower
$X'=\{X_s\}$ under $X$ of principal fibrations
\[
 K(\omega^sP_s)\xrightarrow{\ i_s\ }X_s\xrightarrow{\ p_s\ }X_{s-1},\qquad
 X_{s+1}=\hofib\bigl(k_s\colon X_s\to K(\omega^sP_{s+1})\bigr),\qquad X_0=K(P_0),
\]
with maps $j_s\colon X\to X_s$ lifting each other, that is, $p_sj_s=j_{s-1}$, such that $k_s\circ i_s=K(\omega^s\partial_s)$. For $s\geq1$, $i_s$ is the
Barratt--Puppe boundary map (denoted $\partial_s$ in~\cite[(3.2)--(3.3), p.~79]{HM}), and $k_s$ is defined as in~\cite[p.~82]{HM}, for a
chosen splitting. Here $K(F)$ is the
generalised Eilenberg--MacLane space with $H^*K(F)=U(F)$, a weak product as in Section~\ref{sec:towers}, and
$[W,K(F)]\cong\operatorname{Hom}_{\mathcal U}(F,H^*W)$ for $W$ of CW type~\cite[p.~72]{HM}; maps into the topological
abelian groups $K(F)$, such as the $k_s$, and homotopies between such maps are based (Section~\ref{sec:towers}). If $X$
has CW type, so do the stages $X_s$, as homotopy fibres, and their iterated loop spaces (Section~\ref{sec:towers}).
We call $X'$ the \emph{Massey--Peterson tower} of $P_*$. Its classifying squares satisfy the hypotheses
of~\cite[Theorem~2.3, p.~73]{HM}, the square defining $X_{s+1}$ with the submodule $Q_s=\ker(\omega^s\partial_s)$, which is the submodule of~\cite[(2.8), p.~74]{HM}:
for $s=0$ since $k_0=K(\partial_0)$, and for $s\geq1$ by~\cite[Theorem~3.8, p.~80]{HM}, the definition of $k_s$
with~\cite[Example~2.7(a), p.~74]{HM}, and the injectivity of $\omega Q_{s-1}\to\omega^sP_s$~\cite[proof of Lemma~4.5, p.~83]{HM}. For $s\geq1$ we write
$\mathcal G_s\subset H^*X_s$ for the image of the fundamental module of the square
defining $X_s$, constructed in~\cite[(2.11)--(2.13), pp.~76--77]{HM}, under the map $i\colon G\to H^*(E)$ of~\cite[Theorem~2.3, p.~73]{HM}, and we set $\mathcal G_0=P_0\subset U(P_0)=H^*X_0$. The tower has the
following properties.
\begin{enumerate}
\item[(R)] $j_s^*\colon H^*X_s\to H^*X$ is onto, and for $s\geq1$, $\mathcal G_s$ contains the copy
$R_s=\operatorname{im}p_s^*$ of $U(M)$, mapped isomorphically by $j_s^*$. This follows from~\cite[(2.4) and the sentence after (2.5), p.~73; (3.4), p.~79;
3.7 and Theorem~3.8, p.~80]{HM}; for $s=0$, $j_0^*=U(P_0\to M)$ is onto~\cite[p.~79]{HM}.
\item[(DK)] If $e\in\mathcal G_s$ and $i_s^*e=0=j_s^*e$, then $e=0$. (For $s=0$, $i_0$ is the identity.) Indeed, let $s\geq1$
and take $e$ homogeneous. If $e$ has degree~$0$, then $e\in H^0X_s=\F_3$ and $j_s^*e=0$ gives $e=0$. Otherwise write $e=i(g)$
with $g\in G$ homogeneous, and let $R\subset G$ be as in~\cite[(2.4), p.~73]{HM}, for the square defining $X_s$. By~\cite[(2.5), p.~73]{HM} (compare~\cite[p.~75]{HM}),
$i_s^*e$ is the image of $g$ under $G\to\omega Q_{s-1}\to\omega^sP_s\subset U(\omega^sP_s)$, where the second map is $\omega$ of
the inclusion $Q_{s-1}\subset\omega^{s-1}P_s$; it is injective~\cite[proof of Lemma~4.5, p.~83, with $k=0$]{HM}. So $g$ maps
to~$0$ in $\omega Q_{s-1}$, hence $g\in R$, $e\in i(R)=R_s$, and $e=0$ by (R).
\item[(G)] $k_s^*(\omega^sP_{s+1})\subset\mathcal G_s$. For $s\geq1$ this holds by the definition of $k_s$~\cite[p.~82]{HM}, and for $s=0$ it holds since
$k_0=K(\partial_0)$.
\end{enumerate}
\emph{Finite type.} If $F\to E\to B$ is a fibration with $B$ simply connected, $F$ connected, and $H^*F$ and $H^*B$
of finite type, then $H^*E$ is of finite type: the Serre spectral sequence is a first quadrant spectral sequence
converging to $H^*E$ with $E_2^{p,q}=H^p(B;H^q(F))$~\cite[Theorem~5.2, p.~135]{McCleary}, with simple
coefficients (\emph{op.\ cit.}, Proposition~5.20, p.~165), so finite in each bidegree. The fibres $K(\omega^sP_s)$ of
the tower are simply connected and of finite type, as $\omega^sP_s$ is of finite type and zero in degrees at most $1$,
so by induction every stage $X_s$ is simply connected and of finite type. The same induction applies to the iterated
loop spaces $\Omega^jX_s$ when the generators of every $\omega^{s+j}P_s$ have degree at least $2$ and the stages are
$(j+1)$-connected: below, for $S^{23}$ with $j\leq2$ and for $S^{83}$ with $j\leq63$, whose stages are $22$- and
$82$-connected as the generators of $P_s(23)$ and $P_s(83)$ have degree at least $23+s$ and $83+s$ (for $P_s(23)$ by minimality, as
in the proof of Theorem~\ref{thm:AF}, and for $P_s(83)$ as in the proof of Proposition~\ref{prop:A1}). It also applies to the spaces $U_s$ of
Proposition~\ref{prop:A2}, with the fibrations displayed in its proof and the weak equivalences there, and to the stages of the tower of an Adams tower
(Section~\ref{sec:towers}), whose base $H_0$ and fibres $\Omega B_s$ are simply connected generalised Eilenberg--MacLane
spaces of finite type, as $c\geq2$.

For a finite complex $W=\Sigma W'$ which is a suspension the tower gives $E_1$- and $E_2$-terms, and, under the condition of
Section~\ref{sec:towers}, a spectral sequence, with $E_1^{s,t}=[\Sigma^{t-s}W,K(\omega^sP_s)]
=\operatorname{Hom}_{\mathcal U}(\omega^sP_s,\Sigma^{t-s}\tilde H^*W)=\operatorname{Hom}_{\mathcal U}(P_s,\Sigma^t\tilde H^*W)$
for $t\geq s$, by adjunction, and also for $t=s-1$, the target of $d_1$ at the edge, where $\Sigma^{-1}W$ stands for
$W'$ (Section~\ref{sec:towers}). As $k_s\circ i_s=K(\omega^s\partial_s)$ and the boundary map of a principal fibration
is induced by its classifying map, $d_1$ is induced by $\partial$, up to a sign that does not change kernels and images, so that
$E_2^{s,t}=\Ext^s_{\mathcal U}(M,\Sigma^t\tilde H^*W)$ for $t\geq s$.

\subsection{The two propositions}
We prove the following two propositions at the end of this appendix, using Lemmas~\ref{lem:natfund}, \ref{lem:comparison},
and~\ref{lem:split}; Lemmas~\ref{lem:stablerange} and~\ref{lem:stabcomp} are used in the proof of Lemma~\ref{lem:stab}. Let
$Z=\hofib(E^{60})$.

\begin{proposition}\label{prop:A1}
There are a minimal free unstable resolution $P_*(23)\to N_{23}$, a free unstable resolution $P_*(83)\to N_{83}$ of finite
type, the Massey--Peterson towers $X'$ and $(S^{83})'$ of these resolutions under $S^{23}$ and $S^{83}$, and a map of
towers $\phi\colon X'\to Y'=\Omega^{60}(S^{83})'$ covering $E^{60}\colon S^{23}\to\Omega^{60}S^{83}$, with squares with the
$p_s$ commuting strictly, such that
\begin{enumerate}
\item the map $f_s$ of fibres of $\phi$ at stage $s$ is injective on homotopy groups, the cokernel of $f_s$ on homotopy groups vanishes in
degrees below $70$, and $f_0$ is a homotopy equivalence;
\item for maps out of suspensions of a finite complex $W$, the induced map of $E_2$-terms is the map
$\Ext^s_{\mathcal U}(N_{23},\Sigma^t\tilde H^*W)\to\Ext^s_{\mathcal U}(N_{83},\Sigma^{t+60}\tilde H^*W)$ induced by a chain map
$\omega^{60}P_*(83)\to P_*(23)$ lifting the identity of $N_{23}$; this map of $E_2$-terms does not depend on the choice of that chain map.
\end{enumerate}
\end{proposition}

\begin{proposition}\label{prop:A2}
Let $X'$, $Y'$, and $\phi$ be as in Proposition~\ref{prop:A1}, and let
\[
 V_s=\hofib(X_s\xrightarrow{\ \phi_s\ }Y_s),\qquad U_s=\Omega^2V_s,\qquad U=\Omega^2Z.
\]
For $s\geq1$ and $d\leq184$, the map $H^dU_s\to H^dU$ is surjective and
\[
 \ker\bigl(H^dU_s\to H^dU_{s+1}\bigr)=\ker\bigl(H^dU_s\to H^dU\bigr).
\]
\end{proposition}

\begin{lemma}\label{lem:natfund}
Let $f\colon B\to B_0$ and $f'\colon B'\to B_0'$, with chosen submodules $Q\subset H^*B_0$ and $Q'\subset H^*B_0'$,
satisfy the hypotheses of~\cite[Theorem~2.3, p.~73]{HM}, and let $E$ and $E'$ be the fibres of the induced fibrations. Let
$b\colon B\to B'$ and $b_0\colon B_0\to B_0'$ satisfy $f'b=b_0f$ and $b_0^*Q'\subset Q$, and let $e\colon E\to E'$ be the
induced map. Then $e^*$ carries the fundamental module of $f'$ into that of $f$, by a map of fundamental sequences whose
right-hand component is $\omega(b_0^*|_{Q'})\colon\omega Q'\to\omega Q$.
\end{lemma}

\begin{proof}
The fundamental module is constructed in~\cite[(2.11)--(2.13), pp.~76--77]{HM} from the first two terms $F^0\subset
F^{-1}$ of the Eilenberg--Moore filtration of $H^*(E)$ and from a factorisation of $\Sigma^{-1}Q\to E_1^{-1}$,
$b'\mapsto1\otimes b'$, through the quotient $\Sigma^{-1}Q\to\omega Q$ and $E_\infty^{-1}$, as the pull-back of
$F^{-1}\to E_\infty^{-1}\leftarrow\omega Q$. The mapping cylinders in that construction are functorial, so the squares
induce a map of exact couples, and hence of Eilenberg--Moore spectral sequences, compatible with the filtrations and
equal to $b^*\otimes b_0^*$ on $E_1^{-1}$. Since $b_0^*Q'\subset Q$, the map $\Sigma^{-1}Q'\to E_1'^{-1}$ is carried to
$\Sigma^{-1}Q\to E_1^{-1}$; as $\Sigma^{-1}Q'\to\omega Q'$ is onto and natural, the two factorisations through
$E_\infty^{-1}$ are compatible with $\omega(b_0^*)$. The universal property of the pull-back gives the map of
fundamental modules, compatible with their maps to $H^*(E')$ and $H^*(E)$.
\end{proof}

If the square formed by $f$, $f'$, $b$, and $b_0$ commutes only up to a chosen homotopy, we replace $f'$ by a fibration and $b$ by a homotopic map that makes the square
commute; then $e$ is the map of homotopy fibres defined by the homotopy, and Lemma~\ref{lem:natfund} applies to $e$.

\subsection{A comparison lemma}
The following lemma extends the naturality theorem of Harper~\cite[Theorem~2.1.5, pp.~18--19]{HarperMem}, which concerns
two Massey--Peterson towers, to a target tower that need not be of this kind.

\begin{lemma}\label{lem:comparison}
Let $X'$ be the Massey--Peterson tower of a resolution $P_*\to M$ of $H^*X=U(M)$ as above. Let $R_*$ be a complex of
free unstable modules of finite type, and let $Y'$ be a tower under a space $Y$ with $Y_0=K(R_0)$ and
$Y_{s+1}=\hofib(\ell_s\colon Y_s\to K(\omega^sR_{s+1}))$, whose classifying maps restrict on the fibres to
$K(\omega^s\partial^R_s)$, and with $p_sj^Y_s=j^Y_{s-1}$, where $j^Y_s\colon Y\to Y_s$ are its maps. Assume that each
$Y_s$ is simply connected with $H^*Y_s$ of finite type, and that $H^*Y_s$ has the structure of a Hopf algebra for which
$\ell_s^*$ is a map of Hopf algebras, where $U(\omega^sR_{s+1})$ has the primitives $\omega^sR_{s+1}$ (for instance, if
$Y_s$ is a homotopy-associative $H$-space and $\ell_s$ an $H$-map), so that its classifying square
satisfies~\cite[Theorem~2.3, p.~73]{HM} with the submodule $Q^Y_s=\omega^sR_{s+1}\cap\ker\ell_s^*$ of~\cite[(2.8) and
Example~2.7, p.~74]{HM}, and that
\[
 \ell_s^*(\omega^sR_{s+1})\subset\mathcal G^Y_s\qquad(s\geq0),\tag{G}
\]
where, for $s\geq1$, $\mathcal G^Y_s\subset H^*Y_s$ is the image of the fundamental module of the square defining $Y_s$,
and $\mathcal G^Y_0=R_0$; for $s=0$, (G) holds since $\ell_0=K(\partial^R_0)$. Let $g\colon X\to Y$ be
a map and $\sigma\colon R_*\to P_*$ a chain map such that $K(\sigma_0)\colon X_0\to Y_0$ covers $g$. Then there is a map
of towers $\phi\colon X'\to Y'$ whose map of fibres at stage $s$ is $K(\omega^s\sigma_s)$, whose squares with the $p_s$
commute strictly and whose squares with the classifying maps commute up to homotopy, and which covers $g$ by homotopies
$H_s\colon\phi_sj_s\simeq j^Y_sg$ such that $p_sH_s$ is homotopic to $H_{s-1}$ relative to the ends. For maps out of suspensions of a finite complex $W$ it induces on $E_1$ the map
$\operatorname{Hom}_{\mathcal U}(P_s,\Sigma^t\tilde H^*W)\to\operatorname{Hom}_{\mathcal U}(R_s,\Sigma^t\tilde H^*W)$ given by composition with
$\sigma_s$.
\end{lemma}

\begin{proof}
\emph{The principal action.} Let $E\to B$ be the fibration with fibre $K(\omega N)$ induced by $f\colon B\to K(N)$, with
$N$ free, $H^*B$ of finite type with the structure of a Hopf algebra for which $f^*$ is a map of Hopf algebras, and
let $a\colon K(\omega N)\times E\to E$ be the principal action. Then
\[
 a^*e=i^*e\otimes1+1\otimes e\qquad(e\in\mathcal G(f)\text{ of positive degree}).\tag{PA}
\]
To see this, let $c\colon B\to K(N)$ be the constant map. The fibre of $(c,f)\colon B\to K(N)\times K(N)$ is
$K(\omega N)\times E$, and $a$ is the map of fibres induced by the square from $(c,f)$ to $f$ given by the identity of
$B$ and the addition map $K(N)\times K(N)\to K(N)$. The square for $(c,f)$ satisfies~\cite[Theorem~2.3, p.~73]{HM} with chosen
submodule $N\oplus Q$. We apply Lemma~\ref{lem:natfund} to the squares from $(c,f)$ to $*\to K(N)$, given by $B\to*$ and the first
projection, and to $f$, given by the identity of $B$ and the second projection; the fundamental module of $*\to K(N)$ is $\F_3\oplus\omega N$. Writing bars for positive-degree parts, we obtain a
map from $0\to\bar R(f)\to\omega N\oplus\bar{\mathcal G}(f)\to\omega N\oplus\omega Q\to0$ to the positive-degree part of the fundamental sequence of $(c,f)$.
This map is the identity on the outer terms, and hence an isomorphism. The addition map pulls $Q\subset N$ back into $N\oplus Q$,
since elements of $N$ are primitive in $U(N)$, so Lemma~\ref{lem:natfund} applies to the addition square, and therefore $a^*$ carries
$\bar{\mathcal G}(f)$ into $\omega N\oplus\bar{\mathcal G}(f)$. The restrictions of $a$ to $K(\omega N)\times*$ and to $*\times E$ are the
fibre inclusion and the identity, and they determine the two components; (PA) follows
(compare~\cite[Proposition~1.2.6, p.~8]{HarperMem}).

\emph{Induction.} Let $\phi_0=K(\sigma_0)$. The classifying square at stage $0$ commutes, since
$\ell_0\phi_0=K(\sigma_0\partial^R_0)=K(\partial_0\sigma_1)=K(\omega^0\sigma_1)k_0$, where $K$ is contravariant. Let $s\geq1$, and suppose $\phi_{s-1}$ has been constructed with the classifying square at
stage $s-1$ commuting up to a chosen homotopy. The map $\phi_{s-1}$ and this homotopy induce a map $\phi'_s\colon X_s\to Y_s$ of homotopy fibres whose map of
fibres is $K(\omega^s\sigma_s)$. The classifying square at stage $s-1$ has $b_0=K(\omega^{s-1}\sigma_s)$, and $b_0^*Q^Y_{s-1}\subset Q^X_{s-1}$. Indeed, restricting $\ell_{s-1}$ to the fibre
shows that $Q^Y_{s-1}\subset\ker(\omega^{s-1}\partial^R_{s-1})$, we have $Q^X_{s-1}=\ker(\omega^{s-1}\partial_{s-1})$, and $\omega^{s-1}\partial_{s-1}\circ\omega^{s-1}\sigma_s=\omega^{s-1}\sigma_{s-1}\circ\omega^{s-1}\partial^R_{s-1}$. Hence
Lemma~\ref{lem:natfund} gives $\phi_s'^*\mathcal G^Y_s\subset\mathcal G^X_s$ for $s\geq1$. The map $\phi'_s$ lies over
$\phi_{s-1}$, so $\phi'_sj_s$ and $j^Y_sg$ lie over $\phi_{s-1}j_{s-1}$ and $j^Y_{s-1}g$, as $p_sj_s=j_{s-1}$ in both
towers, and the homotopy $H_{s-1}$ joins these.
As $p_s$ is a fibration, $H_{s-1}$ lifts to a homotopy $L$ over it starting at $\phi'_sj_s$; the end of $L$ and $j^Y_sg$
lie over the same map, so, $p_s$ being principal, they differ by the action of a map $w\colon X\to K(\omega^sR_s)$. By
(R), $w$ extends to $w''\colon X_{s-1}\to K(\omega^sR_s)$, that is, $w''j_{s-1}\simeq w$; correcting $\phi'_s$ by the
principal action of $w''p_s$ gives $\phi_s$, still over $\phi_{s-1}$. Acting on $L$ by $w''j_{s-1}$, and then along a
homotopy $w''j_{s-1}\simeq w$ at the end, gives a homotopy $H_s$ from $\phi_sj_s$ to $j^Y_sg$; since the principal
action preserves the projection, $p_sH_s$ is $H_{s-1}$ followed by a constant homotopy, so $\phi_s$ covers $g$ as
required. Its map of fibres is unchanged, since $w''p_si_s$ is null, and by (PA) and (R) the inclusion
$\phi_s^*\mathcal G^Y_s\subset\mathcal G^X_s$ persists. We now compare $\ell_s\phi_s$ and $K(\omega^s\sigma_{s+1})k_s$ on a
generator of $\omega^sR_{s+1}$. By (G) for $Y'$ and the inclusion just proved, the first class lies in $\mathcal G^X_s$, and
by (G) for $X'$ so does the second, and therefore their difference lies in $\mathcal G^X_s$. Its restriction to the fibre is zero, since
$\omega^s\sigma_s\circ\omega^s\partial^R_s=\omega^s\partial_s\circ\omega^s\sigma_{s+1}$, and its image under $j_s^*$ is zero, since
both composites with $j_s$ are null. By (DK) the difference is zero, so the classifying square at stage $s$ commutes up
to homotopy. The chosen homotopies are part of the induction: the homotopy for the classifying square at stage $s$ defines
$\phi'_{s+1}$, and $H_{s+1}$ is obtained from $H_s$ as above, starting from the homotopy $H_0$ by which $K(\sigma_0)$ covers
$g$. Each $\phi_s$ lies over $\phi_{s-1}$, since $\phi'_s$ is a map of homotopy fibres and the principal action preserves
the projection, so the squares with the $p_s$ commute strictly.
The statement about $E_1$ follows from the adjunction $[\Sigma^{t-s}W,K(\omega^sF)]\cong\operatorname{Hom}_{\mathcal U}(F,\Sigma^t\tilde
H^*W)$, natural in $F$.
\end{proof}

\subsection{The towers}
Let $P_*(m)\to N_m$ denote a free unstable resolution of finite type. A chain map $\sigma\colon\omega^{60}P_*(83)\to
P_*(23)$ inducing the identity of $N_{23}=\omega^{60}N_{83}$ on $H_0$ exists by the comparison theorem, since
$\omega^{60}$ preserves free modules and $P_*(23)$ is exact.

\begin{lemma}\label{lem:split}
There are a minimal resolution $P_*(23)$, a resolution $P_*(83)$ equal to a minimal one plus contractible free
complexes $F(d)\xrightarrow{1}F(d)$ in adjacent degrees, and such a chain map $\sigma$, such that for every $s\geq0$ the
map $\sigma_s$ is split surjective, its kernel is a free module generated in degrees at least $70+s$, and $\sigma_0$ is the
identity of $F(23)$.
\end{lemma}

\begin{proof}
Write $D_b=H_b(\omega^{60}P_*(83))=\omega^{60}_bN_{83}$, which does not depend on the resolution. Then $D_0=N_{23}$, and
$D_b=0$ for $b>60$~\cite[(1.6), p.~71]{HM}. For $2\leq b\leq60$, a lemma of Harper and Miller~\cite[Lemma~1.8, p.~71]{HM} shows that $D_b$ vanishes in
degrees at most $3^b(22+b)$, in particular below $217$. For $b=1$, the exact sequence of~\cite[(1.5), p.~71]{HM} filters
$D_1$ by quotients of the modules $\omega^i\omega_1N_{24+i}$, $0\leq i\leq59$, and by~\cite[(1.3), p.~70]{HM}
$\omega_1N_d=N_{3d-1}$ for $d$ even and $N_{3d-2}$ for $d$ odd, $d\geq3$; since $\omega$ lowers degrees by at most one,
$D_1$ vanishes below degree $71$.

We take minimal resolutions $P^{\min}_*(23)$ and $P^{\min}_*(83)$, and a chain map $\sigma^{\min}\colon
Q_*=\omega^{60}P^{\min}_*(83)\to P^{\min}_*(23)$ as above, with $\sigma^{\min}_0$ the identity of $F(23)$. Let $C$ be the
mapping cone of $\sigma^{\min}$. Then $H_0C=H_1C=0$ and $H_bC=D_{b-1}$ for $b\geq2$. For each $j$ both $\operatorname{Hom}_{\mathcal U}(P^{\min}_*(23),N_j)$
and $\operatorname{Hom}_{\mathcal U}(Q_*,N_j)=\operatorname{Hom}_{\mathcal U}(P^{\min}_*(83),N_{j+60})$ have zero differential, by minimality and the
naturality of the adjunction. Hence $H^n\operatorname{Hom}_{\mathcal U}(C,N_j)=\ker\sigma_n^*\oplus\operatorname{coker}\sigma_{n-1}^*$,
where $\sigma_n^*=\operatorname{Hom}(\sigma^{\min}_n,N_j)$. The hyper-cohomology spectral sequence
$\Ext^a_{\mathcal U}(H_bC,N_j)\Rightarrow H^{a+b}\operatorname{Hom}_{\mathcal U}(C,N_j)$, constructed in the proof of
Lemma~\ref{lem:stablerange} from~\cite[Chapter~XVII]{CE}, together with
$\Ext^a_{\mathcal U}(D,N_j)=0$ for $j<d+a$ when $D$ vanishes below degree $d$ (by a minimal resolution of $D$), gives
$H^n\operatorname{Hom}_{\mathcal U}(C,N_j)=0$ for $j<69+n$. Hence the map of generators $\F_3\otimes_A\sigma^{\min}_s$ is onto in degrees
at most $68+s$ and injective in degrees at most $69+s$.

For $s\geq1$ we choose generators $x$ of $P^{\min}_s(23)$ spanning a complement of the image of $\F_3\otimes_A\sigma^{\min}_s$;
they have degree at least $69+s$. For each such $x$ we add to $P^{\min}_*(83)$ the contractible complex
$F(|x|+60)\xrightarrow{1}F(|x|+60)$ in degrees $s$ and $s-1$, and we extend $\sigma$ by sending the top generator to $x$ and
the bottom one to $\partial x$. This gives a resolution $P_*(83)$, still of finite type and with $P_s(83)$ zero in degrees
at most $s+1$, and a chain map $\sigma$ which is onto on generators, hence onto and split since the target is
free. The kernel of $\sigma_s$ is projective, hence free (a projective unstable module of finite type that vanishes in degree $0$ is
free, by a minimal free cover and Nakayama's lemma), with generators the kernel of $\F_3\otimes_A\sigma_s$, which vanishes in degrees
at most $69+s$, since the minimal part is injective there, the added top generators map to the chosen complement, and the
added bottom generators in degree $s$ come from generators of $P^{\min}_{s+1}(23)$, of degree at least $70+s$. In degree $0$
no complex is added, since $P^{\min}_1(23)$ is generated in degrees at most $67$. Indeed, $P^{\min}_1(23)$ is a minimal free
cover of the kernel of $F(23)\to N_{23}$, which is $\bar A\iota$, where $\iota$ is the generator and $\bar A$ the
augmentation ideal, so its generators lie in the degrees of any set of generators of $\bar A\iota$. The algebra $A$ is
generated by $\beta$ and the $P^i$, $i\geq1$~\cite[p.~153]{MilnorSteenrod}, so every element of $\bar A$ is a sum of
products $\theta g$ with $g$ one of these generators, and $\bar A\iota$ is generated by $\beta\iota$ and the $P^i\iota$. By
instability ($\beta^eP^ix=0$ if $2i+e>|x|$, $e\in\{0,1\}$), $P^i\iota=0$ for $i\geq12$, and the remaining generators have degree at most
$23+4\cdot11=67$.
\end{proof}

\begin{lemma}\label{lem:stablerange}
Let $m\geq3$ be odd and let $C$ be an unstable module of finite type that vanishes above degree $c$. The forgetful map
$\Ext^s_{\mathcal U}(N_m,C)\to\Ext^s_A(N_m,C)$ is an isomorphism if $c-s<3m$.
\end{lemma}

\begin{proof}
\emph{The adjunction.} For unstable modules $M$ and $N$, $\operatorname{Hom}_{\mathcal U}(\omega M,N)\cong
\operatorname{Hom}_{\mathcal U}(M,\Sigma N)$. Indeed, by~\cite[(1.3), p.~70]{HM}, $\Sigma\omega M$ is the cokernel of the natural map
$\lambda\colon\Phi M\to M$, which sends the class of degree $6n$ corresponding to $x\in M^{2n}$ to $P^nx$, and the class of
degree $6n+2$ corresponding to $x\in M^{2n+1}$ to $\beta P^nx$. Every map $M\to\Sigma N$ kills the image of $\lambda$, since
$P^n$ vanishes on classes of $N$ of degree $2n-1$ and $\beta P^n$ on classes of degree $2n$, by instability of $N$,
and $\Sigma$ is fully faithful. (Harper and Miller~\cite[p.~71]{HM} call $\omega$ the right
adjoint of $\Sigma$; it is the left adjoint, as their next sentence, on projectives, requires.) In particular $\omega$ preserves free modules, and
$\omega^kF(d)=F(d-k)$.

\emph{Suspension.} Let $k\geq1$, let $P_*\to N_{m+k}$ be a free unstable resolution of finite type, and let
$Q_*=\omega^kP_*$, a complex of free modules with $H_0(Q)=N_m$ and $H_b(Q)=\omega^k_bN_{m+k}$. By the adjunction,
$H^s\operatorname{Hom}_{\mathcal U}(Q,C)=\Ext^s_{\mathcal U}(N_{m+k},\Sigma^kC)$. A projective resolution $X$ of the complex $Q$
in the sense of Cartan and Eilenberg~\cite[Chapter~XVII, Proposition~1.2, p.~363]{CE}, whose construction uses only
projective resolutions and so applies in $\mathcal U$, gives a double complex $\operatorname{Hom}_{\mathcal U}(X,C)$. Its rows
split, so the filtration by rows gives a spectral sequence with $E_2$-term $\Ext_{\mathcal U}(H_*(Q),C)$, as in~\cite[Chapter~XVII,
\S2, (4), p.~368]{CE}; the other filtration collapses, since the $Q_b$ are projective, to $H^*\operatorname{Hom}_{\mathcal U}(Q,C)$.
We thus obtain a first-quadrant spectral sequence
\[
 E_2^{a,b}=\Ext^a_{\mathcal U}(H_b(Q),C)\Longrightarrow\Ext^{a+b}_{\mathcal U}(N_{m+k},\Sigma^kC),\qquad
 d_r\colon E_r^{a,b}\to E_r^{a+r,b-r+1},
\]
whose edge map on the row $b=0$ is induced by $\Sigma^k$. Indeed, by naturality of the spectral sequence in the complex, the edge map is
induced by $Q_*\to H_0(Q)=N_m$, which factors through the comparison $Q_*\to P'_*$ to a resolution $P'_*$ of $N_m$, and a chain map $\tau\colon P_*\to\Sigma^kP'_*$ lifting the identity of $N_{m+k}=\Sigma^kN_m$ is adjoint to that comparison. If a module $D$
vanishes below degree $d$, then $\Ext^a_{\mathcal U}(D,C)=0$ for $c<d+a$, because the $a$-th term of a minimal free
resolution of $D$ is generated in degrees at least $d+a$. Now $H_b(Q)=0$ for $b>k$~\cite[(1.6), p.~71]{HM}; for $2\leq b\leq k$,
$H_b(Q)$ vanishes below degree $3^b(m+b-1)+1$ by~\cite[Lemma~1.8, p.~71]{HM}; and $H_1(Q)$ vanishes below degree
$3m+2$. For the last bound, the exact sequence~\cite[(1.5), p.~71]{HM} filters $H_1(Q)$ by quotients of the modules
$\omega^i\omega_1N_{m+1+i}$, $0\leq i\leq k-1$; by~\cite[(1.3), p.~70]{HM}, $\omega_1N_d=N_{3d-1}$ for $d$ even and $N_{3d-2}$ for
$d$ odd, and $\omega$ lowers degrees by at most one, so these vanish below degree $3m+2$ for $i=0$, where $m+1$ is even,
and below $3m+1+2i$ for $i\geq1$. Hence the terms with $b\geq1$ on the line $a+b=s$, and on the line $a+b=s-1$ from
which the differentials into $E_r^{s,0}$ start, vanish when $c-s<3m$, and the $k$-fold suspension
$\Ext^s_{\mathcal U}(N_m,C)\to\Ext^s_{\mathcal U}(N_{m+k},\Sigma^kC)$ is an isomorphism.

\emph{Stabilisation.} Let $D$ be the destabilisation functor, left adjoint to the inclusion of unstable modules into
$A$-modules. Then $D(\Sigma^nA)=F(n)$, with unit the quotient map $\Sigma^nA\to F(n)$, and this map is an isomorphism in
degrees at most $2n$. Indeed, let $J\subset\Sigma^nA$ be the submodule of elements of degree greater than $2n$. If $x$ has
degree $d\geq n$ and $2i+e>d$, $e\in\{0,1\}$, then $\beta^eP^ix$ has degree $d+4i+e>3d>2n$, so $\Sigma^nA/J$ is unstable,
the map $\Sigma^nA\to\Sigma^nA/J$ factors through $F(n)$, and the kernel of $\Sigma^nA\to F(n)$ lies in $J$.

Now take $k\geq\max(1,c-2m)$, let $n=m+k$, and let $C'=\Sigma^kC$, which vanishes above degree $c+k\leq2n$. Let
$R_*\to N_n$ be a minimal free $A$-resolution; its generators have degree at least $n$. Then $DR_*$ is a complex of free
unstable modules with $H_0(DR_*)=DN_n=N_n$, as $D$ is right exact and $N_n$ is unstable, and the unit $R_*\to DR_*$ is a
chain map that is an isomorphism in degrees at most $2n$, so that $H_b(DR_*)$ vanishes in these degrees for $b\geq1$. Let
$\tau\colon DR_*\to P_*$ be a chain map lifting the identity of $N_n$, with $P_*$ as above. The composite $R_*\to DR_*\to
P_*$ is a chain map of $A$-modules lifting the identity, so it induces the forgetful map; as $\operatorname{Hom}_{\mathcal
U}(DR_b,C')=\operatorname{Hom}_A(R_b,C')$, the forgetful map $\Ext^s_{\mathcal U}(N_n,C')\to\Ext^s_A(N_n,C')$ is the map
induced by $\tau$ on $H^s\operatorname{Hom}_{\mathcal U}(-,C')$. As $\tau$ is an isomorphism on homology in degrees at most
$2n$, the homology of its mapping cone $K$, a complex of free unstable modules, vanishes in these degrees. The construction
of the spectral sequence above applies to every complex of free unstable modules in nonnegative degrees, and for $K$ all
its terms $\Ext^a_{\mathcal U}(H_b(K),C')$ vanish, as $c+k<2n+1+a$. So $\operatorname{Hom}_{\mathcal U}(K,C')$ is acyclic,
and the forgetful map is an isomorphism for every $s$. The forgetful map commutes with $\Sigma^k$,
and $\Sigma^k\colon\Ext^s_A(N_m,C)\to\Ext^s_A(N_{m+k},\Sigma^kC)$ is an isomorphism. This proves the lemma.
\end{proof}

\begin{lemma}\label{lem:stabcomp}
Let $m=83$, let $\mathbb T$ be a stable mod~$3$ Adams tower of $\Sigma^mS$ realising a free $A$-resolution $Q_*\to N_m$ of finite type
with $Q_s$ generated in degrees at least $m+s$ (for instance a minimal one),
and let $S'$ be the tower of $\mathbb T$ (Section~\ref{sec:towers}, with $c=m$), a tower under $\mathcal R\Sigma^mS$. There
is a map $\iota\colon S^m\to\mathcal R\Sigma^mS$ with $\nu\iota$ homotopic to the inclusion $S^m\to QS^m=\Omega^\infty\Sigma^mS$, and
$\iota$ is covered by a map of towers from the Massey--Peterson tower
$(S^{83})'$ of $P_*(83)$ to $S'$ which induces on $E_2$, for maps out of a suspension of a finite complex $W$, the canonical map
$\Ext^s_{\mathcal U}(N_m,\Sigma^t\tilde H^*W)\to\Ext^s_A(N_m,\Sigma^t\tilde H^*W)$.
\end{lemma}

\begin{proof}
Such a tower exists. Margolis constructs, from any resolution of the cohomology of a spectrum by free modules of finite
type, an Adams tower realising it, inductively, for $p$-complete spectra~\cite[Chapter~16, \S4,
pp.~273--274]{Margolis}. Besides cofibre sequences, the construction uses only that each module of the resolution is the
cohomology of a wedge $W=\bigvee_i\Sigma^{d_i}H\F_3$, and that maps $Y\to W$ correspond, by $f\mapsto f^*$, to $A$-module
maps $H^*W\to H^*Y$~\cite[Chapter~16, Propositions~7 and~8, p.~259]{Margolis}. For $Q_*$ the degrees $d_i$ are bounded
below, with finitely many in each degree, and then both facts hold for every spectrum $Y$, so the construction applies to
$\Sigma^mS$. Indeed, $H^*(\Sigma^dH\F_3)$ is free on one generator of degree $d$~\cite[Chapter~16, Proposition~1,
p.~251]{Margolis}, and $H^*W$ is the product of the $H^*(\Sigma^{d_i}H\F_3)$, with finitely many nonzero factors in each
degree; so $H^*W$ is free on classes $\iota_i$ of degree $d_i$, where $\iota_i$ restricts to the generator on the $i$-th
summand and to zero on the others. The canonical map from $W$ to the product $\prod_i\Sigma^{d_i}H\F_3$~\cite[Chapter~5,
Theorem~6, p.~70]{Margolis} is an equivalence, since each homotopy group is nonzero for only finitely many
factors~\cite[Chapter~5, Proposition~7, p.~70]{Margolis}, and $\iota_i$ is the pull-back of the fundamental class along
the $i$-th projection. So maps $Y\to W$ correspond, by $f\mapsto(f^*\iota_i)_i$, to families of classes in the groups
$H^{d_i}Y$, and so do $A$-module maps $H^*W\to H^*Y$, by their values on the $\iota_i$.

The map $\iota$ exists as $\nu$ is a weak equivalence and $S^m$ has CW type~\cite[Proposition~4.22, p.~357]{Hatcher}.
Let $D$ be the destabilisation functor of the proof of Lemma~\ref{lem:stablerange}. For a free
$A$-module $Q$ we have $D(\Sigma^{-s}Q)=\omega^sDQ$. By property (i) of Section~\ref{sec:towers}, $S'_0=K(DQ_0)$, $S'_{s+1}$ is the
homotopy fibre of $\ell_s\colon S'_s\to B_{s+1}=K(\omega^sDQ_{s+1})$, as $B_{s+1}$ has a factor $K(\Z/3,d+1)$ for each generator of
$Q_{s+1}$ of degree $d+s+1$, and $p_sj_s=j_{s-1}$. We compute the restrictions of the $\ell_s$ to the fibres. For each summand $x$ of $K_s$ let $\varpi_x\colon K_s\to\Sigma^{d_x}H\F_3$ be
the projection, so that $\pi_x=\operatorname{Susp}(\varpi_x)\circ(\text{collapse})$ in Section~\ref{sec:towers}, and for a summand $y$
of $K_{s+1}$ write $\operatorname{Susp}(\varpi_y)\circ d=\sum_x\theta_{xy}\varpi_x$, $\theta_{xy}\in A$, where $d\colon K_s\to\operatorname{Susp}Y_{s+1}\to
\operatorname{Susp}K_{s+1}$; as $d$ induces the differential of $Q_*$, $\omega^sD\partial_s(y)=\sum_x\theta_{xy}x$. We identify $\Omega B_s$ with
$K(\omega^sDQ_s)$ by the classes $\sigma\iota_x$, where $\sigma$ is the cohomology suspension, and we use the classes $\bar v$ and
the isomorphisms $\alpha_A$ of Section~\ref{sec:towers}. Throughout, suspension coordinates come last: $\Sigma A=A\wedge S^1$,
the $n$th space of $\operatorname{Susp}E$ is $E_n\wedge I/\{0,1\}$, the $n$th space of $\Sigma^\infty A$ is $A\wedge S^n$, the
$n$-fold suspension $SX=X\wedge S^1$ of~\cite[Part~III, p.~140]{AdamsBlue}, so that moving the coordinate of $S^1$ past those of $S^n$ gives a natural isomorphism
$\tau\colon\Sigma^\infty\Sigma A\to\operatorname{Susp}\Sigma^\infty A$, the
adjoint of $u\colon A\to\Omega X$ is $(a,t)\mapsto u(a)(t)$, $\sigma=\varsigma^{-1}\mathrm{ev}^*$ for the evaluation $\Omega X\wedge
S^1\to X$, and the suspension isomorphism is $\varsigma(x)=x\times e$, the cross product with a generator $e$ of $\tilde
H^1(S^1)$; $A$ acts on the cohomology of spectra by composition with the iterated $\operatorname{Susp}$ of its elements. We
choose this order so that $\varsigma$ commutes with the Bockstein $\beta$: as $x\times e=p_1^*x\smile p_2^*e$ and $\beta$ is a
derivation~\cite[p.~304, (\(*\))]{Hatcher}, $\beta(x\times e)=\beta x\times e+(-1)^{|x|}x\times\beta e=\beta x\times e$, since
$\beta e\in H^2(S^1)=0$. It also commutes with the $P^i$~\cite[p.~490, property~(4)]{Hatcher}. For a finite complex $A$, let
$T_A=\varsigma^{-1}\alpha_{\Sigma A}\tau^*\operatorname{Susp}\alpha_A^{-1}$ on $\tilde H^n(A)$. It is a natural automorphism of
$\tilde H^n$ on finite complexes, and it commutes with $\beta$, as $\alpha$ intertwines the Steenrod operations exactly~\cite[Chapter~16, Proposition~1, p.~251]{Margolis}: we apply the framework of~\cite[Chapter~16]{Margolis} to the category of~\cite[Part~III]{AdamsBlue} with the suspension $-\wedge S^1$ and the suspension isomorphism $\varsigma$ above, so that a stable operation acts in each degree as the corresponding unstable operation, $\operatorname{Susp}$ and $\tau^*$ commute with composition
with them, and $\varsigma$ commutes with $\beta$.
For $n\geq1$, every class in $\tilde H^n(A)$ is pulled back from $\iota_n$ on a finite skeleton of dimension at least $n+2$ of $K(\Z/3,n)$, where $\tilde H^n$ is
spanned by $\iota_n$, so $T$ is multiplication by a scalar $c_n\neq0$. For a generator $u$ of
$\tilde H^n(S^n\cup_3e^{n+1})$ we have $\beta u\neq0$, as $u$ is not the reduction of a class with coefficients $\Z/9$:
the cellular cochains $\Z/9\xrightarrow{3}\Z/9$ give $H^n(S^n\cup_3e^{n+1};\Z/9)=3\Z/9$, which reduces to
zero~\cite[Theorem~3.5, p.~203, and p.~303]{Hatcher}. So $T(\beta u)=\beta T(u)$ gives $c_{n+1}=c_n=c$ for $n\geq1$,
which are the degrees we use.

Now let $u\colon A\to\Omega B_s$, with classes $a_x=u^*\sigma\iota_x$, let $v\colon\Sigma A\to\mathcal RN_s$ with $k_sv$ adjoint to
$u$, so that $\alpha_{\Sigma A}(\pi_x\hat v)=v^*\bar\pi_x=\varsigma(a_x)$, and let $v^\flat\colon A\to\Omega\mathcal RN_s$ be the adjoint of $v$, so
that $u\simeq(\Omega k_s)v^\flat$. By (iii), $\ell_s\iota_su\simeq k_{s+1}\mathcal R\kappa_{s+1}w$ with $w=e_*^{-1}(\Omega\mathcal R c_s)v^\flat$, so
the pull-backs of the fundamental classes $\iota_y$ of $B_{s+1}$ along $\ell_s\iota_su$ are
$b_y=w^*\overline{\pi_y\kappa_{s+1}}=\alpha_A(\pi_y\kappa_{s+1}\hat w)$. For $z\colon A\to\mathcal RE$, the
adjoint $\Sigma A\to\mathcal R\operatorname{Susp}E$ of $ez$ sends $[a,t]$ to $\mathcal R(h_t)(z(a))$, so its stable map has
$n$th component $(a,t,w)\mapsto[\hat z_n(a,w),t]$, that is, it is $\operatorname{Susp}(\hat z)\tau$; hence
$\operatorname{Susp}(\hat w)\tau=c_s\hat v$. By the last statement of (iii), $\operatorname{Susp}(\pi_y\kappa_{s+1})c_s=\eta\sum_x
\theta_{xy}\pi_x$, where $\eta=\pm1$ is the sign of the interchange of the two suspension coordinates there, the same for all
$s$, $x$ and $y$. So $\tau^*\operatorname{Susp}(\pi_y\kappa_{s+1}\hat w)=\eta\sum_x\theta_{xy}\pi_x\hat v$, and applying
$\alpha_{\Sigma A}$ and $\varsigma^{-1}$, $c\,b_y=\eta\sum_x\theta_{xy}a_x$, since $\varsigma$ commutes with the Steenrod
operations. As classes on a CW complex are determined on
its finite subcomplexes~\cite[Chapter~16, p.~251]{Margolis}, and are unchanged on a CW approximation~\cite[Proposition~4.21,
p.~356]{Hatcher}, the restriction of $\ell_s$ to the fibre is $K(\epsilon_s\omega^sD\partial_s)$ with $\epsilon_s=\eta c^{-1}\in\{\pm1\}$
for $s\geq1$. For $s=0$, $\kappa_1$ followed by the collapse is $d$, so $\varepsilon_0^*\ell_0^*\iota_y=\overline{\pi_y\kappa_1}=
\sum_x\theta_{xy}\bar \varpi_x=\varepsilon_0^*(\sum_x\theta_{xy}\iota_x)$, and $\ell_0=K(\epsilon_0D\partial_0)$ with $\epsilon_0=1$. Let $R_*$ be $DQ_*$ with the differential
$\partial^R_s=\epsilon_sD\partial_s$, and let $u\colon DQ_*\to R_*$ be multiplication by $u_s$ in degree $s$, where $u_0=1$ and
$u_{s+1}=\epsilon_su_s$; it is an isomorphism of complexes, as $\partial^R_su_{s+1}=u_sD\partial_s$. We apply
Lemma~\ref{lem:comparison} with $Y'=S'$, this $R_*$, and $g=\iota$. The stages are simply connected and of finite
type (\emph{Finite type} above). Under the isomorphisms $\varepsilon_s^*$ and $e^*$, $H^*S'_s$ is the cohomology of the loop
space $\Omega\mathcal R\operatorname{Susp}C_{s+1}$, a Hopf algebra; $\ell_s^*$ is a map of Hopf algebras, as it is an algebra
map and carries the generators to primitives: $\ell_s\varepsilon_s\simeq k_{s+1}\mathcal R\kappa_{s+1}$, the classes
$k_{s+1}^*\iota=\bar\pi$ are pulled back from bottom classes, which are primitive, and the maps involved are $\mathcal R$
of maps of spectra, which correspond under $e$, which is natural, to loop maps.

To prove (G), we fix $s\geq1$ and a generator $x$ of $\omega^sR_{s+1}$, of degree $a$, with projection
$\pi\colon N_{s+1}\to\Sigma^aH\F_3$ (Section~\ref{sec:towers}), so that $\varepsilon_s^*\ell_s^*x=(k_{s+1}\mathcal R\kappa_{s+1})^*x=\bar v$
for the stable class $v=\pi\kappa_{s+1}$ of $C_{s+1}$. For $r\geq0$ let $f^{(r)}=\mathcal R\operatorname{Susp}^r\kappa_s$,
with homotopy fibre $P^{(r)}$, and let $\theta^{(r)}\colon\mathcal R\operatorname{Susp}^rC_{s+1}\to P^{(r)}$ be formed as $\theta$ in (a)
with the homotopy $\operatorname{Susp}^rh^s_t$; interchanging the suspension and cone coordinates identifies the mapping cone of
$\operatorname{Susp}^rq_s$ with $\operatorname{Susp}^rN_s$, so (a) applies, and $P^{(r)}$ is $(m+r-1)$-connected. Let
$f=f^{(0)}$ and $\theta=\theta^{(0)}$. The spaces $\Omega^j\mathcal R\operatorname{Susp}^rC_s$ and
$\Omega^j\mathcal R\operatorname{Susp}^rN_s$, $0\leq j\leq r$, are at least $82$-connected, and of finite type, as $e^j$, applied to the $(r-j)$-fold suspension, maps the stages and bases of the tower of the $(r-j)$-fold suspension of $\mathbb T$ homotopy equivalently to them; here $e^k\colon\mathcal RE\to\Omega^k\mathcal R\operatorname{Susp}^kE$ denotes the $k$-fold iterate of $e$, natural in $E$.

We use the following fact for stable classes, which need not be represented by functions. Let $E$ be a $1$-connected CW spectrum, $n\geq2$, $u\in H^n(E)$ a stable class and $j\geq1$, and assume that $\Omega^j\mathcal R\operatorname{Susp}^jE$ has mod~$3$ cohomology of finite type, as for the spaces above, and define $\lambda_{n,j}\in\F_3$ by
$(e^j)^*\sigma^j\overline{\operatorname{Susp}^j1}=\lambda_{n,j}\bar1$ for $E=\Sigma^nH\F_3$ and $u=1$, where $\sigma^j$ is the $j$-fold
cohomology suspension. Then $\sigma^j\overline{\operatorname{Susp}^ju}$ is primitive and
$(e^j)^*\sigma^j\overline{\operatorname{Susp}^ju}=\lambda_{n,j}\bar u$; and $\lambda_{n,j}\neq0$ for $n\geq2$, as $e^j$ is then a
homotopy equivalence and on the bottom cohomology groups $\sigma^j$ is dual, under the Hurewicz isomorphisms, to the
adjunction isomorphism of homotopy groups. Indeed, let $E'\subset E$ be a cofinal subspectrum on which $u$ is a
function. The inclusions $\mathcal RE'\to\mathcal RE$ and $\Omega^j\mathcal R\operatorname{Susp}^jE'\to\Omega^j\mathcal R\operatorname{Susp}^jE$
are bijective on the homotopy groups of these connected spaces (Section~\ref{sec:towers}), so they induce isomorphisms
in cohomology~\cite[Proposition~4.21, p.~356]{Hatcher}, the second one of Hopf algebras, as it is a loop map. By
naturality (Section~\ref{sec:towers}), $\sigma^j\overline{\operatorname{Susp}^ju}$ restricts to
$(\Omega^j\mathcal R\operatorname{Susp}^ju)^*\sigma^j\overline{\operatorname{Susp}^j1}$, which is primitive, as
$\sigma^j\overline{\operatorname{Susp}^j1}$ is a bottom class of an $H$-space and $\Omega^j\mathcal R\operatorname{Susp}^ju$ is a loop map,
and whose pull-back along $e^j$ is $(\mathcal Ru)^*(e^j)^*\sigma^j\overline{\operatorname{Susp}^j1}=\lambda_{n,j}(\mathcal Ru)^*\bar1$, the
restriction of $\lambda_{n,j}\bar u$.

\emph{Step 1.} The map of squares from $f$ to the square defining $S'_s$, given by $\varepsilon_{s-1}$, $k_s$ and $G_{s-1}$,
induces $\Psi_s$ on homotopy fibres. We give $f$ the submodule $Q(f)=k_s^*Q^Y_{s-1}$; as $\varepsilon_{s-1}$ and $k_s$ are homotopy
equivalences, the hypotheses of~\cite[Theorem~2.3, p.~73]{HM} for $f$ follow from those for $\ell_{s-1}$, and by
Lemma~\ref{lem:natfund}, in the form after it, $\Psi_s^*$ maps the fundamental module of $\ell_{s-1}$ to that of $f$ by a map
of fundamental sequences that is an isomorphism on the outer terms, hence an isomorphism. As $\theta^*\Psi_s^*\ell_s^*x=\bar v$
and $\theta^*$ and $\Psi_s^*$ are isomorphisms, (G) for $x$ says that $(\theta^*)^{-1}\bar v$ lies in the image of the fundamental
module of $f$.

\emph{Step 2.} For $1\leq j\leq r$ and a generator $y$ of $\omega^{s-1}R_s$, of degree $b$, with projection $\pi_y\colon N_s\to
\Sigma^bH\F_3$, let $c_y=\lambda^{-1}\sigma^j\overline{\operatorname{Susp}^r\pi_y}$, with $\lambda=\lambda_{b+r-j,j}$. By the
paragraph before Step~1, applied to $E=\operatorname{Susp}^{r-j}N_s$ and $u=\operatorname{Susp}^{r-j}\pi_y$, we have
$\lambda\neq0$, $(e^j)^*c_y=\bar\pi_y$ for the suspension $\operatorname{Susp}^{r-j}N_s$, and $c_y$ is primitive; so all
$\theta c_y$, $\theta\in A$, are primitive, by the Cartan formula. Let $F_j$ be the free unstable module with one generator $y'$ of degree $b+r-j$ for each $y$, so that
$F_r=\omega^{s-1}R_s$. The map of unstable algebras $U(F_j)\to H^*(\Omega^j\mathcal R\operatorname{Susp}^rN_s)$, $y'\mapsto c_y$,
is $k_s^*$ for the $(r-j)$-fold suspension composed with $((e^j)^*)^{-1}$, hence an isomorphism, and it carries the
primitives $F_j$ of $U(F_j)$~\cite[p.~74]{HM} into, hence onto, the primitives. Thus $\Omega^jf^{(r)}$, a loop map of loop spaces, satisfies~\cite[Theorem~2.3, p.~73]{HM} with the
submodule $Q(\Omega^jf^{(r)})$ of~\cite[(2.8) and Example~2.7(b), p.~74]{HM}, which lies in a free module, so that
$\Omega_1Q(\Omega^jf^{(r)})=0$, and, for $j=r$, $(e^r)^*Q(\Omega^rf^{(r)})=k_s^*(\omega^{s-1}R_s)\cap\ker f^*=k_s^*Q^Y_{s-1}=Q(f)$,
as the square from $f$ to $\Omega^rf^{(r)}$ formed by the maps $e^r$ commutes and $\ell_{s-1}\varepsilon_{s-1}\simeq k_sf$.

\emph{Step 3.} Choose $r\geq1$ with $a<2m+r-1$. The fundamental module of $\Omega f^{(r)}$ contains every class of positive
degree below $2(m+r-1)$ of the $(m+r-2)$-connected fibre $\Omega P^{(r)}$, as it generates the cohomology as an
algebra~\cite[Theorem~2.3, p.~73]{HM}; in particular it contains $\sigma w$, where $w=(\theta^{(r)*})^{-1}\overline{\operatorname{Susp}^rv}$.
By~\cite[Addendum~2.10, p.~75]{HM}, applied to $\Omega^jf^{(r)}$, $1\leq j<r$, whose spaces are $2$-connected, the cohomology
suspension carries the fundamental module of $\Omega^jf^{(r)}$ into that of $\Omega^{j+1}f^{(r)}$, so $\sigma^rw$ lies in the
fundamental module of $\Omega^rf^{(r)}$.

\emph{Step 4.} The maps $e^r$ form a strict map of squares from $f$ to $\Omega^rf^{(r)}$, whose map of homotopy fibres
is $\tilde e\colon P^{(0)}\to\hofib(\Omega^rf^{(r)})=\Omega^rP^{(r)}$, $(z,\gamma)\mapsto(e^rz,e^r\circ\gamma)$. It satisfies
$\tilde e\theta=(\Omega^r\theta^{(r)})e^r$: on the first components by the naturality of $e^r$, and on the second because,
at the cone parameter $t$ and the loop parameters $t_1,\dots,t_r$, both sides realise the simplicial map that applies
$(x,t,t_1,\dots,t_r)\mapsto[h^s_t(x),t_1,\dots,t_r]=\operatorname{Susp}^rh^s_t([x,t_1,\dots,t_r])$, levelwise in the
telescopes, to a singular simplex and $r+1$ simplices of $\Delta[1]$~\cite[Theorem~14.3 and Remark~14.4,
pp.~57--58]{MaySimplicial}. By Lemma~\ref{lem:natfund} and Step 2,
$\tilde e^*$ maps the fundamental module of $\Omega^rf^{(r)}$ into that of $f$. By the naturality of $e^r$ and $\sigma^r$,
$\theta^*\tilde e^*\sigma^rw=(e^r)^*\sigma^r\theta^{(r)*}w=(e^r)^*\sigma^r\overline{\operatorname{Susp}^rv}=\lambda\bar v$, with
$\lambda=\lambda_{a,r}\neq0$, by the paragraph before Step~1 for $E=C_{s+1}$. Hence $(\theta^*)^{-1}\bar v=\lambda^{-1}\tilde e^*\sigma^rw$ lies in the image of the fundamental
module of $f$, which proves (G) by Step 1.

Let $\sigma\colon R_*\to P_*(83)$ be a chain map lifting the identity of $N_m=H^*(S^m)$, identified with $H^*(\Sigma^mS)$ by
$\iota^*$; it exists by projectivity. As $Q_1$ is zero in degree $m$, the degree-$m$ part of $Q_0$ maps isomorphically
onto $N_m$, so $R_0=DQ_0$ has one generator $g$ of degree $m$, which we normalise to map to the generator of $N_m$, and
its other generators have degrees greater than $m$. Then $K(\sigma_0)$ covers $\iota$, as both composites pull $g$ back
to the fundamental class of $S^m$ and the other generators back to zero. Lemma~\ref{lem:comparison} gives the map of towers, which on $E_1$ is composition with
$Q_*\to DQ_*\xrightarrow{u}R_*\xrightarrow{\sigma}P_*(83)$, a chain map of $A$-modules from a free resolution to an exact one
lifting the identity, as $u_0=1$. By the comparison theorem, this chain map induces the canonical map on $\Ext$, since
$\operatorname{Hom}_{\mathcal U}(DQ_s,C)=\operatorname{Hom}_A(Q_s,C)$.
\end{proof}

\subsection{Proofs of Propositions~\ref{prop:A1} and~\ref{prop:A2}}

\begin{proof}[Proof of Proposition~\ref{prop:A1}]
We take the resolutions $P_*(23)$ and $P_*(83)$ and the chain map $\sigma$ of Lemma~\ref{lem:split}, and let $X'$ and
$(S^{83})'$ be their Massey--Peterson towers.
We apply Lemma~\ref{lem:comparison} with $R_*=\omega^{60}P_*(83)$. The stages $Y_s$ are $60$-fold loop spaces and the
classifying maps are loop maps, so the Hopf algebra hypotheses hold, the stages are simply connected and of finite
type (\emph{Finite type} above), $p_sj_s=j_{s-1}$, and $\Omega^{60}K(\omega^sP_s(83))=K(\omega^{s+60}P_s(83))$. For $s\geq1$, condition (G)
is a result of Harper and Miller~\cite[(4.3), p.~82]{HM}, whose hypotheses hold here, since $S^{83}$ is $61$-connected and $P_s(83)$ is $(s+60)$-connected, as
all generators of $P_s(83)$ have degree at least $83+s$. The bottom class of $X_0=K(F(23))$ pulls back to the fundamental class of
$S^{23}$, so $K(\sigma_0)$ covers $E^{60}$. The map of fibres $K(\omega^s\sigma_s)$ is injective on homotopy groups, since
$\sigma_s$ is onto on generators, with cokernel dual to the generators of $\omega^s\ker\sigma_s$, which vanish in degrees
below $70+s-s=70$; for $s=0$ it is the identity. Two choices of $\sigma$ are chain homotopic, since $P_*(23)$ is exact.
\end{proof}

\begin{proof}[Proof of Proposition~\ref{prop:A2}]
\emph{Splitting off the common factors.} Write $F_s$ and $G_s$ for the fibres of $X_s\to X_{s-1}$ and
$Y_s\to Y_{s-1}$, and $f_s\colon F_s\to G_s$ for the map of fibres. They are simply connected topological abelian groups
of CW type (for $s\geq1$, loop spaces of the targets of the classifying maps), and we identify them by based homotopy
equivalences with the weak products $K(\omega^sP_s(23))$ and $K(\omega^{s+60}P_s(83))$, through which we speak of the
factors of $G_s$. Maps into $F_s$, $G_s$ and the weak products $Q_s$ below, and homotopies between such maps, are based
(Section~\ref{sec:towers}). By Proposition~\ref{prop:A1}, the map $f_s$ is injective on homotopy groups and $f_0$ is a homotopy equivalence, so $V_0\simeq*$. Since $f_s$ is injective on homotopy groups, we can choose a projection $q_0$ of $G_s$ onto a product
of some of its factors such that $q_0f_s$ induces an isomorphism on homotopy groups. By Whitehead's theorem
(Section~\ref{sec:towers}) $q_0f_s$ is then a homotopy equivalence; with a based homotopy inverse $(q_0f_s)^{-1}$ (Section~\ref{sec:towers}), let
$r=(q_0f_s)^{-1}q_0\colon G_s\to F_s$, so that $rf_s\simeq1$ by a based homotopy, and let
$q\colon G_s\to Q_s$ be the projection onto the complementary factors. Then $q'=q-qf_sr$, formed with the group structure
of $Q_s$, satisfies $q'f_s\simeq*$, and $(r,q')\colon G_s\to F_s\times Q_s$ is bijective on homotopy groups.

Since the squares with the $p_s$ commute strictly, we may write $\phi_s(x)=(\phi_{s-1}p_sx,\delta_x)$, where
$Y_s=\hofib(\kappa_s)$ for the classifying map $\kappa_s\colon Y_{s-1}\to B_s$, and $G_s=\Omega B_s$. With
$Z_s=\hofib(X_s\to Y_{s-1})$ as in Section~\ref{sec:filtration}, there are fibre sequences
\[
 F_s\to Z_s\to V_{s-1},\qquad V_s\to Z_s\xrightarrow{\ \ell_s\ }G_s,\qquad \ell_s(x,\gamma)=(\kappa_s\gamma)^{-1}\cdot\delta_x .
\]
Here $Z_s\to V_{s-1}$, $(x,\gamma)\mapsto(p_sx,\gamma)$, is a pull-back of $p_s$; $\ell_s|_{F_s}$ is $f_s$ preceded by a
constant path; and the map $V_s\to\hofib(\ell_s)$, $(x,\varepsilon)\mapsto\bigl((x,\gamma),((\kappa_s\gamma|_{[u,1]})^{-1}\cdot\delta_u)_u\bigr)$
for $\varepsilon(u)=(\gamma(u),\delta_u)$, is a weak equivalence, by the five lemma over $X_s$ and, on the fibres, over
$\Omega Y_{s-1}$. Let $D=\hofib(r\ell_s)$ and $a\colon D\to Z_s\to V_{s-1}$. As $r\ell_s|_{F_s}\simeq rf_s\simeq1$, the
exact sequences of the two fibre sequences show that $a$ maps $\pi_*D=\ker(r\ell_s)_*$ isomorphically onto
$\pi_*V_{s-1}$. So $a^*$ is bijective on homotopy classes of maps into $Q_s$, which are families of cohomology
classes~\cite[Proposition~4.21, p.~356]{Hatcher}, and we choose a based map $k_s\colon V_{s-1}\to Q_s$ and a based
homotopy $K$ from $k_sa$ to $q'\ell_s|_D$. The maps
\[
 V_s\longrightarrow\hofib(\ell_s)\longrightarrow\hofib((r,q')\ell_s)=\hofib(q'\ell_s|_D)\longrightarrow\hofib(k_s),
\]
the second applying $(r,q')$ to paths and the third sending $(d,\beta)$ to $(a(d),K(d)\cdot\beta)$, lie over $V_{s-1}$
and are weak equivalences, the last two by the five lemma over $Z_s$ and over $a$. Looping twice, $U_s\to\hofib(\Omega^2k_s)$
is a weak equivalence over $U_{s-1}$, which induces isomorphisms in cohomology, and through which
\[
 \Omega^3Q_s\longrightarrow U_s\longrightarrow U_{s-1}\xrightarrow{\ \Omega^2k_s\ }\Omega^2Q_s
\]
is a principal fibration classified by an $H$-map of double loop spaces. On the fibres over the base points, the
composite of these maps with $\Omega G_s\to\hofib(f_s)\subset V_s$ is, up to reparametrisation, the loop product of
$\Omega q'$ and $\chi\circ\Omega r$, where $\chi\colon\Omega F_s\to\Omega Q_s$ is the restriction of $K$ to the fibre of
$D\to Z_s$. So it pulls a primitive $x$ of $H^*(\Omega Q_s)$ back to $(\Omega q')^*x+(\Omega r)^*\chi^*x=(\Omega q')^*x$:
pulled back further along $\Omega f_s$ this becomes $\chi^*x$, as $q'f_s\simeq*$ and $rf_s\simeq1$, and it becomes zero, as
$\Omega F_s\to\Omega G_s\to\hofib(f_s)$ is null-homotopic, through $\alpha\mapsto(\alpha(t),(f_s\alpha)|_{[t,1]})$.
By Proposition~\ref{prop:A1}, $Q_s$ is
$69$-connected, and, since $V_0\simeq*$, every $U_s$ is $66$-connected.

\emph{The modules.} For the resolutions $P_*(m)$ of Lemma~\ref{lem:split}, with differential
$\partial_s\colon P_{s+1}(m)\to P_s(m)$, let
\[
 B_s(m,k)=\omega^{s+k-1}P_s(m),\qquad d_s=\omega^{s+k}\partial_s\colon B_{s+1}(m,k)\to\omega B_s(m,k).
\]
Let $B^X=B(23,2)$ and $B^Y=B(83,62)$, the primitives of $H^*(\Omega F_s)$ and $H^*(\Omega G_s)$. Looping the splitting gives
termwise split exact sequences of unstable modules
\[
 0\to W_s\to B^Y_s\xrightarrow{\ \theta_s\ }B^X_s\to0,\qquad W_s=PH^*(\Omega Q_s),
\]
compatible with the differentials, as we see by looping once the natural square of fibre-boundary maps of the map of
towers and taking primitives. Hence $d^Y$ restricts to $d^W\colon W_{s+1}\to\omega W_s$, where $W_s\to B^Y_s$ is $(\Omega q')^*$. The tower $U_s$ has
classifying modules $C_s=\omega W_s\cong PH^*(\Omega^2Q_s)$, the primitives of the cohomology of the targets
$\Omega^2Q_s$ of the classifying maps $\Omega^2k_s$, and its differential $\delta_s\colon C_{s+1}\to\omega C_s$, induced by
$\Omega^2k_{s+1}$ on the fibre $\Omega^3Q_s$ of $U_s\to U_{s-1}$, is $\pm\omega d^W_s$, where the sign depends only
on $s$ and on the order of the loop coordinates (compare the proof of Lemma~\ref{lem:stabcomp}). Indeed, the primitives of $H^*(\Omega^jQ)$, for $Q=Q_{s+1}$ or $\Omega Q_s$, are the
unstable module generated by the fundamental classes~\cite[p.~74]{HM}, so they are the classes $\sigma^jy$, $y\in PH^*(Q)$, as
the cohomology suspension $\sigma$ carries fundamental classes to nonzero multiples of fundamental classes and commutes with the
Steenrod operations~\cite[p.~490, property~(4)]{Hatcher} and with $\beta$ (proof of Lemma~\ref{lem:stabcomp}). So for a
generalised Eilenberg--MacLane space $K$ the adjoint $\omega^jPH^*(K)\to PH^*(\Omega^jK)$ of $\sigma^j$ is an isomorphism; we identify the fibres of the sphere towers with $K(\omega^sP_s)$ through the boundary maps $\partial_s$ of~\cite[(3.3), p.~79]{HM}, and primitives by these isomorphisms throughout, also for $B^X$, $B^Y$, $W_s$ and $C_s$, starting from those fibres, and then, by the naturality of $\sigma$, $\Omega^j$ of a map induces exactly $\omega^j$ of
the map that it induces on primitives, with no scalar depending on the generator. Let
$z=(q'\ell_{s+1})^*y$. The map $(\pi,r\ell_{s+1})\colon Z_{s+1}\to V_s\times F_{s+1}$, with $\pi$ the projection, is bijective
on homotopy groups, by the split exact sequences above, so by the K\"unneth theorem~\cite[Theorem~3.16, p.~219, and
p.~357]{Hatcher} $z$ corresponds to $v_0\times1+1\times f_0+m$, where $m$ is a sum of cross products of classes of
positive degree. On $D_{s+1}$ this map is homotopic to $(a,*)$, so, by the homotopy $K$ for $s+1$, $a^*k_{s+1}^*y=a^*v_0$
and $k_{s+1}^*y=v_0$; on $F_{s+1}$ it is homotopic to $(*,1)$, so $f_0$, the pull-back of $z$ to $F_{s+1}$, is
$(q'f_{s+1})^*y=0$. Let $\iota_G\colon\Omega G_s\to V_s$, $\varepsilon\mapsto(*,\varepsilon)$, and let $\nu$ invert loops. Then
$\iota_G\nu=\pi\tilde e$ for $\tilde e(\varepsilon)=(*,\nu\varepsilon)$, and $\ell_{s+1}\tilde e$ is $\Omega\kappa_{s+1}$ up to
reparametrisation, so pulling back along $(\pi,r\ell_{s+1})\tilde e=(\iota_G\nu,r\ell_{s+1}\tilde e)$ gives
$(\iota_G\nu)^*k_{s+1}^*y=(q'\Omega\kappa_{s+1})^*y$ up to cup products of classes of positive degree. The cohomology
suspension $\sigma=\varsigma^{-1}\mathrm{ev}^*$ kills these, as $(a\times e)\smile(b\times e)=\pm(a\smile b)\times(e\smile e)=0$
(\emph{op.\ cit.}, p.~219). So, applying $\sigma^2$, $(\Omega^2(\iota_G\nu))^*(\Omega^2k_{s+1})^*\sigma^2y=
(\Omega^3\kappa_{s+1})^*(\Omega^2q')^*\sigma^2y$ on $\Omega^3G_s$. On the left, write $\delta_s(\sigma^2y)=\sigma^2x$ with $x$
primitive; by the map of fibres above, $\iota_G$ followed by the weak equivalence to $\hofib(k_s)$ pulls $x$ back to
$(\Omega q')^*x$, and $\nu^*=-1$ on primitives, so the left side is $-\sigma^2(\Omega q')^*x=-(\Omega^3q')^*\delta_s(\sigma^2y)$. On the right,
$\kappa_{s+1}$ restricts on $G_s$ to $\Omega^{60}$ of $k_s\circ i_s=K(\omega^s\partial_s)$ for $(S^{83})'$, so $\Omega^3\kappa_{s+1}$ induces $\omega^{s+63}\partial_s=\omega d^Y_s$ on
primitives. As $(\Omega^3q')^*=\omega^2(\Omega q')^*$ is injective, $\delta_s=\pm\omega d^W_s$, with one sign for all generators. Below we use only the
kernels and images of the $\delta_s$, which do not depend on these signs.

\emph{Relative acyclicity.} For each of these complexes let $\mathcal H_s(B)=\omega\ker d_{s-1}/\operatorname{im}d_s$;
the looped kernel embeds in $\omega B_s$, since the image of $d_{s-1}$ is a submodule of a projective module and
$\omega_1$ is left exact and zero on projectives. By~\cite[Lemma~4.5, pp.~82--83, and Lemma~1.8, p.~71]{HM}, which
apply to any projective resolution,
\[
 \mathcal H_s(B(m,k))\cong\omega\,\omega_s^{s+k-1}N_m,\qquad \mathcal H_s(B(m,k))^d=0\quad(d<3^s(m-k)),
\]
and $m-k=21$ for both $B^X$ and $B^Y$. We claim that $\mathcal H_s(C)^d=0$ for $s\geq2$ and $d\leq184$. The modules
$W_s$ and $C_s$ vanish below degrees $69$ and $68$, so by the exact sequence
$0\to\Sigma\omega_1M\to\Phi M\to M\to\Sigma\omega M\to0$ of~\cite[(1.3), p.~70]{HM}, in which $\Phi M$ vanishes below degree
$204$ when $M$ vanishes below degree $68$, the functor $\omega$ is desuspension on these modules and their subquotients in
all the degrees used below. To prove the claim, let $z\in(\omega\ker\delta_{s-1})^d$. It is the double desuspension of some
$a\in(\ker d^W_{s-1})^{d+2}$, and $u=\omega a$ lies in $\omega\ker d^Y_{s-1}$. As $d+1\leq185<189=21\cdot3^2$, there is
$y\in B^Y_{s+1}$ with $d^Y_sy=u$. Then $x=\theta_{s+1}y$ is a cycle, since $d^X_sx=(\omega\theta_s)d^Y_sy=\omega(\theta_sa)=0$, and since $\bar x$ has
degree $d<21\cdot3^3$ there is $t\in B^X_{s+2}$ with $d^X_{s+1}t=\bar x$.
Let $\tilde t\in B^Y_{s+2}$ be a lift of $t$. The element $v=\bar y-d^Y_{s+1}\tilde t$ lies in
$\ker(\omega\theta_{s+1})=\omega W_{s+1}=C_{s+1}$, and $(\omega d^W_s)v=z$, since $(\omega d^Y_s)d^Y_{s+1}=0$; so
$\delta_s(\pm v)=z$, with the sign of $\delta_s=\pm\omega d^W_s$. This proves the claim.

\emph{Primitives.} Let $H$ be a connected bicommutative Hopf algebra over $\F_3$ that vanishes in positive degrees below
$r$. In degrees below $3r$, every tensor factor of the reduced coproduct $\bar\Delta x$ is primitive, and
$x\mapsto x-\tfrac12\mu\bar\Delta x$ is a natural projection onto the primitives which kills products, since
cocommutativity gives $\bar\Delta(\mu\bar\Delta x)=2\bar\Delta x$. Hence in degrees below $3r$ the primitives map
isomorphically to the indecomposables, and $H$ is the free graded commutative algebra on its primitives, truncated to
linear and quadratic terms (products of primitives are linearly independent, as their reduced coproducts are, since $2$
is invertible). We apply this with $r=67$ to the cohomology of the double loop spaces $U_s$, through degree
$185<201$. It is a connected Hopf algebra of finite type (\emph{Finite type} above), commutative by the cup product, and cocommutative: a double
loop space is a $\mathcal C_2$-space~\cite[Theorem~1.3, p.~3]{MayGILS}, so its mod~$3$ homology is graded
commutative~\cite[III, Theorem~1.2(1),(2), p.~215]{Cohen}, and its cohomology is the dual Hopf algebra. (The restriction to degrees below $3r$ is needed, since in general a subalgebra need not inject on
indecomposables, as for $\F_3[x^3]\subset\F_3[x]$.)

\emph{The fundamental sequence.} Let $E_s=PH^*U_s$, and let $h_{s-1}\colon C_s\to E_{s-1}$ and
$r_s\colon E_s\to\omega C_s$ be induced by the classifying map and by restriction to the fibre, so that
$\delta_s=r_sh_s$ up to the sign above, which we absorb into $h_s$. The theorem of Harper and Miller~\cite[Theorem~2.3 and (2.5), p.~73]{HM} applies to the fibration
$U_s\to U_{s-1}$, up to the weak equivalence above, with its hypotheses supplied by~\cite[Example~2.7(b), p.~74]{HM}, since the spaces are simply connected
$H$-spaces of finite type, the classifying map is an $H$-map, and its target has cohomology $U(C_s)$ with $C_s$
projective. In the notation there, with $H=H^*U_s$: $Q=\ker h_{s-1}$~\cite[(2.8), p.~74]{HM}; $R$ is the quotient of
$H^*U_{s-1}$ by the ideal generated by $\operatorname{im}h_{s-1}$, and it is the image of $H^*U_{s-1}$ in $H$~\cite[p.~73]{HM},
a sub-Hopf algebra; and $H\cong\bar U_R(G)$ for the fundamental sequence $0\to R\to G\to\omega Q\to0$, so that
$H/\!/R\cong U(\omega Q)$~\cite[p.~72]{HM}, with the projection $H\to H/\!/R$ followed by
$U(\omega Q)\to H^*(\Omega^3Q_s)$ equal to restriction to the fibre~\cite[(2.5), p.~73]{HM}. All of $H^*U_{s-1}$, $R$, $H$
and $H/\!/R$ are connected bicommutative Hopf algebras vanishing in positive degrees below $r$, so by the paragraph
\emph{Primitives}, in degrees below $3r$ each is free graded commutative on its primitives, truncated, and $P(R)\to P(H)$
is injective. Hence in these degrees $P(R)=E_{s-1}/\operatorname{im}h_{s-1}$, as $\operatorname{im}h_{s-1}$ consists of
primitives, $P(H/\!/R)=P(H)/P(R)$, and $P(U(\omega Q))=\omega Q$ there. So the fundamental sequence of this fibration gives,
through degree $185$, an exact sequence
\[
 0\to E_{s-1}/\operatorname{im}h_{s-1}\to E_s\xrightarrow{\ r_s\ }\omega\ker h_{s-1}\to0 .
\]

\emph{One-stage killing and surjectivity.} Let $a\in\ker\delta_s$ have degree at most $185$, with $s\geq1$. By the
claim, $\bar a\in\operatorname{im}\delta_{s+1}\subset\operatorname{im}r_{s+1}=\omega\ker h_s$, so $a\in\ker h_s$. Hence
$\ker h_s=\ker\delta_s$ through degree $185$; for $s=0$ both are everything, as $U_0\simeq*$. Let $a_s\colon E_{s-1}\to E_s$ be the transition map. By the exact sequence above, $\ker a_{s+1}=\operatorname{im}h_s$
and $\operatorname{im}a_s=\ker r_s$, and $\operatorname{im}h_s\cap\ker r_s=0$, since $r_sh_s=\delta_s$ and
$\ker\delta_s=\ker h_s$. Hence a primitive class that survives one transition survives all later ones. The
quotient of the surviving primitives from stage $s\geq2$ by those from stage $s-1$ is
$\omega\ker h_{s-1}/\operatorname{im}\delta_s=\mathcal H_s(C)=0$ through degree $184$. The maps $H^*U_s\to H^*U_{s+1}$ and $H^*U_s\to H^*U$ are induced by double loop maps, so they are maps
of Hopf algebras, and by the paragraph \emph{Primitives} the same statements hold for the whole cohomology through degree $184$, that is,
the kernels of $H^*U_s\to H^*U_{s+1}$ and of $H^*U_s\to\operatorname{colim}_tH^*U_t$ agree, and $H^*U_1$ maps onto
the colimit.

\emph{The colimit.} We consider the Serre spectral sequences of the fibrations
$\Omega^3Y_s\to U_s\to\Omega^2X_s$ and $\Omega^{63}S^{83}\to U\to\Omega^2S^{23}$, whose bases are simply connected. For the
sphere towers, $\operatorname{colim}_sH^*(\Omega^2X_s)=H^*(\Omega^2S^{23})$ and
$\operatorname{colim}_sH^*(\Omega^3Y_s)=H^*(\Omega^{63}S^{83})$. Indeed, the filtration of the cohomology of a looped Massey--Peterson
tower of a simply connected finite complex $X$ with $H^*X=U(M)$ is exhaustive under the hypothesis $k-1\leq b-t/p^2$
of~\cite[Theorem, p.~69]{HM}, where $M^i=0$ unless $b<i\leq t$. We apply this to the ordinary sphere $S^m$, with $b=m-1$ and
$t=m$, so that the hypothesis holds for $S^{23}$ with $k=2$ and for $S^{83}$ with $k=63$. Composing the maps $j_s$ of the
towers with the localisation $\lambda\colon S^m\to S^m_{(3)}$ gives Massey--Peterson towers of the ordinary sphere, since
$\lambda$ is an isomorphism in mod~$3$ cohomology and the defining conditions~\cite[(3.1)--(3.3), p.~79, and Theorem~3.8,
p.~80]{HM} involve the sphere only through its cohomology. For $(m,k)=(23,2)$ and $(83,63)$, the space $\Omega^kS^m$ is
$(m-k-1)$-connected, so $\Omega^k\lambda$ is a map of simply connected
spaces that induces localisation at $3$ on homotopy groups into a $3$-local space, hence a localisation~\cite[Theorems~6.1.1
and~6.1.2, pp.~111--112]{MayPonto},
which induces an isomorphism on integral homology tensored with $\Z_{(3)}$ (\emph{op.\ cit.}, Remark~6.1.3, p.~112), hence on
mod~$3$ homology, by the universal coefficient theorem~\cite[Corollary~3A.4, p.~264]{Hatcher}, as $-\otimes\F_3$ and
$\operatorname{Tor}(-,\F_3)$ do not change under tensor product with $\Z_{(3)}$, and so on mod~$3$ cohomology, its
dual~\cite[p.~198]{Hatcher}. So the statements for
the ordinary spheres give those for the localised spheres. Moreover, by~\cite[Theorem~3.9, p.~81]{HM}, the kernel of each map to the limit equals the kernel to the next stage,
which gives the injectivity of the colimit map. Filtered colimits are
exact and commute with the tensor products on the $E_2$-terms, and in each total degree the spectral sequences
stabilise after a uniformly bounded number of pages and have finite filtrations. Hence
$\operatorname{colim}_sH^dU_s\cong H^dU$, which proves the proposition.
\end{proof}

\section{Computations}\label{app:comp}

In this appendix, we describe the computer calculations used in Section~\ref{sec:adams}. They check the computations of Proposition~\ref{prop:compare}, Lemma~\ref{lem:b0periodic}, Lemma~\ref{lem:V1}, Proposition~\ref{prop:data}, and Proposition~\ref{prop:D}, and, as a consistency check of the isomorphism~\eqref{eq:change-of-rings} with products, that the products by
$b_0$, $b_1$ and $z$ computed in the two presentations agree on which are zero, in all $69$ cases computed both ways;
the test is equality of these vanishing patterns, not of coordinates in the independently chosen bases. They also give the three groups of calculations used in Section~\ref{sec:adams}, namely the groups of the sphere used in Lemma~\ref{lem:sphere}, the basis of $(144,9)_{V(1)}$ in Lemma~\ref{lem:V1}, that is, its dimension and the linear independence of $v_2^9$ and
$b_0v_2^4x_{70}$, and the products that show that the restriction of $b_1$ is nonzero. We used two independent programs, which share no code. The programs and their outputs are archived~\cite{code}.
The deposit also certifies the stable computations listed here, each in its declared range, which for both
resolutions computing $E_2(M)$ is $t\leq168$, $s\leq22$: a separate checker, which uses neither program, verifies that
the exported resolutions are minimal and exact in their declared ranges and that the maps giving the stated products
and the comparison with the class in degree $48$ are chain maps there, and a written argument in the deposit proves
that these checks determine the stated groups, products and maps. The unstable computation for (D) is
not certified in this way.

\subsection{The modules}
The cohomology of $\Lone$ is the Steinberg summand of the cohomology of the Thom spectrum of $23\bar\rho_1$ over
$B\Z/3$. It has a basis $\theta y^j$ ($j$ odd, degree $46+2j$) and $\theta uy^j$ ($j$ even, degree $47+2j$), where
$H^*(B\Z/3)=E(u)\otimes\F_3[y]$, $|u|=1$, $|y|=2$, $\beta u=y$, and $\theta$ is the Thom class, with
\[
 P^i(\theta u^\varepsilon y^j)=\sum_{a=0}^{i}\binom{23}{a}\binom{j}{i-a}\,\theta u^\varepsilon y^{j+2i},\qquad
 \beta(\theta uy^j)=\theta y^{j+1}.
\]
These are the formulas displayed before Lemma~\ref{lem:range}, as $\sum_a\binom{23}{a}\binom{j}{i-a}=\binom{23+j}{i}$. Both programs build
$H^*M=H^*V(1)\otimes H^*\Lone$ from these formulas, truncated above the degrees needed, and $H^*V(1)$ as the cyclic
module $A/\bigl(AP^1+A_{>6}\bigr)$, which has basis in degrees $0,1,5,6$: this is the quotient of
$A/\!/\mathcal P=A/A\bar{\mathcal P}$ by its elements of degree above $6$, as $P^1$ is the only
monomial in the reduced powers of positive degree at most $6$, and Section~\ref{subsec:V1} identifies $H^*V(1)$ with
this quotient.

\subsection{First program}
The first program uses the \texttt{ext} library of the \texttt{sseq} project of Chatham, Chua and Beauvais-Feisthauer~\cite{sseq} (written in Rust; the deposit~\cite{code} pins the version),
which computes minimal resolutions over the Steenrod algebra, Yoneda products, and maps induced by module maps. We
compute $E_2(M)$ both as $\Ext_B(H^*\Lone,\F_3)$, by~\eqref{eq:change-of-rings}, and as $\Ext_A(H^*M,\F_3)$ with the full
Steenrod algebra, and we compute the products with classes of the sphere in both presentations. For (D), we compute the unstable Adams $E_2$-term for
maps into $S^{23}$ and the suspension map to the stable $E_2$-term from an unstable minimal
resolution in the same library.

\subsection{Second program}
The second program is written in SageMath~\cite{sage} and uses its implementation of the Steenrod algebra. It computes minimal resolutions of $H^*M$ and of $\F_3$ over the full Steenrod
algebra in the Milnor basis, with its own module and resolution code, and Yoneda products with classes of the sphere by
lifting cocycles to chain maps between the two resolutions. For (D) it computes a minimal resolution of
$\Sigma^{23}\F_3$ by free unstable modules and the map to the stable resolution, and from these it computes the two $E_2$-terms and
the suspension homomorphism between them, which is the forgetful map of Lemmas~\ref{lem:stablerange} and~\ref{lem:stabcomp}.

\subsection{Controls}
Each program contains controls, computations whose answers are known independently. Both compute the $E_2$-term of the sphere, the first in stems at most $66$
and the second in stem $61$ and in seven further bidegrees, and the two agree in every bidegree that the second
program computes. For (D), the second program checks the construction of the free unstable
modules (the defining ideal is closed under the Steenrod operations, and the quotient is unstable), and computes the
suspension map in three cases where the answer is known. For maps from spheres into $S^{23}$, the suspension map is an isomorphism
in stems at most $42$ and first fails to be one in stem $46$, filtration $2$, where the unstable and stable $E_2$-terms of
$S^{23}$ first differ; this agrees with Lemma~\ref{lem:stablerange}, whose bound $2\cdot23=46$ is attained here. On $S^3$ the class $b_0$ is not in the
image and on $S^5$ it is. For maps $\Sigma^nV(1)\to S^{23}$ the kernel of the suspension map at $n=160$ agrees with the
one computed by the first program, in every filtration $s\leq22$.

Each run of either program has a record (command, input files, output and exit status), and the records are listed in
the deposit~\cite{code}.

\subsection{Results}
For (D), both programs find that at $n=161$ and $s=9$ the unstable and the stable $E_2$-terms are two-dimensional, and
that the suspension map has rank $2$.

The computations of Section~\ref{sec:adams} agree with the programs. The first program computes $E_2(V(1))$ in two ranges,
stems at most $62$ with filtrations at most $16$, and stems $50$ to $100$ with filtrations at most $24$, and it computes $E_2(M)$ in
stems $44$ to $146$ with filtrations at most $22$. In all $1473$ bidegrees in this range with $16s>n-24$ for which both groups were computed, the groups
$E_2(M)_{(n,s)}$ and $E_2(V(1))_{(n-48,s)}$ have the same dimension, and in none of the $1578$ bidegrees with $16s>n-41$
is the first larger, as Proposition~\ref{prop:compare} asserts. In all $1328$ bidegrees with $16s>n+36$ and $n\leq100$,
$E_2(V(1))_{(n,s)}$ and $E_2(V(1))_{(n-10,s-2)}$ have the same dimension, as Lemma~\ref{lem:b0periodic} predicts. Every
group of Lemma~\ref{lem:V1} with $s\leq16$ has the stated dimension, and the three groups stated there to be at most
one-dimensional are one-dimensional; the first program covers those in stems at most
$100$, and both programs compute $(144,9)_{V(1)}$. The first program also computes the products $v_2^9$ and
$b_0v_2^4x_{70}$ in $(144,9)_{V(1)}$, by multiplying by $v_2$ and $b_0$ one factor at a time in both orders, and finds
them linearly independent. For Lemma~\ref{lem:sphere}, both programs find that $(61,s)_S=0$ for $s\leq10$ and $s\neq6$,
that $(61,6)_S$ is one-dimensional, and that $(60,12)_S$ is two-dimensional; the first program also finds that
$(34,s)_S$ is one-dimensional for $3\leq s\leq5$ and spanned by the nonzero Yoneda product $a_0^{s-2}b_1$, as in
Ravenel's chart~\cite[Figure~1.2.15, p.~11]{Ravenel}. The groups $(34,s)_{V(1)}$ and $(35,s)_{V(1)}$ with $s\geq17$ are zero by
Lemma~\ref{lem:vline}. Both programs compute the groups of
Proposition~\ref{prop:data} with the stated dimensions, finding $(144,9)$ and $(144,11)$ one-dimensional (the second program all of them except $(109,12)$ and $(83,s)$ for
$s\geq6$, which only the first program covers), and the products $b_0^2w_{59}$, $b_0^5w_{59}$, $b_0^3y_{80}$,
$b_1y_{110}$, $b_1x_{109}$, $b_0^6w_{83}$ and $zw_{83}$; the first program also finds $h_0b_0^3u_{110}\neq0$ in
$(143,14)$ and $b_1u_{110}\neq0$ in $(144,9)$.

\section{The summand $Y_1$ of $DV(1)\wedge V(1)$}\label{app:Y1}

Behrens and Pemmaraju's proof of the splitting $DV(1)\wedge V(1)\simeq Y_1\vee Y_2$~\cite[Proposition~4.1, pp.~16--17]{BP}
evaluates the secondary operation based on the relation $P^2P^1=0$ on the class $e_1\wedge e_0+e_0\wedge e_1$, where $e_i$
generates $H^i(V(1))$~\cite[p.~17]{BP}. This operation is defined on the classes annihilated by
$P^1$~\cite[Definition~4.1.1, p.~85]{HarperSCO}, whereas, by the Cartan formula,
$P^1(e_1\wedge e_0+e_0\wedge e_1)=P^1e_1\wedge e_0+e_0\wedge P^1e_1\neq0$, as $P^1e_0=0$ and $P^1e_1\neq0$
(Section~\ref{subsec:V1}). We give a proof of the part we use.

Everything in this appendix is $3$-local. We use the following notation of Toda~\cite{TodaKyoto}.
\begin{itemize}
\item The spectrum $M=V(0)$ is the mod~$3$ Moore spectrum, with $i\colon S\to M$ and $\pi\colon M\to S^1$, and $A_t(X)=[\Sigma^tX,X]$.
\item The map $\alpha\in A_4(M)$ is the Adams map, and $V(1)=C(\alpha)$.
\item The map $i_1\colon M\to V(1)$ is the inclusion of the bottom cells and $q_1\colon V(1)\to\Sigma^5M$ is the pinch.
\item We write $p=\pi q_1\colon V(1)\to S^6$ and $i_0=i_1i\colon S\to V(1)$.
\item The element $\beta_1$ lies in $\pi_{10}(S)$, and $\beta_{(1)}=q_1[\beta i_1]\in A_{11}(M)$ is Toda's
element~\cite[p.~240]{TodaKyoto} (Toda writes $\pi_1$ for the pinch $q_1$); we write $\beta_{(1)}i\in\pi_{11}(M)$ for its
restriction to the bottom cell, so that $\pi\beta_{(1)}i=\beta_1$.
\end{itemize}
Let
\[
 \delta=i_1\circ(\beta_1\wedge1_M)\circ\Sigma^5q_1,\qquad y=i_1\circ\beta_{(1)}i\circ\Sigma^5p\qquad\text{in }A_5(V(1)),
\]
and let $\Sigma^6Y_1=C(\delta)$, with projection $\mathrm{pr}\colon C(\delta)\to\Sigma^6V(1)$. The spectrum $Y_1$ is the complex $Y_1$
of Behrens and Pemmaraju~\cite[p.~16]{BP}, with the extension of $\beta_1$ over $M$ taken to be $\beta_1\wedge1_M$, as in their
construction of $v$~\cite[\S9, p.~32]{BP}. This choice makes a difference (part~(d) below).

Let $\tau$ interchange the two factors of $V(1)\wedge V(1)$, and let $T_\pm$ be the images of the idempotents
$e_\pm=(1\pm\tau)/2$, which split, as the stable homotopy category is triangulated and has
coproducts~\cite[Chapter~2, Axioms~1 and~2, pp.~20--21]{Margolis}, \cite[Proposition~1.6.8, p.~65]{Neeman}, with $\pi_\pm\colon V(1)\wedge V(1)\to T_\pm$ and $j_\pm\colon T_\pm\to V(1)\wedge V(1)$, $\pi_\pm j_\pm=1$.

\begin{lemma}\label{lem:Y1}
\begin{enumerate}
\item[(a)] There is an equivalence $\psi\colon\Sigma^6Y_1\to T_+$ with $(p\wedge1)\circ j_+\circ\psi=\mathrm{pr}$.
\item[(b)] Let $J=\Sigma^{-6}(j_+\psi)\colon Y_1\to\Sigma^{-6}V(1)\wedge V(1)$. Then $\tau J=J$. For every equivalence
$u\colon\Sigma^{-6}V(1)\to DV(1)$ there is a $3$-local unit $c$ with
$(D(i_0)\wedge1)\circ(u\wedge1)\circ J=c\,\Sigma^{-6}\mathrm{pr}$.
\item[(c)] $A_5(V(1))=\F_3\{\delta\}\oplus\F_3\{y\}$.
\item[(d)] For every $c\in\F_3^\times$, the cofibre $C(\delta+cy)$ is not equivalent to $T_+$.
\end{enumerate}
\end{lemma}

\begin{proof}
\emph{Extension classes.} For $h\colon\Sigma^{-1}B'\to A'$ with $h^*=0$ in mod~$3$ cohomology, let
$e(h)\in\Ext^1_A(H^*A',H^*B')$ be the class of $0\to H^*B'\to H^*C(h)\to H^*A'\to0$.
\begin{itemize}
\item By naturality of cofibre sequences, $e(ahb)$ is obtained from $e(h)$ by pulling back and pushing out. In
particular, if $e(h)=0$, then $e(ahb)=0$.
\item The class $e(h)$ is additive in $h$, that is, $e(h_1+h_2)=e(h_1)+e(h_2)$, as we see by writing $h_1+h_2=\nabla(h_1\vee h_2)\Delta$.
\end{itemize}

\emph{Step 1: cohomology.} Write $H=H^*V(1)$ with basis $e_0,e_1,e_5,e_6$, where $\beta e_0=e_1$, $P^1e_1=e_5$ and
$\beta e_5=e_6$. Then the following hold.
\begin{itemize}
\item The cohomology $H^*(T_+)$ is the $+1$-eigenspace of the involution $\tau^*(x\otimes y)=(-1)^{|x||y|}y\otimes x$ of $H\otimes H$.
\item A direct computation with the Cartan formula shows that $H^*(T_+)=U\oplus W$ as $A$-modules, where
$U=\langle e_0e_0,\ e_0e_1+e_1e_0,\ e_0e_5+e_5e_0,\ e_0e_6+e_6e_0+e_1e_5-e_5e_1\rangle\cong H$ and $W$ is the image of
$g^*$ for $g=(p\wedge1)j_+\colon T_+\to\Sigma^6V(1)$. Moreover, $g^*$ is injective, and
$g^*(\sigma^6e_k)=\tfrac12(e_6e_k+e_ke_6)$.
\item The operation $P^3$ vanishes on $H^*(T_+)$.
\end{itemize}

\emph{Step 2: the fibre of $g$.} Since $g^*$ is injective, the fibre $F$ of $g$ has $H^*F\cong H$ as an $A$-module.
\begin{itemize}
\item The integral homology of $F$ is $\Z/3$ in degrees $0$ and $5$ and zero otherwise. Indeed, that of $V(1)$ is $\Z/3$
in degrees $0$ and $5$ and zero otherwise (Section~\ref{subsec:V1}), so, by the K\"unneth formula~\cite[Chapter~6,
Proposition~7, p.~89]{Margolis}, the integral homology groups of $V(1)\wedge V(1)$, and of its retract $T_+$, are finite
and zero in negative degrees. By the exact homology sequence of $F\to T_+\to\Sigma^6V(1)$, so are the groups
$G_n=H_n(F;\Z)$, which are $3$-groups, as $F$ is $3$-local. For a finite $3$-group $G$ the groups $\operatorname{Hom}(G,\F_3)$
and $\operatorname{Ext}(G,\F_3)$ both have dimension $d(G)$, the number of cyclic summands of $G$, so the universal
coefficient theorem~\cite[Chapter~6, Proposition~4(b), p.~88]{Margolis} gives $\dim H^nF=d(G_n)+d(G_{n-1})$. As
$H^*F\cong H$, induction on $n$ shows that $G_n=0$ for $n\neq0,5$ and that $G_0$ and $G_5$ are nonzero and cyclic. As
$\beta\neq0$ on $H^0F$ and on $H^5F$, the criterion at the beginning of the proof of Lemma~\ref{lem:Lbottom} gives
$G_0\cong G_5\cong\Z/3$.
\item Hence $F\simeq C(w)$ for some $w\in A_4(M)$. Indeed, $F$ is bounded below, as $T_+$ and $\Sigma^6V(1)$ are, so the
Hurewicz theorem~\cite[Chapter~6, Theorem~9, p.~91]{Margolis} gives $\pi_nF=0$ for $n<0$ and $\pi_0F\cong\Z/3$. As in the
proof of Lemma~\ref{lem:Lbottom}, a generator extends over $M$ to a map $a\colon M\to F$ that induces an isomorphism on
$H_0(-;\Z)$. By the exact homology sequence, the integral homology of the cofibre $C(a)$ is $\Z/3$ in degree $5$ and zero
otherwise, so in the same way there is a map $\Sigma^5M\to C(a)$ that induces an isomorphism in integral homology, and it
is an equivalence~\cite[Chapter~6, Corollary~10(b), p.~91]{Margolis}. Rotating the exact triangle
$M\to F\to C(a)\to\Sigma M$~\cite[Chapter~2, Axiom~2(c), p.~21]{Margolis} shows that $F$ is the cofibre of a map
$w\colon\Sigma^4M\to M$.
\item We have $A_4(M)=\F_3\{\alpha\}$~\cite[(6.4), p.~241]{TodaKyoto}; this group has order three also by the exact
sequences of $S\xrightarrow{3}S\to M$, since the $3$-primary groups $\pi^s_3$, $\pi^s_4$ and $\pi^s_5$ are $\Z/3$, $0$ and
$0$~\cite[the table on p.~3]{Ravenel}. Moreover $w\neq0$ since $P^1\neq0$ on $H^*F$, so $F\simeq V(1)$.
\end{itemize}
Hence $T_+\simeq C(f)$ for some $f\in A_5(V(1))$, with $g$ the cofibre projection, and $e(f)=0$ by Step~1.

\emph{Step 3: $f\neq0$.} Suppose $f=0$. Then the fibre inclusion has a retraction $r\colon T_+\to F\simeq V(1)$. The composite
$\varepsilon=r\pi_+(1\wedge i_0)\colon V(1)\to V(1)$ is an isomorphism on cohomology by Step~1, and so an equivalence:
the integral homology groups of its cofibre are finite $3$-groups, by the exact sequence, and its mod~$3$ cohomology is
zero, so the count of Step~2 shows that its integral homology is zero, and the cofibre is
contractible~\cite[Chapter~6, Corollary~10(a), p.~91]{Margolis}. Let $\mu=\varepsilon^{-1}r\pi_+\colon V(1)\wedge V(1)\to V(1)$. Then $\mu(1\wedge i_0)=1$, and $\mu(i_0\wedge1)=\mu\tau(1\wedge i_0)=1$,
since $\pi_+\tau=\pi_+$. The restriction of $\mu$
to $V(\tfrac12)\wedge V(1)$, where $V(\frac12)$ is the $5$-skeleton of $V(1)$, is a multiplication in the sense
of Toda~\cite[pp.~58--59]{TodaTopology}, which contradicts Toda's theorem~\cite[Theorem~6.3, pp.~62--63]{TodaTopology}.

\emph{Step 4: $A_5(V(1))$ is spanned by $\delta$ and $y$.} From Toda's computations~\cite[(6.4) and~(6.5), p.~241]{TodaKyoto} and the
cofibre sequence of $\alpha$ we find that $\pi_nV(1)=0$ for $n=5,6,7$, that $\pi_{10}V(1)=\F_3\{i_1 i\beta_1\}$ and that
$\pi_{11}V(1)=\F_3\{i_1\beta_{(1)}i\}$. These groups have the orders given by $E_2(V(1))$, which is zero in stems $5$ to $9$ and
one-dimensional in stems $10$ and $11$, in bidegrees $(10,2)$ and $(11,1)$, so that no differential is possible in these
stems: in filtrations at most $2$ this is the reading of the chart in Section~\ref{subsec:data}, where only $b_0$ and
$h_1$ reach these stems, and in higher filtrations these groups vanish by Lemma~\ref{lem:vline}; the programs of
Appendix~\ref{app:comp} give the same groups. Hence $[\Sigma^5M,V(1)]=0$, by the exact sequence of $S^5\xrightarrow{3}S^5\to\Sigma^5M\to S^6$, so, by the exact
sequence of the cofibre sequence $\Sigma^5M\to\Sigma^5V(1)\to\Sigma^{10}M$, precomposition with $q_1$ maps
$[\Sigma^{10}M,V(1)]$ onto $A_5(V(1))$. As $3$ annihilates $\pi_{10}V(1)$ and $\pi_{11}V(1)$, the exact sequence of
$S^{10}\xrightarrow{3}S^{10}\xrightarrow{i}\Sigma^{10}M\xrightarrow{\pi}S^{11}$ gives a short exact sequence
\[
 0\longrightarrow\pi_{11}V(1)\xrightarrow{\ \pi^*\ }[\Sigma^{10}M,V(1)]\xrightarrow{\ i^*\ }\pi_{10}V(1)\longrightarrow0.
\]
Here $\pi^*(i_1\beta_{(1)}i)=i_1\beta_{(1)}i\circ\pi$ and $i^*\bigl(i_1(\beta_1\wedge1_M)\bigr)=i_1(\beta_1\wedge i)=i_1i\beta_1$, so
the group $[\Sigma^{10}M,V(1)]$ is generated by $i_1(\beta_1\wedge1_M)$ and $i_1\beta_{(1)}i\circ\pi$.

\emph{Step 5: $e(\delta)=0\neq e(y)$.}
\begin{itemize}
\item The cofibre $C(\beta_1)$ has a split cohomology extension, since $A$ has no indecomposables in degree~$11$. Hence so has
$C(\beta_1\wedge1_M)=C(\beta_1)\wedge M$, and $e(\delta)=0$.
\item On the other hand, $e(y)\neq0$. Toda's complex $V(1\tfrac12)$ is the cofibre of a map $[\beta i_1]\colon\Sigma^{16}M\to V(1)$
with $q_1[\beta i_1]=\beta_{(1)}$, and $\pi\beta_{(1)}i=\beta_1$~\cite[pp.~239--240]{TodaKyoto}.
The cohomology of Toda's complex is the quotient $Q(6)$ of $A/\!/\mathcal P$ with basis $1,Q_0,Q_1,Q_0Q_1,Q_2,Q_0Q_2$ in degrees $0,1,5,6,17,18$~\cite[p.~53]{TodaTopology}.
Since $Q_2=P^3Q_1-Q_1P^3$ and $P^3$ acts as zero on $1$, we have $P^3Q_1=Q_2$ in $Q(6)$, so $P^3$ is nonzero from degree $5$ to degree $17$.
Collapsing $V(0)\subset V(1)\subset V(1\tfrac12)$ gives $V(1\tfrac12)/V(0)\simeq\Sigma^5C(\beta_{(1)})$, so $P^3$ is nonzero from
degree $0$ to degree $12$ in $H^*C(\beta_{(1)})$. The maps of cofibres induced by $i\colon S\to M$ (from $C(\beta_{(1)}i)$ to
$C(\beta_{(1)})$), by $i_1$ (from $C(\beta_{(1)}i)$ to $C(i_1\beta_{(1)}i)$) and by $\Sigma^5p$ (from $C(y)$ to $C(i_1\beta_{(1)}i)$)
are isomorphisms on $H^0$ and $H^{12}$, so $P^3e_0\neq0$ in $H^*C(y)$.
\item A split extension of $H$ by $\Sigma^6H$ has $P^3=0$, since $P^3$ vanishes on $H$ for degree reasons, and hence
$e(y)\neq0$.
\end{itemize}

\emph{Conclusion.}
\begin{itemize}
\item We have $3\cdot1_M=0$: the exact sequence of $S\xrightarrow{3}S\xrightarrow{i}M\xrightarrow{\pi}S^1$ gives
$\pi_1M=0$, as the $3$-primary group $\pi^s_1$ is zero~\cite[the table on p.~3]{Ravenel} and $3$ is injective on
$\pi_0S$, and then restriction to the bottom cell embeds $A_0(M)$ in $\pi_0M\cong\Z/3$. So every element $x$ of
$[\Sigma^{10}M,V(1)]$ satisfies $3x=x\circ(3\cdot1_{\Sigma^{10}M})=0$, and, by Step~4, the group $A_5(V(1))$ is an
$\F_3$-vector space, spanned by $\delta$ and $y$. By
additivity, $e(a\delta+by)=b\,e(y)$, and $e(y)\neq0$, so every element with $e=0$ is a multiple of $\delta$. The map $f$
satisfies $e(f)=0$ and $f\neq0$, so $f=a\delta$ with $a\neq0$; in particular $\delta\neq0$, which together with
$e(\delta)=0\neq e(y)$ gives~(c), and $f=\pm\delta$.
\item Replacing the equivalence $F\simeq V(1)$ by its negative if necessary, we may assume that $f=\delta$. Axiom TR3 then
gives $\psi$ with $\mathrm{pr}=g\circ\psi$, which proves~(a).
\item For~(b), we use that $\tau j_+=j_+$. Moreover, $[V(1),S^6]=\{0,p,-p\}$. Indeed, $\pi_nS=0$ for $n<0$, since
$\pi_{n+k}(S^k)=0$ for $n<0$~\cite[Corollary~4.9, p.~349]{Hatcher}, and $\pi_0S\cong\Z_{(3)}$~\cite[the table on
p.~3]{Ravenel}; so the exact sequences of $S\xrightarrow{3}S\xrightarrow{i}M\xrightarrow{\pi}S^1$ give $[M,S^6]=0$ and
$[M,S^1]\cong\Z/3$, generated by $\pi$. By the exact sequence of the cofibre sequence $M\xrightarrow{i_1}V(1)\xrightarrow{q_1}\Sigma^5M$,
precomposition with $q_1$ therefore maps $[\Sigma^5M,S^6]\cong\Z/3$, generated by $\pi$, onto $[V(1),S^6]$, and
$p=\pi q_1$ is nonzero, as it is nonzero on $H^6$. The map $D(i_0)$ is nonzero, since under the isomorphisms
$H_0(DX;\F_3)\cong H^0(X;\F_3)$, natural in the finite spectrum $X$~\cite[Part~III, Proposition~6.4,
p.~198]{AdamsBlue}, it induces the map corresponding to $i_0^*\colon H^0(V(1))\to H^0(S)$, which is an isomorphism. As
$u$ is an equivalence, $D(i_0)u\neq0$, so $D(i_0)u=c\,\Sigma^{-6}p$ with $c=\pm1$.
\item For~(d), let $\varpi(h)\in\F_3$ be the coefficient of $P^3$ on the unique lift of the bottom class of $H^*C(h)$.
It is additive in $h$: by the second item under \emph{Extension classes}, the extension $e(h_1+h_2)$ is the Baer sum of
$e(h_1)$ and $e(h_2)$, obtained by pulling back along the diagonal of the quotient module and pushing out along the sum
on the submodule; the unique lift of the degree-zero generator is the image of the pair of the two lifts, and its
$P^3$ is the sum of theirs after the pushout. Moreover $\varpi(\delta)=0$ and $\varpi(y)\neq0$, so $P^3\neq0$ on $H^*C(\delta+cy)$ for $c\in\F_3^\times$,
while $P^3=0$ on $H^*(T_+)$.\qedhere
\end{itemize}
\end{proof}

\begin{remark}
\begin{itemize}
\item Behrens and Pemmaraju also identify the other summand $T_-$ with $\Sigma^6Y_2$. We neither use nor
prove this identification; the cohomology of $T_-$ agrees with that of $\Sigma^6Y_2$.
\item The construction of $v$ in Appendix~\ref{app:bp6repair} uses the projection property in part~(b).
\item The comparison of $f_H$ with $pv$ in Proposition~\ref{prop:bp6repair} uses $\tau J=J$.
\end{itemize}
\end{remark}

\section{The self-map and the map of filtration nine}\label{app:bp6repair}

In this appendix we construct the maps $v$ and $f_H$ of Section~\ref{sec:obstruction} and prove the properties of
them that the rest of the paper uses. The self-map $v$ is obtained by the construction of Belmont and
Shimomura~\cite[Section~4, pp.~4362--4365]{BS}, extended over the summand $Y_1$ of Appendix~\ref{app:Y1} as in~\cite[Section~9, pp.~32--40]{BP};
we give proofs of the facts about homotopy groups that this construction uses, other than the published results listed
in Section~\ref{subsec:D-inputs}. The map $f_H$ is
dual to a separate class of $\pi_{144}V(1)$ of Adams filtration nine. Theorem~A and Corollary~B use only the
existence of these two maps, the Adams filtration of $f_H$, and the Adams--Novikov detector of the composites
$f_Hv^{t-1}v_2$.

All spectra are localised at $3$. Let $M=V(0)$ be the mod~$3$ Moore spectrum (in this appendix $M$ does not denote the
spectrum $V(1)\wedge\Lone$ of Section~\ref{sec:adams}) and $X=V(1)$, let $\alpha\colon
\Sigma^4M\to M$ be the Adams map, which induces multiplication by $v_1$ in $BP$-homology~\cite[pp.~18--19]{Ravenel}, and for $j\geq1$ let $M_j$ be the cofibre of $\alpha^j\colon\Sigma^{4j}M\to M$. We write
\[
 M\xrightarrow{\ i_1\ }X\xrightarrow{\ q_1\ }\Sigma^5M,\qquad
 M\xrightarrow{\ i_j\ }M_j\xrightarrow{\ q_j\ }\Sigma^{4j+1}M
\]
for the cofibre sequences, $i_0\colon S\to X$ for the inclusion of the bottom cell and $p\colon X\to S^6$ for the
projection onto the top cell; thus $p$ is the map $\nu$ of Section~\ref{sec:obstruction}. The map
$r_j\colon M_j\to X$ is a map of cofibre sequences induced by the identity of $M$ and by $\alpha^{j-1}$ on the attaching
domains, and $\rho\colon M_8\to M_3$ is a map of cofibre sequences induced by the identity of $M$ and by
$\Sigma^{12}\alpha^5$; they exist since $\alpha\circ\Sigma^4\alpha^{j-1}=\alpha^j$ and $\alpha^3\circ\Sigma^{12}\alpha^5=\alpha^8$, by
the fill-in axiom of the triangulated structure~\cite[Chapter~1, \S2, axiom~(e), p.~8]{Margolis}. Thus $\rho i_8=i_3$ and $r_ji_j=i_1$. As
$\alpha^j$ induces multiplication by $v_1^j$, which is injective on $BP_*M=BP_*/3$, the exact sequence in $BP$-homology of
the cofibre sequence of $\alpha^j$ shows that $BP_*(q_j)=0$, that $BP_*(i_j)$ is onto, and that $BP_*M_j=BP_*/(3,v_1^j)$; in
particular $BP_*X=BP_*M_1=BP_*/(3,v_1)$. Hence $\rho$ and $r_j$ induce the quotient maps $BP_*/(3,v_1^8)\to
BP_*/(3,v_1^3)$ and $BP_*/(3,v_1^j)\to BP_*/(3,v_1)$.

\begin{proposition}\label{prop:bp6repair}
There are maps
\[
 v\colon\Sigma^{144}X\longrightarrow X,\qquad
 f_H\colon\Sigma^{144}X\longrightarrow S^6
\]
with the following properties.
\begin{enumerate}
\item[(a)] The map $v$ induces multiplication by $v_2^9$ in $BP$-homology, and its
Spanier--Whitehead adjoint factors through the symmetric summand inclusion $(u\wedge1)\circ J$ of
Lemma~\ref{lem:Y1}(b), for an equivalence $u\colon\Sigma^{-6}X\to DX$.
\item[(b)] The map $f_H$ has Adams filtration at least $9$, and $f_H-pv$ has Adams--Novikov filtration at least $4$.
\item[(c)] There is a class $a_2\in\pi_{16}X$ with $BP$-Hurewicz image $v_2$ (the class written $v_2$ in
Section~\ref{sec:obstruction}), and for every $t\geq1$ the composites $f_Hv^{t-1}a_2$ and $pv^ta_2$ of
$\pi^s_{144t+10}$ have Adams--Novikov filtration at least two and the same representative $\beta_{9t+1}$ in
filtration two.
\end{enumerate}
\end{proposition}

We do not identify $f_H$ with $pv$, and we prove no bound on the Adams filtration of the restriction of $v$ to the
bottom cell. The proof occupies the rest of the appendix. Sections~\ref{subsec:D-conventions}
and~\ref{subsec:D-inputs} fix notation and list the inputs. Sections~\ref{subsec:D-sphere}--\ref{subsec:D-selfmap}
construct $v$; the main point is Proposition~\ref{prop:D-stem106}, which proves that the $3$-primary stem $106$ is
$\Z/3$ without using a table of homotopy groups. Sections~\ref{subsec:D-pairing}--\ref{subsec:D-xH} construct a class
$x_H\in\pi_{144}X$ of Adams filtration nine. Section~\ref{subsec:D-proof} proves
Proposition~\ref{prop:bp6repair}, and Section~\ref{subsec:D-tmf} computes the image of the new family in the
homotopy of $\tmf$.

\subsection{Conventions}\label{subsec:D-conventions}

\emph{Spectral sequences.} We use two spectral sequences for a spectrum $Y$. The Adams spectral sequence of
Section~\ref{sec:adams}, built from mod~$3$ cohomology, has $E_2$-term $\Ext_A(H^*Y,\F_3)$; as in
Section~\ref{sec:adams} we write $(n,s)_Y$ for its group $E_2^{s,n+s}(Y)$ in stem $n$ and filtration $s$, and $F_A$
for the Adams filtration. The \emph{Adams--Novikov spectral sequence} is the analogue built from Brown--Peterson
homology $BP$; its $E_2$-term is $\Ext_{BP_*BP}(BP_*,BP_*Y)$~\cite[Theorem~2.2.3(a) and Proposition~2.2.6, p.~50]{Ravenel}. We write
$\AN^{n,s}(Y)$ for its group in stem $n$ and filtration $s$, and $F_{BP}$ for the Adams--Novikov filtration. Both
spectral sequences converge for the connective finite spectra below, namely $S$, $M$, $M_j$, $X$ and the cofibre
$C(\beta_1)$ of Section~\ref{subsec:D-pairing}~\cite[Theorem~2.2.3, Proposition~2.2.6 and
Theorem~2.2.13, pp.~50 and~52]{Ravenel}, to $\pi_*(Y)\otimes\Z_3$~\cite[Proposition~2.5, pp.~262--263]{Bousfield79} and to $\pi_*(Y)_{(3)}$ respectively (Bousfield's formula is stated for finitely generated homotopy groups: for $Y=M,M_j,X$ the homotopy groups are finite, by the cofibre sequences that define them, and for $Y=S$ we apply it to the sphere before localisation, which has the same mod~$3$ homology and the same group $\pi_*(Y)\otimes\Z_3$; for $Y=C(\beta_1)$ we apply it in the same way to the cofibre of an element of order $3$ of $\pi_{10}S=\Z/6$~\cite[table on p.~3]{Ravenel} that represents $\beta_1$, whose homotopy groups are finitely generated by its cofibre sequence and the finiteness of $\pi_nS$ for $n>0$~\cite[Theorem~1.1.8, p.~3]{Ravenel}), which agree in every
stem where $\pi_*(Y)_{(3)}$ is finite; and both are modules over the corresponding
spectral sequences of the sphere, with the Leibniz rule: for the Adams spectral sequence by
Lemma~\ref{lem:D-signs}(a),(b), and for the Adams--Novikov spectral sequence by adapting the proof
of~\cite[Theorem~4.7.4(b), pp.~183--184]{Kochman}, stated there for connective ring spectra, to the action map $S\wedge
Y\to Y$: that proof uses only the map of filtered spectra built from the product. For a connective ring spectrum the
product on homotopy induces the product on $E_\infty$~\cite[Theorem~4.7.4(b), p.~183]{Kochman}, and by the same adaptation
the action of $\pi_*S$ on $\pi_*Y$ induces the action on $E_\infty$; so, as in Section~\ref{sec:adams} for the Adams spectral
sequence, a product of permanent cycles that is nonzero in $E_\infty$ detects the product of the elements they detect, and
it is zero in $E_\infty$ if that product is zero. The classical Adams spectral sequence also converges for the spectrum
$k(2)$ of Lemma~\ref{lem:D-k2}, which is not finite, and there no completion is needed: $k(2)$ is connective, $H^*k(2)$
is of finite type, and each group $\pi_nk(2)$ is finite of exponent $3$ (Lemma~\ref{lem:D-k2}), so the inverse limit of
any Adams resolution $(k(2)_s)$ is a point~\cite[Lemma~2.1.16, p.~47]{Ravenel}, and $E_\infty^{s,n+s}(k(2))$ is the
quotient $F^s/F^{s+1}$ of the filtration $F^s=\operatorname{im}\pi_n(k(2)_s)$ of $\pi_nk(2)$ itself, with
$\bigcap_sF^s=0$~\cite[Lemma~2.1.12, p.~46]{Ravenel}. This is the connective case of finite type recalled in
Section~\ref{sec:adams}, for which $\pi_nk(2)\otimes\Z_3=\pi_nk(2)$. We always write a
bidegree as (stem, filtration), and $E_r(n,s)_Y$ for the group of $E_r(Y)$ in stem $n$ and filtration $s$.

\emph{Standard facts.} For $E=H\F_3$ or $BP$ we use the canonical Adams resolution $W_s=\overline E^{\wedge s}\wedge W$,
where $\overline E$ is the fibre of the unit $S\to E$; its $E_1$-term is the cobar complex of $E_*W$~\cite[Lemma~2.2.9,
Definition~2.2.10 and Proposition~2.2.11, p.~51]{Ravenel}. It is functorial in $W$, so a map of spectra does not lower
the Adams or the Adams--Novikov filtration, which do not depend on the resolution~\cite[proof of Theorem~2.2.3,
p.~52]{Ravenel}, and an equivalence preserves them. A map $h\colon W\to Y$ induces a map of canonical towers, hence of
exact couples and of spectral sequences, and so, by functoriality of the canonical tower, it maps $F^s\pi_*W=\operatorname{im}\pi_*(W_s)$ into $F^s\pi_*Y$ (compare~\cite[Theorem~2.2.14 and its proof, p.~53]{Ravenel}, stated there for maps out of spheres). The map it induces on $F^s/F^{s+1}$ is the map it induces
on $E_\infty$, since the identification of $E_\infty$ with $F^s/F^{s+1}$ sends the class of the image of $y\in\pi_*(W_s)$
in $\pi_*W$ to the class of the image of $y$ in $\pi_*(E\wedge W_s)$~\cite[proof of Lemma~2.1.12, p.~46, and proof of
Theorem~2.2.13, p.~52]{Ravenel}, and the map of towers commutes with both maps. As $W_1\to W\to E\wedge W$ is a cofibre sequence, $F^1\pi_*W$ is the
kernel of the $E$-Hurewicz map $\pi_*W\to E_*W$, and an element of filtration exactly zero is detected, in $E_\infty^0\subset E_2^0$, the primitives of
$E_*W$, by its Hurewicz image. Finally, a short exact sequence of $BP_*BP$-comodules gives a long exact sequence of $\Ext$ groups:
the reduced cooperations form a direct summand of $BP_*BP=BP_*[t_1,t_2,\ldots]$, which is free as a left and, by the
conjugation, as a right $BP_*$-module~\cite[Theorems~4.1.18(b) and~4.1.19, pp.~108--109]{Ravenel}, so the normalised cobar
complex~\cite[(A1.2.11) and Corollary~A1.2.12, p.~313]{Ravenel} is an exact functor of the comodule, and the long exact sequence of a short exact sequence of complexes
applies~\cite[Theorem~2.16, p.~117, and p.~127]{Hatcher}.

\emph{Filtrations of maps.} For a finite spectrum $W$ and a spectrum $Y$, an element of $\{W,Y\}$ has Adams filtration,
respectively Adams--Novikov filtration, at least $n$ if it is a composite of $n$ maps each of which induces zero in
mod~$3$ cohomology, respectively becomes null after composition with the unit $Z\to BP\wedge Z$ of its target $Z$. The
first is the definition of Section~\ref{sec:towers}. Let $W=S^k$ and let $Y$ be connective of finite type. By
Section~\ref{sec:towers}, whose Adams resolutions include the canonical one (proof of Lemma~\ref{lem:D-signs}(b)), the
first filtration of $\pi_kY$ is $F^s\pi_kY=\operatorname{im}\pi_k(Y_s)$ for the canonical tower, and the completion map
$\pi_kY\to\pi_kY\otimes\Z_3$ carries it into the filtration $F_A$ of Section~\ref{sec:adams}, of which it is the preimage (Section~\ref{sec:adams}). We
identify the two filtrations only when
every homotopy group of $Y$ is a finite $3$-group: then $\pi_kY\otimes\Z_3=\pi_kY$, and $E_\infty$ is the graded group of
the filtration $F^s\pi_kY$, whose intersection is zero~\cite[Lemmas~2.1.12 and~2.1.16, pp.~46--47]{Ravenel}. This holds
for $Y=M$, $M_j$ and $X$: localised at $3$, the groups $\pi_nS$ are $\Z_{(3)}$ for $n=0$, finite for
$n>0$~\cite[Theorem~1.1.8 and the table, p.~3]{Ravenel} and zero for $n<0$, so the exact sequences of the cofibre sequences
of $3$ and of $\alpha^j$ show that the homotopy groups of $M$, and then of $M_j$ and $X=M_1$, are finite $3$-groups. The
second filtration is $F_{BP}$, by~\cite[Theorem~2.2.14 and its proof, p.~53]{Ravenel}. Both properties of a map $g$ are inherited by $g\wedge1_X$, the first by the K\"unneth formula
(Section~\ref{sec:towers}) and the second as $(\eta\wedge1_X)(g\wedge1_X)=((\eta\wedge1)g)\wedge1_X$ for the unit $\eta$. So,
by the argument of Section~\ref{sec:towers}, Spanier--Whitehead duality preserves both filtrations, and the filtration of a
map $\Sigma^mX\to Z$ of finite spectra is that of its adjoint in $\pi_m(DX\wedge Z)$; a composite has at least the sum of the
filtrations of its factors.

\emph{Sparseness.} For $Y=S,M,M_j,X$ the comodule $BP_*Y$ is concentrated in degrees divisible by $4$. Hence
$\AN^{n,s}(Y)=0$ unless $n+s\equiv0\pmod4$, and a nonzero Adams--Novikov differential $d_r$ has $r\equiv1\pmod4$.
In particular $E_2=E_5$, and $E_6=E_9$, and so on. In the normalised cobar complex of the sphere each reduced
cooperation has degree at least $4$, so $\AN^{n,s}(S)=0$ if $0<n<3s$.

\emph{Greek letters.} For a class $w$ of $BP_*/(3,v_1^j)$ that is invariant, that is, primitive, write
$\partial_j(w)$ for its image in $\AN^{*,1}(M)$ under the connecting homomorphism of the cofibre sequence
$\Sigma^{4j}M\to M\to M_j$, and $\partial$ for the connecting homomorphism $\AN^{n,s}(M)\to\AN^{n-1,s+1}(S)$ of
$S\xrightarrow{3}S\to M$. We use the classes
\[
 z_{a/j}=\partial_j(v_2^a)\in\AN^{16a-4j-1,1}(M),\qquad
 \beta_{a/j}=\partial(z_{a/j})\in\AN^{16a-4j-2,2}(S),\qquad \beta_a=\beta_{a/1},
\]
for the pairs $(a,j)$ with $v_2^a$ invariant modulo $(3,v_1^j)$ that occur below~\cite[Definition~1.3.14, p.~17,
and Section~5.1]{Ravenel}, and $\alpha_1=\partial(v_1)\in\AN^{3,1}(S)$. We use the same letters for the classes of
$\AN(S)$ and for the elements of $\pi^s_*$ that they detect whenever the latter is defined; $\beta_1\in\pi^s_{10}$ is
Toda's element of Section~\ref{sec:seed}. In the classical Adams spectral sequence we keep the names of
Section~\ref{subsec:adams-notation}, namely $a_0\in(0,1)_S$, $h_0\in(3,1)_S$, $h_1\in(11,1)_S$, $b_0\in(10,2)_S$,
$b_1\in(34,2)_S$ and $v_2\in(16,1)_X$, and we write $g_0\in(18,2)_S$ and $k_0\in(26,2)_S$ for generators of these
one-dimensional groups, whose restrictions to $E_2(X)$ are the classes so named in the chart of Section~\ref{sec:adams}; the class $k_0$ is described in Lemma~\ref{lem:D-k0}, and the restriction of $g_0$
spans $(18,2)_X$ by (K1). The class $h_0$ detects $\alpha_1$,
$b_0$ detects $\beta_1$, and $k_0$ detects $\beta_2$ (Lemma~\ref{lem:D-k0}).

\emph{Units.} Throughout, ``a unit multiple'' means a multiple by an element of $\F_3^\times$, or of
$\Z_{(3)}^\times$ for maps. The units in the formulas below are never needed explicitly; equations are used only up
to such units.

\subsection{Inputs}\label{subsec:D-inputs}

We use the following published results. The Brown--Peterson Hopf algebroid, its Hazewinkel generators and right
unit~\cite[Theorems~4.1.18--4.1.19, pp.~108--109, and (A2.2.1), p.~351]{Ravenel}, the geometric boundary
theorem~\cite[Theorem~2.3.4, p.~54]{Ravenel}, the Thom map from the Adams--Novikov to the Adams spectral
sequence~\cite[proof of Theorem~5.2.8, pp.~161--162]{Ravenel}, the collapse of the odd-primary Cartan--Eilenberg spectral
sequence~\cite[Theorem~4.4.3, pp.~129--130]{Ravenel}, and the vanishing line of the classical Adams
$E_2$-term~\cite[Theorem~9.43, p.~431]{McCleary}, proved at odd primes by
Liulevicius~\cite[Corollary~1, p.~972, and its proof, p.~976]{LiuleviciusZeroes} (stated there for all
$t<(2p-1)s-2$; the condition $t>s$, which excludes the $a_0$-towers in stem $0$, is needed, and we use it only in
positive stems). Toda's relation $\alpha_1\beta_1^3=0$~\cite[Corollary,
p.~839]{Toda67}, with the proof in~\cite[Theorem~3, p.~201]{Toda68}, and his composition
identity~\cite[Proposition~1.4, pp.~11--12]{Toda}. The image of $J$~\cite[Theorem~1.1.13, p.~5]{Ravenel}.
Oka's ring structure on $M_3$~\cite[Theorem~5.6 and Example~5.7, p.~98, and Theorem~6.1, p.~99]{Oka}. Toda's
computations of the low homotopy of $X$ and of the complex realising $Q(6)$~\cite[pp.~239--241]{TodaKyoto},
\cite[Theorem~1.1, p.~53, Corollary~4.3, p.~58, Corollary~5.4, p.~61, and Theorem~6.3,
pp.~62--63]{TodaTopology}, as used in Appendix~\ref{app:Y1}. The filtered cofibre argument of Behrens and
Pemmaraju for their product rule~\cite[Theorem~5.1 and its proof, pp.~18--21]{BP}, which we carry out for $d_2$ in Lemma~\ref{lem:D-mu}. The cohomology of the quotient
$BP/(3,v_1,v_3,v_4,\ldots)$ computed by Jeanneret and W\"uthrich~\cite[Theorem, p.~62]{JW}. Bauer's computation of
$\pi_*\tmf_{(3)}$~\cite[Section~6, pp.~21--22]{Bauer}.

The finite computations are of two kinds. The deposit~\cite{code} contains the certificates and checkers for all of
them and lists, for each fact below, the command, the output and its checksum; the programs that produced the data are
cited there by pinned versions.
\begin{itemize}
\item[(C1)] \emph{Adams--Novikov groups and products}: the groups of $S$ and $M$ listed below, in internal degree at most $180$
and filtration at most $37$, and the products by $\alpha_1$, $\beta_1$, $\beta_2$, $\beta_{3/3}$ and $\beta_4$, the
multiplications by~$3$ and the Greek-letter classes listed below, each in the range of its certificate stated in the
deposit. They were computed with the version for $p=3$ by Belmont and Wang~\cite{BWcode} of Wang's program~\cite{Wang21,WangMR}, from a
cofree resolution over the Brown--Peterson Hopf algebroid modulo $3$ and modulo $9$, and they are
\emph{certified}. A separate checker reconstructs the resolution maps from the exported data, verifies the
composites, the exactness of the reduced complex and the chain maps for the products with formulas derived
independently from the Hazewinkel identities, and a written argument in the deposit proves that these checks
determine the stated groups and products.
\item[(C2)] \emph{Classical Adams $E_2$-terms and products} of $X$ in stems at most $146$ and filtration at most
$30$, and of $S$ in the positions listed below, computed by the first program of Appendix~\ref{app:comp}, and by a
second program that shares no code with it. They are also \emph{certified}: a separate checker verifies that the
exported resolutions over $A$ and over $B$ are minimal and exact in their declared ranges, which cover the groups
stated below, and that the comparison maps giving the stated products and restrictions from $E_2(S)$ to $E_2(X)$ are
chain maps there, and a written argument in the deposit proves that these checks determine the stated groups and
products.
\end{itemize}
In the small cobar calculations in internal degrees $12$, $20$, $28$ and $36$ below, the cochains, the boundary
identities and the functionals that show that a cocycle is not a boundary are given in full and can be checked by
expanding coproducts. The dimensions and ranks stated in degrees $28$ and $36$ are obtained by listing the monomial
basis of the normalised cobar complex in that internal degree and row-reducing the matrices of the coboundaries
over~$\F_3$; we report the results, and the deposit checks these ranks and the identities.

The Adams--Novikov $E_2$-terms are bounded as follows, so that (C1) is complete in the stems we use.

\begin{lemma}\label{lem:D-tail}
$\AN^{n,s}(S)=0$ if $0<n<4s-2$. In particular $\AN^{n,s}(S)=0$ for $n\leq144$ and $s\geq37$, and the same holds for
$M$.
\end{lemma}

\begin{proof}
Filter the cobar complex of $BP_*BP$ by powers of the ideal $I=(3,v_1,v_2,\ldots)$. The resulting algebraic
Novikov spectral sequence~\cite[Theorem~4.4.4, p.~130]{Ravenel} converges to $\AN(S)$, and its $E_1$-term is $\bigoplus_\nu\Ext_P(\F_3,I^\nu/I^{\nu+1})$,
where $P=BP_*BP/I$. By the collapse of the Cartan--Eilenberg spectral sequence~\cite[Theorem~4.4.3(d), pp.~129--130]{Ravenel},
$\Ext_A^{F,n+F}(\F_3,\F_3)$ is the sum of the groups $\Ext_P^{s,n+s}(\F_3,I^\nu/I^{\nu+1})$ with $s+\nu=F$. Hence a
nonzero group $\AN^{n,s}(S)$ gives a nonzero group $\Ext_A^{F,n+F}$ with $F\geq s$, and the vanishing line, by which
$\Ext_A^{F,n+F}=0$ for $0<n<4F-2$~\cite[Theorem~9.43, p.~431]{McCleary}, \cite[Corollary~1, p.~972]{LiuleviciusZeroes}, gives $n\geq4F-2\geq4s-2$. For $n\leq0$ and $s\geq1$,
$\AN^{n,s}(S)=0$, since in cohomological degree $s$ the cobar complex of $BP_*BP$ is zero in internal degrees below
$2s$. The statement for $M$
follows from the exact sequence $\AN^{n,s}(S)\to\AN^{n,s}(M)\to\AN^{n-1,s+1}(S)$.
\end{proof}

\subsection{The Adams--Novikov spectral sequence of the sphere}\label{subsec:D-sphere}

We use the following values of (C1). For brevity write $\alpha=\alpha_1$, $\beta=\beta_1$, $\gamma=\beta_{3/3}$,
and $\kappa=\beta_2$, and let $x_{57}\in\AN^{57,3}(S)$, $x_{75}\in\AN^{75,5}(S)$ and
$x_{96}\in\AN^{96,4}(S)$ be generators of these one-dimensional groups, with $x_{57}$ normalised so that
$\alpha x_{57}=\kappa\gamma$ (twice the basis element of the certified data).

\begin{itemize}
\item[(N1)] $\AN^{34,2}(S)=\Z/3\{\gamma\}$ and $\AN^{33,7}(S)=\Z/3\{\alpha\beta^3\}$; $\AN^{9,7}(S)=\AN^{25,7}(S)=0$.
\item[(N2)] In stem $56$ the only nonzero group is $\AN^{56,8}(S)=\F_3\{\beta^3\kappa\}$, and
$\alpha\beta^3\kappa\neq0$. In stem $57$ the only nonzero groups are $\F_3\{x_{57}\}$ in filtration $3$ and
$\F_3\{\alpha\beta^2\gamma\}$ in filtration $7$. In stem $53$ the only nonzero group is $\F_3\{\alpha\beta^5\}$, in
filtration $11$. Also $\alpha\beta^4\gamma\neq0$, and $\AN^{60,8}(S)=0$.
\item[(N3)] The relations $\alpha x_{57}=\kappa\gamma$, $\kappa^3=2(\beta\gamma^2+\beta^2\beta_4)$ and
$\beta_4^2=\beta\beta_7$ hold in $\AN(S)$.
\item[(N4)] In stems $105$ and $106$ the nonzero groups are
\[
\begin{array}{c|cccc}
 \text{stem }105&\AN^{105,3}&\AN^{105,7}=\F_3\{t_{105}\}&\AN^{105,11}&\AN^{105,15}\\
 \text{stem }106&\AN^{106,2}=\F_3\{\beta_{9/9},\beta_7\}&\AN^{106,6}&\AN^{106,10}&\AN^{106,18}
\end{array}
\]
all one-dimensional except $\AN^{106,2}$, and all of exponent $3$. Moreover $\alpha\beta^2\gamma\beta_4$ and
$\beta t_{105}$ are equal up to a unit and nonzero in $\AN^{115,9}(S)$; $\beta x_{96}$, $\beta^2\gamma\kappa^2$ and
$\beta^8\kappa$ generate $\AN^{106,6}$, $\AN^{106,10}$ and $\AN^{106,18}$; $\beta^3x_{75}$ and $\alpha\beta^5\kappa^2$
generate $\AN^{105,11}$ and $\AN^{105,15}$; and $\beta^5x_{57}\neq0$.
\item[(N5)] $\AN^{74,10}(S)=\F_3\{\beta^4\gamma\}$ and $\alpha\beta^7\neq0$; $\AN^{76,0}(S)=\AN^{74,14}(S)=0$;
$\AN^{61,3}(S)=\F_3\{\alpha\beta_4\}$ and $\AN^{61,7}(S)=0$; $(\alpha\beta_4)x_{75}=0$; $\beta^6x_{75}\neq0$ in
$\AN^{135,17}(S)$; $\AN^{136,12}(S)=\F_3\{\beta^4x_{96}\}$ and $\AN^{95,9}(S)=\F_3\{\beta^2x_{75}\}$.
\end{itemize}

\begin{lemma}\label{lem:D-seed}
In the Adams--Novikov spectral sequence of the sphere, $d_5\gamma$ is a unit multiple of $\alpha\beta^3$.
\end{lemma}

\begin{proof}
The classes $\alpha$ and $\beta$ are permanent cycles, since every possible target of a differential on them
vanishes, by (N1) and the bound $\AN^{n,s}(S)=0$ for $0<n<3s$. The class $\alpha\beta^3$ is a nonzero product of them
by (N1), so it supports no differential. It does
not survive to $E_\infty$, since it would then detect the product $\alpha_1\beta_1^3$
(Section~\ref{subsec:D-conventions}), which is zero by Toda's relation. Hence it is hit by a differential. By sparseness, an incoming differential $d_r$ has $r\equiv1\pmod4$ and
source $\AN^{34,7-r}(S)$, so the only possibility is $r=5$, with source $\AN^{34,2}(S)=\Z/3\{\gamma\}$.
\end{proof}

\begin{lemma}\label{lem:D-low}
In the Adams--Novikov spectral sequence of the sphere, $d_5x_{57}$ is a unit multiple of $\beta^3\kappa$ and
$d_5\beta_4$ is a unit multiple of $\alpha\beta^2\gamma$. Moreover $\pi_{53}S=\pi_{56}S=\pi_{57}S=0$, so that
$\beta_1^3\beta_2=0$, and $\beta_1^6=0$. Finally, $d_9(\alpha\beta_4)$ is a unit multiple of $\beta^6$.
\end{lemma}

\begin{proof}
Write $D=d_5$. The classes $\alpha$, $\beta$ and $\kappa$ are permanent cycles, by the argument in the proof of
Lemma~\ref{lem:D-seed}. Applying $D$ to $\alpha x_{57}=\kappa\gamma$
and using Lemma~\ref{lem:D-seed}, we obtain $-\alpha Dx_{57}=\kappa D\gamma$, a unit multiple of $\alpha\beta^3\kappa$,
which is nonzero by (N2). Since $\AN^{56,8}(S)=\F_3\{\beta^3\kappa\}$, the class $Dx_{57}$ is a unit multiple of
$\beta^3\kappa$. Next, $D(\kappa^3)=0$, and differentiating $\kappa^3=2(\beta\gamma^2+\beta^2\beta_4)$ gives
$0=4\beta\gamma D\gamma+2\beta^2D\beta_4$. The first term is a unit multiple of $\alpha\beta^4\gamma\neq0$, and $D\beta_4$
lies in the one-dimensional group spanned by $\alpha\beta^2\gamma$, so $D\beta_4$ is a unit multiple of
$\alpha\beta^2\gamma$.

By (N2), the stems $53$, $56$ and $57$ have the nonzero groups $\F_3\{\alpha\beta^5\}$, $\F_3\{\beta^3\kappa\}$,
$\F_3\{x_{57}\}$ and $\F_3\{\alpha\beta^2\gamma\}$, and all of them die. Indeed, $\alpha\beta^5$ is hit by
$D(\beta^2\gamma)$, which is a unit multiple of $\alpha\beta^5$ by Lemma~\ref{lem:D-seed}, and the other three are
the source or the target of $Dx_{57}$ or $D\beta_4$. By Lemma~\ref{lem:D-tail} these stems have no other groups, so
$\pi_{53}S=\pi_{56}S=\pi_{57}S=0$ by convergence, and in particular $\beta_1^3\beta_2=0$.

For $\beta_1^6$ we use Toda brackets. The element $\beta_1$ lies in the Toda bracket
$\langle\alpha_1,\alpha_1,\alpha_1\rangle$, up to a unit~\cite[p.~281]{Ravenel}.

The composites $\alpha_1\alpha_1$ and $\alpha_1\beta_1^5$ vanish, the first by graded commutativity~\cite[(3.4), p.~32]{Toda}, since $\alpha_1$ has odd stem and $2$ is a unit at the prime $3$,
and the second because $\pi_{53}S=0$. By Toda's composition identity~\cite[Proposition~1.4, pp.~11--12]{Toda},
\[
 \langle\alpha_1,\alpha_1,\alpha_1\rangle\beta_1^5=\pm\alpha_1\langle\alpha_1,\alpha_1,\beta_1^5\rangle
\]
as sets. The bracket on the right is a nonempty subset of $\pi_{57}S=0$, and the left-hand side contains a unit
multiple of $\beta_1^6$. Hence $\beta_1^6=0$.

Finally, $\beta^6\in\AN^{60,12}(S)$ is nonzero, since $\beta^6x_{75}\neq0$ by (N5), and it is a product of permanent cycles which cannot survive to $E_\infty$, since
$\beta_1^6=0$. The groups that could contain the source of an incoming differential are $\AN^{61,7}(S)=0$ and
$\AN^{61,3}(S)=\F_3\{\alpha\beta_4\}$, the latter on page $9$; the class $\alpha\beta_4$ survives to $E_9$, since
$\AN^{60,8}(S)=0$. Hence $d_9(\alpha\beta_4)$ is a unit multiple of $\beta^6$.
\end{proof}

The relation $\beta_1^6=0$ is also in Ravenel's table~\cite[Theorem~7.5.3, p.~278]{Ravenel}, where $\beta_1^6$ is
bracketed; the argument above avoids that table.

\begin{lemma}\label{lem:D-96}
In the Adams--Novikov spectral sequence of the sphere, $d_5x_{96}$ is a unit multiple of $\beta^2x_{75}$.
\end{lemma}

\begin{proof}
Write $D=d_5$. The only possible target of $Dx_{75}$ is $\AN^{74,10}(S)=\F_3\{\beta^4\gamma\}$, on which $D$ is
nonzero, since $D(\beta^4\gamma)$ is a unit multiple of $\alpha\beta^7\neq0$; as $D^2=0$, we get $Dx_{75}=0$. Nothing
hits $x_{75}$ before $E_9$, since the possible source of an incoming $d_5$ is $\AN^{76,0}(S)=0$, and
$d_9x_{75}\in\AN^{74,14}(S)=0$. The class $\alpha\beta_4$ survives to $E_9$ by the proof of Lemma~\ref{lem:D-low},
and $(\alpha\beta_4)x_{75}=0$ already in $E_2$. On $E_9$ the Leibniz rule and Lemma~\ref{lem:D-low} give
\[
 0=d_9\bigl((\alpha\beta_4)x_{75}\bigr)=d_9(\alpha\beta_4)\,x_{75}-(\alpha\beta_4)\,d_9x_{75},
\]
which is a unit multiple of $\beta^6x_{75}$. But $\beta^6x_{75}$ is nonzero in $E_2$, and it is a $D$-cycle because
$Dx_{75}=0$, so it must be a $D$-boundary. The only possible source is $\AN^{136,12}(S)=\F_3\{\beta^4x_{96}\}$, so
$D(\beta^4x_{96})=\beta^4Dx_{96}\neq0$. Hence $Dx_{96}$ is a nonzero element of $\AN^{95,9}(S)=\F_3\{\beta^2x_{75}\}$.
\end{proof}

\begin{proposition}\label{prop:D-stem106}
The group $\pi_{106}(S)_{(3)}$ is cyclic of order three. It is generated by an element detected in
$\AN^{106,2}(S)$ by $\beta_{9/9}+c\beta_7$ for some $c\in\F_3$.
\end{proposition}

\begin{proof}
Write $D=d_5$. Differentiating $\beta_4^2=\beta\beta_7$ and using Lemma~\ref{lem:D-low}, we find that $\beta D\beta_7=
2\beta_4 D\beta_4$ is a unit multiple of $\alpha\beta^2\gamma\beta_4$, which is nonzero by (N4). Since
$\AN^{105,7}(S)=\F_3\{t_{105}\}$ and $\beta t_{105}\neq0$, the class $D\beta_7$ is a nonzero multiple of $t_{105}$.
Thus $D\colon\AN^{106,2}(S)\to\AN^{105,7}(S)$ has rank one, and its kernel is spanned by a class $\beta_{9/9}+c\beta_7$;
the coefficient of $\beta_{9/9}$ is not zero because $D\beta_7\neq0$.

All the other groups in stem $106$ die. In filtration $6$, the generator $\beta x_{96}$ supports the nonzero
differential $D(\beta x_{96})=\beta Dx_{96}$, a unit multiple of $\beta^3x_{75}$ by Lemma~\ref{lem:D-96}. In filtration
$10$, the generator $\beta^2\gamma\kappa^2$ supports $D(\beta^2\gamma\kappa^2)$, a unit multiple of
$\alpha\beta^5\kappa^2\neq0$. In filtration $18$, the generator $\beta^8\kappa$ is hit by $D(\beta^5x_{57})$, a unit
multiple of $\beta^8\kappa$ by Lemma~\ref{lem:D-low}. These differentials also kill $\AN^{105,11}(S)$ and
$\AN^{105,15}(S)$.

The class $\beta_{9/9}+c\beta_7$ receives no differential, since its filtration is two. Its possible targets on later
pages lie in $\AN^{105,11}$ and $\AN^{105,15}$, which are zero from $E_6$ on, and in filtrations not listed in (N4),
which vanish by (N4) and Lemma~\ref{lem:D-tail}. Hence $\beta_{9/9}+c\beta_7$ is a permanent cycle, and it spans the
only nonzero group of $E_\infty$ in stem $106$. By convergence $\pi_{106}(S)_{(3)}$ has order three, with no room for an
extension.
\end{proof}

Ravenel's list for the $3$-primary stems is the output of his input/output procedure, which starts from a list of
generators in which each element of order greater than $3$ is listed with its nontrivial multiples by powers of $3$, removes
the pairs connected by a differential and appends products with $\beta_1$~\cite[7.1.17 and~7.1.18, pp.~232--233, and pp.~277--279]{Ravenel}. Its only entry in stem $106$ is $\beta_7\pm\beta_{9/9}$, which is not removed~\cite[Theorem~7.5.3,
p.~279]{Ravenel}. Proposition~\ref{prop:D-stem106} recovers the order of this stem independently and is compatible with that
detector, but, as we do not determine $c$, it does not decide whether the coefficient of $\beta_7$ is nonzero.

\subsection{The Moore spectrum in stem 143}\label{subsec:D-moore}

This section proves the input~\cite[Proposition~3.7, p.~4359]{BS} of the construction of Belmont and Shimomura without
their tables of homotopy groups. We use the following further values of (C1), in the notation of
Section~\ref{subsec:D-sphere}; $\beta_{6/3}\in\AN^{82,2}(S)$.
\begin{itemize}
\item[(N6)] In stem $80$ the nonzero groups are $\AN^{80,8}=\F_3\{\beta^2\kappa\gamma\}$ and $\AN^{80,16}=\F_3\{\beta^8\}$,
and $\alpha\beta^5\kappa\neq0$. In stem $81$ the nonzero groups are $\AN^{81,3}$, of dimension two, and
$\AN^{81,7}=\F_3\{\alpha\beta^2\beta_4\}$; $\AN^{81,11}=0$. In stem $98$ the only nonzero group is $\AN^{98,10}$, with
basis $\alpha\beta^2x_{75}$, $\beta^4\beta_4$. In stem $99$, $\AN^{99,5}$ has dimension two, multiplication by $\alpha$ on
it has rank one and kills $\alpha x_{96}$, since $\alpha^2=0$; $\AN^{100,0}=0$; $\alpha\beta^6\gamma\neq0$.
\item[(N7)] In stem $141$, $\AN^{141,15}$ has basis $\beta^6y,\beta^6y'$, where $y,y'$ is a basis of $\AN^{81,3}$.
In stem $99$, $\AN^{99,5}$ has a basis $w_0,w_1$ with $\alpha\beta^4w_0\neq0$, $\gamma\beta w_0=0$, $\gamma\beta
w_1\neq0$, and $w_1$ a nonzero multiple of $\alpha x_{96}$. In stem $142$, $\AN^{142,14}$ has basis
$\alpha\beta^4w_0,\beta^6\beta_{6/3}$; $\AN^{142,6}$ and $\AN^{142,10}$ are one-dimensional; $\AN^{142,18}=0$. In stem
$143$, $\AN^{143,9}$ is one-dimensional; $\AN^{143,5}$ has exponent $3$; the generator of $\AN^{143,17}$ is a unit
multiple of $\beta^6\kappa x_{57}$, and $\beta^9\kappa^2\neq0$ is not divisible by $3$. In stems $142$--$144$ every
group of the sphere in filtration greater than five has exponent $3$.
\item[(N8)] The groups of $M$ in stem $143$ above filtration five are the following, where ``bottom'' and ``top''
give the dimensions of the image of $\AN^{143,s}(S)$ and of the image in $\AN^{142,s+1}(S)$ in the exact sequence
$0\to\AN^{143,s}(S)/3\to\AN^{143,s}(M)\to\AN^{142,s+1}(S)[3]\to0$:
\[
\begin{array}{c|ccccc}
 s&9&13&17&21&29\\\hline
 \text{bottom}&1&0&1&0&1\\
 \text{top}&1&2&0&1&0
\end{array}
\]
The bottom group in filtration $29$ is spanned by the image of $\alpha\beta^{14}$. Also $\AN^{144,8}(M)$ is
one-dimensional.
\end{itemize}

\begin{lemma}\label{lem:D-perm}
In the Adams--Novikov spectral sequence of the sphere, every element of $\AN^{81,3}(S)$ and the class $\beta_{6/3}$
are permanent cycles, and there is a permanent cycle $w\in\AN^{99,5}(S)$ with $\alpha w\neq0$.
\end{lemma}

\begin{proof}
Write $D=d_5$. In stem $80$, the class $\beta^2\kappa\gamma$ supports $D(\beta^2\kappa\gamma)$, a unit multiple of
$\alpha\beta^5\kappa\neq0$, so $D^2=0$ forces $D=0$ on $\AN^{81,3}$. The possible target of $d_9$ is
$\AN^{80,12}=0$. The class $\beta^8$ survives to $E_9$, since its only possible earlier source is $\AN^{81,11}=0$, and
$d_9(\alpha\beta^2\beta_4)=\beta^2d_9(\alpha\beta_4)$ is a unit multiple of $\beta^8$ by Lemma~\ref{lem:D-low}. Hence the
target of a possible $d_{13}$ from $\AN^{81,3}$ is zero from $E_{10}$ on, and there are no later targets. This proves
the first assertion, since no differential enters filtration $3$ from filtration zero in stem $82$ by sparseness.

In stem $81$ the group $\AN^{81,7}=\F_3\{\alpha\beta^2\beta_4\}$ supports a nonzero $d_9$, so it survives to $E_9$, and
a $d_5$ from $\beta_{6/3}$ cannot hit it. All later targets of $\beta_{6/3}$ vanish, and nothing enters filtration
two, so $\beta_{6/3}$ is permanent.

For the last assertion let $V=\AN^{99,5}$ and $W=\AN^{98,10}$. In $W$ we have $D(\alpha\beta^2x_{75})=0$ by the proof
of Lemma~\ref{lem:D-96}, and $D(\beta^4\beta_4)$ is a unit multiple of $\alpha\beta^6\gamma\neq0$, so $\ker D|_W$ is the
line spanned by $\alpha\beta^2x_{75}$. Since $D^2=0$, the image of $D|_V$ lies in that line, and it contains
$D(\alpha x_{96})=-\alpha Dx_{96}\neq0$ by Lemma~\ref{lem:D-96}. Hence $D|_V$ has rank one, and its kernel is a line
that does not contain $\alpha x_{96}$. Multiplication by $\alpha$ has rank one on $V$ and kills $\alpha x_{96}$, so it
is nonzero on that kernel; let $w$ span it. In the basis of (N7), $w=c_0w_0+c_1w_1$ with $c_0\neq0$, since $\alpha w\neq0$
and $\alpha w_1=0$; we normalise $w$ so that $c_0=1$, and then $\alpha\beta^4w=\alpha\beta^4w_0$. Nothing enters filtration five in stem $99$, since $\AN^{100,0}=0$ and
later pages would have negative source filtration, and the only nonzero group of stem $98$ is in filtration $10$, so
$w$ supports no later differential.
\end{proof}

\begin{proposition}\label{prop:D-moore}
$F_{BP}^6\pi_{143}M=0$.
\end{proposition}

\begin{proof}
In the sphere, the products $\beta^6y$ and $\beta^6y'$, where $y,y'$ is the permanent basis of $\AN^{81,3}$ of
Lemma~\ref{lem:D-perm}, are products of permanent cycles and are zero from $E_{10}$ on, because
$\beta^6=d_9(\alpha\beta_4)$ up to a unit. They span $\AN^{141,15}$, and the only possible sources of incoming
differentials up to that page are the one-dimensional groups $\AN^{142,10}$ (on page $5$) and $\AN^{142,6}$ (on page
$9$). Hence both differentials are nonzero, with independent images. By the Leibniz rule, $d_5(\gamma\beta w)$ is a
unit multiple of $\alpha\beta^4w=\alpha\beta^4w_0\neq0$. Hence $\gamma\beta w\neq0$ spans the one-dimensional
$\AN^{143,9}$, and $d_5$ maps it onto the first line of $\AN^{142,14}$. The second line $\beta^6\beta_{6/3}$ survives to $E_9$, being a product of cycles that is not in the
image of $d_5$, and it must die by $E_{10}$. Hence there is $t_2\in E_9(143,5)_S$ with $d_9t_2$ a nonzero multiple of
$\beta^6\beta_{6/3}$, and $3t_2=0$ by (N7).

We now treat the groups of $M$ listed in (N8), writing $i$ for the bottom inclusion and $j$ for the projection to
the top cell. In filtration $9$, the bottom class $i(\gamma\beta w)$ supports a nonzero $d_5$, since its image
$i(\alpha\beta^4w)$ is nonzero, $\alpha\beta^4w$ being of exponent three and not divisible by $3$. A lift of the top
class supports a $d_5$ whose image under $j$ is nonzero, by the nonzero $d_5$ on $\AN^{142,10}(S)$. The first image
lies in the kernel of $j$ and the second does not, so $d_5$ is injective on the whole two-dimensional group. In
filtration $13$, lift $\alpha\beta^4w$ and $\beta^6\beta_{6/3}$ to top classes. The first lift is hit by $d_5$ from a top
lift of $\gamma\beta w$, and there is no bottom indeterminacy. The second is a $d_5$-cycle, since its possible target
lies in $\AN^{142,18}(M)$, on which $j$ is injective because $\AN^{142,18}(S)=0$, and $\beta^6\beta_{6/3}$ is a cycle in
the sphere. As $\AN^{144,8}(M)$ is one-dimensional, the $d_5$-image in filtration $13$ is exactly the first line, so the
second lift spans $E_9$ there. Lift $t_2$ to $\bar t_2\in\AN^{144,4}(M)$. Nothing enters $\bar t_2$ before $E_9$, and its
only possible earlier differential is a $d_5$ into $\AN^{143,9}(M)$; since $d_5$ is injective there and $d_5^2=0$, we
get $d_5\bar t_2=0$. The geometric boundary theorem~\cite[Theorem~2.3.4(b), p.~54]{Ravenel} for $j$ now shows that $d_9\bar t_2$ is nonzero in the remaining line of
filtration $13$.

In filtration $17$, the bottom class is the image of a unit multiple of $\beta^6\kappa x_{57}$, and $d_5$ of it is a
unit multiple of $i(\beta^9\kappa^2)\neq0$ by Lemma~\ref{lem:D-low}, as $\beta^9\kappa^2$ is not divisible by $3$. A
top lift of $\beta^6\kappa x_{57}$ in $\AN^{144,16}(M)$ hits the line of filtration $21$ in the same way, since $j$ is
injective there. Finally the line of filtration $29$ is spanned by $i(\alpha\beta^{14})$, which is hit by
$d_5i(\gamma\beta^{11})$, a unit multiple of $i(\alpha\beta^{14})$. All higher groups vanish by
Lemma~\ref{lem:D-tail}, so convergence gives $F_{BP}^6\pi_{143}M=0$.
\end{proof}

\subsection{The self-map}\label{subsec:D-selfmap}

We now follow the construction of Belmont and Shimomura~\cite[Section~4, pp.~4362--4365]{BS}. The following lifting lemma replaces
their use of~\cite[Lemma~1.4, p.~1825]{Shimomura}, whose proof is given there by reference. Its proof is a diagram chase in the
exact couple of an Adams tower.

\begin{lemma}\label{lem:D-lift}
Let $U\xrightarrow{f}V\xrightarrow{g}Z\to\Sigma U$ be a cofibre sequence of spectra whose $BP$-homology sequence is
short exact, and consider the Adams--Novikov spectral sequences. Let $y\in E_n^{k,s}(Z)$, with $n\geq2$, be represented by a class $y_2\in\AN^{k,s}(Z)$ that survives to $E_n$, and
suppose that the algebraic connecting image $\partial y_2\in\AN^{k-1,s+1}(U)$ of $y_2$ detects an element
$a\in\pi_{k-1}U$. If
$\AN^{k-1,s+m}(V)=0$ for $2\leq m\leq n-1$, then $f(a)\in F_{BP}^{s+n}\pi_{k-1}V$, and $f(a)$ has a representative $b$
in the $(s+n)$th stage of the Adams tower of $V$ whose projection $[pb]$ to the $(s+n)$th layer satisfies
$d_n(y)=-g_*[pb]$, modulo the images of the incoming boundaries $g_*B_\infty^{k-1,s+n}(V)$.
\end{lemma}

\begin{proof}
The short exact sequence in $BP$-homology gives a short exact sequence of $E_1$-terms. Indeed, if $\overline{BP}$ is the
fibre of the unit $S\to BP$, then $BP_*\overline{BP}$ is the desuspension of the cokernel of the unit $BP_*\to BP_*BP$,
which is flat over $BP_*$ since the multiplication splits the unit. As $BP_*BP=BP_*[t_1,t_2,\ldots]$ is flat
over $BP_*$~\cite[Theorems~4.1.18(b) and~4.1.19, pp.~108--109]{Ravenel}, also as a right module by the conjugation, the
product map
$BP_*BP\otimes_{BP_*}BP_*Y\to BP_*(BP\wedge Y)$ is an isomorphism for every $Y$~\cite[Part~III, Lemma~12.5,
p.~281]{AdamsBlue}; with the cofibre sequence $\overline{BP}\to S\to BP$ this gives, by induction on $j$, natural
isomorphisms $BP_*(Y\wedge\overline{BP}^{\wedge j})\cong(BP_*\overline{BP})^{\otimes j}\otimes_{BP_*}BP_*Y$, so the sequences
$BP_*(U\wedge\overline{BP}^{\wedge j})\to BP_*(V\wedge\overline{BP}^{\wedge j})\to BP_*(Z\wedge\overline{BP}^{\wedge j})$
remain short exact. Write $W_j=\overline{BP}^{\wedge j}\wedge W$ for the $j$th stage of the canonical Adams tower of a spectrum $W$; it is
functorial in $W$, so $f$ and $g$ induce maps of towers, and since $gf$ is null, so is its effect on every stage. The
tower has maps $W_{j+1}\xrightarrow{\iota}
W_j\xrightarrow{p}K_jW\xrightarrow{\delta}\Sigma W_{j+1}$, so that $d_1=p\delta$. For $n>2$ the class $y$ determines $y_2$ only
modulo boundaries, so we work with the chosen $y_2$; if $s=0$, no differential enters filtration $s$ and $y_2=y$.
Choose $\widehat y\in E_1^{k,s}(V)$
mapping to an $E_1$-representative $\widetilde y$ of $y_2$, and $\widetilde x\in E_1^{k-1,s+1}(U)$ with
$f\widetilde x=d_1\widehat y$; its class is $\partial y_2$. Since $\partial y_2$ detects $a$, some lift
$a'\in\pi_{k-1}U_{s+1}$ of $a$ satisfies $pa'-\widetilde x=p\kappa'$ for an element $\kappa'$ of the kernel of
$\pi_{k-1}U_{s+1}\to\pi_{k-1}U$, and $a_{s+1}=a'-\kappa'$ is a lift of $a$ with $pa_{s+1}=\widetilde x$. As $p(\delta\widehat y-fa_{s+1})=0$, there is
$b_2\in\pi_{k-1}V_{s+2}$ with $\delta\widehat y-fa_{s+1}=\iota b_2$, and then $f(a)=-\iota^{s+2}b_2$. Choose
$w\in\pi_{k-1}Z_{s+n}$ with $\iota^{n-1}w=\delta\widetilde y$, so that $d_n(y)=[pw]$; applying $g$ gives
$gb_2-\iota^{n-2}w\in\ker\iota$.

Suppose inductively that $\iota^{s+m}b_m=-f(a)$ and $gb_m-\iota^{n-m}w\in\ker\iota^{m-1}$, for some $2\leq m<n$. The
element $pb_m$ is a $d_1$-cycle, so by hypothesis $pb_m=d_1q$ for a layer element $q$, and exactness gives
$b_m-\delta q=\iota b_{m+1}$. This does not change the image in $V_0$, and since $\iota\delta=0$,
\[
 \iota^m\bigl(gb_{m+1}-\iota^{n-m-1}w\bigr)=\iota^{m-1}\bigl(gb_m-\delta gq-\iota^{n-m}w\bigr)=0.
\]
At $m=n$ the difference $p(gb_n)-pw$ lies in the boundaries $B_n$, and $b=-b_n$ has the stated properties. Two lifts
of $f(a)$ differ by an element of the kernel of $\pi_{k-1}V_{s+n}\to\pi_{k-1}V$, which gives the stated
indeterminacy.
\end{proof}

\begin{lemma}\label{lem:D-prim}
The primitives of $BP_*/3$ in degree $144$ are $\F_3\{v_1^{36}\}$; that is, $\AN^{144,0}(M)=\F_3\{v_1^{36}\}$.
\end{lemma}

\begin{proof}
A primitive of degree $144$ is a homogeneous polynomial $F(v_1,v_2,v_3)$, since $|v_4|=160$. From the right unit
formulas~\cite[Theorems~4.1.18--4.1.19, pp.~108--109, and (A2.2.1), p.~351]{Ravenel} one derives that, if we set $t_1=t_3=0$ and $t_2=t$, then modulo $3$
\[
 \eta_R(v_1)=v_1,\qquad\eta_R(v_2)=v_2,\qquad\eta_R(v_3)=v_3+v_1t^3-v_1^9t,
\]
so primitivity, which means $\eta_R(F)=F$ modulo $3$ as in the proof of~\cite[Theorem~4.3.2(b), p.~117]{Ravenel}, gives
$F(v_1,v_2,v_3+v_1t^3-v_1^9t)=F(v_1,v_2,v_3)$. If $F$ had positive degree $k$ in $v_3$, with
leading coefficient $P(v_1,v_2)\neq0$, the left-hand side would contain the term $P\,v_1^kt^{3k}$, which no other term
cancels. Hence $F$ does not involve $v_3$. Setting $t_1=t$ and $t_2=0$ gives, modulo $3$,
$\eta_R(v_2)=v_2+v_1t^3-v_1^3t$, and the same argument shows that $F$ does not involve $v_2$. Conversely,
$\eta_R(v_1)=v_1$ modulo $3$, so $v_1^{36}$ is primitive.
\end{proof}

We use the following values (N9) of (C1) for $M$. We have $\AN^{135,5}(M)=0$; in the cochain
complex of primitives modulo $3$, $v_1z_7=d(v_2^7)$ and $v_1z_{9/9}=z_{9/8}$, where $z_7=z_{7/1}$; and $v_2^3$ is
invariant modulo $(3,v_1^3)$.

\begin{proposition}\label{prop:D-xi}
There is an element $\xi\in\pi_{144}M_8$ whose $BP$-Hurewicz image is $v_2^9\in BP_{144}M_8$.
\end{proposition}

\begin{proof}
Let $z\in\pi_{106}S$ be the element of order three of Proposition~\ref{prop:D-stem106}. Since $3z=0$, there is
$\widetilde z\in\pi_{107}M$ whose image under the projection $M\to S^1$ is $z$. The projection raises
Adams--Novikov filtration by one, $z$ has filtration exactly two, and $\AN^{107,0}(M)=0$ by sparseness, so
$\widetilde z$ has filtration one, and its detector maps to $\beta_{9/9}+c\beta_7$. As nothing can hit filtration two
in stem $106$, this holds already in $E_2$. Hence the detector of $\widetilde z$ differs from $z_{9/9}+cz_7$ by an
element of the kernel of $\partial$, that is, by the image of an element of $\AN^{107,1}(S)$. The group
$\AN^{107,1}(S)$ consists of permanent cycles detecting the image of $J$~\cite[Theorem~5.3.7(a), p.~167]{Ravenel}, so after
subtracting from $\widetilde z$ the image of a suitable element of $\im J$, we may assume that $\widetilde z$ is
detected by $z_{9/9}+cz_7$. Then $a_M=\alpha\widetilde z\in\pi_{111}M$ is detected by
$v_1(z_{9/9}+cz_7)=z_{9/8}=\partial_8(v_2^9)$ (Section~\ref{subsec:D-conventions}), once we show that this class is
nonzero. This class is not zero, since the kernel of $\partial_8$ on
$\AN^{144,0}(M_8)$ is the image of $\AN^{144,0}(M)=\F_3\{v_1^{36}\}$ (Lemma~\ref{lem:D-prim}), which is zero modulo
$v_1^8$; so $a_M$ has filtration exactly one.

We next show that $v_2^9\in\AN^{144,0}(M_8)$ is a $d_5$-cycle. Let $x=d_5(v_2^9)$. Since $v_2^3$ is invariant modulo
$(3,v_1^3)$ and Oka's unital multiplication on $M_3$ induces on the cyclic module $BP_*M_3=BP_*/(3,v_1^3)$ a unital
$BP_*$-bilinear product, necessarily the quotient-ring product, the Adams--Novikov spectral sequence of $M_3$ is a
spectral sequence of algebras: its differentials are derivations, the product on $E_{r+1}$ is induced by that on $E_r$, and
the product on $E_2$ is the canonical product on $\Ext(BP_*M_3)$ induced by the product of
$BP_*M_3$, by the proof of~\cite[Theorem~4.7.4(b), pp.~183--184]{Kochman}, which is stated for connective ring spectra
but uses only the multiplication and the unit.
In filtration zero this product is that of $BP_*M_3$, and it is graded commutative~\cite[Corollary~A1.2.14,
p.~314]{Ravenel}, with no sign for the classes below, since $v_2^3$ lies in filtration zero and all classes involved have
even internal degree. Hence the image
of $x$ under $\rho$ is $d_5((v_2^3)^3)=3v_2^6d_5(v_2^3)=0$. Its boundary $\partial_8x$ is
$d_5(z_{9/8})=0$, since $z_{9/8}$ detects $a_M$. By the exact sequence of the cofibration $M\to M_8\to\Sigma^{33}M$ on
$E_2=E_5$, we get $x=i_8(y)$ for some $y\in\AN^{143,5}(M)$, and since the image of $y$ in $M_3$ is zero, $y$ is
divisible by $v_1^3$. As $\AN^{135,5}(M)=0$, every class of $\AN^{143,5}(M)$ that is divisible by $v_1^2$ is zero, so
$y=0$ and $x=0$.

Now apply Lemma~\ref{lem:D-lift} to the cofibre sequence $\Sigma^{32}M\xrightarrow{\alpha^8}M\xrightarrow{i_8}M_8$,
the class $v_2^9$ in bidegree $(144,0)$, which is its own representative $y_2$ as $s=0$, the element $a_M$, and $n=5$. The groups $\AN^{143,s}(M)$ with $s=2,3,4$
vanish by sparseness. Hence $\alpha^8a_M$ has filtration at least five, with a representative $b$ such that
$i_8[pb]=-d_5(v_2^9)=0$ modulo the incoming boundaries. The only possible incoming boundary in $\AN^{143,5}(M)$ is
$d_5$ of $\AN^{144,0}(M)=\F_3\{v_1^{36}\}$ (Lemma~\ref{lem:D-prim}), and $v_1^{36}$ is a permanent cycle, realised by
$\alpha^{36}$ on the bottom cell. So $i_8[pb]=0$ in $E_2$, and $[pb]$ is divisible by $v_1^8$, hence zero as above.
Therefore $\alpha^8a_M\in F_{BP}^6\pi_{143}M$, which is zero by Proposition~\ref{prop:D-moore}.

By exactness there is $\xi\in\pi_{144}M_8$ with $q_8\xi=a_M$. Since $q_8$ raises filtration by one and $a_M$ has
filtration exactly one, $\xi$ has filtration zero, and by the geometric boundary theorem the $BP$-Hurewicz image of
$\xi$ has boundary $\partial_8(v_2^9)$. It therefore differs from $v_2^9$ by the image of $\AN^{144,0}(M)=
\F_3\{v_1^{36}\}$, which is zero modulo $v_1^8$.
\end{proof}

\begin{lemma}\label{lem:D-extend}
There is a map $v\colon\Sigma^{144}X\to X$ with the properties of Proposition~\textup{\ref{prop:bp6repair}(a)}, and with
$vi_0=r_8\xi$.
\end{lemma}

\begin{proof}
Let $d'=(\Sigma^5i_1)q_1\colon X\to\Sigma^5X$. Naturality of the cofibre projections gives $q_1r_8=
\Sigma^5(\alpha^7)q_8$, and $i_1\alpha=0$ as a consecutive composite of the cofibre sequence of $\alpha$, so
$d'r_8=(\Sigma^5i_1)(\Sigma^5\alpha^7)q_8=0$. The fibre of $\beta_1d'\colon X\to\Sigma^{-5}X$ is the
complex $Y_1$ of Appendix~\ref{app:Y1}, since $\Sigma^6Y_1=C(\delta)$ and $\delta=\Sigma^5(\beta_1d')$: by functoriality
of the smash product, $i_1\circ(\beta_1\wedge1_M)=\beta_1\wedge i_1=(\beta_1\wedge1_X)\circ\Sigma^{10}i_1$, so
$\delta=(\beta_1\wedge1_X)\circ\Sigma^{10}i_1\circ\Sigma^5q_1=(\beta_1\wedge1_X)\circ\Sigma^5d'$, whose fivefold
desuspension is $\beta_1d'$. Hence
$r_8\xi$ lifts to $\pi_{144}Y_1$. Composing the lift with the summand inclusion $(u\wedge1)\circ J$ of
Lemma~\ref{lem:Y1}(b) and taking the Spanier--Whitehead adjoint~\cite[Part~III, \S5, pp.~193--195]{AdamsBlue} gives a map $v$, and the projection property of
Lemma~\ref{lem:Y1}(b) says that $vi_0$ is a unit multiple of $r_8\xi$; rescaling $v$ gives $vi_0=r_8\xi$. By
naturality of the $BP$-Hurewicz map, $vi_0$ has $BP$-Hurewicz image $BP_*(r_8)(v_2^9)=v_2^9\in BP_{144}X$, as $BP_*(r_8)$ is
the quotient map.

Finally, $BP_*X=BP_*/(3,v_1)$ is a cyclic $BP_*$-module generated by the bottom class, and $BP_*(v)$ is
$BP_*$-linear, so $BP_*(v)$ is multiplication by the $BP$-Hurewicz image $v_2^9$ of $vi_0$.
\end{proof}

\subsection{The pairing and the differential on \texorpdfstring{$v_2^2$}{v2 squared}}\label{subsec:D-pairing}

The Adams $E_2$-term of $X$ is $\Ext_{B_*}(\F_3,\F_3)$, where $B_*=A_*/(\tau_0,\tau_1)$, and it has the product induced
by the comodule algebra $N=H_*X=E(\tau_0,\tau_1)$. Precisely, we identify $E_2$-terms with Ext groups by Moss's
isomorphism and the normalised duality of Section~\ref{subsec:D-signs}, form Yoneda products with lifts of cocycles to chain maps whose squares commute
strictly, as the deposit does, and for $x,y\in E_2(X)$ let $xy$ be the image under the multiplication of $N$ of the Yoneda
product of $x\otimes1\in E_2(X,X\wedge X)$ (Lemma~\ref{lem:D-signs}(b)) and $y$. By Lemma~\ref{lem:D-signs}(c) this
product is associative and graded commutative, and it is induced by the Koszul cup product of
Lemma~\ref{lem:D-signs}(c) on cobar complexes up to the sign $(-1)^{g(x,y)}$, where $g(x,y)$ is the product of the filtrations of $x$ and $y$. Since $X$ is not
a ring spectrum, $d_2$ need not be a derivation for this product. Write $Q$ and $T$ for the maps $E_2(X)\to E_2(X)$ induced by $i_1q_1\colon X\to\Sigma^5X$ and
$i_0p\colon X\to\Sigma^6X$. Let $B=i_1(\beta_1\wedge1_M)\colon\Sigma^{10}M\to X$, so that the map $\delta$ of
Appendix~\ref{app:Y1} is $B\circ\Sigma^5q_1$.

\begin{lemma}\label{lem:D-mu}
There is a map $\mu\colon X\wedge X\to C(B)$ that induces the product of $E_2(X)$ described above, and whose
composite with the connecting map $C(B)\to\Sigma^{11}M$ is a unit multiple of $(p\wedge q_1)(1+\tau)$, where $\tau$
interchanges the factors. Consequently, there are functions $a$ and $b$ of the bidegree with values in $\Z/2$,
additive in the bidegree, such that for $x,y\in E_2(X)$
\begin{equation}\label{eq:D-d2}
 d_2(xy)=(-1)^{a(y)}d_2(x)\,y+(-1)^{b(x)}x\,d_2(y)+\epsilon\,b_0\bigl(Q(x)T(y)\pm T(x)Q(y)\bigr),
\end{equation}
where $\epsilon$ is a unit that may depend on the bidegrees of $x$ and $y$.
\end{lemma}

\begin{proof}
Let $T_+\subset X\wedge X$ be the symmetric summand, the image of $(1+\tau)/2$ (which splits, as in Appendix~\ref{app:Y1}), with inclusion $j_+$ and projection
$\pi_+$. Lemma~\ref{lem:Y1}(a) gives an equivalence $\psi\colon C(\delta)\simeq T_+$ under which the projection of
$C(\delta)$ onto $\Sigma^6X$ corresponds to $(p\wedge1)j_+$. The factorisation $\delta=B\circ\Sigma^5q_1$ gives a map of
cofibre sequences from $\Sigma^5X\xrightarrow{\delta}X\to C(\delta)$ to $\Sigma^{10}M\xrightarrow{B}X\to C(B)$, which is
$\Sigma^5q_1$ on the first term and the identity on the second; let $k\colon C(\delta)\to C(B)$ be the induced map,
so that the connecting map of $C(B)$ composed with $k$ is $(\Sigma^6q_1)$ composed with the projection of $C(\delta)$.
Then $\mu_0=k\psi^{-1}\pi_+$ satisfies
\[
 \partial\mu_0=\tfrac12(p\wedge q_1)(1+\tau)\colon X\wedge X\longrightarrow\Sigma^{11}M,
\]
since $j_+\pi_+=(1+\tau)/2$. The cohomology extension of $C(B)$ splits. Indeed, let $H=H\F_3$, with unit
$\eta\colon S\to H$, and let $\bar\eta\colon\overline H\to S$ be the fibre of $\eta$ (Section~\ref{subsec:D-conventions}).
For every spectrum $W$ the map $\bar\eta\wedge1_W$ is zero on mod~$3$ cohomology: every class $f\colon W\to\Sigma^nH$ is
the composite of $\eta\wedge1_W$ with the multiplication of $H$ applied to $1_H\wedge f$, and $(\eta\wedge1_W)(\bar\eta\wedge1_W)=0$.
As $\beta_1$ has Adams filtration two, $\beta_1=\bar\eta(\bar\eta\wedge1_{\overline H})\gamma$ for some
$\gamma\colon S^{10}\to\overline H\wedge\overline H$. Hence $B=f_2f_1$, where $f_1=(\bar\eta\wedge1_{\overline H\wedge
M})(\gamma\wedge1_M)\colon\Sigma^{10}M\to\overline H\wedge M$ and $f_2=i_1(\bar\eta\wedge1_M)$, and $f_1^*=0$ and $f_2^*=0$.
The fill-in axiom~\cite[Chapter~2, Axiom~2(e), p.~21]{Margolis} gives a map $\phi\colon C(B)\to C(f_2)$ of cofibre
sequences that is $f_1$ on the first term and the identity of $X$ on the second. As $f_2^*=0$, the restriction
$H^*C(f_2)\to H^*X$ is onto, and its kernel is the image of $H^*(\Sigma\overline H\wedge M)$, on which $\phi^*$ vanishes
since $f_1^*=0$. So $\phi^*$ factors through an $A$-linear map $H^*X\to H^*C(B)$, which is a section of the restriction to
$X$, as $\phi$ is the identity on $X$. Moreover, $\mu_0^*$ maps the bottom class to $c$ times the square of the bottom class, with $c\neq0$, since $k$, $\psi$
and $\pi_+$ preserve the bottom cell. As $H^*X$ is cyclic as an $A$-module, $\mu_0^*$ is $c$ times the dual of the
product of $N$ on the summand $H^*X$. Rescaling $\mu_0$ by a $3$-local unit lifting $c^{-1}$ gives $\mu$.

We derive \eqref{eq:D-d2} on $E_2$, following the filtered cofibre argument of Behrens and
Pemmaraju~\cite[Theorem~5.1 and its proof, pp.~18--21]{BP}. Let $C=C(\beta_1)$, let $j\colon S\to C$ be the inclusion of the
bottom cell and let $e\in(11,0)_C$ be the top class. The argument above, with $\bar\eta$ and
$(\bar\eta\wedge1_{\overline H})\gamma$ in place of $f_2$ and $f_1$, shows that the cohomology extension of $C$ splits,
so $E_2(C)=E_2(S)\oplus E_2(S^{11})$. Since $j\beta_1=0$, the permanent cycle $j_*b_0\neq0$ is zero in $E_\infty$. The only
class that can support a differential hitting it is $e$, because $(11,0)_S=0$, and the component of $d_2(e)$ in
$E_2(S^{11})$ lies in a negative stem. Hence $d_2(e)=\lambda\,j_*b_0$ for a unit $\lambda$. Choose a map
$k\colon C\wedge M\to C(B)$ of cofibre sequences that is $i_1$ on the bottom and the identity on the top. The primary
$E_2$-terms of $C\wedge M$ and $C(B)$ split uniquely into bottom and top parts, for degree reasons, and every choice of
$k$ induces the map $(i_1,1)$ on these parts. For $z\in E_2(M)$ the external product $e\cdot z$ is the top class
corresponding to $z$, and the Leibniz rule for external products (Lemma~\ref{lem:D-signs}(a),(b), as below) gives
$d_2(e\cdot z)=\lambda b_0z\pm e\cdot d_2z$. Applying $k$, we find that the component of $d_2$ on $E_2(C(B))$ from the
top summand to the bottom summand is $z\mapsto\lambda b_0i_1(z)$. Now
apply naturality of $d_2$ to the external product induced by $\mu$. For $x,y\in E_r(X)$ the external product is
$x\wedge y=(x\wedge1_X)\circ y$, with $x\wedge1_X\in E_r(X,X\wedge X)$ given by Lemma~\ref{lem:D-signs}(b); so, by
Lemma~\ref{lem:D-signs}(a), $d_2(x\wedge y)=d_2(x)\wedge y+(-1)^{|x|}x\wedge d_2(y)$, where $|x|$ is the stem, and on
$E_2$ the class $x\wedge y$ is $(-1)^{|x|t_y}$ times the Yoneda composite of $x\otimes1$ and $y$, where $t_y$ is the
internal degree of $y$. Hence the value of the external product induced by $\mu$ has bottom component $(-1)^{|x|t_y}xy$,
by the normalisation of $\mu$, and top component a unit multiple, depending on the bidegrees, of the class of
$(p\wedge q_1)(1+\tau)(x\otimes y)$. Its image $\lambda b_0i_1[(p\wedge q_1)(1+\tau)(x\otimes y)]$ under the component
of $d_2$ found above is $\epsilon\,b_0(Q(x)T(y)\pm T(x)Q(y))$ for a unit $\epsilon$ depending on the bidegrees: the external product is natural in both variables, and for a class
$\alpha$ of $E_2$ of a sphere, $i_{0*}\alpha$ is $\alpha$ times the unit of $E_2(X)$, the product of $E_2(X)$ with it is
the action of $\alpha$, the Koszul cup product with $\Ext_{A_*}(\F_3,\F_3)$, up to a sign depending on the bidegrees
(Lemma~\ref{lem:D-signs}(b),(c)), and $i_1$ commutes with this action, so $i_1(p_*x\cdot q_{1*}y)=\pm(i_0p_*x)(i_1q_{1*}y)=\pm T(x)Q(y)$, and the term with $\tau$ gives
$\pm Q(x)T(y)$, by the graded commutativity of the product up to such a sign. Taking bottom components of $d_2$ and dividing by $(-1)^{|x|t_y}$ gives
\eqref{eq:D-d2} with $a(y)=t_y$ and $b=0$; this holds whether or not $x$ and $y$ are cycles. The sign of the correction term depends on the degrees of $x$ and $y$, and below the correction terms
are used only through whether they vanish.
\end{proof}

\begin{lemma}\label{lem:D-QT}
In $E_2(X)$, up to units, $Q(v_2)=h_1$, $T(v_2)=0$, $T(v_2^2)=k_0$, and $Q(v_2^3)=T(v_2^3)=0$.
\end{lemma}

\begin{proof}
Write $x=\xi_1$, $y=\xi_2$ and $u=\tau_2$ in $A_*$. In internal degrees at most $51$ only these generators and
$\tau_0,\tau_1$ occur, with coproducts $\Delta x=x\otimes1+1\otimes x$, $\Delta y=y\otimes1+x^3\otimes x+1\otimes y$,
$\Delta\tau_0=\tau_0\otimes1+1\otimes\tau_0$, $\Delta\tau_1=\tau_1\otimes1+x\otimes\tau_0+1\otimes\tau_1$ and
$\Delta u=u\otimes1+y\otimes\tau_0+x^3\otimes\tau_1+1\otimes u$. In the cobar complex $C(A_*,N)$ the cochain
$V=[u]+[y]\tau_0+[x^3]\tau_1$ is a cocycle, and change of rings sends it to $[u]$, which represents $v_2$. Let $V_2$
and $V_3$ be its cup square and cube; they have $15$ and $92$ terms. The top projection sends $\tau_0\tau_1$ to $1$
and the other basis elements of $N$ to zero; the projection $q_1\colon X\to\Sigma^5M$ sends $\tau_1$ to $1$,
$\tau_0\tau_1$ to $-\tau_0$, and kills $1$ and $\tau_0$. A map of spectra induces on $E_2$ the map of $\Ext$ induced by
its effect on homology~\cite[Theorem~1.4(i), p.~183]{Moss}, which on cobar complexes~\cite[Corollary~A1.2.12, p.~313]{Ravenel}
is applied to the coefficients, and
the change of rings $R$ is natural~\eqref{eq:change-of-rings}; so $Q$ and $T$ are computed by applying these projections
and then $H_*(i_1)$, $H_*(i_0)$ and $R$. Applying them gives $q_1V=[x^3]$, which represents $h_1$,
$pV=0$, and
\[
 pV_2=[y|x^3]-[x^3|y]+[x^3|x^4],
\]
which represents $k_0$ by Lemma~\ref{lem:D-k0}. For the cube, the cochain $U'=[u|x^3u]-[x^3u|u]$ of the cobar complex
of $B_*$ satisfies $dU'=R(q_1V_3)$, where $R$ is the change-of-rings map back into $X$; hence $Q(v_2^3)=0$. For $T$, the
cochain
\[
\begin{split}
 U={}&[u|x^3y]-[x^3u|y]+[x^4u|x^3]+[x^3u|x^4]-[xu|x^6]-[u|x^7]\\
 &-[y|x^3u]+[x^3y|u]-[x|x^6u]+[x^4|x^3u]-[x^7|u]
\end{split}
\]
of the cobar complex of $B_*$ satisfies $dU=R(pV_3)$, as one checks, like $dU'=R(q_1V_3)$, by expanding the
coproducts; the deposit~\cite{code} checks both identities. Hence $T(v_2^3)=0$.
\end{proof}

\begin{lemma}\label{lem:bp6low}
In the Adams spectral sequence of $X$, $d_3(v_2^2)=\lambda h_1b_0^2$ for some $\lambda\in\F_3^\times$. Moreover,
$\beta_1^6=0$ in the stable homotopy of the sphere.
\end{lemma}

\begin{proof}
The second assertion is part of Lemma~\ref{lem:D-low}. For the first, let $a\in\pi_{16}X$ be Toda's class with
$pa=\beta_1$ and $q_1a=\beta_{(1)}i$, where $\beta_{(1)}i\in\pi_{11}M$ is the element of
Appendix~\ref{app:Y1}~\cite[pp.~239--240]{TodaKyoto}. By Lemma~\ref{lem:D-mu}, $\partial\mu(a\wedge a)$ is a unit multiple
of $(p\wedge q_1)(1+\tau)(a\wedge a)$, and since $a$ has even degree this is $2(\beta_{(1)}i)\beta_1$. Composing with
$\Sigma^{11}B$, which vanishes on the image of $\partial$, gives
\[
 0=i_1(\beta_{(1)}i)\beta_1^2\in\pi_{31}X.
\]
By (K1) in Section~\ref{subsec:D-classical}, the stems $11$, $16$, $31$ and $32$ of $E_2(X)$ are one-dimensional, in
filtrations $1$, $1$, $5$ and $2$, and stem $15$ is zero. These groups are spanned by $h_1$, $v_2$, $h_1b_0^2$ and
$v_2^2$, since $v_2$ and $v_2^2$ are nonzero by Lemma~\ref{lem:D-k2}, $h_1b_0^2$ is nonzero by the computation below,
and hence so is $h_1$. The class $a$ is nonzero, since $pa\neq0$, so it is detected
by a unit multiple of $v_2$, and $i_1(\beta_{(1)}i)=i_1q_1a$ is then detected by a unit multiple of $Q(v_2)=h_1$
(Lemma~\ref{lem:D-QT}). Hence $h_1b_0^2$ is a product of permanent cycles. It is nonzero in $E_2$. Indeed, in internal degree
$36$ the cobar complex of $B_*$ has dimensions $96$ and $95$ in lengths $4$ and $5$, and the boundaries from length $4$
have rank $54$ (Section~\ref{subsec:D-inputs}), which rises to $55$ when $h_1b_0^2=[x^3]\bigl([x|x^2]+[x^2|x]\bigr)^2$ is adjoined. If $h_1b_0^2$
survived to $E_\infty$, it would detect the product above up to sign (Section~\ref{sec:adams}), which is zero; so it is hit by a differential $d_r$ with
source in $(32,5-r)_X$, $2\leq r\leq5$. The only nonzero group is $(32,2)_X=\F_3\{v_2^2\}$, with $r=3$, and $v_2^2$
survives to $E_3$ and is not hit by a $d_2$, since $(31,4)_X=(33,0)_X=0$.
\end{proof}

\subsection{The classical Adams spectral sequence of \texorpdfstring{$X$}{X} in stem 143}\label{subsec:D-classical}

We use the following values of (C2).
\begin{itemize}
\item[(K1)] The groups $(15,3)_X$, $(31,4)_X$, $(17,4)_X$, $(56,5)_X$ and $(64,6)_X$ are zero; the groups $(57,3)_X$, $(65,4)_X$ and
$(81,4)_X$ are one-dimensional; $(18,2)_X$ is one-dimensional and spanned by the restriction of $g_0$;
$b_0k_0h_1\neq0$ in $(47,5)_X$; and the groups $(82,s)_X$ for $s=7,8,9$, for $13\leq s\leq17$ and for $19\leq s\leq23$,
$(86,s)_X$ for $s=11,12,13$, and $(143,s)_X$ for $s=19,20,21$ are zero. In stems $11$, $16$, $31$ and $32$ the only
nonzero groups of $E_2(X)$ are $(11,1)_X$, $(16,1)_X$, $(31,5)_X$ and $(32,2)_X$, which are one-dimensional, and stem $15$
of $E_2(X)$ is zero.
\item[(K2)] For $s\leq29$, the group $(143,s)_X$ is nonzero if and only if $s$ is one of $5$, $6$, $7$, $11$,
$12$, $13$, $17$, $18$, $22$, $23$ and $29$, and the dimensions in filtrations $12$, $13$, $17$, $18$, $22$, $23$ and $29$
are $3$, $1$, $2$, $3$, $1$, $1$ and $1$; also $(146,11)_X=0$, and $(142,15)_X$ is one-dimensional.
\item[(K3)] The products listed in the proofs of Lemmas~\ref{lem:D-d2v} and~\ref{lem:D-high} and of
Proposition~\ref{prop:D-xH}, with the stated values, and the multiplications by $b_0^6$ listed in
Lemma~\ref{lem:D-high}.
\end{itemize}
We also use the following values (K4) of (C2) for the sphere. The group $(57,s)_S$ is $0$ for $s=0,1,2,6$ and one-dimensional for
$s=3,4,5$, with $a_0\colon(57,3)_S\to(57,4)_S$ and $a_0\colon(57,4)_S\to(57,5)_S$ nonzero;
$(56,5)_S=(56,6)_S=(56,7)_S=(58,0)_S=(58,1)_S=0$ and $(56,8)_S=\F_3\{k_0b_0^3\}$; $(81,3)_S$ is one-dimensional,
$(81,4)_S$ is two-dimensional, and $a_0\colon(81,3)_S\to(81,4)_S$ has rank one; $(80,4)_S=(77,3)_S=(76,3)_S=0$,
$(52,2)_S=(53,2)_S=0$.

\begin{lemma}\label{lem:D-k0}
The class $k_0\in(26,2)_S$ is a permanent cycle detecting $\beta_2$, and it is represented in the cobar complex of
$A_*$ by $[\xi_2|\xi_1^3]-[\xi_1^3|\xi_2]+[\xi_1^3|\xi_1^4]$.
\end{lemma}

\begin{proof}
Let $x=\xi_1$ and $y=\xi_2$. Modulo $3$, the first connecting cochain for $v_2^2$ has the integral lift
$Z=2v_2t_1^3+v_1^2v_2t_1+v_1t_1^6+v_1^3t_1^4+v_1^5t_1^2$, computed from the right unit
\[
 \eta_R(v_2)=v_2+3t_2-4v_1^3t_1-18v_1^2t_1^2-35v_1t_1^3-27t_1^4,\qquad\eta_R(v_1)=v_1+3t_1,
\]
and the integral cocycle $dZ/3$ represents $\beta_2$. Its image under the Thom map, which sends $t_i$ to the conjugate
of $\xi_i$ and kills $3$ and the $v_i$~\cite[proof of Theorem~5.2.8, pp.~161--162]{Ravenel}, is $2[t_2|t_1^3]+[t_1|t_1^6]$, that is,
with $t_1=-x$ and $t_2=-y+x^4$,
\[
 \Gamma=2[y|x^3]+[x^4|x^3]+2[x|x^6].
\]
For $K=[y|x^3]-[x^3|y]+[x^3|x^4]$ we have $\Gamma-K=d([x^7]-[x^3y])$. The only cochains of length one in internal degree
$28$ are $[x^7]$ and $[x^3y]$, and the functional that is $2$ on $[y|x^3]$, $1$ on $[x^3|y]$ and zero on the other
monomials vanishes on their boundaries and is $1$ on $K$. Hence $K$ is not a boundary; in internal degree $28$ the
cobar groups of lengths $1$, $2$ and $3$ have dimensions $2$, $31$ and $375$, and the differentials have ranks $2$ and
$28$ (Section~\ref{subsec:D-inputs}), so $(26,2)_S$ is the line spanned by $K$, and $k_0$ is a unit multiple of $K$. The Thom map is a map of spectral
sequences, and $\beta_2$ is a permanent cycle in the Adams--Novikov spectral sequence, since its only possible target
is $\AN^{25,7}(S)=0$ (N1) and it receives no differential. Hence $K$ is a permanent cycle. It is not a boundary in the
Adams spectral sequence, since the only possible source is $(27,0)_S=0$. The restriction of $K$ to $X$ remains nonzero,
because the polynomial Hopf algebra $\F_3[\xi_1,\xi_2,\ldots]$ is a retract of $B_*$.
\end{proof}

\begin{lemma}\label{lem:D-sphere}
In the Adams spectral sequence of the sphere, the generator $e_S$ of $(57,3)_S$ survives to $E_5$ and $d_5(e_S)$ is a
unit multiple of $k_0b_0^3$.
\end{lemma}

\begin{proof}
The class $k_0b_0^3\neq0$ in $(56,8)_S$ is a product of permanent cycles, and it cannot survive to $E_\infty$, since
$\beta_1^3\beta_2=0$ (Lemma~\ref{lem:D-low}). The groups $(57,s)_S$ with $s\leq6$ are spanned by $e_S$, $a_0e_S$ and
$a_0^2e_S$ in filtrations $3$, $4$, $5$, and vanish otherwise. The class $e_S$ survives to $E_5$, as
$(56,5)_S=(56,6)_S=(56,7)_S=0$ and $(58,0)_S=(58,1)_S=0$, and the classes $a_0e_S$ and $a_0^2e_S$ have zero $d_2$, $d_3$
and $d_4$, since $a_0$ is a permanent cycle. Hence the only possible incoming differential is $d_5$ from $e_S$.
\end{proof}

Let $e\in(57,3)_X$ be the restriction of $e_S$, and $r\in(81,4)_X$ a generator. By the cofibre sequences defining $M$
and $X$ and the values of (C2) above, the restriction maps $(57,3)_S\to(57,3)_X$ and $(81,4)_S\to(81,4)_X$ are
surjective. Indeed, $(57,3)_S$ injects into $(57,3)_M$ since $(57,2)_S=0$, and into $(57,3)_X$ since $(53,2)_M=0$; and
$(81,4)_M$ is the quotient of $(81,4)_S$ by the image of $a_0$, and injects into $(81,4)_X$ since $(77,3)_M=0$. So $e$
and $r$ are restrictions of sphere classes. Also $g_0$ and $b_0$ are restrictions of sphere classes.

\begin{lemma}\label{lem:D-d2v}
In the Adams spectral sequence of $X$, $d_2(v_2^3)=\kappa_0b_0k_0h_1$ for some $\kappa_0\in\F_3^\times$, and
$d_2(v_2^9)=0$. The group $E_3(143,13)_X$ is zero, and $d_2(eg_0v_2^3b_0^2)$ is a unit multiple of
$eg_0b_0^3k_0h_1\neq0$.
\end{lemma}

\begin{proof}
We have $d_2v_2=0$ and $d_2(v_2^2)=0$, since $(15,3)_X=(31,4)_X=0$. By \eqref{eq:D-d2} and Lemma~\ref{lem:D-QT}, the
only nonzero term in $d_2(v_2^2\cdot v_2)$ is $\epsilon b_0T(v_2^2)Q(v_2)$, a unit multiple of $b_0k_0h_1$, which is
nonzero by (K1); it is also certified directly, by a linear functional on the cobar complex of $B_*$ in internal degree
$52$ that vanishes on every boundary and takes the value $1$ on $b_0k_0h_1$~\cite{code}.
Write $\theta=d_2(v_2^3)$ and $c=v_2^3$. The correction terms of \eqref{eq:D-d2} vanish whenever one factor is $c$, by
Lemma~\ref{lem:D-QT}. The product of $E_2(X)$ is associative and graded commutative~\cite[Corollary~A1.2.14,
p.~314]{Ravenel} (with Lemma~\ref{lem:D-signs}(c)): $yx=(-1)^{\psi(x,y)}xy$ for bihomogeneous $x$ and $y$, where $\psi$ is a symmetric bilinear function of
the bidegrees with values in $\Z/2$. Let $\delta$ be the bidegree of $d_2$, so that the bidegree of $\theta$ is that of $c$
plus $\delta$. We first determine $b-a$. Let $x$ be a $d_2$-cycle with $x\theta\neq0$. Applying \eqref{eq:D-d2} to $xc$
and to $cx=(-1)^{\psi(x,c)}xc$, and using $\theta x=(-1)^{\psi(x,\theta)}x\theta$, we get
$b(x)-a(x)=\psi(x,c)+\psi(x,\theta)=\psi(x,\delta)$. The classes $x=eg_0b_0^2\in(95,9)_X$ and $x=y'b_0^3\in(95,10)_X$ of
the next paragraph are $d_2$-cycles; their filtrations and internal degrees, $(9,104)$ and $(10,105)$, reduce to a basis
of $(\Z/2)^2$; and $x\theta$ is a unit multiple of $eg_0b_0^3k_0h_1$ and of $y'b_0^4k_0h_1$, which are nonzero by (K3).
Since $b-a$ and $\psi(-,\delta)$ are additive, $b-a=\psi(-,\delta)$ in every bidegree. Moreover $\psi(c,c)=0$, since
$c^2=v_2^6\neq0$ (Lemma~\ref{lem:D-k2}) and the characteristic is odd. Hence, with $\sigma=(-1)^{\psi(c,\delta)}=(-1)^{b(c)-a(c)}$,
we have $c\theta=\sigma\theta c$, so $d_2(c^2)=(-1)^{a(c)}\theta c+(-1)^{b(c)}c\theta=2(-1)^{a(c)}\theta c$, and, since
$a(c^2)=0$ and $c\theta c=\sigma\theta c^2$,
\[
 d_2(v_2^9)=d_2(c\cdot c^2)=\theta c^2+(-1)^{b(c)}c\cdot2(-1)^{a(c)}\theta c=\theta c^2+2\theta c^2=3\theta c^2=0.
\]

The classes $e$, $g_0$ and $b_0$ are restrictions of sphere classes, $d_2e\in(56,5)_X=0$ and $d_2g_0\in(17,4)_X=0$, so,
by the Leibniz rule for the action of the sphere, $eg_0b_0^2$ is a $d_2$-cycle and $d_2(eg_0b_0^2v_2^3)=\pm eg_0b_0^2\theta$,
which is a unit multiple of $eg_0b_0^3k_0h_1$; this product is nonzero by (K3). Similarly let $y'$ span $(65,4)_X$; then
$d_2y'\in(64,6)_X=0$, so $y'b_0^3$ is a $d_2$-cycle, and $d_2(y'v_2^3b_0^3)=\pm y'b_0^3\theta$ is a unit multiple of
$y'b_0^4k_0h_1$, which is nonzero by (K3). The groups $(143,13)_X$ and $(142,15)_X$ are one-dimensional and spanned by
$y'v_2^3b_0^3$ and $y'b_0^4k_0h_1$, so $E_3(143,13)_X=0$.
\end{proof}

\begin{lemma}\label{lem:D-high}
$E_7(143,s)_X=0$ for $s=17,18,22,23,29$.
\end{lemma}

\begin{proof}
Multiplication by the sphere classes $b_0^6$ and $k_0b_0^3$ gives maps of spectral sequences
\[
 G_r\colon E_r(n,s)_X\to E_r(n+60,s+12)_X,\qquad F_r\colon E_r(n,s)_X\to E_r(n+56,s+8)_X.
\]
By
Lemmas~\ref{lem:sphere} and~\ref{lem:D-sphere}, $b_0^6$ is zero in $E_7$ and $k_0b_0^3$ is zero in $E_6$ of the
sphere, so $G_7=0$ and $F_6=0$. We use two rules for a map $P_r$ of spectral sequences. If $P_r$ is surjective at a
position of its domain and injective at the target of the outgoing $d_r$, then $P_{r+1}$ is surjective at that position, since a $d_r$-cycle in the
target is the image of some $x$, and $P_r(d_rx)=d_r(P_rx)=0$ forces $d_rx=0$, so $x$ is a cycle. If $P_r$ is injective at a position of
its domain and surjective at the source of the incoming $d_r$, then $P_{r+1}$ is injective there.

By (K3), $G_2$ maps $(83,6)_X$, $(82,10)_X$, $(82,11)_X$, $(82,12)_X$, $(83,10)_X$, $(83,11)_X$ and $(83,17)_X$
isomorphically onto $(143,18)_X$, $(142,22)_X$, $(142,23)_X$, $(142,24)_X$, $(143,22)_X$, $(143,23)_X$ and
$(143,29)_X$. By (K1), the groups $(143,19)_X$, $(143,20)_X$, $(143,21)_X$, $(82,s)_X$ for $s=7,8,9$, for
$13\leq s\leq17$ and for $19\leq s\leq23$, and $(86,s)_X$ for $s=11,12,13$ are zero.

Consider first $(83,6)_X$, and write $G$ at a position for the restriction of $G_r$ there.
On pages $2$ and $3$ the outgoing targets $(82,8)_X$ and $(82,9)_X$ vanish, so $G_4$ is surjective at $(83,6)$ by the
first rule. At $(82,10)$, $G_2$ is an isomorphism, and the sources $(143,20)_X$ and $(143,19)_X$ of the incoming $d_2$
and $d_3$ on the other side vanish, so $G_4$ is injective at $(82,10)$ by the second rule; the source of the incoming
$d_4$ is $(143,18)$, where $G_4$ is surjective, so $G_5$ is injective at $(82,10)$. Hence $G_5$ is surjective at $(83,6)$.
At $(82,11)$ the sources of the incoming $d_2$, $d_3$, $d_4$ lie in the zero groups $(143,21)_X$, $(143,20)_X$,
$(143,19)_X$, and the source of the incoming $d_5$ is $(143,18)$, where $G_5$ is surjective; so $G_6$ is injective at
$(82,11)$, and $G_6$ is surjective at $(83,6)$. At $(82,12)$ the source of the incoming $d_2$ is $(143,22)_X$, onto which
$G_2$ maps $(83,10)_X$, and the sources on pages $3$, $4$, $5$ are the zero groups $(143,21)_X$, $(143,20)_X$,
$(143,19)_X$; so $G_6$ is injective at $(82,12)$, and $G_7$ is surjective at $(83,6)$. For $(83,10)_X$
the outgoing targets on pages $2$ to $6$ are $(82,12)_X$, where $G_2$ is injective, and the zero groups $(82,13)_X$
to $(82,16)_X$; for $(83,11)_X$ they are the zero groups $(82,13)_X$ to $(82,17)_X$; and for $(83,17)_X$ the zero
groups $(82,19)_X$ to $(82,23)_X$. So $G_7$ is surjective at these three positions as well. Since $G_7=0$, the groups
$E_7(143,s)_X$ vanish for $s=18,22,23,29$.

In filtration $17$, $G_2$ maps the one-dimensional $(83,5)_X$ with rank one into the two-dimensional
$(143,17)_X$. The outgoing groups $(82,7)_X$, $(82,8)_X$, $(82,9)_X$ vanish, and $G$ is injective at $(82,10)$ on $E_5$
and at $(82,11)$ on $E_6$ by the previous paragraph, so the cokernel of $G$ at $(143,17)$ does not grow; as $G_7=0$,
$E_7(143,17)_X$ has dimension at most one. To remove the last dimension we use $F$. By
(K3), $F_2\colon(87,9)_X\to(143,17)_X$ is an isomorphism, and the outgoing groups $(86,11)_X$, $(86,12)_X$, $(86,13)_X$
vanish, so $F_5$ is surjective. Let $\bar e$ be the restriction of $e_S$ to $E_5(X)$, and let $m_1=\bar eb_0^3$ and
$m_2=\bar ek_0$. By Lemma~\ref{lem:D-sphere}, $d_5m_1$ is a unit multiple of $k_0b_0^6$ restricted to $X$, and
$F_5m_1=G_5m_2$.
The restriction of $b_0^4$ to $(40,8)_X$ is nonzero, as one sees by mapping to the Hopf quotient
$\F_3[\xi_1]/(\xi_1^3)$ of $B_*$, whose Ext is $E(h)\otimes\F_3[b]$~\cite[Lemma~3.2.4, p.~69]{Ravenel}, computed with a
minimal resolution in~\cite[p.~19]{Bauer}, with $b_0\mapsto b$; and multiplication by $b_0^2k_0$
maps $(40,8)_X$ isomorphically onto the one-dimensional $(86,14)_X$ by (K3). Hence $d_5m_1$ spans every possible value of
$d_5$ on $(87,9)_X$. Now let $y$ be a $d_5$-cycle in $(143,17)$, choose a lift $l$ with $F_5l=y$ and $c\in\F_3$ with
$d_5l=c\,d_5m_1$. Then $l-cm_1$ is a cycle, so $F_6[l-cm_1]=0$. If $c=0$, then
$l$ is a cycle and $[y]=F_6[l]=0$. If $c\neq0$, then $F_5m_1=c^{-1}(y-F_5(l-cm_1))$ is a cycle, so
$[y]=c[F_5m_1]=c[G_5m_2]$ and $G_5(d_5m_2)=d_5(G_5m_2)=d_5(F_5m_1)=0$; as $G_5$ is injective on $(82,10)_X$, we get
$d_5m_2=0$, and $[y]=cG_6[m_2]$ lies in the image of $G_6$ on $(83,5)$. As $G_6$ is injective on
$(82,11)_X$, the first rule makes $G_7$ surjective onto $E_7(143,17)_X$, which is therefore zero.
\end{proof}

\subsection{The class of filtration nine}\label{subsec:D-xH}

\begin{lemma}\label{lem:D-k2}
Let $k(2)=BP/(3,v_1,v_3,v_4,\ldots)$, so that $\pi_*k(2)=\F_3[v_2]$. There is a map $q\colon X\to k(2)$ preserving
the bottom class that factors through the $BP$-Hurewicz map and sends $v_2\in(16,1)_X$ to the generator of the
Adams $E_2$-term $E_2(k(2))=\F_3[v_2]$. In particular no differential in the Adams spectral sequence of $X$ hits a
power of $v_2$; in particular $v_2^9$ is never a boundary.
\end{lemma}

\begin{proof}
Jeanneret and W\"uthrich state their theorem for an ideal generated by a regular sequence $w_{i_1},w_{i_2},\ldots$
with $w_{i_k}$ congruent modulo decomposables to Araki's generator $v_{i_k}$, where $v_0=3$~\cite[Theorem,
p.~62]{JW}. Araki's and Hazewinkel's generators, which we use, both generate $BP_*$ as a ring~\cite[Theorem~A2.2.3,
p.~352]{Ravenel}, and the indecomposables of $BP_*$ in degree $2(3^i-1)$ are free of rank one over $\Z_{(3)}$, so each
of the two generators of that degree is a unit multiple of the other modulo decomposables. Hence the ideal
$(3,v_1,v_3,v_4,\ldots)$ is generated by unit multiples of Hazewinkel's generators that satisfy the condition, and
they form a regular sequence, as $BP_*$ is a polynomial ring on these generators. So $H^*k(2)=A/\!/E(Q_2)$, and $E_2(k(2))=\Ext_{E(Q_2)_*}(\F_3,\F_3)=
\F_3[v_2]$ with $v_2$ in $(16,1)$, and for degree reasons the Adams spectral sequence of $k(2)$ has no differentials.
Since $\pi_4k(2)=\pi_5k(2)=0$, the cofibre sequence $S^4\to\Sigma^4M\to S^5$ gives $[\Sigma^4M,k(2)]=0$. So the unit
$S\to k(2)$, which extends over $M$ as $3\pi_0k(2)=0$, extends further over the cofibre $X$ of $\alpha$; let $q\colon
X\to k(2)$ be such an extension. The spectrum $k(2)$ is a left $BP$-module~\cite[p.~62]{JW}, with unital action~\cite[Chapter~II, Definition~3.1, p.~37]{EKMM}, so $q$ is the composite of
the unit $X\to BP\wedge X$ with the map $BP\wedge X\to k(2)$ given by $1_{BP}\wedge q$ followed by the action; that is,
$q$ factors through the $BP$-Hurewicz map. As $H^*k(2)=A/\!/E(Q_2)$ and $H^*X=A/\!/B$ are cyclic $A$-modules and $q^*$ is
$A$-linear and preserves the bottom class, $q^*$ is the canonical quotient map. Let $E_*=E(\tau_2)$ be the quotient
Hopf algebra of $B_*$ dual to $E(Q_2)$, with projection $g\colon B_*\to E_*$. Dually, $H_*(q)$ is the inclusion
$A_*\Box_{B_*}\F_3\subset A_*\Box_{E_*}\F_3$ (Section~\ref{subsec:adams-notation}, with the same argument for $E_*$), and a
map of spectra induces on $E_2$ the map of $\Ext$ induced by its effect on homology~\cite[Theorem~1.4(i), p.~183]{Moss},
which on cobar complexes is applied to the coefficients. The change-of-rings maps $\Phi$ of
Section~\ref{subsec:adams-notation} for $B_*$ and for $E_*$ apply $f$, respectively $gf$, to each cobar entry and the
counit of $A_*$ to the coefficient; so $\Phi$ for $E_*$, composed with this inclusion, equals $\Phi$ for $B_*$ followed by
$g$ applied to each entry, already on cochains. Hence on $E_2$, under the change-of-rings isomorphisms, $q$ induces the
map given by $g$, which sends $v_2$, represented by $[\tau_2]$, to the generator, and $v_2^j$ to $v_2^j\neq0$. A differential hitting $v_2^j$ in $X$ would map to one hitting
$v_2^j$ in $k(2)$.
\end{proof}

We now use the Adams spectral sequence $\mathcal E_r=E_r(X,X)$ of $\{X,X\}_*$ (Section~\ref{subsec:D-signs}), whose
$E_2$-term is, under the identification of Section~\ref{subsec:D-signs}, $\Ext_{A_*}(N,N)\cong\Ext_{A_*}(\F_3,N\otimes
N^\vee)$ by finite duality, as follows; we use only its pages $\mathcal E_2$ and $\mathcal E_3$. Let $(e_k)$ be a
homogeneous basis of $N$, with $e_k$ of degree $n_k$ and $\psi(e_k)=\sum_la_{lk}\otimes e_l$, and $(e^k)$ the dual basis
of $N^\vee=\operatorname{Hom}(N,\F_3)$. The comodule structure of~\cite[Lemma~A1.1.6(a), p.~303]{Ravenel}, made a left
comodule with the conjugation $c$ as on p.~303 there, is $\psi(e^j)=\sum_l(-1)^{n_j(n_l+1)}c(a_{jl})\otimes e^l$. As
$\Delta a_{jk}=\sum_la_{lk}\otimes a_{jl}$, the identities $\sum_lc(a_{lk})a_{jl}=\delta_{jk}=\sum_la_{lk}c(a_{jl})$
of~\cite[Definition~A1.1.1(f), p.~302]{Ravenel} and graded commutativity show that the evaluation $\mathrm{ev}\colon N^\vee\otimes N\to\F_3$
and the coevaluation $\mathrm{coev}\colon\F_3\to N\otimes N^\vee$, $1\mapsto\sum_ke_k\otimes e^k$, are maps of comodules, for the tensor
product of comodules of~\cite[Definition~A1.1.2, p.~302]{Ravenel}. Hence $f\mapsto(f\otimes1)(1\otimes\mathrm{coev})$
is a bijection $\operatorname{Hom}_{A_*}(P\otimes N,M)\cong\operatorname{Hom}_{A_*}(P,M\otimes N^\vee)$, natural in the
comodules $P$ and $M$, with inverse $g\mapsto(1\otimes\mathrm{ev})(g\otimes1)$. So the exact functor $-\otimes N^\vee$ is
right adjoint to the exact functor $-\otimes N$; it therefore preserves injective comodules and carries an injective
resolution of $M$~\cite[Lemma~A1.2.2, p.~310]{Ravenel} to one of $M\otimes N^\vee$. The case $P=\F_3$ gives
$\Ext_{A_*}(N,M)\cong\Ext_{A_*}(\F_3,M\otimes N^\vee)$~\cite[Definition~A1.2.3, p.~310]{Ravenel}, naturally in $M$, and
we take $M=N$. We write $y\cdot z$ for the Yoneda
product of $\mathcal E_2$, in the order of composition of maps, and $y\circ z$ for the composition product of
Lemma~\ref{lem:D-signs}(a); thus $y\circ z=(-1)^{|y|t_z}y\cdot z$ on $\mathcal E_2$, where $|y|$ is the stem and $t_z$ the
internal degree; this is Lemma~\ref{lem:D-signs}(a), as the identification of Section~\ref{subsec:D-signs} carries
Yoneda products formed with strict lifts to Yoneda products of comodules. We compare Yoneda products with maps of coefficients by four rules. Over $\F_3$ the extended
comodules $A_*\otimes V$ are injective~\cite[Lemma~A1.2.2, p.~310]{Ravenel}, and $(A_*\otimes V)\otimes W\cong
A_*\otimes(V\otimes W)$ by the isomorphism $\theta$ of Section~\ref{subsec:adams-notation}; so the tensor product of an
injective comodule, a direct summand of an extended one, with any comodule is injective, and the tensor product $I\otimes
J$ of injective resolutions, with differential $d\otimes1+(-1)^i1\otimes d$ on $I^i\otimes J^j$, is an injective
resolution of the tensor product of the comodules resolved, by the K\"unneth formula~\cite[Theorem~3B.5,
p.~274]{Hatcher}. Let $x\in\Ext_{A_*}^{s,t}(\F_3,M_1)$ and $y\in\Ext_{A_*}^{s',t'}(\F_3,M_2)$ be represented by cocycles
$1\mapsto u$ and $1\mapsto v$, with $u\in I^s$ and $v\in J^{s'}$ primitive, in injective resolutions $I$ and $J$ of $M_1$
and $M_2$. For a comodule $W$ let $x\otimes1_W\in\Ext^{s,t}(W,M_1\otimes W)$ be the class of $w\mapsto u\otimes w$, with
values in the resolution $I\otimes W$; applying $-\otimes W$ to chain maps between resolutions defines $z\otimes1_W$ for
every class $z$, agrees with this definition, and is compatible with Yoneda products.
\begin{itemize}
\item[(i)] The maps $J^n\to(I\otimes J)^{s+n}$, $k\mapsto(-1)^{ns}u\otimes k$, form a chain map of comodules that lifts
$x\otimes1_{M_2}$. Hence $(x\otimes1)\cdot y$ is represented by $(-1)^{ss'}u\otimes v$; for comodule maps $\phi\colon W\to
W'$ and $\phi'\colon M_1\to M_1'$ we have $(1\otimes\phi)\cdot(x\otimes1_W)=(x\otimes1_{W'})\cdot\phi$ and
$(\phi'\otimes1)\cdot(x\otimes1_W)=\phi'_*x\otimes1_W$, as the corresponding chain maps agree.
\item[(ii)] The interchange $\tau\colon M_2\otimes M_1\to M_1\otimes M_2$, $b\otimes a\mapsto(-1)^{|a||b|}a\otimes b$,
is a map of comodules, as $A_*$ is graded commutative, and $b\otimes a\mapsto(-1)^{ij+|a||b|}a\otimes b$ on $J^j\otimes
I^i$ is a chain map of comodules that lifts it; so, by (i), $\tau_*((y\otimes1)\cdot x)=(-1)^{ss'+tt'}(x\otimes1)\cdot y$.
\item[(iii)] On cochains the isomorphism $\Ext(\F_3,M\otimes N^\vee)\cong\Ext(N,M)$ above is $g\mapsto(1\otimes\mathrm{ev})
(g\otimes1)$, so it sends $z$ to $\hat z=\kappa_*(z\otimes1_N)$, where $\kappa=1\otimes\mathrm{ev}$. Let $E=N\otimes N^\vee$, with
the composition $c=1\otimes\mathrm{ev}\otimes1\colon E\otimes E\to E$ and the evaluation $\kappa\colon E\otimes N\to N$, maps of
comodules with $\kappa(1\otimes\kappa)=\kappa(c\otimes1)$. For $y,z\in\Ext(\F_3,E)$ and $x\in\Ext(\F_3,N)$, (i) and these identities give
\[
 \hat y\cdot\hat z=\bigl(c_*((y\otimes1)\cdot z)\bigr)^{\wedge},\qquad \hat y\cdot x=\kappa_*((y\otimes1)\cdot x).
\]
\item[(iv)] The product of $x,y\in E_2(X)$ is $xy=\mu_*((x\otimes1)\cdot y)$, where $\mu$ is the multiplication of $N$; as
$\mu\tau=\mu$, (ii) gives $yx=(-1)^{ss'+tt'}xy$, so the function $\psi$ of the proof of Lemma~\ref{lem:D-d2v} is
$\psi(x,y)=ss'+tt'$.
\end{itemize}
Left multiplication $L\colon N\to E$, $m\mapsto L_m$, is the map of comodules adjoint to $\mu$, and $c(L\otimes L)=L\mu$
and $\kappa(L\otimes1)=\mu$. Let $\ell(x)=(L_*x)^{\wedge}$. By (iii) and (i), $\ell(x)\cdot\ell(y)=(c_*(L\otimes
L)_*((x\otimes1)\cdot y))^{\wedge}=\ell(xy)$ and $\ell(x)\cdot y=xy$, so $\ell\colon E_2(X)\to(\mathcal E_2,\cdot)$ is an
algebra map. Composition with the bottom cell $\iota$, a permanent cycle, gives a map of
spectral sequences $\epsilon_0=-\circ\iota\colon\mathcal E_r\to E_r(X)$ with $\epsilon_0\ell(x)=x$, and $E_r(X)$ is a
module over $(\mathcal E_r,\circ)$. No multiplication on $X$ is used.

\begin{lemma}\label{lem:D-central}
The class $\ell(v_2^3)\in\mathcal E_2$ is central for the graded commutator $[y,z]=y\cdot z-(-1)^{\psi(y,z)}z\cdot y$, with $\psi$
as in the proof of Lemma~\ref{lem:D-d2v}, and $[\ell(v_2^3)^3]$ is a nonzero class of $\mathcal E_3$ that commutes up to
sign with every class for the composition product, with $\epsilon_0[\ell(v_2^3)^3]=v_2^9$.
\end{lemma}

\begin{proof}
Write $D_0=\partial/\partial\tau_0$ and $D_1=\partial/\partial\tau_1$ for the odd derivations of $N$, and $L_m$ for left
multiplication by $m$. The sixteen operators $L_mD_0^iD_1^j$, with $m\in\{1,\tau_0,\tau_1,\tau_0\tau_1\}$ and
$i,j\in\{0,1\}$, form a basis of $\operatorname{End}(N)$. Indeed, $\operatorname{End}(N)$ has dimension $16$, and
$D_0^iD_1^j$ kills $\tau_0^a\tau_1^b$ unless $i\leq a$ and $j\leq b$, and sends it to $\pm1$ if $(i,j)=(a,b)$; so, evaluating a
relation $\sum c_{m,i,j}L_mD_0^iD_1^j=0$ successively on $1$, $\tau_0$, $\tau_1$ and $\tau_0\tau_1$, we get
$\sum_mc_{m,i,j}m=0$ for $(i,j)=(0,0),(1,0),(0,1),(1,1)$, and all $c_{m,i,j}$ vanish. Let $F_k$ be the span of the
operators with $i+j\leq k$, and $F_{-1}=0$. The graded Leibniz rule gives $[D_i,L_n]=L_{D_in}$, and $[L_m,L_n]=0$ as $N$ is
graded commutative; so, by the Leibniz rule for graded commutators, $[L_m,F_k]\subset F_{k-1}$. Hence the map of
comodules $\Lambda_3\colon N\otimes N\otimes N\otimes E\to E$, $m_1\otimes m_2\otimes m_3\otimes
S\mapsto[L_{m_1},[L_{m_2},[L_{m_3},S]]]$, is zero. It is $\Lambda(1\otimes\Lambda)(1\otimes1\otimes\Lambda)$ for the map of comodules $\Lambda\colon N\otimes E\to E$, $\Lambda(m\otimes S)=L_mS-(-1)^{|m||S|}SL_m$. For $m\in E_2(X)$ and $\sigma=\hat\sigma'\in\mathcal
E_2$ let $w=(m\otimes1)\cdot\sigma'$. By rules (iii), (i) and (ii) before the lemma, $\ell(m)\cdot\sigma=((c(L\otimes
1))_*w)^{\wedge}$ and $\sigma\cdot\ell(m)=((c(1\otimes L))_*((\sigma'\otimes1)\cdot m))^{\wedge}=(-1)^{\psi(m,\sigma)}
((c(1\otimes L)\tau^{-1})_*w)^{\wedge}$, where $\tau\colon E\otimes N\to N\otimes E$ is the interchange; as
$c(1\otimes L)\tau^{-1}(m\otimes S)=(-1)^{|m||S|}SL_m$, we get $[\ell(m),\sigma]=(\Lambda_*w)^{\wedge}$. Applying this three
times, with (i), gives $[\ell(m_1),[\ell(m_2),[\ell(m_3),\sigma]]]=((\Lambda_3)_*w')^{\wedge}=0$, where
$w'=(m_1\otimes1)\cdot(m_2\otimes1)\cdot(m_3\otimes1)\cdot\sigma'$. Hence, for $x\in E_2(X)$ with
$\psi(x,x)=0$, in characteristic three
\[
 [\ell(x)^3,\sigma]=\operatorname{ad}_{\ell(x)}^3(\sigma)=0\qquad(\sigma\in\mathcal E_2).
\]
With $x=v_2$, for which $\psi(v_2,v_2)=0$ because $v_2^2\neq0$ (Lemma~\ref{lem:D-k2}), this shows that
$\omega=\ell(v_2^3)$ is central. By Lemma~\ref{lem:D-signs}(a), $d_r(y\circ z)=d_r(y)\circ z+(-1)^{|y|}y\circ d_r(z)$,
and a class $\omega'$ that is central for $\cdot$ satisfies $\omega'\circ z=(-1)^{\varepsilon(z)}z\circ\omega'$ with
$\varepsilon(z)=\psi(\omega',z)+|\omega'|t_z+|z|t_{\omega'}$. For $\omega'=\omega$ and $z=d_2\omega$, whose bidegree is
that of $\omega$ plus the bidegree $\delta$ of $d_2$, we get $\varepsilon(d_2\omega)\equiv\psi(\omega,\delta)+|\omega|+t_\omega$
modulo $2$, since $\psi(\omega,\omega)=0$ (as $\omega^2\neq0$); and $\psi(\omega,\delta)\equiv t_\omega$ by the proof of
Lemma~\ref{lem:D-d2v}, where $b-a=\psi(-,\delta)$ with $a(y)=t_y$ and $b=0$ (proof of Lemma~\ref{lem:D-mu}). As $\omega$ has
even stem, $\varepsilon(d_2\omega)$ is even, $\omega\circ d_2\omega=d_2\omega\circ\omega$, and
$d_2(\omega^3)=3\,d_2\omega\circ\omega^2=0$, where powers for $\circ$ and $\cdot$ agree as $\omega$ has even stem. Since
$\epsilon_0(\omega^3)=v_2^9$ is not a $d_2$-boundary by Lemma~\ref{lem:D-k2}, $[\omega^3]$ is a nonzero class of
$\mathcal E_3$, and it commutes up to sign with every class because $\omega$ does.
\end{proof}

\begin{lemma}\label{lem:D-chi}
There is a class $\chi\in\mathcal E_3$ of stem $2$ and filtration $1$ with $\chi(1)=0$ that acts on $E_2(X)$ as a
derivation with $\chi(v_2)$ a unit multiple of $g_0$, and $\chi(v_2^j)=jv_2^{j-1}g_0$ up to a unit. It commutes with
the action of the sphere up to sign.
\end{lemma}

\begin{proof}
The coactions of the derivations are $\psi(D_0)=1\otimes D_0-\xi_1\otimes D_1$ and $\psi(D_1)=1\otimes D_1$, so
$\chi=[\xi_1]D_0+[\xi_1^2]D_1$ is a cocycle of internal degree $3$ and length $1$, and $\chi(1)=0$. Its $d_2$ lies in
$\Ext^{3,4}_{A_*}(\F_3,N\otimes N^\vee)$. As a coaction does not raise the degree of the comodule factor, the elements of
$N^\vee$ of degree at most $-n$ form subcomodules, with one-dimensional quotients of trivial coaction in degrees $0$, $-1$, $-5$
and $-6$. Tensoring with $N$ gives a filtration of $N\otimes N^\vee$ by subcomodules with quotients $\Sigma^{-n}N$ for
$n=0,1,5,6$. The cobar complex is an exact functor of the comodule~\cite[(A1.2.11) and Corollary~A1.2.12, p.~313]{Ravenel},
so the long exact sequences~\cite[Theorem~2.16, p.~117]{Hatcher} show that this group vanishes if the groups
$\Ext^{3,4+n}_{A_*}(\F_3,N)=(1+n,3)_X$ do, that is, $(1,3)_X$, $(2,3)_X$, $(6,3)_X$ and $(7,3)_X$. These vanish because a cobar word of length three
over $B_*$ has internal degree at least $12$; nothing hits filtration one by $d_2$. So $\chi$ survives to $E_3$. With the
representative $V$ of $v_2$ of Lemma~\ref{lem:D-QT}, the class $\chi(v_2)$ is represented, up to a unit, by the cocycle
\[
 \chi(V)=[x|y]-[x|x^4]+[x^2|x^3]
\]
of $C_{A_*}(\F_3,N)$, writing $x=\xi_1$, $y=\xi_2$; all its coefficients are $1\in N$. The change-of-rings map $\Phi$ of
Section~\ref{subsec:adams-notation}, which induces the isomorphism~\eqref{eq:change-of-rings}, sends it to the cocycle with
the same entries in the cobar complex of $B_*$. There, in internal degree $20$, the cochains of length one are $[x^5]$ and
$[xy]$, and the functional that is $1$ on $[x|y]$, $-1$ on $[y|x]$ and zero otherwise vanishes on their boundaries and is
$1$ on $\Phi\chi(V)$. (In $C_{A_*}(\F_3,N)$ there is a third cochain of length one in that degree,
$[\xi_1^2\tau_0\tau_1]\tau_0\tau_1$.) So $\chi(v_2)\neq0$, and since $(18,2)_X$ is one-dimensional and spanned by the
restriction of $g_0$ (K1), $\chi(v_2)$ is a unit multiple of $g_0$. The cocycle $\chi$ takes values in the span $\mathrm{Der}$ of $D_0$ and $D_1$, a subcomodule of $E$ by the coactions
above, so $\chi=\hat\chi'$ for a class $\chi'$ of $\Ext(\F_3,\mathrm{Der})$. On $\mathrm{Der}\otimes N\otimes N$ the
graded Leibniz rule reads $\kappa(1\otimes\mu)=\mu(\kappa\otimes1)+\mu(1\otimes\kappa)(\tau\otimes1)$; so, by rules (iii), (i) and (ii)
before Lemma~\ref{lem:D-central} and the compatibility of $-\otimes1$ with Yoneda products, the action of $\chi$ on
$E_2(X)$ satisfies the Leibniz rule $\chi(yz)=(-1)^{e'(z)}\chi(y)z+(-1)^{e(y)}y\chi(z)$, with $e'=0$ and
$e(y)=\psi(y,\chi)$, which are additive in the bidegree. The class $\chi(v_2)$, a multiple of $g_0$, has even filtration and internal degree, so it commutes with every
class, and $e(v_2)=\psi(v_2,\chi)=1\cdot1+17\cdot3$ is even. So $\chi(v_2^j)=\chi(v_2)v_2^{j-1}+v_2\chi(v_2^{j-1})$, and by
induction $\chi(v_2^j)=jv_2^{j-1}\chi(v_2)$.
The action commutes with the sphere up to sign. For $\alpha\in\Ext_{A_*}(\F_3,\F_3)$ the class of $\alpha\wedge1_X$ in
$\mathcal E_2$ is $\alpha\otimes1_N$ (Lemma~\ref{lem:D-signs}(b)), and $\alpha$ acts on $E_2(X)$ by composition with it,
which is its Yoneda product up to sign (Lemma~\ref{lem:D-signs}(a)). As $\kappa(\mathrm{coev}\otimes1)$ is the identity of $N$,
$\alpha\otimes1_N=(\mathrm{coev}_*\alpha)^{\wedge}$; as $c(\mathrm{coev}\otimes1)$ and $c(1\otimes\mathrm{coev})$ are the
identity of $E$, rules (iii) and (i) give $(\alpha\otimes1_N)\cdot\chi=((\alpha\otimes1)\cdot\chi')^{\wedge}$ and
$\chi\cdot(\alpha\otimes1_N)=((\chi'\otimes1)\cdot\alpha)^{\wedge}$, which agree up to the sign $(-1)^{\psi(\alpha,\chi)}$
by (ii). Hence $\chi(\alpha x)=\pm\alpha\chi(x)$, with a sign that depends only on the bidegrees.
\end{proof}

\begin{proposition}\label{prop:D-xH}
The class $v_2^9\in(144,9)_X$ is a nonzero permanent cycle. There is $x_H\in\pi_{144}X$ of Adams filtration exactly
nine, detected by a nonzero multiple of $v_2^9$, whose $BP$-Hurewicz image is exactly $v_2^9$.
\end{proposition}

\begin{proof}
\emph{No incoming differentials.} By Lemma~\ref{lem:D-k2}, no differential hits $v_2^9$, and $v_2^9\neq0$.

\emph{Outgoing differentials.} By (K2) and Lemma~\ref{lem:vline}, the possible targets of $d_r(v_2^9)$ in stem $143$
lie in filtrations $9+r\in\{11,12,13,17,18,22,23,29\}$. The differential $d_2(v_2^9)$ vanishes by
Lemma~\ref{lem:D-d2v}. On page $4$ the target is $E_4(143,13)_X=0$ (Lemma~\ref{lem:D-d2v}), and on pages
$8,9,13,14,20$ the targets vanish already in $E_7$ (Lemma~\ref{lem:D-high}). It remains to show $d_3(v_2^9)=0$.

By (K2) and (K3), $(143,12)_X$ has basis $y_1=rv_2^2b_0^3$, $y_2=g_0h_0b_0v_2^7$, $y_3=eg_0v_2^3b_0^2$. By
Lemma~\ref{lem:D-chi} and the sphere linearity of $\chi$ up to sign, $\chi(y_1)=2rb_0^3v_2g_0$ and
$\chi(y_2)=7v_2^6g_0^2h_0b_0$ up to units, and these two products are linearly independent in $(145,13)_X$ by (K3), while $\chi(y_3)=0$ because
$\chi(v_2^3)$ is a unit multiple of $3v_2^2g_0=0$. So the kernel of $\chi$ on $(143,12)_X$ is the line spanned by $y_3$, on which $d_2$ is nonzero
by Lemma~\ref{lem:D-d2v}. Let $\zeta$ be a $d_2$-cycle in $(143,12)_X$ with $\chi[\zeta]=0$ in $E_3$. Then $\chi\zeta$ is a
$d_2$-boundary, and since $(146,11)_X=0$ it is zero; hence $\zeta$ lies in the kernel of $\chi$ and of $d_2$, so
$\zeta=0$. Thus
$\chi$ is injective on $E_3(143,12)_X$.

By Lemma~\ref{lem:D-central}, $\Omega=[\ell(v_2^3)^3]$ satisfies $\Omega\circ z=(-1)^{\varepsilon(z)}z\circ\Omega$ in
$\mathcal E_3$, with $\varepsilon(z)=\psi(\Omega,z)+|\Omega|t_z+|z|t_\Omega$ as in its proof. Differentiating these relations
with $d_3(y\circ z)=d_3(y)\circ z+(-1)^{|y|}y\circ d_3(z)$ (Lemma~\ref{lem:D-signs}(a)) shows that $d_3\Omega$ commutes up to
sign with every class, since $\varepsilon(d_3z)-\varepsilon(z)\equiv\psi(\Omega,\delta_3)+t_\Omega$ is even for the bidegree
$\delta_3$ of $d_3$: here $\delta_3$ is $\delta$ plus the bidegree of $v_2$ modulo $2$, $\psi(\Omega,\delta)\equiv t_\Omega$
as in the proof of Lemma~\ref{lem:D-central}, and $\psi(\Omega,v_2)=\psi(v_2^9,v_2)=0$ since $v_2^{10}\neq0$. For a class $c$
of $\mathcal E_3$ that commutes up to sign with every class we have
$\chi\epsilon_0(c)=\epsilon_0(\chi c)=\pm\epsilon_0(c\chi)=\pm c\cdot\chi(1)=0$. With $c=d_3\Omega$ and $\epsilon_0(d_3\Omega)=d_3(v_2^9)$, the
injectivity of $\chi$ gives $d_3(v_2^9)=0$. We do not claim that $d_3\Omega=0$.

\emph{The class $x_H$.} Hence $v_2^9$ is a permanent cycle, and convergence (Section~\ref{subsec:D-conventions}) gives
$x_H\in F_A^9\pi_{144}X$ detected by $v_2^9$. The map $q$ of Lemma~\ref{lem:D-k2} carries $x_H$ into
$F_A^9\pi_{144}k(2)$, and by the naturality of the identification of $E_\infty$ with the associated graded group and the
convergence for $k(2)$ (Section~\ref{subsec:D-conventions}), the class of $q(x_H)$ in $F^9/F^{10}$ is the image of $v_2^9$ in
$E_\infty^{9,153}(k(2))=E_2^{9,153}(k(2))$, which is $v_2^9\neq0$ by Lemma~\ref{lem:D-k2}. Hence $q(x_H)\neq0$, and $x_H$ does not
lie in $F_A^{10}\pi_{144}X$, since otherwise $q(x_H)$ would lie in $F^{10}$; so $x_H$ has Adams filtration exactly nine. The
map $q$ factors through the $BP$-Hurewicz map, and $BP_{144}X=\F_3\{v_2^9\}$, since $v_2^iv_3^j$ with $16i+52j=144$ forces
$(i,j)=(9,0)$ and $|v_4|=160$; this group maps injectively to $\pi_{144}k(2)$, since it contains the $BP$-Hurewicz image
of $x_H$, whose image $q(x_H)$ is nonzero. So the $BP$-Hurewicz image of $x_H$ is a nonzero multiple of $v_2^9$. Replacing
$x_H$ by a unit multiple, we make it exactly $v_2^9$; the class detecting $x_H$ is then a nonzero multiple of $v_2^9$. We do
not compare the two normalisations, and only the $BP$-Hurewicz image is used below.
\end{proof}

\subsection{Proof of Proposition~\ref{prop:bp6repair}}\label{subsec:D-proof}

\begin{proof}[Proof of Proposition~\ref{prop:bp6repair}]
Lemma~\ref{lem:D-extend} gives $v$ with property~(a), and Proposition~\ref{prop:D-xH} gives $x_H$.

The fixed self-duality $u\colon\Sigma^{-6}X\to DX$ and the suspension isomorphisms give an additive isomorphism
$G\colon\pi_{144}X\to[\Sigma^{144}X,S^6]$. It preserves both the Adams and the Adams--Novikov filtration, since
equivalences preserve them and the filtration of a map $\Sigma^{144}X\to S^6$ is that of its adjoint
(Section~\ref{subsec:D-conventions}). We claim that $pv=\epsilon G(vi_0)$ for a
unit $\epsilon$. Let $\widehat v=(u^{-1}\wedge1)\,a(v)\in\pi_{144}(\Sigma^{-6}X\wedge X)$, where $a(v)$ is the adjoint of $v$; the adjunction is natural in both variables, being given by
$T(f)=(1\wedge e)(f\wedge1)$ with $e_Y(1\wedge g)=e_X(g^*\wedge1)$~\cite[Part~III, pp.~193--194, and
Proposition~5.4, p.~195]{AdamsBlue}. By
construction $\widehat v$ factors through $J$, so $\tau \widehat v=\widehat v$ by Lemma~\ref{lem:Y1}(b). The map $D(i_0)\circ u$ induces an
isomorphism on $H^0$ and lies in $\{\Sigma^{-6}X,S^0\}\cong\pi_0X=\Z/3$, so it is $\pm\Sigma^{-6}p$, and the adjoint of
$vi_0$ is $\pm(\Sigma^{-6}p\wedge1)\widehat v$. The adjoint of $pv$ is $(u\wedge1)(1\wedge p)\widehat v$. Since $(1\wedge p)\tau=\tau'
(\Sigma^{-6}p\wedge1)$, where $\tau'$ is an interchange of factors, and $\tau \widehat v=\widehat v$, the two adjoints agree up to an
equivalence and a sign. This proves the claim.

The difference $x_H-vi_0$ has zero $BP$-Hurewicz image, so it lies in $F_{BP}^1\pi_{144}X$; by sparseness the
groups $\AN^{144,s}(X)$ vanish for $s=1,2,3$, so $x_H-vi_0\in F_{BP}^4\pi_{144}X$. Let $f_H=\epsilon G(x_H)$. Then $f_H$
has Adams filtration at least $9$, and $f_H-pv=\epsilon G(x_H-vi_0)$ has Adams--Novikov filtration at least $4$. This
proves~(b).

For (c), let $a$ be Toda's class of Lemma~\ref{lem:bp6low}. In $(16,1)_X$ there is only the line spanned by $v_2$, and the
map $q$ of Lemma~\ref{lem:D-k2} detects the $BP$-Hurewicz image of $a$, which is therefore a nonzero
multiple of $v_2$. Let $a_2$ be the multiple of $a$ with $BP$-Hurewicz image $v_2$. Since $v$ acts by $v_2^9$, the
composite $v^ta_2$ has $BP$-Hurewicz image $v_2^{9t+1}$, and the projections $X\to\Sigma^5M$ and $M\to S^1$ are zero in
$BP$-homology. By the geometric boundary theorem~\cite[Theorem~2.3.4, p.~54]{Ravenel}, applied twice, $pv^ta_2$ has
Adams--Novikov filtration at least two and is represented in filtration two by
$\partial\partial_1(v_2^{9t+1})=\beta_{9t+1}$. Composition preserves filtration, as a factorisation of $f_H-pv$ into maps that become trivial after smashing their
targets with $BP$, which the canonical tower provides, gives one of the composite~\cite[Theorem~4.4.1(b), p.~128]{Ravenel}; so
$f_Hv^{t-1}a_2-pv^ta_2=(f_H-pv)v^{t-1}a_2$ has filtration at least $4$, and the two composites have the same representative
in filtration two. That this representative is not a boundary, so that it detects both composites, is shown in
Lemma~\ref{lem:bp6ell}.
\end{proof}

\subsection{The image of the family in \texorpdfstring{$\tmf$}{tmf}}\label{subsec:D-tmf}

\begin{lemma}\label{lem:bp6ell}
The map from the Adams--Novikov spectral sequence of the sphere to the elliptic spectral sequence of $\tmf_{(3)}$
sends $\beta_{9t+1}$ to a nonzero multiple of $\Delta^{6t}\beta$ for every $t\geq0$. In particular the element
$c_t=pv^ta_2$ maps to an element of $\pi_{144t+10}\tmf_{(3)}$ detected by a nonzero multiple of $\Delta^{6t}\beta$ in
filtration two, and $\beta_{9t+1}$ detects $c_t$ and, for $t\geq1$, the composite $f_Hv^{t-1}a_2$.
\end{lemma}

\begin{proof}
We first compute the map $\Phi$ of $E_2$-terms; the comparison of spectral sequences is made precise below. After
completing the square, the elliptic Hopf algebroid has coefficient ring $R=\Z_{(3)}[A,B,C]$, where $y^2=x^3+Ax^2+Bx+C$
is the curve, and cooperations $R[r]$, with right unit $A\mapsto A+3r$, $B\mapsto B+2Ar+3r^2$, $C\mapsto
C+Br+Ar^2+r^3$~\cite[Lemma~4.1 and Section~5, pp.~17--19]{Bauer}. In particular $(3,A)$ is an invariant regular ideal.

Let $z=-x/y$ and $w=-1/y=z^3s$. The equation of the curve gives $s=1+Az^2s+Bz^4s^2+Cz^6s^3$, hence
\[
 s=1+Az^2+(A^2+B)z^4+(A^3+3AB+C)z^6+(A^4+6A^2B+2B^2+4AC)z^8+O(z^{10}).
\]
The invariant differential $dx/(2y)=(1+zs'/(2s))\,dz$ integrates to the logarithm of the formal group~\cite[III.5,
Proposition~5.1, p.~76, and IV.5, Proposition~5.2, pp.~127--128]{SilvermanAEC}; we apply this over the fraction field $K$ of the domain $R$, over
which the curve is nonsingular, as $\Delta$ below is a nonzero polynomial. The power series obtained have coefficients in
$R\otimes\Q\subset K$, and identities between elements of $R$ that hold in $K$ hold in $R$. Moreover the $3$-typical logarithm keeps its coefficients of
$z^{3^i}$~\cite[proof of Theorem~A2.1.18, (A2.1.24), p.~347]{Ravenel}. Thus $\ell_1=A/3$ and
$\ell_2=(A^4+12A^2B+6B^2+12AC)/9$, and Hazewinkel's recursion gives the images
\[
 \Phi(v_1)=A,\qquad\Phi(v_2)=4A^2B+2B^2+4AC
\]
of the generators. Here $\Phi\colon(BP_*,BP_*BP)\to(R,R[r])$ is the map of Hopf algebroids that classifies, on objects, the
$3$-typicalisation of the formal group law of the curve in the coordinate $z$ and, on arrows, the strict isomorphism between
the $3$-typicalisations at the two ends of the translation by $r$, obtained from the change of the coordinate $z$ induced by the
translation, which is $z+O(z^3)$ as $w=z^3s$, by composing it with the canonical strict isomorphisms to the
$3$-typicalisations~\cite[Theorem~A2.1.18, p.~345]{Ravenel}. These constructions are given by universal formulas, so they are
natural in the ring, and they are compatible with composition and identities; as $(BP_*,BP_*BP)$ represents the groupoid of
strict isomorphisms of $3$-typical formal group laws~\cite[Theorem~A2.1.27 and the paragraph before it, p.~348]{Ravenel},
$\Phi$ is a map of Hopf algebroids. Bauer's map, compared with $\Phi$ below, is defined on the $MU$-based Hopf
algebroid. From Bauer's formulas for $\Delta$~\cite[p.~16]{Bauer} one finds
\[
 \Delta=16A^2B^2-64B^3-64A^3C-432C^2+288ABC.
\]
Modulo $(3,A)$ we have $\Phi(v_2)=-B^2$ and $\Delta=-B^3$, so $\Phi(v_2)^9=-\Delta^6$ there. Multiplication by $\Delta$ is a map of
comodules, since $\Delta$ is invariant: it is $16$ times the discriminant of $x^3+Ax^2+Bx+C$, which the right unit, the
translation of $x$ by $r$, does not change. It commutes with the maps of the two short exact sequences of comodules that
define the connecting maps, so by naturality of connecting homomorphisms~\cite[p.~127]{Hatcher} the two
connecting maps commute with multiplication by $\Delta$. The map $\Phi$ of Hopf algebroids carries the two short exact
sequences of $BP_*BP$-comodules that define $\partial$ and $\partial_1$ to the corresponding sequences modulo $3$ and
$(3,A)$, and induces maps of cobar complexes that commute with the maps of these sequences, so $\Phi$ commutes with the
connecting maps~\cite[p.~127]{Hatcher}. Hence $\Phi(\partial\partial_1(v_2^{9t+1}))=(-1)^t\Delta^{6t}\Phi(\beta_1)$.

It remains to see that $\Phi(\beta_1)\neq0$. By a faithfully flat change of rings Bauer passes to the presentation with
$C=0$~\cite[Theorem~2.4 and Section~5, p.~19]{Bauer}, and we map it further to the Hopf algebra $\F_3[r]/(r^3)$ obtained
modulo $(3,A,B)$. This last map need not induce an isomorphism, but a cocycle whose image is not a boundary is not a
boundary. The first
connecting cochain for $\Phi(v_2)$ is $Z=r^3-A^2r$ modulo $3$, and its integral boundary divided by $3$ reduces to
$-[r^2|r]-[r|r^2]$ in that Hopf algebra. This cocycle of internal degree $12$ is nonzero and not a boundary there, since
there are no cochains of length one in that degree, and the elliptic $E_2$-term in stem $10$ and filtration $2$ is the line
spanned by $\beta$. So $\Phi(\beta_1)$ is a nonzero multiple of $\beta$. (Bauer prints the class $\beta$ on p.~19 as
$[r^2|r]-[r|r^2]$, which is not a cocycle; the sum is the class used on his p.~20.)

The map of the statement is defined as follows. Bauer gives a map of Hopf algebroids $H$ from $(MU_*,MU_*MU)$ to the
Weierstrass Hopf algebroid, classifying the formal group law of the universal Weierstrass curve, and a map from the
$MU$-based Adams--Novikov spectral sequence to the elliptic spectral sequence that converges to the Hurewicz map
$h\colon S\to\tmf$~\cite[Section~3, pp.~16--17]{Bauer}. Localised at $3$, $BP$ is a retract of $MU_{(3)}$: there are a
multiplicative map $g\colon MU_{(3)}\to BP$ and a map $i$ with $gi=1$~\cite[Theorem~4.1.12, p.~106]{Ravenel}. The map $i$
preserves units, since $g$ does and $g$ is injective on $\pi_0MU_{(3)}=\Z_{(3)}$~\cite[Theorem~3.1.5(a), p.~61]{Ravenel}.
So $g$ and $i$ induce maps between the fibres of the units, and their smash powers give maps in both directions between
the canonical $MU_{(3)}$- and $BP$-Adams towers of $S$ (Section~\ref{subsec:D-conventions}, with $E=MU_{(3)}$), over the
identity of $S$. Hence every element of $\pi_*S_{(3)}$ has the same $MU_{(3)}$- and $BP$-Adams--Novikov filtration, and
$g$ carries its $MU_{(3)}$-detector to its $BP$-detector. On
objects, $H$ composed with the equivalence of~\cite[Lemma~4.1, p.~17]{Bauer} and $\Phi g$ classify the formal group law
of the curve, in Bauer's coordinate, and the $3$-typicalisation of that law in the coordinate $z$ above; for $\Phi g$
this holds because $g$ carries the universal formal group law to the universal $3$-typical one~\cite[Theorem~4.1.12(c),
p.~106, and Theorem~A2.1.25, p.~347]{Ravenel}. On arrows, a map of Hopf algebroids from $(MU_*,MU_*MU)_{(3)}$ to
$(R,R[r])$ sends the universal arrow to a strict isomorphism over $R[r]$ between the formal group laws classified at
its source and at its target, as $MU_*MU$ represents strict isomorphisms~\cite[Theorem~4.1.11, p.~106, and
Proposition~A2.1.15, p.~344]{Ravenel}. The two coordinates differ by a power series over $R$ whose leading coefficient
is a unit $u\in\Z_{(3)}^\times$, and the $3$-typicalisation is strictly isomorphic to the law it comes
from~\cite[Theorem~A2.1.18, p.~345]{Ravenel}. Let $\sigma$ be the automorphism of the graded Hopf algebroid $(R,R[r])$
that multiplies elements of degree $2k$ by $u^{-k}$; it multiplies classes in $\Ext^{s,t}$ by $u^{-t/2}$, and if $\phi$
classifies a law $F$, then $\sigma\phi$ classifies $uF(u^{-1}x,u^{-1}y)$. The coordinate change, precomposed with
multiplication by $u^{-1}$ and followed by the typicalisation, is then a strict isomorphism over $R$ from the law
classified by $\sigma H$ to that classified by $\Phi g$. It is a natural equivalence between $\sigma H$ and $\Phi g$ in the
sense of~\cite[Definition~6.1.4, p.~189]{Ravenel}. By naturality in the ring it suffices to check the square there for
the universal arrow, over $R[r]$, and both composites around that square are strict isomorphisms over $R[r]$ between the
same two formal group laws. Over $R[r]$, which is torsion-free, there is at most one such isomorphism. Indeed, over
$R[r]\otimes\Q$ every formal group law $F$ has a logarithm $\log_F$, a strict isomorphism to the additive
law~\cite[Definition~A2.1.5 and Theorem~A2.1.6, p.~341]{Ravenel}; if $h$ is a strict isomorphism from $F$ to $G$, then
$k=\log_Gh\log_F^{-1}$ satisfies $k(x+y)=k(x)+k(y)$ and $k(x)\equiv x$ modulo $x^2$, and comparing the coefficients of
$x^{n-1}y$ shows that $n$ times the coefficient of $x^n$ in $k$ vanishes for $n>1$, so $k(x)=x$ and
$h=\log_G^{-1}\log_F$; and $R[r]$ embeds in $R[r]\otimes\Q$. Hence $\sigma H$ and $\Phi g$ induce the same map of $\Ext$
groups~\cite[proof of Lemma~6.1.5, p.~189]{Ravenel}. Hence an element of $\pi_*S_{(3)}$ of $BP$-filtration at least $s$ maps under $h$ to an element of
elliptic filtration at least $s$, whose class in filtration $s$ is represented by a unit multiple of $\Phi(x)$ if $x$ is the image under $g$
of a representative of its $MU_{(3)}$-detector. In filtration two the $BP$-detector itself is such an $x$, since by
sparseness (Section~\ref{subsec:D-conventions}) no differential enters filtration two.

Finally, by Proposition~\ref{prop:bp6repair}(c) the element $c_t$ has Adams--Novikov filtration at least two, with
representative $\beta_{9t+1}$ in filtration two, for $t\geq1$, and $c_0=pa_2$ is a unit multiple of $\beta_1$. By
this comparison, the image of $c_t$ in $\pi_*\tmf_{(3)}$ has elliptic filtration at least two, with representative
a unit multiple of $(-1)^t\Delta^{6t}\Phi(\beta_1)$, hence a nonzero multiple of $\Delta^{6t}\beta$, and this class survives to $E_\infty$ by
Bauer's computation~\cite[Section~6, pp.~21--22, and Figures~1--2]{Bauer}. (There the differentials are derived from
$d_5(\Delta)=\beta^2\alpha$ and from a $d_9$ forced by the extension $b\alpha_1=\beta_1^3$, and the $E_\infty$-term is
stated to have the free polynomial generator $\Delta^3$ in degree $72$ and displayed up to dimension $76$; we use these
statements, which give the survival of $\Delta^{6t}\beta=(\Delta^3)^{2t}\beta$.) Hence the image of $c_t$ is nonzero and
detected by it, $\beta_{9t+1}$ is not a boundary, and $\beta_{9t+1}$ detects $c_t$; by
Proposition~\ref{prop:bp6repair}(c) it also detects $f_Hv^{t-1}a_2$.
\end{proof}

\subsection{Composition products and signs}\label{subsec:D-signs}
For spectra $W$ and $Y$ that are bounded below and of finite type, let $E_r(W,Y)$ be the Adams spectral sequence of
$\{W,Y\}_*$ constructed by Moss~\cite[Theorem~1.4, p.~182]{Moss}, with the isomorphism $\theta\colon
E_2^{s,t}(W,Y)\cong\Ext_A^{s,t}(H^*Y,H^*W)$ of~\cite[pp.~183--184]{Moss}. Thus $E_r(Y)=E_r(S,Y)$ is the Adams spectral
sequence of $Y$, built from an Adams resolution of $Y$, and $\mathcal E_r=E_r(X,X)$. For a class $a$ we write $|a|$ for its stem and $t_a$ for its internal degree. Yoneda products are
formed with lifts of cocycles to chain maps whose squares commute strictly, and are written in the order of
composition of maps.

We identify these $\Ext$ groups with $\Ext$ groups of comodules as follows. Moss's projective resolution of $H^*Y$ consists
of the modules $C_n=H^*(K_n)$ regraded by $n$ (op.\ cit., p.~183); the maps between them that represent classes and lifts
are induced by maps of spectra (op.\ cit., pp.~184 and~187), and a map of stem $p$ commutes with $a\in A$ up to
$(-1)^{p|a|}$ (op.\ cit., p.~180). We write $C_n$ as the suspension $\Sigma^nH^*(K_n)$, on which
$a\in A$ acts by $a\,\sigma^nx=(-1)^{n|a|}\sigma^n(ax)$; a map of stem $p$ from $C_{n+s}$ to $C_n$ then has internal degree
$t=p+s$ and satisfies $f(ax)=(-1)^{t|a|}af(x)$, and composites are unchanged. For such a map $f\colon P\to Q$ of internal
degree $t$ between $A$-modules of finite type, let $f^\#\colon Q^\#\to P^\#$ be its graded transpose,
$\langle b,f^\#(v)\rangle=(-1)^{t|b|}\langle f(b),v\rangle$. Here $V^\#$ is the degreewise dual, tensor products are paired by
$\langle a\otimes b,r\otimes v\rangle=(-1)^{|b||r|}\langle a,r\rangle\langle b,v\rangle$, $A$ is paired with $A_*$ by
$\langle ab,x\rangle=\langle a\otimes b,\Delta x\rangle$, and $V^\#$ is an $A_*$-comodule by $\langle
a\otimes x,\psi(v)\rangle=\langle ax,v\rangle$. Then $A^\#$ is $A_*$ with the coaction $\Delta$, and $H_*X=(H^*X)^\#$ is the
comodule $N\subset A_*$ of Section~\ref{subsec:adams-notation}, the dual of the quotient $H^*X$ of $A$. Evaluating both sides
on elements shows that $f^\#$ is a map of comodules of internal degree $t$, that $(f\otimes1_V)^\#=f^\#\otimes1_{V^\#}$, and
that $(f'f)^\#=(-1)^{tt'}f^\#f'^\#$ if $f'$ has internal degree $t'$. We therefore use the normalised transpose
$Df=(-1)^{t(t-1)/2}f^\#$. As $\binom{t+t'}2\equiv\binom t2+\binom{t'}2+tt'$ modulo $2$, it satisfies $D(f'f)=Df\circ Df'$ and
$D(f\otimes1_V)=Df\otimes1_{V^\#}$, and $Df=f^\#$ for maps of degree $0$, such as the differentials. Applied termwise, $D$
carries a projective resolution of $H^*Y$ of finite type to an injective resolution of $H_*Y$, since the dual of a free
module $A\otimes V$ of finite type is the extended comodule $A_*\otimes V^\#$, which is injective~\cite[Lemma~A1.2.2, p.~310]{Ravenel}; it
carries cocycles to cocycles and lifts whose squares commute strictly to lifts of the same kind. Composed with $\theta$, it
gives isomorphisms $E_2^{s,t}(W,Y)\cong\Ext_{A_*}^{s,t}(H_*W,H_*Y)$. They carry the Yoneda product of $a$ and $a'$, the
composite of a lift of the cocycle of $a$ followed by the cocycle of $a'$, to the Yoneda product of comodules in the order of
composition, and $f\otimes1$ to $Df\otimes1$. These are the identifications of $E_2$-terms with $\Ext$ groups of comodules
that we use. With the unnormalised transpose $f^\#$ the two Yoneda products would differ by $(-1)^{tt'}$, which is $-1$
already for the square of $v_2$, where $t=t'=17$.

\begin{lemma}\label{lem:D-signs}
Let $W$, $W'$, $W''$ and $Z$ be spectra that are bounded below and of finite type.
\begin{enumerate}
\item[(a)] Composition of maps induces associative pairings $E_r(W',W)\otimes E_r(W'',W')\to E_r(W'',W)$,
$a\otimes a'\mapsto a\circ a'$, with $d_r(a\circ a')=d_r(a)\circ a'+(-1)^{|a|}a\circ d_r(a')$; on $E_2$, $a\circ a'$ is
$(-1)^{|a|t_{a'}}$ times the Yoneda product of $a$ and $a'$.
\item[(b)] Smashing with $Z$ induces maps of spectral sequences $E_r(W',W)\to E_r(W'\wedge Z,W\wedge Z)$, compatible
with the pairings of (a), given on $E_2$ by $\alpha\mapsto\alpha\otimes1$.
\item[(c)] If $H_*Y$ is a comodule algebra, the product of $x,y\in E_2(Y)$ defined as the image under the multiplication
of $H_*Y$ of the Yoneda product of $x\otimes1\in E_2(Y,Y\wedge Y)$ and $y$ is $(-1)^{g(x,y)}$ times the cup product
of~\cite[Definition~A1.2.13, p.~313]{Ravenel}, formed with the differential $d\otimes1+(-1)^i1\otimes d$ on $I^i\otimes J^j$
for the tensor product of injective resolutions, under the identification of $E_2(Y)$ with $\Ext_{A_*}(\F_3,H_*Y)$, where
$g(x,y)=ss'$ for $x$ and $y$ of bidegrees $(s,t)$ and $(s',t')$. The same holds, with the same $g$ and with the evaluation in
place of the multiplication, for the Yoneda action of $\mathcal E_2$ on $E_2(X)$, which is also the cup product of
$\mathcal E_2$ with $E_2(X)$; and it holds for the action of $\alpha\in E_2(S)$ on $x\in E_2(W)$ by composition with
$\alpha\wedge1_W$, for any such $W$, with $g(\alpha,x)=ss'+|\alpha|t'$ for $\alpha$ and $x$ of bidegrees $(s,t)$ and
$(s',t')$, where the extra term is the sign of (a). The external cup product on $\Ext_{A_*}(\F_3,-)$ is induced by the following pairing of the cobar complexes $C(\F_3,-)$, the \emph{Koszul cup product}, so the preceding products and actions are induced by it with the signs just specified: the shuffle formula~\cite[(A1.2.15),
p.~314]{Ravenel} with its sign $\tau$ replaced by, in the notation there,
\[
 \sigma=\deg m_2\deg n_1+\sum_{i=0}^{s}\deg m_2^{(i)}\sum_{j=i+1}^{s}\deg\gamma_j
 +\sum_{i=1}^{t+1}\deg n_1^{(i)}\sum_{j=1}^{i-1}\deg\gamma_{j+s}.
\]
(With the printed sign $\tau$ the formula is a chain map when the coactions of the coefficient comodules $M_2$ and
$N_1$ have components of even degree only, but not in general, for instance for $M_2=\F_3$ and $N_1=A_*$, with $x=\tau_0$ and $y=[\tau_1]$.)
\end{enumerate}
\end{lemma}

\begin{proof}
(a) This is~\cite[Theorem~2.1(i),(ii), p.~185]{Moss}, except for the form of the sign on $E_2$. Moss forms the Yoneda
product of $a$ and $a'$ by lifting a cocycle representing $a$, of bidegree $(s,t)$, to maps $f_n$ whose squares commute up
to $(-1)^{t-s}$ (op.\ cit., p.~185), and shows that $a\circ a'$ is $(-1)^{|a||a'|}$ times that product. Replacing $f_n$ by
$(-1)^{n(t-s)}f_n$ makes the squares commute strictly and multiplies the product by $(-1)^{s'|a|}$, where $s'$ is the
filtration of $a'$; as $|a||a'|+s'|a|=|a|t_{a'}$, this gives the stated sign. Under the identification before the lemma
the same holds for the Yoneda product of comodules, as $D(f'f)=Df\circ Df'$.

(b) The spectral sequence and $\theta$ do not depend on the Adams system used~\cite[proof of Theorem~1.4,
p.~183]{Moss}, and we use the canonical resolution $W_n=\overline H^{\wedge n}\wedge W$ of
Section~\ref{subsec:D-conventions}, with $H=H\F_3$ and cofibres $K_n=H\wedge W_n$. It is an Adams system of $W$ in the
sense of~\cite[Definition~1.2, p.~181]{Moss}. Indeed, the maps $W_{n+1}\to W_n$ are zero on mod~$3$ cohomology (proof of
Lemma~\ref{lem:D-mu}). The spectrum $\overline H$ is connective and its homology is of finite type, by the cofibre
sequence $\overline H\to S\to H$, so $W_n$ is bounded below and of finite type, and $K_n$ is a wedge of suspensions of
$H$, with finitely many in each degree and bounded below~\cite[Chapter~6, Proposition~6, p.~89]{Margolis}. Such a wedge
is $H$-injective in the sense of~\cite[Definition~1.1, p.~180]{Moss}: its cohomology is a free $A$-module, and maps into
it from any spectrum correspond to $A$-module maps of cohomology, as in the proof of Lemma~\ref{lem:stabcomp}. As $Z$ is
bounded below and of finite type, $(W_n\wedge Z)$ is the canonical resolution of $W\wedge Z$, hence an Adams system of
$W\wedge Z$, and by the K\"unneth theorem $H^*(K_n\wedge Z)\cong H^*K_n\otimes H^*Z$. Smashing with $Z$ maps the exact couple of the groups $\{W',W_n\}_*$ to that of the groups
$\{W'\wedge Z,W_n\wedge Z\}_*$; on $E_2$ it is $f\mapsto f\otimes1$ under $\theta$. It is compatible with the pairings of
(a): on $E_2$ the lifts of a cocycle $f\otimes1$ can be taken to be $f_n\otimes1$, with the same signs, and the pairing on
$E_r$ is induced by that on $E_2$~\cite[Theorem~2.1(iii), p.~185, and Lemma~2.2, p.~186]{Moss}. Under the identification
before the lemma the map on $E_2$ is $\alpha\mapsto\alpha\otimes1$ for comodules as well, as $D(f\otimes1)=Df\otimes1$.

(c) Let $P\to H^*Y$ be a projective resolution. Then $P\otimes P$, with the diagonal action and the differential
$d\otimes1+(-1)^i1\otimes d$ on $P_i\otimes P_j$, is a projective resolution of $H^*Y\otimes H^*Y$. Indeed, its homology is
$H^*Y\otimes H^*Y$ in degree $0$ by the K\"unneth formula over the field $\F_3$~\cite[Theorem~3B.5, p.~274]{Hatcher}. As $A$
is a connected Hopf algebra~\cite[Theorem~1, p.~155]{MilnorSteenrod}, $A\otimes V$ with the diagonal action is a free
$A$-module for every $A$-module $V$~\cite[Chapter~12, Proposition~4, p.~187]{Margolis}: the shearing map $a\otimes
v\mapsto\sum a'\otimes a''v$, where $\Delta a=\sum a'\otimes a''$, is an $A$-linear bijection from $A\otimes V$ with the
action on the left factor. So $P_i\otimes P_j$ is projective, as $P_i$ is a direct summand of a free module. Let $x$ and $y$ be
represented by cocycles $f\colon P_s\to\F_3$ and $f'\colon P_{s'}\to\F_3$ of internal degrees $t$ and $t'$. Then $x\otimes1$
is represented by $f\otimes\varepsilon$ on $P_s\otimes P_0$, where $\varepsilon\colon P_0\to H^*Y$ is the augmentation, and the
maps $f_n\colon(P\otimes P)_{s+n}\to P_n$ equal to $(-1)^{ns}f\otimes1$ on $P_s\otimes P_n$ and to zero on the other summands
are lifts whose squares commute strictly, because $f$ vanishes on boundaries. Hence the Yoneda product of $x\otimes1$ and
$y$ is represented by $f'f_{s'}$, which is the functional $p\otimes q\mapsto(-1)^{ss'}f(p)f'(q)$ on $P_s\otimes P_{s'}$; that
is, by $(-1)^{ss'}$ times the external product formed with the resolution $P\otimes P$, which we define as the functional
$p\otimes q\mapsto f(p)f'(q)$. (The tensor product $f\otimes f'$ of graded maps, with the Koszul sign for the internal
degrees, is $(-1)^{tt'}$ times this functional, since $f(p)\neq0$ only if $p$ has degree $t$.) The identification before the
lemma carries $P\otimes P$ to the tensor product of the dual injective resolutions of $H_*Y$, with the differential
$d\otimes1+(-1)^i1\otimes d$, as the differentials have degree $0$. It carries the functional $p\otimes q\mapsto f(p)f'(q)$
to $Df\otimes Df'$, that is, to $u\otimes v$ for the cocycles $1\mapsto u$ and $1\mapsto v$ representing $x$ and $y$: for the
pairing of tensor products the transpose of this functional is $(-1)^{tt'}f^\#\otimes f'^\#$, and
$\binom{t+t'}2-\binom t2-\binom{t'}2=tt'$. This is the external product of~\cite[Definition~A1.2.13, p.~313]{Ravenel}, formed
with this differential. The other usual choice, $d\otimes1+(-1)^{i+e}1\otimes d$ with $e$ the internal degree of the first
factor, is not a map of comodules in general: for $I^0=A_*$ and the contractible complex $J^0=J^1=A_*$ with identity
differential, it multiplies $\tau_0\otimes1$ by $-1$ and $1\otimes1$ by $1$, and the terms $\tau_0\otimes(1\otimes1)$ of the
two coactions then have opposite signs. Composing with the multiplication of $H_*Y$ gives the claim, with
$g(x,y)=ss'$. This computation uses only that $x\otimes1$ is formed with the tensor product of resolutions of the two modules, and
not the multiplication. The action of $\sigma\in\mathcal E_2$ on $x\in E_2(X)$, which is also its cup product with $x$, is
$\kappa_*((\sigma'\otimes1)\cdot x)$ for the class $\sigma'$ adjoint to $\sigma$, by rule (iii) before
Lemma~\ref{lem:D-central}, and the action of $\alpha\in E_2(S)$ on $E_2(W)$ is, up to the sign $(-1)^{|\alpha|t'}$ of (a), the Yoneda product
of $\alpha\otimes1$ and $x$, by (b); so the same computation applies, with $P\otimes P$ replaced by the tensor product of
resolutions of the two modules, and with the evaluation map, respectively the identification $\F_3\otimes H^*W=H^*W$, in
place of the multiplication. As $g$ is bilinear, the associativity and graded commutativity of the cup
product~\cite[Corollary~A1.2.14, p.~314]{Ravenel} carry over to the product of (c), with a commutation sign that is again
a symmetric bilinear function of the bidegrees.

Finally, the Koszul cup product. Expanding both sides with the coassociativity of the coactions shows that
$d(u\smile v)=du\smile v+(-1)^su\smile dv$ for $u$ of cobar degree $s$; as for the Alexander--Whitney map, moving a
coaction factor of degree $e$ past cobar entries of total degree $f$ costs $(-1)^{ef}$, and these are the terms of
$\sigma$. We use it only for the cobar complexes $C(\F_3,-)$ computing $\Ext_{A_*}(\F_3,-)$, that is, with trivial comodules
$M_1=M_2=\F_3$. The Koszul cup product is natural in the coefficient comodules. The cobar complex is an exact functor of the
coefficients, so for connecting homomorphisms $\delta$ of short exact sequences of coefficients the Leibniz rule gives
$(\delta x)\smile y=\delta(x\smile y)$ and $x\smile\delta y=(-1)^s\delta(x\smile y)$ for $x$ of bidegree $(s,t)$, by
naturality of connecting homomorphisms~\cite[p.~127]{Hatcher}. The external cup product
of~\cite[Definition~A1.2.13, p.~313]{Ravenel}, in the form fixed above, is formed with the tensor product of cobar
resolutions, a functorial resolution of the tensor product of the coefficients by relatively injective comodules, with the
differential $d\otimes1+(-1)^i1\otimes d$ and the representative $u\otimes v$; the same computation gives the same two rules
for it, with the same signs. Every comodule $N$ embeds, split over $\F_3$, in the extended comodule $A_*\otimes N$, whose
$\Ext$ vanishes in positive degrees~\cite[Lemma~A1.2.8(b), p.~311]{Ravenel}, so every class of positive cobar degree is the
image of a connecting homomorphism. We show by induction on $s+s'$ that the two products induce the same pairing
$\Ext^s(\F_3,N_1)\otimes\Ext^{s'}(\F_3,N_2)\to\Ext^{s+s'}(\F_3,N_1\otimes N_2)$ for all comodules $N_1$ and $N_2$. If
$s=s'=0$, both are the tensor product of primitives of the coefficients, with no sign, as the source comodules are
trivial. If $s>0$, write $x=\delta x'$ for the sequence $0\to N_1\to A_*\otimes N_1\to N_1'\to0$; tensored with $N_2$ it
stays exact and split over $\F_3$, and both products satisfy $(\delta x')\smile y=\delta(x'\smile y)$, so they agree on
$x\smile y$, as they agree on $x'\smile y$. If $s=0<s'$, shift $y$ in the same way and use $x\smile\delta y'=\delta(x\smile
y')$, the rule above with $s=0$. So the two products induce the same pairing on $\Ext_{A_*}(\F_3,-)$; no comparison of
the cochain maps themselves is needed.
\end{proof}

\bibliographystyle{amsplain}
\bibliography{references}

\providecommand{\bysame}{\leavevmode\hbox to3em{\hrulefill}\thinspace}
\providecommand{\MR}{\relax\ifhmode\unskip\space\fi MR }
\providecommand{\MRhref}[2]{%
  \href{http://www.ams.org/mathscinet-getitem?mr=#1}{#2}
}
\providecommand{\href}[2]{#2}
\begin{thebibliography}{100}

\bibitem{AdamsBlue}
J.~F. Adams, \emph{Stable homotopy and generalised homology}, Chicago Lectures
  in Mathematics, University of Chicago Press, Chicago, 1974.

\bibitem{AroneDwyer01}
G.~Z. Arone and W.~G. Dwyer, \emph{Partition complexes, {T}its buildings and
  symmetric products}, Proc. London Math. Soc. (3) \textbf{82} (2001),
  229--256.

\bibitem{AM}
Greg Arone and Mark Mahowald, \emph{The {Goodwillie} tower of the identity
  functor and the unstable periodic homotopy of spheres}, Invent. Math.
  \textbf{135} (1999), 743--788.

\bibitem{Barcus}
W.~D. Barcus, \emph{On a theorem of {Massey} and {Peterson}}, Quart. J. Math.
  Oxford Ser. (2) \textbf{19} (1968), 33--41.

\bibitem{Bauer}
Tilman Bauer, \emph{Computation of the homotopy of the spectrum tmf}, Groups,
  homotopy and configuration spaces ({Tokyo} 2005), Geom. Topol. Monogr.,
  vol.~13, Geom. Topol. Publ., Coventry, 2008, pp.~11--40.

\bibitem{BauerQuigley}
Tilman Bauer and J.~D. Quigley, \emph{Infinite families of very exotic spheres
  with free {$S^1$}- and {$S^3$}-actions}, 2026, arXiv:2603.23241v2.

\bibitem{BP}
Mark Behrens and Satya Pemmaraju, \emph{On the existence of the self map
  {$v_2^9$} on the {Smith}--{Toda} complex {$V(1)$} at the prime $3$}, Homotopy
  theory: relations with algebraic geometry, group cohomology, and algebraic
  {$K$}-theory (Paul Goerss and Stewart Priddy, eds.), Contemp. Math., vol.
  346, Amer. Math. Soc., Providence, RI, 2004, Theorem numbers and pages cited
  refer to the version arXiv:math/0303223v1, pp.~9--49.

\bibitem{BS}
Eva Belmont and Katsumi Shimomura, \emph{Beta families arising from a {$v_2^9$}
  self-map on {$S/(3,v_1^8)$}}, Algebr. Geom. Topol. \textbf{23} (2023),
  4349--4378.

\bibitem{BWcode}
Eva Belmont and Guozhen Wang, \emph{{MinimalResolution} (code for computing
  algebraic {N}ovikov spectral sequence, $p=3$ version)}, 2026, source code,
  \url{https://github.com/ebelmont/MinimalResolution}, commit 1bef302, with
  contributions by Maite Carli.

\bibitem{BM}
Renato~G. Bettiol and Ricardo A.~E. Mendes, \emph{Strongly positive curvature},
  Ann. Global Anal. Geom. \textbf{53} (2018), no.~3, 287--309.

\bibitem{Bott}
Raoul Bott, \emph{The stable homotopy of the classical groups}, Ann. of Math.
  (2) \textbf{70} (1959), 313--337.

\bibitem{BotvinnikQuigley}
Boris Botvinnik and J.~D. Quigley, \emph{Symmetries of exotic spheres via
  complex and quaternionic {Mahowald} invariants}, 2025, arXiv:2309.04275v2.

\bibitem{Bousfield79}
A.~K. Bousfield, \emph{The localization of spectra with respect to homology},
  Topology \textbf{18} (1979), 257--281.

\bibitem{BCKQRS}
A.~K. Bousfield, E.~B. Curtis, D.~M. Kan, D.~G. Quillen, D.~L. Rector, and
  J.~W. Schlesinger, \emph{The mod-$p$ lower central series and the {Adams}
  spectral sequence}, Topology \textbf{5} (1966), 331--342.

\bibitem{BousfieldFriedlander}
A.~K. Bousfield and E.~M. Friedlander, \emph{Homotopy theory of
  {$\Gamma$}-spaces, spectra, and bisimplicial sets}, Geometric applications of
  homotopy theory ({P}roc. {C}onf., {E}vanston, {I}ll., 1977), {II}, Lecture
  Notes in Math., vol. 658, Springer, Berlin, 1978, pp.~80--130.

\bibitem{Bredon67}
Glen~E. Bredon, \emph{A {$\Pi_*$}-module structure for {$\Theta_*$} and
  applications to transformation groups}, Ann. of Math. (2) \textbf{86} (1967),
  no.~3, 434--448.

\bibitem{Bredon}
\bysame, \emph{Introduction to compact transformation groups}, Pure and Applied
  Mathematics, vol.~46, Academic Press, New York, 1972.

\bibitem{BredonTG}
\bysame, \emph{Topology and geometry}, Graduate Texts in Mathematics, vol. 139,
  Springer-Verlag, New York, 1993.

\bibitem{BrendleSchoen}
Simon Brendle and Richard Schoen, \emph{Manifolds with {$1/4$}-pinched
  curvature are space forms}, J. Amer. Math. Soc. \textbf{22} (2009), no.~1,
  287--307.

\bibitem{BurgheleaLashof}
Dan Burghelea and Richard Lashof, \emph{The homotopy type of the space of
  diffeomorphisms. {I}}, Trans. Amer. Math. Soc. \textbf{196} (1974), 1--36.

\bibitem{CE}
H.~Cartan and S.~Eilenberg, \emph{Homological algebra}, Princeton University
  Press, Princeton, NJ, 1956.

\bibitem{sseq}
Hood Chatham, Dexter Chua, and Joey Beauvais-Feisthauer, \emph{The {S}pectral
  {S}equences {P}roject (\texttt{sseq})}, 2026, source code,
  \url{https://github.com/SpectralSequences/sseq}, commit b28ec47.

\bibitem{CDN}
Zhiqi Chen, Shaoqiang Deng, and Junna Ni, \emph{Positive sectional curvature on
  all smooth homotopy {$13$}-spheres}, 2026, arXiv:2611.10535v1.

\bibitem{CDNZ}
Zhiqi Chen, Shaoqiang Deng, Junna Ni, and Hui Zhang, \emph{Positive sectional
  curvature on homotopy nine-spheres}, 2026, arXiv:2610.03298v2.

\bibitem{CDZ}
Zhiqi Chen, Shaoqiang Deng, and Hui Zhang, \emph{Positive sectional curvature
  on a family of exotic fifteen-spheres}, 2026, arXiv:2610.03310v2.

\bibitem{Cohen}
Frederick~R. Cohen, \emph{The homology of {$C_{n+1}$}-spaces, {$n\ge0$}}, The
  homology of iterated loop spaces, Lecture Notes in Math., vol. 533, Springer,
  1976, pp.~207--351.

\bibitem{CrowleySchick}
Diarmuid Crowley and Thomas Schick, \emph{The {Gromoll} filtration,
  {KO}-characteristic classes and metrics of positive scalar curvature}, Geom.
  Topol. \textbf{17} (2013), 1773--1789, arXiv:1204.6474v4.

\bibitem{DHZ}
Shaoqiang Deng, Zhiguang Hu, and Hui Zhang, \emph{Positive sectional curvature
  and non-isometric circle actions on a family of eleven-spheres}, 2026,
  arXiv:2609.32680v3.

\bibitem{DPR}
Carlos Dur{\'a}n, Thomas P{\"u}ttmann, and A.~Rigas, \emph{An infinite family
  of {G}romoll--{M}eyer spheres}, Arch. Math. (Basel) \textbf{95} (2010),
  no.~3, 269--282.

\bibitem{DR}
Carlos~E. Dur{\'a}n and Alcibiades Rigas, \emph{Equivariant homotopy and
  deformations of diffeomorphisms}, Differential Geom. Appl. \textbf{27}
  (2009), no.~2, 206--211.

\bibitem{Lashof}
R.~Lashof (ed.), \emph{Problems in differential and algebraic topology.
  {S}eattle {C}onference, 1963}, Ann. of Math. (2) \textbf{81} (1965),
  565--591.

\bibitem{EKMM}
A.~D. Elmendorf, I.~Kriz, M.~A. Mandell, and J.~P. May, \emph{Rings, modules,
  and algebras in stable homotopy theory}, Mathematical Surveys and Monographs,
  vol.~47, American Mathematical Society, Providence, RI, 1997.

\bibitem{GGINF}
Fernando Galaz-Garc{\'i}a, \emph{Positive sectional curvature on exotic spheres
  in infinitely many dimensions}, 2026, arXiv:2610.31528v1.

\bibitem{GG810}
\bysame, \emph{Positive sectional curvature on the exotic {$8$}-sphere and
  order-three homotopy {$10$}-spheres}, 2026, arXiv:2609.38126v2.

\bibitem{code}
\bysame, \emph{Programs, outputs and certificates for ``{E}xotic spheres with
  positive sectional curvature in infinitely many even dimensions''}, Zenodo,
  2026, Version 1.0.0, doi:10.5281/zenodo.25026664.

\bibitem{GKS}
S.~Goette, M.~Kerin, and K.~Shankar, \emph{Highly connected {$7$}-manifolds and
  non-negative sectional curvature}, Ann. of Math. (2) \textbf{191} (2020),
  no.~3, 829--892.

\bibitem{GoodwillieII}
Thomas~G. Goodwillie, \emph{Calculus {II}: analytic functors}, K-Theory
  \textbf{5} (1992), 295--332.

\bibitem{GoodwillieIII}
\bysame, \emph{Calculus {III}: {Taylor} series}, Geom. Topol. \textbf{7}
  (2003), 645--711.

\bibitem{Gromoll}
Detlef Gromoll, \emph{Differenzierbare {Strukturen} und {Metriken} positiver
  {Kr{\"u}mmung} auf {Sph{\"a}ren}}, Math. Ann. \textbf{164} (1966), 353--371.

\bibitem{GM}
Detlef Gromoll and Wolfgang Meyer, \emph{An exotic sphere with nonnegative
  sectional curvature}, Ann. of Math. (2) \textbf{100} (1974), 401--406.

\bibitem{GroveZiller}
K.~Grove and W.~Ziller, \emph{Curvature and symmetry of {Milnor} spheres}, Ann.
  of Math. (2) \textbf{152} (2000), no.~1, 331--367.

\bibitem{GroveSurvey}
Karsten Grove, \emph{Developments around positive sectional curvature}, Surveys
  in Differential Geometry, vol.~13, International Press, 2009,
  arXiv:0902.4419, pp.~117--133.

\bibitem{GFL}
Shengtao Guo, Ethan~X. Fang, and Junwei Lu, \emph{A two-stage construction of
  positive curvature on the {Gromoll--Meyer} sphere}, 2026, arXiv:2609.12882v1.

\bibitem{HarperMem}
J.~R. Harper, \emph{{$H$}-spaces with torsion}, vol.~22, Mem. Amer. Math. Soc.,
  no. 223, Amer. Math. Soc., Providence, RI, 1979.

\bibitem{HM}
J.~R. Harper and H.~R. Miller, \emph{Looping {Massey}--{Peterson} towers},
  Advances in homotopy theory ({Cortona}, 1988), London Math. Soc. Lecture Note
  Ser., vol. 139, Cambridge Univ. Press, Cambridge, 1989, pp.~69--86.

\bibitem{HarperSCO}
John~R. Harper, \emph{Secondary cohomology operations}, Graduate Studies in
  Mathematics, vol.~49, Amer. Math. Soc., Providence, RI, 2002.

\bibitem{Hatcher}
Allen Hatcher, \emph{Algebraic topology}, Cambridge University Press,
  Cambridge, 2002.

\bibitem{HLY}
Y.-H. He, Z.~Liu, and S.-T. Yau, \emph{Positive sectional curvature on all
  smooth {$7$}-spheres}, 2026, arXiv:2609.29426v1.

\bibitem{HLY9}
Yang-Hui He, Ziran Liu, and Shing-Tung Yau, \emph{Hitchin's
  {$\alpha$}-invariant and positive sectional curvature on homotopy
  {$9$}-spheres}, 2026, arXiv:2610.33474v1.

\bibitem{Hitchin}
Nigel Hitchin, \emph{Harmonic spinors}, Adv. Math. \textbf{14} (1974), 1--55.

\bibitem{IWX}
Daniel~C. Isaksen, Guozhen Wang, and Zhouli Xu, \emph{Stable homotopy groups of
  spheres: from dimension {$0$} to {$90$}}, Publ. Math. Inst. Hautes \'Etudes
  Sci. \textbf{137} (2023), 107--243.

\bibitem{JW}
Alain Jeanneret and Samuel W{\"u}thrich, \emph{On the cohomology of certain
  quotients of the spectrum {BP}}, Glasgow Math. J. \textbf{54} (2012), 61--66.

\bibitem{KM}
Michel~A. Kervaire and John~W. Milnor, \emph{Groups of homotopy spheres: {I}},
  Ann. of Math. (2) \textbf{77} (1963), 504--537.

\bibitem{KhokhliukMaksymenko}
Oleksandra Khokhliuk and Sergiy Maksymenko, \emph{Smooth approximations and
  their applications to homotopy types}, 2020, arXiv:2008.11991v3.

\bibitem{Kochman}
Stanley~O. Kochman, \emph{Bordism, stable homotopy and {A}dams spectral
  sequences}, Fields Institute Monographs, vol.~7, American Mathematical
  Society, Providence, RI, 1996.

\bibitem{Kosinski}
Antoni~A. Kosinski, \emph{Differential manifolds}, Pure and Applied
  Mathematics, vol. 138, Academic Press, Boston, 1993.

\bibitem{Kuhn07}
Nicholas~J. Kuhn, \emph{Goodwillie towers and chromatic homotopy: an overview},
  Proceedings of the {Nishida} {Fest} ({Kinosaki} 2003), Geom. Topol. Monogr.,
  vol.~10, Geom. Topol. Publ., Coventry, 2007, pp.~245--279.

\bibitem{LLY}
Kefeng Liu, Ziran Liu, and Shing-Tung Yau, \emph{Strongly positively curved
  homotopy spheres from quaternionic gluing}, 2026, arXiv:2612.01142v1.

\bibitem{LiuleviciusZeroes}
Arunas Liulevicius, \emph{Zeroes of the cohomology of the {Steenrod} algebra},
  Proc. Amer. Math. Soc. \textbf{14} (1963), 972--976.

\bibitem{Lueck}
Wolfgang L{\"u}ck, \emph{A basic introduction to surgery theory}, Topology of
  high-dimensional manifolds, No. 1, 2 (Trieste, 2001), ICTP Lect. Notes,
  vol.~9, Abdus Salam Int. Cent. Theoret. Phys., Trieste, 2002, Pages cited
  refer to the version of 27 October 2004 on the author's homepage, pp.~1--224.

\bibitem{MadsenMilgram}
Ib~Madsen and R.~James Milgram, \emph{The classifying spaces for surgery and
  cobordism of manifolds}, Annals of Mathematics Studies, vol.~92, Princeton
  University Press, Princeton, NJ, 1979.

\bibitem{MahowaldImJ}
Mark Mahowald, \emph{The image of {$J$} in the {EHP} sequence}, Ann. of Math.
  (2) \textbf{116} (1982), 65--112.

\bibitem{MahowaldThompson87}
Mark Mahowald and Robert~D. Thompson, \emph{A commentary on ``{The} image of
  {$J$} in the {EHP} sequence''}, Algebraic Topology (Seattle, 1985), Lecture
  Notes in Math., vol. 1286, Springer, Berlin, 1987, pp.~298--304.

\bibitem{Margolis}
H.~R. Margolis, \emph{Spectra and the {Steenrod} algebra: modules over the
  {Steenrod} algebra and the stable homotopy category}, North-Holland
  Mathematical Library, vol.~29, North-Holland, Amsterdam, 1983.

\bibitem{MasseyPeterson}
W.~S. Massey and F.~P. Peterson, \emph{The mod 2 cohomology structure of
  certain fibre spaces}, Mem. Amer. Math. Soc., vol.~74, American Mathematical
  Society, Providence, RI, 1967.

\bibitem{MayGILS}
J.~P. May, \emph{The geometry of iterated loop spaces}, Lecture Notes in
  Mathematics, vol. 271, Springer-Verlag, Berlin-New York, 1972.

\bibitem{MayPonto}
J.~P. May and K.~Ponto, \emph{More concise algebraic topology: localization,
  completion, and model categories}, Chicago Lectures in Mathematics,
  University of Chicago Press, Chicago, 2012.

\bibitem{MaySimplicial}
J.~Peter May, \emph{Simplicial objects in algebraic topology}, University of
  Chicago Press, Chicago, 1967, Midway reprint 1982.

\bibitem{McCleary}
John McCleary, \emph{A user's guide to spectral sequences}, second ed.,
  Cambridge Studies in Advanced Mathematics, vol.~58, Cambridge University
  Press, Cambridge, 2001.

\bibitem{MilnorSteenrod}
John Milnor, \emph{The {S}teenrod algebra and its dual}, Ann. of Math. (2)
  \textbf{67} (1958), 150--171.

\bibitem{MilnorCW}
\bysame, \emph{On spaces having the homotopy type of a {CW}-complex}, Trans.
  Amer. Math. Soc. \textbf{90} (1959), 272--280.

\bibitem{MilnorTDV}
John~W. Milnor, \emph{Topology from the differentiable viewpoint}, The
  University Press of Virginia, Charlottesville, 1965.

\bibitem{MilnorMoore}
John~W. Milnor and John~C. Moore, \emph{On the structure of {H}opf algebras},
  Ann. of Math. (2) \textbf{81} (1965), 211--264.

\bibitem{MilnorStasheff}
John~W. Milnor and James~D. Stasheff, \emph{Characteristic classes}, Annals of
  Mathematics Studies, vol.~76, Princeton University Press, Princeton, NJ,
  1974.

\bibitem{MorganTian}
John Morgan and Gang Tian, \emph{Ricci flow and the {Poincar\'e} conjecture},
  Clay Mathematics Monographs, vol.~3, American Mathematical Society,
  Providence, RI; Clay Mathematics Institute, Cambridge, MA, 2007.

\bibitem{Moss}
R.~M.~F. Moss, \emph{On the composition pairing of {A}dams spectral sequences},
  Proc. London Math. Soc. (3) \textbf{18} (1968), 179--192.

\bibitem{Neeman}
Amnon Neeman, \emph{Triangulated categories}, Annals of Mathematics Studies,
  vol. 148, Princeton University Press, Princeton, NJ, 2001.

\bibitem{Oka}
Shichiro Oka, \emph{Ring spectra with few cells}, Japan. J. Math. (N.S.)
  \textbf{5} (1979), 81--100.

\bibitem{Ouyang}
Zexuan Ouyang, \emph{A positively curved metric on the {Gromoll--Meyer}
  sphere}, 2026, arXiv:2609.11484v1.

\bibitem{PW}
Peter Petersen and Frederick Wilhelm, \emph{An exotic sphere with positive
  sectional curvature}, 2008, arXiv:0805.0812v3.

\bibitem{Ravenel}
Douglas~C. Ravenel, \emph{Complex cobordism and stable homotopy groups of
  spheres}, second ed., AMS Chelsea Publishing, Providence, RI, 2004, page
  numbers refer to the author's online version of this edition (PDF of March
  2008), whose pagination can differ from that of the printed book.

\bibitem{RW}
Philipp Reiser and David~J. Wraith, \emph{A generalization of the {Perelman}
  gluing theorem and applications}, 2026, arXiv:2308.06996v3, to appear in
  Math. Ann.

\bibitem{Schultz72}
Reinhard Schultz, \emph{Composition constructions on diffeomorphisms of
  {$S^p\times S^q$}}, Pacific J. Math. \textbf{42} (1972), 739--754.

\bibitem{Serre}
Jean-Pierre Serre, \emph{Homologie singuli{\`e}re des espaces fibr{\'e}s.
  {A}pplications}, Ann. of Math. (2) \textbf{54} (1951), no.~3, 425--505.

\bibitem{Shimomura}
Katsumi Shimomura, \emph{The homotopy groups of the {$L_2$}-localized
  {Toda}--{Smith} spectrum {$V(1)$} at the prime $3$}, Trans. Amer. Math. Soc.
  \textbf{349} (1997), no.~5, 1821--1850.

\bibitem{SilvermanAEC}
Joseph~H. Silverman, \emph{The arithmetic of elliptic curves}, 2 ed., Graduate
  Texts in Mathematics, vol. 106, Springer, 2009.

\bibitem{SmithLNM}
Larry Smith, \emph{Lectures on the {Eilenberg}--{Moore} spectral sequence},
  Lecture Notes in Math., vol. 134, Springer-Verlag, Berlin, 1970.

\bibitem{Snaith}
Victor~P. Snaith, \emph{A stable decomposition of {$\Omega^nS^nX$}}, J. London
  Math. Soc. (2) \textbf{7} (1974), 577--583.

\bibitem{Sp}
Llohann~D. Speran{\c c}a, \emph{Pulling back the {Gromoll--Meyer} construction
  and models of exotic spheres}, Proc. Amer. Math. Soc. \textbf{144} (2016),
  no.~7, 3181--3196.

\bibitem{Stolz}
Stephan Stolz, \emph{Simply connected manifolds of positive scalar curvature},
  Ann. of Math. (2) \textbf{136} (1992), no.~3, 511--540.

\bibitem{sage}
{The Sage Developers}, \emph{{SageMath}, the {S}age {M}athematics {S}oftware
  {S}ystem ({V}ersion 10.9)}, 2026, \url{https://www.sagemath.org}.

\bibitem{Tho}
Robert~D. Thompson, \emph{The {$v_1$}-periodic homotopy groups of an unstable
  sphere at odd primes}, Trans. Amer. Math. Soc. \textbf{319} (1990), 535--559.

\bibitem{Thorpe}
John~A. Thorpe, \emph{The zeroes of nonnegative curvature operators}, J.
  Differential Geom. \textbf{5} (1971), 113--125, Erratum, J. Differential
  Geom. \textbf{11} (1976), 315.

\bibitem{Toda}
Hirosi Toda, \emph{Composition methods in homotopy groups of spheres}, Annals
  of Mathematics Studies, vol.~49, Princeton University Press, Princeton, 1962.

\bibitem{Toda67}
\bysame, \emph{An important relation in homotopy groups of spheres}, Proc.
  Japan Acad. \textbf{43} (1967), 839--842.

\bibitem{Toda68}
\bysame, \emph{Extended $p$-th powers of complexes and applications to homotopy
  theory}, Proc. Japan Acad. \textbf{44} (1968), 198--203.

\bibitem{TodaKyoto}
\bysame, \emph{Algebra of stable homotopy of {$Z_p$}-spaces and applications},
  J. Math. Kyoto Univ. \textbf{11} (1971), 197--251.

\bibitem{TodaTopology}
\bysame, \emph{On spectra realizing exterior parts of the {Steenrod} algebra},
  Topology \textbf{10} (1971), 53--65.

\bibitem{WangMR}
Guozhen Wang, \emph{{MinimalResolution} (code for computing algebraic {N}ovikov
  spectral sequence)}, 2020, source code,
  \url{https://github.com/pouiyter/MinimalResolution}.

\bibitem{Wang21}
\bysame, \emph{Computations of the {A}dams--{N}ovikov {$E_2$}-term}, Chinese
  Ann. Math. Ser. B \textbf{42} (2021), no.~4, 551--560.

\bibitem{Wang}
Wei Wang, \emph{On some {Gromoll} filtration groups and fundamental groups of
  {$\mathrm{Diff}_{\partial}(D^n)$}}, Math. Z. \textbf{314} (2026), no.~2,
  Paper No. 26.

\bibitem{WilkingSurvey}
Burkhard Wilking, \emph{Nonnegatively and positively curved manifolds}, Surveys
  in Differential Geometry, vol.~11, International Press, 2007,
  arXiv:0707.3091, pp.~25--62.

\bibitem{Wraith}
David~J. Wraith, \emph{Exotic spheres with positive {Ricci} curvature}, J.
  Differential Geom. \textbf{45} (1997), no.~3, 638--649.

\bibitem{Ziller}
Wolfgang Ziller, \emph{Riemannian manifolds with positive sectional curvature},
  Geometry of Manifolds with Non-negative Sectional Curvature (Rafael Herrera
  and Luis Hern{\'a}ndez-Lamoneda, eds.), Lecture Notes in Math., vol. 2110,
  Springer, Cham, 2014, pp.~1--19.

\end{thebibliography}
\end{document}